\documentclass[11pt,reqno]{amsart}
\usepackage[utf8]{inputenc}
\usepackage[T1]{fontenc}
\usepackage[a4paper,margin=1.15in]{geometry}
\usepackage{amsmath,amssymb,amsthm,enumitem,booktabs,array}
\usepackage{tikz}
\usepackage{needspace}
\usetikzlibrary{shapes.geometric,decorations.pathreplacing,arrows.meta}
\definecolor{okblue}{HTML}{0072B2}
\definecolor{okvermillion}{HTML}{D55E00}
\definecolor{okgreen}{HTML}{009E73}
\definecolor{okorange}{HTML}{E69F00}
\definecolor{oksky}{HTML}{56B4E9}
\definecolor{okyellow}{HTML}{F0E442}
\colorlet{isoline}{okblue!75}
\colorlet{anline}{okyellow!40!black}
\tikzset{
	cl/.style={draw,line width=0.9pt,inner sep=0pt,font=\small},
	cl-OO/.style={cl,regular polygon,regular polygon sides=6,draw=okorange!85!black,fill=okorange!30},
	cl-RO/.style={cl,diamond,aspect=1,draw=okvermillion,fill=okvermillion!22},
	cl-RRn/.style={cl,circle,draw=okgreen,fill=okgreen!22},
	cl-RRa/.style={cl,rectangle,draw=okblue,fill=okblue!20,double=white,double distance=1.1pt},
	cl-Op/.style={cl-OO},
	cl-Np/.style={cl-RO},
	cl-Nm/.style={cl-RRn},
	cl-Na/.style={cl-RRa},
	cl-Rp/.style={cl,rectangle,draw=okblue,fill=okblue!20},
	isobox/.style={rounded corners=5pt,draw=isoline,line width=0.7pt},
	anbox/.style={rounded corners=5pt,draw=anline,line width=0.7pt,dash pattern=on 3.5pt off 2pt},
	neutralbox/.style={rounded corners=5pt,draw=black!45,line width=0.7pt},
	boxlabel/.style={font=\small,anchor=north,inner sep=0pt,align=center},
	ed/.style={draw=black!72,line width=0.8pt},
	ar/.style={line width=0.8pt,-{Stealth[length=2.4mm,width=1.9mm]},shorten >=0.5pt},
	al/.style={font=\small,inner sep=1.2pt}
}
\usepackage[colorlinks=true,linkcolor=blue,citecolor=blue,urlcolor=blue]{hyperref}
\hypersetup{pdftitle={Connected components of the rational Richelot isogeny graph of superspecial abelian surfaces over a prime field},pdfauthor={Hung Dang}}

\newtheorem{mainthm}{Theorem}
\newtheorem{maincor}[mainthm]{Corollary}
\newtheorem{lemma}{Lemma}[section]
\newtheorem{proposition}[lemma]{Proposition}
\newtheorem{corollary}[lemma]{Corollary}
\theoremstyle{definition}
\newtheorem{definition}[lemma]{Definition}
\theoremstyle{remark}
\newtheorem{remark}[lemma]{Remark}

\newcommand{\Q}{\mathbb Q}
\newcommand{\Z}{\mathbb Z}
\newcommand{\F}{\mathbb F}
\newcommand{\Fp}{\F_p}
\newcommand{\A}{\mathbb A}
\newcommand{\K}{\mathbb K}
\newcommand{\GU}{\mathrm{GU}}
\newcommand{\SL}{\mathrm{SL}}
\newcommand{\GL}{\mathrm{GL}}
\newcommand{\Cl}{\mathrm{Cl}}
\newcommand{\Nm}{\operatorname{N}}
\newcommand{\Tr}{\operatorname{Tr}}
\newcommand{\End}{\operatorname{End}}
\newcommand{\Aut}{\operatorname{Aut}}
\newcommand{\Hom}{\operatorname{Hom}}
\newcommand{\ord}{\operatorname{ord}}
\newcommand{\diag}{\operatorname{diag}}
\newcommand{\cG}{\mathcal G}
\newcommand{\cA}{\mathcal A}
\newcommand{\eps}{\varepsilon}
\newcommand{\cls}[1]{\mathsf{#1}}

\newcommand{\Mass}{\operatorname{Mass}}
\newcommand{\Pic}{\operatorname{Pic}}
\newcommand{\nrd}{\operatorname{nrd}}
\newcommand{\Bq}{\mathfrak B}
\providecommand{\leg}[2]{\bigl(\frac{#1}{#2}\bigr)}

\begin{document}

\title[Components of the rational Richelot graph]{Connected components of the rational Richelot isogeny graph of superspecial abelian surfaces over a prime field}

\author{Hung Dang}
\address{Department of Mathematics, University of Phuong Dong, Hanoi, Vietnam}


\begin{abstract}
	Let \(p\ge7\) be a prime. We determine the connected components of the graph of
	principally polarised superspecial abelian surfaces over \(\Fp\) with Frobenius
	\(\pi^{2}=\pm p\) and their \((2,2)\)-isogenies defined over \(\Fp\). For
	\(\pi^{2}=p\) the graph is connected. For \(\pi^{2}=-p\) it has
	\(\#Y_p\,(1+T(2,p))\) components if \(p\not\equiv7\pmod8\) and \(\#Y_p\) if
	\(p\equiv7\pmod8\), where \(Y_p\) is the quotient of the class group of
	\(\Q(\sqrt{-p})\) by the classes of the primes above \(2\), and \(T(2,p)\) is the
	type number of an Eichler order of level \(p\) in the quaternion algebra
	ramified at \(2\) and \(\infty\). The two terms correspond to whether the
	norm-one group of an associated definite quaternion algebra is compact at \(2\):
	if it is not, strong approximation applies; if it is, type numbers appear. The
	Picard group of \(\Z[\sqrt{-p}]\) acts on the graph and permutes the \(\#Y_p\)
	components of the first term transitively. The method also describes the
	\(\Fp\)-rational \((\ell,\ell)\)-isogenies for odd primes \(\ell\ne p\), and shows
	that for \(p\ge11\) every non-trivial element of this Picard group maps every
	Weil restriction with \(\pi^{2}=-p\) to a Jacobian.
\end{abstract}

\maketitle

\section{Introduction}\label{sec:intro}

Over \(\bar\F_p\) the superspecial principally polarised abelian surfaces and their
\((2,2)\)-isogenies, also called Richelot isogenies, form a connected graph \cite[Theorem~44(a)]{JordanZaytman}, as
conjectured in \cite[Conjecture~1]{CDS}, and so does its subgraph of Jacobians
\cite[Theorem~7.2]{FloritSmith}. Over \(\Fp\) this fails: the graph of the
\(\Fp\)-rational \((2,2)\)-isogenies between the surfaces with \(\pi^{2}=-p\) has
in general many components; in \cite[Section~6]{III} we computed it for the \(43\)
primes \(7\le p\le199\) and conjectured a formula for the number of its
components that contain a vertex hyperbolic at \(2\) in the sense defined below
(the components of type~A of \cite{III}), and that the graph for \(\pi^{2}=p\) is
connected \cite[Conjecture~6.2]{III}. We explain and count the components of both
graphs. The
\(\Fp\)-rational \((\ell,\ell)\)-isogenies are the similitude neighbours at
\(\ell\) of the unimodular Hermitian lattices of rank two over \(\Z[\sqrt{-p}]\),
which lie, up to similitude, in one Hermitian plane over \(\Q(\sqrt{-p})\) if
\(p\equiv7\pmod8\) and in two otherwise, and form one genus for each \(2\)-adic
class; the norm-one subgroup of the similitude group is the
norm-one group of a definite quaternion algebra over \(\Q\) (over \(\Q(\sqrt p)\)
when \(\pi^{2}=p\)). Whether that group is compact at \(\ell\) decides the answer:
if it is not, strong approximation reduces the count to a quotient of the class
group of \(\Q(\sqrt{-p})\) or of the Picard group of \(\Z[\sqrt{-p}]\); if it is,
which happens at \(\ell=2\) exactly for the vertices whose \(2\)-adic Hermitian plane
is anisotropic, the count acquires the type number of an Eichler order.

\subsection*{Notation}

Throughout, \(p\ge7\) is a prime and \(\eps\in\{\pm1\}\); Corollary~\ref{cor:wrjac}
assumes \(p\ge11\). The hypothesis \(p\ge7\) is also the standing hypothesis of
\cite{III}. The proofs do not use the results of \cite{III}: the facts that we need
on the objects defined below and on their \(\ell\)-adic modules are proved in
Appendix~\ref{app:facts}, and \cite{III} is cited for the history of the problem,
for the origin of some notation, for the places where a result proved here is also
in \cite{III} (Appendix~\ref{app:facts}), for comparisons with its results and its
computations for \(7\le p\le199\), and, in Section~\ref{sec:comp}, for the mass
formulas that certify the completeness of the computed vertex sets. Our conventions
on polarisations, Tate modules and Dieudonn\'e modules are those of \S\ref{ss:conv}.

We write \(\cA_\eps\) for the groupoid of the principally polarised
abelian surfaces \((A,\theta)\) over \(\Fp\) with \(\pi_A^{2}=\eps p\) (they are
superspecial by Lemma~\ref{lem:Aeps}(a)); \(\K=\Q(\sqrt{-p})\), with conjugation
\(a\mapsto\bar a\), norm \(\Nm\), ring of integers \(\mathcal O_\K\) and class
group \(\Cl(\mathcal O_\K)\); for a negative discriminant \(D\), \(h(D)\) is the
class number of the imaginary quadratic order of discriminant \(D\). For a prime
\(\ell\), \(R_\ell=\Z_\ell[T]/(T^{2}-\eps p)\), \(\pi\) is the class of \(T\), and
\(O_\ell\) is the maximal order of \(R_\ell\otimes\Q\); one has \(R_\ell=O_\ell\) unless
\(\ell=2\) and \(\eps p\equiv1\pmod4\), and then \(O_2=\Z_2[\xi]\) with
\(\xi=(1+\pi)/2\) and \(R_2=\Z_2+2O_2\) (\S\ref{ss:conv}). \(T_\ell A\) is the Tate
module for \(\ell\ne p\) and the covariant Dieudonn\'e module for \(\ell=p\), and
\(T_\ell(A,\theta)=(T_\ell A,\pi_A,E_\theta)\), where \(E_\theta\) is the perfect
alternating form defined by \(\theta\); it is a polarised \(\ell\)-adic module of
sign \(\eps\) (Definition~\ref{def:ladic} and Lemma~\ref{lem:Aeps}(a)), so that
\(E_\theta(\pi x,y)=\eps E_\theta(x,\pi y)\). The isomorphism class of
\(T_2(A,\theta)\) is the \(2\)-adic class of \((A,\theta)\); the classes are listed
in Table~\ref{tab:classes}. The two signs are the two
Weil polynomials \((T^{2}\mp p)^{2}\) of \cite{III}. For \(\eps=-1\) a basis
\(e_1,e_2\) of a Hermitian plane is \emph{hyperbolic} if
\(H(x,y)=x_1\bar y_2+x_2\bar y_1\), and \(\langle u_1,u_2\rangle\) denotes the form
\(u_1x_1\bar y_1+u_2x_2\bar y_2\). By Lemma~\ref{lem:Aeps}(b) every object
is the Jacobian of a superspecial curve of genus two over \(\Fp\), a product of two
supersingular elliptic curves over \(\Fp\) with the product polarisation, or a Weil
restriction, and the products and Weil restrictions are exactly the objects that
are not Jacobians: the products lie in \(\cA_{-1}\), and the Weil restrictions in
\(\cA_\eps\) are those of the supersingular \(E/\F_{p^{2}}\) with \(\pi_E=\eps p\).
Conversely (Lemma~\ref{lem:ssec}(c)), every such product, with the product
polarisation, is an object of \(\cA_{-1}\), and the Weil restriction of every
\(E/\F_{p^{2}}\) with \(\pi_E=\eps p\) is an object of \(\cA_\eps\).

\begin{table}[tb]
	\centering
	\small
	\caption{The \(2\)-adic classes (Proposition~\ref{prop:tw-class}): the \(R_2\)-module \(T_2A\), the Hermitian form \(H\) in the basis \(e_1,e_2\) (for \(\eps=+1\) the alternating form \(E\), with \(\det\) the determinant in this basis), and the cell \((d,\text{alt.})\), where \(d=\dim_{\F_2}\ker(\pi-1\mid T_2A/2T_2A)\) and ``alt.'' means \(E(x,\pi x)\in2\Z_2\) for all \(x\); the symbol before the colon is the name of the cell (\S\ref{ss:twoadic}). The last column is Lemma~\ref{lem:classes}.}\label{tab:classes}
	\renewcommand{\arraystretch}{1.12}
	\begin{tabular}{@{}rllllll@{}}
		\toprule
		\(\eps\) & \(p\) & class & module & form & cell & isotropic at \(2\)\\
		\midrule
		\(-1\) & \(3\bmod4\) & \(\cls{OO}\) & \(O_2e_1\oplus O_2e_2\) & \(H=\langle2,2\rangle\) & \(1^{6}\): \(4\), alt. & yes\\
		\(-1\) & \(3\bmod4\) & \(\cls{RO}\) & \(R_2e_1\oplus O_2e_2\) & \(H=\langle1,2\rangle\) & \(1^{4}2\): \(3\), not alt. & iff \(p\equiv7\bmod8\)\\
		\(-1\) & \(3\bmod4\) & \(\cls{RR}_{\mathrm n}\) & \(R_2e_1\oplus R_2e_2\) & \(H=\langle1,1\rangle\) & \(1^{2}2^{2}\): \(2\), not alt. & yes\\
		\(-1\) & \(3\bmod4\) & \(\cls{RR}_{\mathrm a}\) & \(R_2e_1\oplus R_2e_2\) & \(H\) hyperbolic & \(2^{3}\): \(2\), alt. & yes\\
		\(-1\) & \(1\bmod4\) & \(\cls N_{+}\) & \(R_2e_1\oplus R_2e_2\) & \(H=\langle1,1\rangle\) & \(1^{2}2^{2}\): \(2\), not alt. & no\\
		\(-1\) & \(1\bmod4\) & \(\cls N_{-}\) & \(R_2e_1\oplus R_2e_2\) & \(H=\langle1,-1\rangle\) & \(1^{2}2^{2}\): \(2\), not alt. & yes\\
		\(-1\) & \(1\bmod4\) & \(\cls N_{\mathrm a}\) & \(R_2e_1\oplus R_2e_2\) & \(H\) hyperbolic & \(2^{3}\): \(2\), alt. & yes\\
		\(+1\) & \(1\bmod4\) & \(\cls O^{+}\) & \(O_2e_1\oplus O_2e_2\) & \(E=\Tr(\det/\pi)\) & \(1^{6}\): \(4\), alt. & --\\
		\(+1\) & all & \(\cls R^{+}\) & \(R_2e_1\oplus R_2e_2\) & \(E=\Tr(\det/2\pi)\) & \(2^{3}\): \(2\), alt. & --\\
		\bottomrule
	\end{tabular}
\end{table}

\begin{definition}\label{def:graph}
	For a prime \(\ell\ne p\), \(\cG_{p,\ell}^{\eps}\) is the graph whose vertices are
	the isomorphism classes of \(\cA_\eps\), with an edge from \((A,\theta)\) to
	\((A/\mathcal K,\theta_{\mathcal K})\) for every subgroup
	\(\mathcal K\subset A[\ell]\) of order \(\ell^{2}\) that is defined over \(\Fp\) and
	isotropic for the Weil pairing of \(\theta\); here \(\theta_{\mathcal K}\) is the
	principal polarisation of \(A/\mathcal K\) whose pull-back to \(A\) is
	\(\ell\theta\), which exists and is unique (Lemma~\ref{lem:dict}). We put
	\(\cG_p^{\eps}=\cG_{p,2}^{\eps}\) and call it the \emph{rational Richelot isogeny
	graph} for \(\pi^{2}=\eps p\).
\end{definition}

The number of edges from a vertex \(v\) to a vertex \(w\) does not depend on the
representative \((A,\theta)\) of \(v\): an isomorphism
\(f\colon(A,\theta)\to(A',\theta')\) maps the subgroups \(\mathcal K\) of
Definition~\ref{def:graph} bijectively onto those of \(A'\), and induces
isomorphisms \((A/\mathcal K,\theta_{\mathcal K})\to(A'/f(\mathcal K),\theta'_{f(\mathcal K)})\),
by the uniqueness of \(\theta_{\mathcal K}\). An \emph{automorphism} of such a graph
is a permutation of its vertices that preserves, for every ordered pair \((u,w)\) of
vertices, the number of edges from \(u\) to \(w\). Isomorphisms between unions of
components are defined in the same way, and a permutation of a union of components
with this property is also called an automorphism of the graph (extended by the
identity, it is one). By Lemma~\ref{lem:dict}(c), an edge from \(v\) to \(w\) is accompanied by an edge
from \(w\) to \(v\), so the components of these graphs are those of the underlying
undirected graphs. For \(\eps=-1\) and a vertex \((A,\theta)\) let
\(H(x,y)=E_\theta(\pi x,y)+\pi E_\theta(x,y)\) be the Hermitian form on
\(T_2A\otimes\Q\), see Lemma~\ref{lem:herm}. We say that \((A,\theta)\) is
\emph{isotropic at \(2\)} if this Hermitian plane has a non-zero vector \(x\)
with \(H(x,x)=0\), \emph{anisotropic at \(2\)} otherwise, and \emph{hyperbolic at
\(2\)} if \(T_2A\) has a hyperbolic \(R_2\)-basis. By Proposition~\ref{prop:tw-class}(c) the vertices that are
hyperbolic at \(2\) are those of the classes \(\cls{RR}_{\mathrm a}\)
(\(p\equiv3\bmod4\)) and \(\cls N_{\mathrm a}\) (\(p\equiv1\bmod4\)). The \emph{mass}
of a finite set of vertices is the sum of the numbers \(1/\#\Aut_{\Fp}(A,\theta)\)
over its elements, and \(\Mass(X)\) is the mass of the set of vertices of class
\(X\). Let \(\A_f\) be the ring of finite ad\`eles of \(\Q\), \(\A_{\K,f}^{\times}\) the
group of finite id\`eles of \(\K\),
\(\Pic=\Pic(\Z[\sqrt{-p}])=\A_{\K,f}^{\times}/\K^{\times}\prod_\ell R_\ell^{\times}\)
(\S\ref{ss:picard}) and
\[
Y_p=\Cl(\mathcal O_\K)\big/\bigl\langle[\mathfrak q]:\ \mathfrak q
\text{ a prime of }\mathcal O_\K\text{ above }2\bigr\rangle .
\]

\needspace{6\baselineskip}
\subsection*{Results}

\begin{mainthm}\label{thm:main1}
	\begin{enumerate}[label=\textup{(\alph*)},leftmargin=*]
		\item The graph \(\cG_p^{+}\) is connected.
		\item The vertices of \(\cG_p^{-}\) that are isotropic at \(2\) form exactly
		\(\#Y_p\) components, and \(\#Y_p\) is \(h(-4p)/2\) if \(p\equiv1\pmod4\),
		\(h(-p)\) if \(p\equiv3\pmod8\), and \(h(-p)/\ord[\mathfrak p_2]\) if
		\(p\equiv7\pmod8\), where \(\mathfrak p_2\) is a prime above \(2\). The group
		\(\Pic\) acts on the set of these vertices by automorphisms of \(\cG_p^{-}\)
		that preserve the \(2\)-adic class and the group \(\Aut_{\Fp}(A,\theta)\) up to
		isomorphism; its action on these components factors through the quotient
		\(Y_p\) of \(\Pic\), and the induced action of \(Y_p\) is simply
		transitive. In particular these components
		are pairwise isomorphic, by isomorphisms that respect the \(2\)-adic classes
		and the orders of the automorphism groups, and they have the same mass.
		\item The vertices of \(\cG_p^{-}\) that are anisotropic at \(2\) are those of
		class \(\cls{RO}\) if \(p\equiv3\pmod8\) and those of class \(\cls N_{+}\) if
		\(p\equiv1\pmod4\); there are none if \(p\equiv7\pmod8\). If \(p\not\equiv7\pmod8\), they form exactly
		\[
		\#Y_p\cdot T(2,p)
		\]
		components, where \(T(2,p)\) is the type number of an Eichler order of level
		\(p\) in the quaternion algebra over \(\Q\) ramified at \(2\) and \(\infty\),
		given explicitly by Proposition~\ref{prop:pizer}. Each of these components
		has at most six vertices and is a complete graph with a loop at every vertex
		or a complete bipartite graph. They are not always pairwise isomorphic by
		isomorphisms that preserve the orders of the automorphism groups: for
		\(p=13\) there are two of them, and they have different masses
		\textup{(}\S\textup{\ref{ss:aniso-mass})}.
	\end{enumerate}
\end{mainthm}

As the vertices isotropic at \(2\) and those anisotropic at \(2\) form unions of
components (Lemma~\ref{lem:X0}), Theorem~\ref{thm:main1}(b),(c) give the number of
components of \(\cG_p^{-}\):
\[
\#Y_p\,\bigl(1+T(2,p)\bigr)\quad\text{if }p\not\equiv7\pmod8,\qquad
\#Y_p\quad\text{if }p\equiv7\pmod8 .
\]

Part~(a) and the count in (b) are Conjecture~6.2 of \cite{III}: the components
counted there are those formed by the vertices isotropic at \(2\)
(Lemmas~\ref{lem:X0} and~\ref{lem:hyppath}). Part~(b) also proves the expectation, stated in
\cite[Section~6]{III}, that the class group permutes these components. The factor \(T(2,p)\) grows like \(p/48\); for \(p=131\) the
formula in (c) gives \(5\cdot5=25\) components, as in the computation shown in
Figure~\ref{fig:p131}.

\emph{Idea of the proof.} Fix a vertex \((A_0,\theta_0)\) hyperbolic at \(2\), let
\(\GU\) be the group of similitudes of the Rosati involution in
\(\End^{0}_{\Fp}(A_0)\cong M_2(\K)\), \(\mu\) its multiplier,
\(\nu=(\det/\mu,\mu)\) its map to the torus
\(T\) of norm-one elements of \(\K\) and multipliers, \(\mathcal H\subset\GU(\Q_2)\)
the stabiliser of the component of \(T_2A_0\) in the graph of the lattices at
\(2\), and \(U^{(2)}\) the stabiliser of \((T_\ell A_0)_{\ell\ne2}\). Tate's theorem
with polarisations identifies the set \(\mathcal C_{\mathrm{iso}}\) of the components
of (b) with a double coset space, and \(\nu\) maps it to the torus
(Section~\ref{sec:iso}):
\[
\mathcal C_{\mathrm{iso}}\cong\GU(\Q)\backslash\GU(\A_f)/\mathcal H\,U^{(2)}
\xrightarrow{\ \nu\ }T(\Q)^{+}\backslash T(\A_f)/\nu(\mathcal H\,U^{(2)})
\cong\Cl(\mathcal O_\K)/\langle[\mathfrak q]:\mathfrak q\mid2p\rangle=Y_p .
\]
The last equality holds because the prime above \(p\) is principal. The kernel
\(G^{1}\) of \(\nu\) is the norm-one group of a definite quaternion
algebra \(\Bq\) over \(\Q\), split at \(2\); the local graph at \(2\) gives \(G^{1}(\Q_2)\subset\mathcal H\) and \(\nu(\mathcal H)=\nu(\GU(\Q_2))\), hence \(\mathcal H=\GU(\Q_2)\), and strong
approximation for \(G^{1}\) with respect to \(\{2\}\), which applies because
\(G^{1}(\Q_2)\) is not compact, makes the middle map bijective
(Proposition~\ref{prop:cosets}). Here the component of \(T_2A_0\) in the local graph
is infinite modulo scalars (Figure~\ref{fig:local}, left). For the vertices anisotropic at \(2\) the quaternion
algebra is ramified at \(2\) and \(G^{1}(\Q_2)\) is compact. There the local graph
at \(2\) is connected: its vertices sit on levels of three lattices each,
consecutive levels are completely joined, and modulo \(\Q_2^{\times}\) it is
\(K_{3,3}\) (Lemma~\ref{lem:anisolocal} and Figure~\ref{fig:local}, right). So the
stabiliser of the component of the base lattice is again all of \(\GU(\Q_2)\), but
strong approximation with respect to \(\{2\}\) is not available; the
components are the double cosets of \(\GU(\Q_2)U^{(2)}\), and writing
\(\GU\) as a quotient of \(\K^{\times}\times\Bq'^{\times}\), with \(\Bq'\) the
quaternion algebra of a vertex anisotropic at \(2\), splits them into \(Y_p\) times
the type set of an Eichler order of level \(p\) (Section~\ref{sec:aniso}). For
\(\pi^{2}=p\) the same argument as in the non-compact case works with the reduced
norm of a quaternion algebra over \(\Q(\sqrt p)\) as multiplier
(Section~\ref{sec:plus}).

For odd degrees the quaternion algebra is split at \(\ell\) for all vertices, and
the same method gives the following. For a prime \(\mathfrak l\) of \(\mathcal O_\K\)
above \(\ell\) we also write \([\mathfrak l]\) for its class in \(\Pic\)
(Section~\ref{sec:odd}).

\begin{mainthm}\label{thm:main2}
	Let \(\ell\ne p\) be an odd prime and \(\mathfrak l\) a prime of
	\(\mathcal O_\K\) above \(\ell\).
	\begin{enumerate}[label=\textup{(\alph*)},leftmargin=*]
		\item Every edge of \(\cG_{p,\ell}^{\eps}\) joins two vertices of the same
		\(2\)-adic class and has an opposite edge. Every vertex has exactly
		\(\ell+3\), resp.\ \(\ell+1\), outgoing edges if \(\eps=-1\) and
		\(\leg{-p}{\ell}=1\), resp.\ \(-1\), and \((\ell+1)^{2}\), resp.\
		\(\ell^{2}+1\), if \(\eps=+1\) and \(\leg p\ell=1\), resp.\ \(-1\).
		\item Let \(X\) be a \(2\)-adic class of sign \(-1\). The components of
		\(\cG_{p,\ell}^{-}\) that contain a vertex of class \(X\) consist of vertices of
		class \(X\) and are in bijection with \(G_X/\langle[\mathfrak l]\rangle\), where
		\(G_X=\Pic\) if \(p\equiv3\pmod8\) and \(X\in\{\cls{RR}_{\mathrm n},
		\cls{RR}_{\mathrm a}\}\), \(G_X=\Cl(\mathcal O_\K)/\langle[\mathfrak p_2]\rangle\) if
		\(p\equiv1\pmod4\) and \(X\in\{\cls N_{-},\cls N_{+}\}\), and
		\(G_X=\Cl(\mathcal O_\K)\) otherwise. The group \(\Pic\) acts on the vertices of
		class \(X\) by automorphisms of \(\cG_{p,\ell}^{-}\), transitively on these
		components, which are therefore pairwise isomorphic and have the same mass.
		\item In the graph \(\cG_p^{-}\cup\cG_{p,\ell}^{-}\), which has the edges of both
		graphs, the vertices isotropic at \(2\) form
		\(\#\Cl(\mathcal O_\K)/\langle[\mathfrak q]:\mathfrak q\mid2\ell\rangle\)
		components. If \(p\not\equiv7\pmod8\), the vertices anisotropic at \(2\) form as
		many components, and these are the components of \(\cG_{p,\ell}^{-}\) on them.
		\item For \(\eps=+1\) the vertices of each \(2\)-adic class form exactly one
		component of \(\cG_{p,\ell}^{+}\); the classes are \(\cls R^{+}\) and, if
		\(p\equiv1\pmod4\), \(\cls O^{+}\).
		\item Let \(S\) be a non-empty finite set of odd primes different from \(p\).
		Statements \textup{(b)} and \textup{(c)} hold for
		\(\bigcup_{\ell\in S}\cG_{p,\ell}^{-}\) in place of \(\cG_{p,\ell}^{-}\), with
		\(\langle[\mathfrak l]\rangle\) replaced by the image in \(G_X\) of the subgroup
		of \(\Pic\) generated by the classes of the primes above the elements of
		\(S\), and \(\langle[\mathfrak q]:\mathfrak q\mid2\ell\rangle\) by
		\(\langle[\mathfrak q]:\mathfrak q\mid2\text{ or }\mathfrak q\mid\ell\text{ for
		some }\ell\in S\rangle\).
	\end{enumerate}
\end{mainthm}

\begin{figure}[!b]
	\centering
	\begin{tikzpicture}[x=1cm,y=1cm,
		lv/.style={circle,fill=black!72,inner sep=0pt,minimum size=5.5pt},
		pv/.style={circle,fill=okblue,draw=white,line width=0.6pt,inner sep=0pt,minimum size=8.5pt},
		ge/.style={draw=black!35,line width=0.7pt},
		pe/.style={draw=okblue,line width=2pt},
		ke/.style={draw=okvermillion,line width=1pt},
		lb/.style={font=\small,inner sep=1.5pt}]
		\draw[isobox] (0,-1.25) rectangle (8.25,3.95);
		\node[boxlabel] at (4.125,3.78) {isotropic at \(2\)};
		\foreach \k/\y in {0/0,1/1.25,2/2.5}
		\node[lb,anchor=west] at (0.12,\y) {\(k=\k\)};
		\foreach \i in {-2,...,2} \node[lv] (a\i) at ({4.65+1.1*\i},0) {};
		\foreach \j in {-3,...,2} \node[lv] (b\j) at ({5.2+1.1*\j},1.25) {};
		\foreach \i in {-2,...,2} \node[lv] (c\i) at ({4.65+1.1*\i},2.5) {};
		\foreach \i in {-2,...,2} {
			\pgfmathtruncatemacro{\jl}{\i-1}
			\draw[ge] (a\i) -- (b\jl);
			\draw[ge] (a\i) -- (b\i);
			\draw[ge] (c\i) -- (b\jl);
			\draw[ge] (c\i) -- (b\i);
		}
		\draw[pe] (a0) -- (b0) -- (c1);
		\node[pv] at (a0) {};
		\node[pv] at (b0) {};
		\node[pv] at (c1) {};
		\foreach \i in {-2,...,2}
		\node[lb,below=3pt] at (a\i) {\(\i\)};
		\node[lb,anchor=west,text=okblue!80!black] at ([xshift=2pt]a0.east) {\(L_0\)};
		\node[lb,anchor=west,text=okblue!80!black] at ([xshift=2pt]b0.east) {\(\delta L_0\)};
		\node[lb,anchor=west,text=okblue!80!black] at ([xshift=2pt]c1.east) {\(\tau L_0\)};
		\foreach \y in {0,2.5} {
			\node at (1.9,\y) {\(\cdots\)};
			\node at (7.42,\y) {\(\cdots\)};
		}
		\node at (1.38,1.25) {\(\cdots\)};
		\node at (7.95,1.25) {\(\cdots\)};
		\node at (5.2,3.15) {\(\vdots\)};
		\node at (5.2,-0.85) {\(\vdots\)};
		\draw[anbox] (8.55,-1.25) rectangle (15.1,3.95);
		\node[boxlabel] at (11.825,3.78) {anisotropic at \(2\)};
		\foreach \k/\y in {0/0,1/1.25,2/2.5} {
			\node[lb,anchor=west] at (8.65,\y) {\(W_2(\k)\)};
			\foreach \i in {-1,0,1} \node[lv] (w\k\i) at ({11.1+0.95*\i},\y) {};
		}
		\draw[okvermillion,line width=0.7pt,dash pattern=on 3pt off 2pt,rounded corners=4pt]
		(9.8,-0.72) rectangle (12.4,1.6);
		\foreach \i in {-1,0,1} \foreach \j in {-1,0,1} {
			\draw[ke] (w0\i) -- (w1\j);
			\draw[ge] (w1\i) -- (w2\j);
		}
		\node[lb,below=3pt] at (w0-1) {\(L_X\)};
		\node at (11.1,3.15) {\(\vdots\)};
		\node at (11.1,-0.95) {\(\vdots\)};
		\draw[decorate,decoration={brace,amplitude=5pt},line width=0.7pt] (12.58,1.6) -- (12.58,-0.72);
		\node[lb,anchor=west,align=left] at (12.78,0.44) {modulo \(\Q_2^{\times}\):\\[2pt] \textcolor{okvermillion!85!black}{\(K_{3,3}\)}};
	\end{tikzpicture}
	\caption{The local graph \(\Gamma=\Gamma_2\) at \(2\) (\S\ref{sec:local}), with each
		lattice \(L\) on the level \(k(L)\); edges join consecutive levels, and the scalar
		\(2\) maps the level \(k\) onto the level \(k-2\) (\S\ref{ss:lattices}). Left,
		schematic: base lattice \(L_0=T_2A_0\), hyperbolic at \(2\); on the level \(0\), the
		vertex marked \(n\) is \(\diag(2^{-n},2^{n})L_0\); these lie in the component of
		\(L_0\) and are pairwise distinct modulo \(\K_2^{\times}\) (Lemma~\ref{lem:SU} and
		the paragraph after Lemma~\ref{lem:nuH}); \(L_0,\delta L_0,\tau L_0\) (blue) is a
		path (Lemma~\ref{lem:steps}(i)); the grey edges are only schematic. Right: base
		lattice \(L_X=T_2A_1\), anisotropic at \(2\); each level \(W_2(k)\) has three
		lattices, each joined to every lattice of \(W_2(k+1)\), and modulo
		\(\Q_2^{\times}\) the graph is \(K_{3,3}\) on \(W_2(0)\sqcup W_2(1)\) (vermilion;
		Lemma~\ref{lem:anisolocal}(c),(d) and the paragraph after it).}\label{fig:local}
\end{figure}

Isogenies of finitely many odd degrees, together with the \((2,2)\)-isogenies,
connect all vertices isotropic at \(2\), but no isogeny of odd degree joins a
vertex isotropic at \(2\) to one that is not (Corollary~\ref{cor:connect}).

\begin{maincor}\label{cor:wrjac}
	Let \(p\ge11\). For every non-trivial element \(\mathfrak c\) of \(\Pic\) and every Weil
	restriction \((A,\theta)\in\cA_{-1}\) of a supersingular elliptic curve
	\(E/\F_{p^{2}}\) with \(\pi_E=-p\), with its principal polarisation, the image of
	\((A,\theta)\) under \(\mathfrak c\), for the action of Theorem~\textup{\ref{thm:main1}(b)},
	is the Jacobian of a curve of genus two.
\end{maincor}

Robert defined an action of \(\Pic\) on the abelian varieties over \(\Fp\)
isogenous to a power of a supersingular elliptic curve
\cite[Corollary~4.25]{Robert} and conjectured that acting by an invertible ideal on
the Weil restriction of a supersingular \(E/\F_{p^{2}}\) does not give another Weil
restriction unless \(E\) is defined over \(\Fp\) \cite[Remark~5.23]{Robert};
Corollary~\ref{cor:wrjac} is an analogue of this statement for the action of
Theorem~\ref{thm:main1}(b), without exceptions. On the products of elliptic curves
with the product polarisation that are isotropic at \(2\), where both actions are
diagonal \cite[Example~4.20 and Theorem~4.21]{Robert}, the class of an invertible
ideal \(\mathfrak a\) acts in Theorem~\ref{thm:main1}(b) as the class of
\(\mathfrak a^{-1}\) acts in \cite{Robert} (Proposition~\ref{prop:products}); we
have not compared the two actions on the other vertices, and Robert's statement
concerns the underlying surfaces, which are all isomorphic to products of elliptic
curves when the polarisation is forgotten \cite[Lemma~2.2 and Example~4.10]{Robert}.
In the terminology of \cite[Definition~2.9]{Robert} the edges of \(\cG_p^{-}\) are
the \(2\)-isogenies between principally polarised surfaces, so, by
Theorem~\ref{thm:main1}, the \(\Fp\)-rational \(\ell\)-isogeny graphs of
\cite[Remark~5.23]{Robert}, conjectured there to be expanders, are for \(\ell=2\) in
general not connected. For odd \(\ell\ne p\) these graphs, whose edges are those of
\(\cG_{p,\ell}^{-}\), are never connected: their edges preserve the \(2\)-adic class
(Theorem~\ref{thm:main2}(a)), and the Weil restrictions and the products of two
supersingular elliptic curves over \(\Fp\) have different classes
(Proposition~\ref{prop:tw-prodwr}).

\subsection*{What is known and what is proved here}
For Hermitian lattices over the maximal order \(\mathcal O_\K\) the mechanism
behind Theorems~\ref{thm:main1}(b) and~\ref{thm:main2}(b) is classical. By Shimura
\cite[Theorem~5.24, Proposition~5.27 and \S5.28]{Shimura64}, stated there for
indefinite forms, in the form given by Schiemann \cite[Theorem~2.10]{Schiemann}
and Kirschmer \cite[Theorem~4.3 and Lemma~4.6]{Kirschmer19}, a genus of Hermitian
\(\mathcal O_\K\)-lattices is a disjoint union of finitely many special genera,
whose number is computed from the class group of \(\K\) (for unimodular lattices
of rank two see also \cite[Lemmas~2.2 and~2.4]{HashimotoKoseki1}). Kneser's
neighbour method was adapted to Hermitian lattices by Hoffmann \cite{Hoffmann} and
Schiemann \cite{Schiemann}, after Iyanaga for \(\Z[i]\) \cite[p.~400]{Hoffmann}; if
the space is isotropic at the prime below a prime \(\mathfrak P\) of
\(\mathcal O_\K\), the \(\mathfrak P\)-neighbours of a lattice reach its whole
special genus \cite[Corollary~2.7]{Schiemann}, and when \(\mathfrak P\) is
unramified or prime to \(2\), a neighbour step moves the special genus by the class
of \(\mathfrak P^{-1}\bar{\mathfrak P}\) \cite[p.~495]{Schiemann},
\cite[Lemma~4.5]{Kirschmer19} (up to inversion: the two sources use opposite
conventions). In rank two, \(\mathrm{SU}(V)\) is the norm-one group of a definite
quaternion algebra over \(\Q\) that is split exactly at the primes where \(V\) is
isotropic \cite[(2.1) and Lemma~2.1]{HashimotoKoseki2}; strong approximation,
there for the quaternionic unitary group, is also the tool of Jordan and Zaytman
over \(\bar\F_p\)
\cite[Theorem~43]{JordanZaytman}, and Corte-Real Santos, K{\i}r, Ta\"{\i}bi and
Wesolowski describe the components and the periodicity of the superspecial isogeny
graphs over \(\bar\F_p\), with level structure, through the multiplier
\cite[Theorem~4.1 and Proposition~4.2]{CKTW}. Combining these results, for
\(p\equiv3\pmod4\) the graph whose vertices are the lattices of a genus of
unimodular \(\mathcal O_\K\)-lattices of rank two, in a space isotropic at \(2\),
and whose edges are their \(\mathfrak P\)-neighbours for the primes
\(\mathfrak P\mid2\) has \(\#Y_p\) components; this is a statement about a graph of
\(\mathcal O_\K\)-lattices, not about \(\cG_p^{-}\) or its restriction to the
vertices of class \(\cls{OO}\). Likewise, for odd \(\ell\) the count of
Theorem~\ref{thm:main2}(b) is classical for the classes whose lattices at \(2\) are
\(O_2\)-lattices; the case \(\pi^{2}=p\) is the standard strong approximation
argument for a definite quaternion algebra over a real quadratic field
\cite[Proposition~7.3]{KirschmerVoight}, cf.\ \cite[Theorem~43]{JordanZaytman}; and the
type numbers of Eichler orders were computed by Pizer
\cite[Theorems~16 and~26]{Pizer76}.

These results do not cover the graph \(\cG_p^{-}\), nor the graphs
\(\cG_{p,\ell}^{-}\), \(\ell\) odd, on the classes whose lattices at \(2\) are not
\(O_2\)-lattices. For \(p\equiv3\pmod4\) the vertices of \(\cG_p^{-}\) run over four
\(2\)-adic classes, three of which consist of lattices over the non-maximal order
\(\Z_2[\sqrt{-p}]\), and the \((2,2)\)-isogenies move between them; neighbours of
unimodular lattices over non-maximal quadratic orders are constructed by Hoffmann
\cite[\S8]{Hoffmann}, and such lattices are enumerated by Kirschmer, Narbonne,
Ritzenthaler and Robert \cite{KNRR}, but we found no theory of their components.
For \(p\equiv1\pmod4\) the prime \(2\) is dyadic and ramified in \(\K\), a case
excluded by the formula for the shift, and there a neighbour may leave the genus
\cite[Lemma~2.8]{Schiemann}. The edges are similitudes, not isometries, and the
identification of the isogeny graphs with graphs of lattices requires Tate's
theorem with polarisations (Section~\ref{sec:lattices}).

The closest prior work on the \(\Fp\)-rational surfaces is that of Lin, Xue and
Yu, who use the same local-global argument, with the Hilbert symbols
\((\,\cdot\,,-p)_\ell\) and the product formula, to decide in which Hermitian spaces
there are lattices \(L\) with \(\sqrt{-p}\,L^{\vee}=L\)
\cite[Lemma~4.2 and Theorem~4.11]{LinXueYu}; these correspond to the polarisations
with kernel \(A[\pi_A]\), ours to the principal polarisations, and for
\(p\equiv3\pmod8\) their determinant class \([2]\) is the analogue of the class
\(\cls{RO}\). The dictionary between the \(\Q\)-polarised abelian varieties over
\(\Fp\) isogenous to a power of a supersingular elliptic curve with endomorphism
ring \(\Z[\sqrt{-p}]\) and the positive definite Hermitian
\(\Z[\sqrt{-p}]\)-lattices, in which the principal polarisations correspond to the
perfect forms, is due to Ibukiyama, Karemaker and Yu \cite[Corollary~4.6 and
Lemma~4.4]{IKY}, see \cite[Theorem~2.1]{LinXueYu}; at the level of lattices, the
bijections induced by central id\`eles go back to Hashimoto and Koseki
\cite[Proposition~2.8]{HashimotoKoseki1}. Without polarisations, Xue, Yang and Yu
describe the superspecial abelian surfaces over \(\Fp\) by lattices
\cite[Proposition~5.1]{XYY} and count them through class numbers; those
with \(\pi^{2}=-p\) are \(h(-4p)\) in number if \(p\equiv1\pmod4\) and
\(\bigl(4-\leg2p\bigr)h(-p)\) if \(p\equiv3\pmod4\) \cite[(5.5)]{XYY}. For ordinary
abelian surfaces, Brooks, Jetchev and Wesolowski describe the components of
polarised isogeny graphs through Cayley graphs of a Shimura class group
\cite[Theorem~5.7]{BJW}; Castryck, Dina, Kutas and Lorenzon \cite{CDKL} study
actions of Shimura class groups of quartic CM orders on oriented superspecial
abelian varieties, which are rank-one modules over such orders, consider in
\cite[Appendix~C]{CDKL} oriented surfaces over \(\Fp\) with \(\Pi_p^{2}=\pm p\),
whose underlying surfaces are vertices of \(\cG_p^{\pm}\), and report a relation of
one of these families to \(\Cl(\Z[\sqrt{-p}])\) \cite[Remark~4.9]{CDKL}. In genus one
Delfs and Galbraith described the \(\Fp\)-rational supersingular \(\ell\)-isogeny
graphs through the class groups of \(\Z[\sqrt{-p}]\) and \(\mathcal O_\K\), the
possible \(\Fp\)-endomorphism rings (the floor and the surface)
\cite[\S2 and Theorem~2.7]{DelfsGalbraith}; the action of \(\Cl(\Z[\sqrt{-p}])\)
through isogenies of small odd prime degree underlies CSIDH \cite{CSIDH}, and the
superspecial graph over \(\bar\F_p\) underlies the hash function of Castryck, Decru
and Smith \cite{CDS} and the algorithm of Costello and Smith \cite{CostelloSmith}. We make no claim about the security of any
cryptographic construction.

Independently, Wang, Yu, Xing, Tian and Wang \cite{WYXTW} study the same graphs for
\(\pi^{2}=-p\) through Hermitian lattices. They prove the count in
Theorem~\ref{thm:main1}(b) for \(p\equiv7\pmod8\), with the Steinitz class of
\(\mathcal O_\K\Hom_{\Fp}(E,A)\) modulo \([\mathfrak q]\), \(\mathfrak q\mid2\), as
component invariant \cite[Theorem~9 and Proposition~9]{WYXTW}; this is the case
\(p\equiv7\pmod8\) of \cite[Conjecture~6.2(a)]{III}. They also show that the graphs
of odd degree are disconnected, with at least two or four components \cite[Theorem~6]{WYXTW},
that \(\cG_p^{-}\) is disconnected for \(p\not\equiv7\pmod8\)
\cite[Theorem~7]{WYXTW}, and that, for \(p\equiv3\pmod8\), the products of an
elliptic curve with \(\Fp\)-endomorphism ring \(\Z[\sqrt{-p}]\) and one with
\(\mathcal O_\K\) form \(h(-p)\) components with three vertices and
\(h(-p)(h(-p)-1)/2\) components with six vertices \cite[Theorem~8]{WYXTW}; these
are among the components of Theorem~\ref{thm:main1}(c). They count the products and
the Weil restrictions and estimate the number of Jacobians. The count for \(p\not\equiv7\pmod8\), the type-number
count, the action of the Picard group, the case \(\pi^{2}=p\), the exact counts
for odd degrees and Corollary~\ref{cor:wrjac} are not in \cite{WYXTW}.

In the non-compact case our proof treats all \(2\)-adic classes in the same way,
including those whose lattices at \(2\) are not \(O_2\)-lattices, and uses only
strong approximation and a computation in a torus; for \(p\equiv1\pmod4\) and
\(p\equiv3\pmod8\) the number \(\#Y_p\) equals the order of the subgroup
\(\Cl(\mathcal O_\K)^{2}\) of squares, which is the number of fibres of Shimura's
index map \cite[Lemma~2.2]{HashimotoKoseki1}, and for \(p\equiv7\pmod8\) it is the
number of orbits of \(\langle[\mathfrak p_2]\rangle\) on these fibres. In the
compact case, where the space is anisotropic at \(2\) and
\cite[Corollary~2.7]{Schiemann} does not apply, the count is reduced to type
numbers of Eichler orders. What is added to the actions of Robert and of Hashimoto
and Koseki is that the action of Theorem~\ref{thm:main1}(b) is by automorphisms of
the \(\Fp\)-rational graphs.

\subsection*{Organisation}
Section~\ref{sec:lattices} describes the vertices and the edges by adelic lattices,
the Hermitian space of a vertex and its quaternion algebra.
Section~\ref{sec:iso} proves Theorem~\ref{thm:main1}(b) (the non-compact case),
Section~\ref{sec:aniso} Theorem~\ref{thm:main1}(c) (the compact case),
Section~\ref{sec:plus} Theorem~\ref{thm:main1}(a), and
Section~\ref{sec:odd} Theorem~\ref{thm:main2} and Corollary~\ref{cor:wrjac};
Section~\ref{sec:comp} lists the numerical checks. Appendix~\ref{app:local}
treats the lattices at \(2\) class by class, and Appendix~\ref{app:facts} proves the
local and global facts used throughout.

\subsection*{Data and use of AI tools}
The scripts, logs and data of the computations of Section~\ref{sec:comp} are
available from the author on request. The author used the large language model
Claude Opus 5.5 (Anthropic) as an assistant in the computations, in the literature search
and in drafting; the author has checked all proofs, computations and citations and
takes full responsibility for the content.

\section{The lattice model and the Hermitian space}\label{sec:lattices}

\subsection{Lattices}\label{ss:lattices}

In Sections~\ref{sec:lattices}, \ref{sec:iso}, \ref{sec:aniso} and~\ref{sec:odd} we take
\(\eps=-1\), unless stated otherwise. In this section \((A_0,\theta_0)\in\cA_{-1}\) is an
arbitrary base point; all results of the section hold for every base point. Let
\(B=\End^{0}_{\Fp}(A_0)\), with Rosati
involution \(\dagger\). By Lemma~\ref{lem:genus}(a),(b),
\(B\cong M_2(\K)\) with \(\pi_{A_0}\) corresponding to \(\sqrt{-p}\), and
\(\dagger\) is the adjoint involution of a positive definite Hermitian form
\(s_0\) on \(\K^{2}\), unique up to a factor in \(\Q_{>0}\). For a prime
\(\ell\) put \(V_\ell=T_\ell A_0\otimes\Q\), with the form \(E_0=E_{\theta_0}\)
and the Hermitian form \(H_0(x,y)=E_0(\pi x,y)+\pi E_0(x,y)\); \(V_\ell\) is
free of rank two over \(\K_\ell=\K\otimes\Q_\ell\), and by Tate's theorem
\(B\otimes\Q_\ell=\End_{\K_\ell}(V_\ell)\); the involution \(\dagger\) is the
adjoint involution of \(E_0\) and of \(H_0\), by Lemma~\ref{lem:quat}. Let
\[
\GU=\{g\in B^{\times}:g^{\dagger}g\in\Q^{\times}\},\qquad\mu(g)=g^{\dagger}g ,
\]
an algebraic group over \(\Q\). Then \(\GU(\Q_\ell)\) is the group of the
\(\K_\ell\)-linear automorphisms \(g\) of \(V_\ell\) with
\(E_0(gx,gy)=\mu(g)E_0(x,y)\), \(\mu(g)\in\Q_\ell^{\times}\); equivalently
\(H_0(gx,gy)=\mu(g)H_0(x,y)\). Taking determinants of Gram matrices,
\(\Nm(\det g)=\mu(g)^{2}\), where \(\det\) is the determinant over \(\K_\ell\).
Let \(\K_\ell^{1}=\{u\in\K_\ell^{\times}:u\bar u=1\}\), similarly \(\K^{1}\),
and
\[
\nu=(\det/\mu,\ \mu)\colon\GU(\Q_\ell)\to\K_\ell^{1}\times\Q_\ell^{\times},
\qquad \nu\colon\GU(\Q)\to\K^{1}\times\Q^{\times}.
\]
Since \(\dagger\) is positive, \(\mu(g)>0\) for \(g\in\GU(\Q)\).

A \emph{lattice} in \(V_\ell\) is a \(\Z_\ell\)-lattice \(L\) with
\(\pi L\subset L\); its dual is
\(L^{\vee}=\{x\in V_\ell:E_0(x,L)\subset\Z_\ell\}\). For \(g\in\GU(\Q_\ell)\),
\begin{equation}\label{eq:dual}
	(gL)^{\vee}=\mu(g)^{-1}\,g\,L^{\vee}.
\end{equation}
Let \(W_\ell\) be the set of the lattices \(L\) with \(L^{\vee}=\ell^{k}L\) for
some \(k=k(L)\in\Z\). By \eqref{eq:dual}, \(\GU(\Q_\ell)\) acts on \(W_\ell\),
and \(k(gL)=k(L)-v_\ell(\mu(g))\). An \emph{adelic lattice} is a family
\(\Lambda=(\Lambda_\ell)_\ell\) of lattices with \(\Lambda_\ell=T_\ell A_0\) for
almost all \(\ell\). Let \(W\) be the set of the adelic lattices with
\(\Lambda_\ell\in W_\ell\) for all \(\ell\), and for \(\Lambda\in W\) put
\(c(\Lambda)=\prod_\ell\ell^{k(\Lambda_\ell)}\in\Q_{>0}\). The group \(\GU(\Q)\)
acts on \(W\), and \(c(\gamma\Lambda)=c(\Lambda)/\mu(\gamma)\).

We use Tate's theorem in the following classical form. For \textup{(T1)} see \cite[Lemma~5.2 and its proof]{XueYu2021} and
\cite[\S2.6 and the proof of Lemma~2.8]{XueYu2020} (stated there for a simple
isogeny class); \textup{(T2)} is Tate's theorem \cite[Main Theorem]{Tate66} for
\(\ell\ne p\) and its analogue at \(p\) \cite[\S\S1.1--1.2]{Waterhouse69}, with the
lattice criterion of \cite[Propositions~3.2 and~3.3]{Waterhouse69} (stated there for
the contravariant Dieudonn\'e module, the dual of ours; see \S\ref{ss:conv}), and
\cite[Theorems~5.3(a) and~5.7(a)]{XueYu2021} give its adelic form; for \textup{(T3)} see \cite[\S2.7]{XueYu2020} (stated there for a simple isogeny
class, which plays no role).
\begin{itemize}[leftmargin=*]
	\item[\textup{(T1)}] For every adelic lattice \(\Lambda\) there are an abelian
	variety \(A_\Lambda\) over \(\Fp\) and an \(\Fp\)-quasi-isogeny
	\(\varphi_\Lambda\colon A_\Lambda\to A_0\) with
	\(\varphi_\Lambda(T_\ell A_\Lambda)=\Lambda_\ell\) for all \(\ell\). Every
	abelian variety over \(\Fp\) that is \(\Fp\)-isogenous to \(A_0\), with a
	quasi-isogeny to \(A_0\), arises in this way.
	\item[\textup{(T2)}] For adelic lattices \(\Lambda,\Lambda'\) the map
	\(f\mapsto\varphi_{\Lambda'}f\varphi_\Lambda^{-1}\) is a bijection from
	\(\Hom_{\Fp}(A_\Lambda,A_{\Lambda'})\) to
	\(\{b\in B:b\Lambda_\ell\subset\Lambda'_\ell\text{ for all }\ell\}\).
	\item[\textup{(T3)}] For \(c\in\Q_{>0}\) the \(\Q\)-polarisation
	\(c\,\varphi_\Lambda^{*}\theta_0\) of \(A_\Lambda\) is a principal
	polarisation if and only if \(cE_0\) is a perfect form on \(\Lambda_\ell\)
	for every \(\ell\), that is, if and only if \(\Lambda\in W\) and
	\(c=c(\Lambda)\).
\end{itemize}
For \(\Lambda\in W\) let \(v(\Lambda)\) be the class of
\((A_\Lambda,c(\Lambda)\varphi_\Lambda^{*}\theta_0)\); it is a vertex of
\(\cG_p^{-}\), because \(\varphi_\Lambda\) commutes with the Frobenius
endomorphisms. Its Weil form on \(T_\ell A_\Lambda\cong\Lambda_\ell\) is
\(c(\Lambda)E_0\).

\begin{lemma}\label{lem:dict}
	\begin{enumerate}[label=\textup{(\alph*)},leftmargin=*]
		\item For \(\Lambda,\Lambda'\in W\) we have \(v(\Lambda)=v(\Lambda')\) if
		and only if \(\Lambda'=\gamma\Lambda\) for some \(\gamma\in\GU(\Q)\).
		Moreover \(\Aut_{\Fp}(v(\Lambda))\cong\{\gamma\in\GU(\Q):
		\gamma\Lambda=\Lambda\}\).
		\item The image of \(v\) is the set \(X_0\) of the vertices \((A,\theta)\)
		for which there is an \(\Fp\)-quasi-isogeny \(\varphi\colon A\to A_0\)
		with \(\varphi^{*}\theta_0\in\Q_{>0}\theta\).
		\item Let \(\ell\ne p\) be a prime and \(\Lambda\in W\). The edges of
		\(\cG_{p,\ell}^{-}\) that start at \(v(\Lambda)\) are in bijection with the
		lattices \(\Lambda'_\ell\) such that
		\(\Lambda_\ell\subset\Lambda'_\ell\subset\ell^{-1}\Lambda_\ell\) and
		\(k(\Lambda'_\ell)=k(\Lambda_\ell)+1\); for such a lattice
		\([\Lambda'_\ell:\Lambda_\ell]=\ell^{2}\). The end point of the edge attached
		to \(\Lambda'_\ell\) is \(v(\Lambda')\), where \(\Lambda'_q=\Lambda_q\) for
		\(q\ne\ell\); moreover \(\Lambda'\in W\) and \(c(\Lambda')=\ell c(\Lambda)\).
		For each such \(\Lambda'\) there is also an edge from \(v(\Lambda')\) to
		\(v(\Lambda)\).
	\end{enumerate}
	The principal polarisation \(\theta_{\mathcal K}\) of
	Definition~\textup{\ref{def:graph}} exists and is unique.
\end{lemma}

\begin{proof}
	(a) For \(b\in B^{\times}\), regarded as a quasi-isogeny of \(A_0\),
	\(b^{*}\theta_0=\theta_0\,b^{\dagger}b\). By (T2) the isomorphisms
	\(f\colon A_\Lambda\to A_{\Lambda'}\) correspond to the \(\gamma\in B^{\times}\)
	with \(\gamma\Lambda=\Lambda'\), and
	\(f^{*}\bigl(c(\Lambda')\varphi_{\Lambda'}^{*}\theta_0\bigr)
	=c(\Lambda')\,\varphi_\Lambda^{*}\gamma^{*}\theta_0
	=c(\Lambda')\,\varphi_\Lambda^{*}(\theta_0\gamma^{\dagger}\gamma)\). This equals
	\(c(\Lambda)\varphi_\Lambda^{*}\theta_0\) if and only if
	\(\gamma^{\dagger}\gamma=c(\Lambda)/c(\Lambda')\). So \(f\) respects the
	polarisations if and only if \(\gamma\in\GU(\Q)\) and
	\(\mu(\gamma)=c(\Lambda)/c(\Lambda')\); the second condition follows from
	the first and from \(\gamma\Lambda=\Lambda'\), because
	\(c(\gamma\Lambda)=c(\Lambda)/\mu(\gamma)\). The case \(\Lambda=\Lambda'\)
	gives the automorphism group.

	(b) By construction \(v(\Lambda)\in X_0\). Conversely let
	\(\varphi^{*}\theta_0=c\theta\) and \(\Lambda_\ell=\varphi(T_\ell A)\). Then
	\(A\cong A_\Lambda\) by (T1) and (T2), \(\theta=c^{-1}\varphi^{*}\theta_0\) is
	principal, so \(\Lambda\in W\) and \(c(\Lambda)=c^{-1}\) by (T3), and
	\((A,\theta)\cong v(\Lambda)\).

	(c) Write \(c=c(\Lambda)\), \((A,\theta)=v(\Lambda)\), and identify
	\(T_\ell A\) with \(\Lambda_\ell\) and \(A[\ell]\) with
	\(\ell^{-1}\Lambda_\ell/\Lambda_\ell\). The Weil pairing of \(\theta\) on
	\(A[\ell]\) is \(e^{\theta}_{\ell}(x,y)=\zeta^{\ell^{2}cE_0(x,y)}\) for
	\(x,y\in\ell^{-1}\Lambda_\ell\), where \(\zeta\) is a primitive \(\ell\)-th root of
	unity (for \(\ell=2\), \(e^{\theta}_{2}(x,y)=(-1)^{4cE_0(x,y)}\)): it is the reduction
	modulo \(\ell\) of the perfect form \(cE_0\) on \(\Lambda_\ell\), as in
	Lemma~\ref{lem:Aeps}(c); the sign convention plays no role, since only
	isotropy is used. A subgroup of \(A[\ell]\) is defined over \(\Fp\) if and only
	if it is stable under \(\pi_A\), which acts on \(A[\ell](\bar\F_p)\) as the
	arithmetic Frobenius; so the subgroups \(\mathcal K\subset A[\ell]\) defined
	over \(\Fp\) are the \(\Lambda'_\ell/\Lambda_\ell\) for the lattices
	\(\Lambda_\ell\subset\Lambda'_\ell\subset\ell^{-1}\Lambda_\ell\); by (T1)
	and (T2), \(A/\mathcal K=A_{\Lambda'}\) with \(\Lambda'_q=\Lambda_q\) for
	\(q\ne\ell\), the quotient map corresponding to \(1\in B\). Such a
	\(\mathcal K\) is isotropic if and only if \(\ell cE_0\) is integral on
	\(\Lambda'_\ell\). As \(\ell cE_0\) has discriminant \(\ell^{4}\) on
	\(\Lambda_\ell\), up to a unit, it has discriminant
	\(\ell^{4}/[\Lambda'_\ell:\Lambda_\ell]^{2}\) on \(\Lambda'_\ell\); so
	\(\mathcal K\) is isotropic of order \(\ell^{2}\) if and only if \(\ell cE_0\)
	is perfect on \(\Lambda'_\ell\), that is, \((\Lambda'_\ell)^{\vee}=\ell
	c\Lambda'_\ell\), that is, \(k(\Lambda'_\ell)=k(\Lambda_\ell)+1\). In that
	case \(\Lambda'\in W\), \(c(\Lambda')=\ell c\), and the polarisation
	\(c(\Lambda')\varphi_{\Lambda'}^{*}\theta_0\) of \(A/\mathcal K\) pulls back to
	\(\ell c\,\varphi_\Lambda^{*}\theta_0=\ell\theta\); hence it is a polarisation
	\(\theta_{\mathcal K}\) as in Definition~\ref{def:graph}, and
	\((A/\mathcal K,\theta_{\mathcal K})=v(\Lambda')\). Finally
	\(\Lambda'_\ell\subset\ell^{-1}\Lambda_\ell\subset\ell^{-1}\Lambda'_\ell\) and
	\(k(\ell^{-1}\Lambda_\ell)=k(\Lambda_\ell)+2=k(\Lambda'_\ell)+1\), so there is
	an edge from \(v(\Lambda')\) to \(v(\ell^{-1}\Lambda)\), and
	\(v(\ell^{-1}\Lambda)=v(\Lambda)\) by (a), as \(\ell^{-1}\in\GU(\Q)\).

	Existence of \(\theta_{\mathcal K}\) for an arbitrary vertex \((A,\theta)\)
	follows from (c), applied with \((A,\theta)\) itself as base point and
	\(\Lambda=(T_qA)_q\). Uniqueness: if \(f\colon A\to A'\) is an isogeny and
	\(\lambda_1,\lambda_2\) are polarisations of \(A'\) with
	\(f^{\vee}\lambda_1f=f^{\vee}\lambda_2f\), choose an isogeny \(g\) with
	\(fg=n\) for some integer \(n\ge1\); then
	\(n^{2}(\lambda_1-\lambda_2)=g^{\vee}f^{\vee}(\lambda_1-\lambda_2)fg=0\), and
	\(\lambda_1=\lambda_2\) because \(\Hom(A',A'^{\vee})\) is torsion free.
\end{proof}

\subsection{The Hermitian space of a vertex}\label{sec:space}

A Hermitian plane over \(\K_\ell\) (which is a field or
\(\Q_\ell\times\Q_\ell\)) with Gram determinant \(\delta\) is isotropic if and
only if \(-\delta\in\Nm(\K_\ell^{\times})\): diagonalise it as
\(\langle a,b\rangle\); a vector \((x,y)\) with
\(a\Nm(x)+b\Nm(y)=0\) and \((x,y)\ne0\) has \(x,y\in\K_\ell^{\times}\) when
\(\K_\ell\) is a field, and gives \(-b/a=\Nm(x/y)\); when
\(\K_\ell=\Q_\ell\times\Q_\ell\) the norm is surjective and the vector
\(((1,0),0)\) is isotropic. Conversely \(-b/a=\Nm(z)\) gives the isotropic
vector \((z,1)\). The property of being isotropic does not change when the form
is multiplied by an element of \(\Q_\ell^{\times}\).

\begin{lemma}\label{lem:reciprocity}
	Let \((A,\theta)\in\cA_{-1}\). For every prime \(\ell\nmid2p\) the Hermitian
	plane \(T_\ell A\otimes\Q\) is isotropic, and exactly one of the Hermitian
	planes \(T_2A\otimes\Q\), \(T_pA\otimes\Q\) is isotropic.
\end{lemma}

\begin{proof}
	It suffices to treat \((A_0,\theta_0)\). Let \(d_0=-\det s_0\); it is a
	negative rational number, well defined modulo \(\Nm(\K^{\times})\). Fix
	\(\ell\). Every \(\K_\ell\)-algebra automorphism of \(M_2(\K_\ell)\) is inner,
	so there is a \(\K_\ell\)-linear isomorphism \(j\colon\K_\ell^{2}\to V_\ell\)
	that transports the action of \(B\otimes\Q_\ell=M_2(\K_\ell)\) to its action
	on \(V_\ell\). The forms \(s_0\) and \(H_0(jx,jy)\) on \(\K_\ell^{2}\) have
	the same adjoint involution \(\dagger\), so \(H_0(jx,jy)=s_0(x,zy)\) with
	\(z\) in the centre \(\K_\ell\) of \(M_2(\K_\ell)\), and \(z\in\Q_\ell^{\times}\)
	because both forms are Hermitian. Hence \(V_\ell\) is isotropic if and only
	if \(d_0\in\Nm(\K_\ell^{\times})\), that is, if and only if the Hilbert
	symbol \((d_0,-p)_\ell\) is \(1\). At the real place \((d_0,-p)_\infty=-1\).
	For \(\ell\nmid2p\) the lattice \(T_\ell A_0\) has a hyperbolic basis
	by Lemma~\ref{lem:otherprimes}(a), so \((d_0,-p)_\ell=1\). By the product formula
	\cite[Proposition~14.2.1]{Voight} we get
	\((d_0,-p)_2\,(d_0,-p)_p=-1\).
\end{proof}

\begin{lemma}\label{lem:X0}
	A vertex \((A,\theta)\) of \(\cG_p^{-}\) lies in \(X_0\) if and only if
	\((A,\theta)\) and \((A_0,\theta_0)\) are both isotropic at \(2\) or both
	anisotropic at \(2\). For every prime \(\ell\ne p\), the two end points of an
	edge of \(\cG_{p,\ell}^{-}\) are both isotropic at \(2\) or both not; so \(X_0\)
	is a union of components of \(\cG_{p,\ell}^{-}\).
\end{lemma}

\begin{proof}
	If \(\varphi^{*}\theta_0=c\theta\), then \(\varphi\) is a \(\K_2\)-linear
	isomorphism \(T_2A\otimes\Q\to V_2\) with
	\(H_0(\varphi x,\varphi y)=cH(x,y)\), so the two planes are isotropic at the
	same time. Conversely suppose they are. Choose an \(\Fp\)-quasi-isogeny
	\(\varphi_1\colon A\to A_0\); it exists by Tate's theorem, since
	\(\pi_A\) and \(\pi_{A_0}\) have the same characteristic polynomial
	by Lemma~\ref{lem:Aeps}(a). By Lemma~\ref{lem:genus}(c),
	\((\varphi_1^{-1})^{*}\theta=\theta_0a\) with \(a\in B\) such that \(s_0a\)
	is a positive definite Hermitian form, and it is enough to find
	\(g\in B^{\times}\) with \(g^{\dagger}g=a\): then \(\varphi=g\varphi_1\)
	satisfies \(\varphi^{*}\theta_0=\theta\). By Lemma~\ref{lem:hasse} such a
	\(g\) exists if \(\det a\in\Nm(\K_\ell^{\times})\) for every prime
	\(\ell\ne p\). For \(\ell\ne p\) the map \(\varphi_1\) is an isometry from
	\((T_\ell A\otimes\Q,H)\) to \(V_\ell\) with the form \(H_0(x,ay)\), so
	\(\det a\) is, modulo norms, the quotient of the Gram determinants of the
	planes \(T_\ell A\otimes\Q\) and \(V_\ell\). For \(\ell\nmid2p\) both planes
	are isotropic (Lemma~\ref{lem:reciprocity}), for \(\ell=2\) both are
	isotropic or both are not; in each case the two determinants have the same
	class modulo \(\Nm(\K_\ell^{\times})\), because
	\(\Q_\ell^{\times}/\Nm(\K_\ell^{\times})\) has at most two elements. This
	proves the first assertion. Let there be an edge of \(\cG_{p,\ell}^{-}\) from
	\(v\) to \(w\). Take \(v=(A,\theta)\) as base point and \(\Lambda=(T_qA)_q\). By
	Lemma~\ref{lem:dict}(c), \(w=v(\Lambda')\) with \(\Lambda'_2\subset V_2\) and
	Weil form \(c(\Lambda')E_0\), so the Hermitian spaces of \(v\) and \(w\) at
	\(2\) are \((V_2,H_0)\) and \((V_2,c(\Lambda')H_0)\); being isotropic does not
	change when the form is multiplied by an element of \(\Q_2^{\times}\). The last
	assertion follows from the first.
\end{proof}

By Proposition~\ref{prop:tw-class}(b), a polarised \(2\)-adic module of sign \(\eps\) is
determined up to isomorphism by its cell, except that for \(\eps=-1\) and
\(p\equiv1\pmod4\) the classes \(\cls N_{+}\) and \(\cls N_{-}\) have the same
cell; they are distinguished by the isotropy of their Hermitian planes. For a
vertex of class \(X\), the number \(c(X\to Y)\) of edges of \(\cG_p^{\eps}\) from it to
vertices of class \(Y\) depends only on \(X\) and \(Y\) (Lemma~\ref{lem:dict}(c), with
Lemma~\ref{lem:orbits2}, Lemma~\ref{lem:typeB}(v) for \(X=X_{\mathrm{an}}\), and, for
\(\eps=+1\), Lemma~\ref{lem:plusaway}(b)); these numbers are computed in
\cite[Proposition~A.3 and Table~8]{III} and rechecked in Section~\ref{sec:comp}
(Table~\ref{tab:checks}). Apart from the edges exhibited in Lemmas~\ref{lem:hyppath}
and~\ref{lem:plusedges}, the numbers \(c(X\to Y)\) are not used in the proofs.

\begin{lemma}\label{lem:classes}
	A vertex of \(\cG_p^{-}\) is anisotropic at \(2\) if and only if
	\(p\equiv3\pmod8\) and its class is \(\cls{RO}\), or \(p\equiv1\pmod4\) and
	its class is \(\cls N_{+}\).
\end{lemma}

\begin{proof}
	By Proposition~\ref{prop:tw-class}(b) the \(2\)-adic module of a vertex is
	isomorphic to a module of Table~\ref{tab:classes}, and an isomorphism preserves
	the Hermitian forms (Lemma~\ref{lem:herm}). The classes \(\cls{RR}_{\mathrm a}\) and
	\(\cls N_{\mathrm a}\) have hyperbolic bases, so they are isotropic, and
	\(\cls N_{+}\) is anisotropic and \(\cls N_{-}\) isotropic by
	Proposition~\ref{prop:tw-class}(b); this settles the case \(p\equiv1\pmod4\). Let
	\(p\equiv3\pmod4\). The Gram determinants of \(\cls{OO}\), \(\cls{RO}\) and
	\(\cls{RR}_{\mathrm n}\) in the bases of Table~\ref{tab:classes} are \(4\), \(2\) and
	\(1\) (Proposition~\ref{prop:tw-class}(a)), and a plane with Gram determinant \(\delta\)
	is isotropic if and only if \(-\delta\) is a norm (\S\ref{sec:space}). As
	\(\Nm(R_2^{\times})=\Z_2^{\times}\) by Lemma~\ref{lem:norms}(a), \(-1\) and
	\(-4\) are norms, and \(-2\) is a norm if and only if \(2\) is. If
	\(p\equiv7\pmod8\), \(\K_2=\Q_2\times\Q_2\) and every element of
	\(\Q_2^{\times}\) is a norm. If
	\(p\equiv3\pmod8\), \(\K_2\) is the unramified quadratic extension of
	\(\Q_2\) and the norms are the elements of even valuation, so \(2\) is not
	a norm.
\end{proof}

\begin{lemma}\label{lem:rescale}
	Let \((L,\pi,E)\) be a polarised \(2\)-adic module of sign \(\eps\) and
	\(u\in\Z_2^{\times}\). Then \((L,\pi,uE)\) is a polarised \(2\)-adic module of
	sign \(\eps\) of the same class.
\end{lemma}

\begin{proof}
	The conditions of Definition~\ref{def:ladic} hold for \(uE\). The number \(d\)
	does not involve the form, and \(E(x,\pi x)\in2\Z_2\) if and only if
	\(uE(x,\pi x)\in2\Z_2\), so the cell does not change. For \(\eps=+1\) the cell
	determines the class (Table~\ref{tab:classes} and Proposition~\ref{prop:tw-class}(b)).
	For \(\eps=-1\) the Hermitian
	form of \((L,\pi,uE)\) is \(uH\), which is isotropic if and only if \(H\) is; by
	Proposition~\ref{prop:tw-class}(b) the cell determines the class except for
	\(\cls N_{+}\) and \(\cls N_{-}\), which have the same cell and differ in
	isotropy (Table~\ref{tab:classes}).
\end{proof}

\subsection{The quaternion algebra}\label{ss:quat}

We use Hilbert's Theorem~90 in the form: every \(u\in\K_\ell^{1}\) is
\(y/\bar y\) with \(y\in\K_\ell^{\times}\) (if \(\K_\ell=\Q_\ell\times\Q_\ell\)
and \(u=(a,a^{-1})\), take \(y=(a,1)\)), and every \(u\in\K^{1}\) is \(y/\bar y\)
with \(y\in\K^{\times}\). For \(b\in B\) let \(\bar b\) be its adjugate matrix,
and let
\[
\Bq=\{b\in B:\ b^{\dagger}=\bar b\}.
\]
By Lemma~\ref{lem:quat}(a), \(\Bq\) is a definite quaternion algebra over \(\Q\)
with \(\Bq\otimes\K=B\), whose reduced norm \(\nrd\) is the determinant, and the
group \(G^{1}=\ker\nu\) of the \(g\in\GU\) with \(\mu(g)=1\) and \(\det g=1\) is
the group of the elements of reduced norm one of \(\Bq\). Moreover
\(\Bq_\ell=\Bq\otimes\Q_\ell\) is split if \(V_\ell\) has a hyperbolic basis,
by Lemma~\ref{lem:quat}(b), and it is a division algebra if
\(\{x\in V_\ell:H_0(x,x)\in\Z_\ell\}\) is a lattice by Lemma~\ref{lem:quat}(c). For
\(\ell\nmid2p\), \(V_\ell\) has a hyperbolic basis by Lemma~\ref{lem:otherprimes}(a), so
\(\Bq\) is split at \(\ell\). We shall see that \(\Bq\) is ramified exactly at \(p\)
and \(\infty\) if \((A_0,\theta_0)\) is hyperbolic at \(2\) (\S\ref{sec:away}), and
exactly at \(2\) and \(\infty\) if \((A_0,\theta_0)\) is anisotropic at \(2\)
(Lemma~\ref{lem:anisoalg}(a)).

\begin{lemma}\label{lem:isog}
	Let \(F\) be \(\Q\) or \(\Q_\ell\). The map
	\(m\colon(\K\otimes F)^{\times}\times\Bq(F)^{\times}\to\GU(F)\),
	\(m(a,b)=ab\), is a surjective homomorphism with kernel
	\(\{(c,c^{-1}):c\in F^{\times}\}\), and
	\(\mu(m(a,b))=\Nm(a)\nrd(b)\).
\end{lemma}

\begin{proof}
	\(\K\) is the centre of \(B\), so \(m\) is a homomorphism. For a scalar
	\(a\) we have \(a^{\dagger}=\bar a\), so for \(b\in\Bq\),
	\(\mu(ab)=b^{\dagger}\bar aab=\Nm(a)\,\bar bb=\Nm(a)\nrd(b)\). If \(ab=1\),
	then \(b=a^{-1}\) is a scalar lying in \(\Bq\), and a scalar \(c\) lies in
	\(\Bq\) if and only if \(\bar c=c\), that is, \(c\in F\). Let
	\(g\in\GU(F)\). Then \(\Nm(\det g)=\mu(g)^{2}\), so by Hilbert's Theorem~90
	\(\det(g)/\mu(g)=y/\bar y\) with
	\(y\in(\K\otimes F)^{\times}\). Put \(b=y^{-1}g\). Then
	\(b^{\dagger}b=\mu(g)/\Nm(y)\) and
	\(\det b=y^{-2}\det g=\mu(g)/\Nm(y)\), so \(b^{\dagger}b=\bar bb\). As
	\(\det b\in F^{\times}\), \(b\) is invertible, and right cancellation gives
	\(b^{\dagger}=\bar b\), also when \(\K_\ell=\Q_\ell\times\Q_\ell\); so
	\(b\in\Bq(F)^{\times}\) and \(g=m(y,b)\).
\end{proof}

\section{The vertices isotropic at \texorpdfstring{$2$}{2}}\label{sec:iso}

This section treats the non-compact case: the quaternion algebra \(\Bq\) of the
base point is split at \(2\), so \(G^{1}(\Q_2)\) is not compact and strong
approximation with respect to \(\{2\}\) applies.

In this section \((A_0,\theta_0)\) is hyperbolic at \(2\). Such a vertex exists: the
Weil restrictions of supersingular elliptic curves \(E/\F_{p^{2}}\) with
\(\pi_E=-p\) are objects of \(\cA_{-1}\) (Lemma~\ref{lem:ssec}(c)) of class
\(\cls{RR}_{\mathrm a}\) or \(\cls N_{\mathrm a}\) by Proposition~\ref{prop:tw-prodwr}(b),
and such curves and their Weil restrictions exist (Lemmas~\ref{lem:ssec}(b)
and~\ref{lem:weilres}(a)). By Lemma~\ref{lem:reciprocity},
\(V_p\) is not isotropic. Put \(L_{0,\ell}=T_\ell A_0\),
\(U_\ell=\{g\in\GU(\Q_\ell):gL_{0,\ell}=L_{0,\ell}\}\), and for \(\ell\nmid p\)
let \(O_\ell^{1}=\K_\ell^{1}\cap O_\ell^{\times}\).

\subsection{Away from \texorpdfstring{$2$}{2}}\label{sec:away}

\begin{lemma}\label{lem:nu}
	\begin{enumerate}[label=\textup{(\alph*)},leftmargin=*]
		\item For every prime \(\ell\), \(\nu\colon\GU(\Q_\ell)\to
		\K_\ell^{1}\times\Q_\ell^{\times}\) is surjective.
		\item \(\nu(\GU(\Q))=\K^{1}\times\Q_{>0}\).
	\end{enumerate}
\end{lemma}

\begin{proof}
	We use Hilbert's Theorem~90 in the form recalled in \S\ref{ss:quat}.

	(a) Let \(\ell\ne p\). Then \(V_\ell\) has a hyperbolic basis \(f_1,f_2\): for
	\(\ell\nmid2p\) by
	Lemma~\ref{lem:otherprimes}(a), for \(\ell=2\) by the choice of \(A_0\). For
	\(y\in\K_\ell^{\times}\) and \(c\in\Q_\ell^{\times}\) the map
	\(g=\diag(c/\bar y,\,y)\) satisfies \(H_0(gf_1,gf_2)=c\), so
	\(g\in\GU(\Q_\ell)\), \(\mu(g)=c\), \(\det g=cy/\bar y\) and
	\(\nu(g)=(y/\bar y,c)\). Let \(\ell=p\). By Lemma~\ref{lem:otherprimes}(b),
	\(L_{0,p}\) has an \(R_p\)-basis \(e_1,e_2\) with
	\(H_0=\langle1,u_0\rangle\), \(u_0\in\Z_p^{\times}\). For \(b\in\K_p^{1}\),
	\(\diag(1,b)\) preserves \(H_0\) and \(\nu(\diag(1,b))=(b,1)\). The scalar
	\(\pi\) has \(\mu(\pi)=\Nm(\pi)=p\). It remains to find, for every
	\(c\in\Z_p^{\times}\), an element with multiplier \(c\). The conic
	\(a^{2}+u_0b^{2}=c\) has a point over \(\Fp\), which lifts to \(\Z_p\) by
	Hensel's lemma, with \(a,b\in\Z_p\). The map \(g\) with
	\(ge_1=ae_1+be_2\), \(ge_2=-u_0be_1+ae_2\) satisfies
	\(H_0(ge_1,ge_1)=a^{2}+u_0b^{2}=c\),
	\(H_0(ge_2,ge_2)=u_0^{2}b^{2}+u_0a^{2}=u_0c\) and
	\(H_0(ge_1,ge_2)=-u_0ab+u_0ba=0\); so it is an element of \(\GU(\Q_p)\)
	with multiplier \(c\).

	(b) For \(g\in\GU(\Q)\), \(\mu(g)>0\) and \(\Nm(\det g/\mu(g))=1\). Conversely,
	in a basis of \(\K^{2}\) in which \(s_0=\langle\alpha,\beta\rangle\), the
	element \(\diag(1,b)\), \(b\in\K^{1}\), has \(\nu=(b,1)\). Let
	\(c\in\Q_{>0}\). The forms \(s_0\) and \(cs_0\) are positive definite and the
	quotient of their determinants is \(c^{2}=\Nm(c)\), so they are isometric
	by Lemma~\ref{lem:hasse}: there is \(g\in\GL_2(\K)\) with
	\(g^{\dagger}g=c\).
\end{proof}

\begin{lemma}\label{lem:away}
	\begin{enumerate}[label=\textup{(\alph*)},leftmargin=*]
		\item Let \(\ell\nmid2p\). Then \(\GU(\Q_\ell)\) is transitive on
		\(W_\ell\), \(\nu(U_\ell)=O_\ell^{1}\times\Z_\ell^{\times}\), and every element of
		\(O_\ell^{1}\) is \(y/\bar y\) with \(y\in O_\ell^{\times}\).
		\item \(W_p=\{\pi^{j}L_{0,p}:j\in\Z\}\),
		\(L_{0,p}=\{x\in V_p:H_0(x,x)\in\Z_p\}\),
		\(U_p=\{g\in\GU(\Q_p):\mu(g)\in\Z_p^{\times}\}\) and
		\(\nu(U_p)=\K_p^{1}\times\Z_p^{\times}\).
	\end{enumerate}
\end{lemma}

\begin{proof}
	If \(gL=L\) for a lattice \(L\in W_\ell\), then
	\(\mu(g)\in\Z_\ell^{\times}\) by \eqref{eq:dual}, and
	\(\det g\in O_\ell^{\times}\) because \(g\) and \(g^{-1}\) preserve the
	\(O_\ell\)-lattice \(O_\ell L\); so \(\nu(U_\ell)\subset
	O_\ell^{1}\times\Z_\ell^{\times}\) for \(\ell\nmid p\), and
	\(U_p\subset\{\mu\in\Z_p^{\times}\}\).

	(a) Let \(L\in W_\ell\), \(k=k(L)\). By Lemma~\ref{lem:nu}(a) there is
	\(g\in\GU(\Q_\ell)\) with \(\mu(g)=\ell^{k}\); then \(k(gL)=0\), so
	\((gL,\pi,E_0)\) is a polarised \(\ell\)-adic module of sign \(-1\). By
	Lemma~\ref{lem:otherprimes}(a) it is isomorphic to \(L_{0,\ell}\), and an
	isomorphism is an element \(g'\) of \(\GU(\Q_\ell)\) with \(\mu(g')=1\) and
	\(g'gL=L_{0,\ell}\). In a hyperbolic \(O_\ell\)-basis of \(L_{0,\ell}\) the
	elements \(\diag(c/\bar y,y)\) with \(y\in O_\ell^{\times}\),
	\(c\in\Z_\ell^{\times}\) lie in \(U_\ell\), with \(\nu=(y/\bar y,c)\), and
	every element of \(O_\ell^{1}\) is \(y/\bar y\) with
	\(y\in O_\ell^{\times}\): write it as \(y/\bar y\) with
	\(y\in\K_\ell^{\times}\); if \(\K_\ell\) is a field, it is unramified and
	\(y\) can be multiplied by a power of \(\ell\); if
	\(\K_\ell=\Q_\ell\times\Q_\ell\), the element is \((a,a^{-1})\) with
	\(a\in\Z_\ell^{\times}\) and \(y=(a,1)\).

	(b) Let \(L\in W_p\) and \(k=k(L)\). The scalar \(\pi^{k}\) has multiplier
	\(p^{k}\), so \(M=\pi^{k}L\) has \(k(M)=0\) and is a polarised \(p\)-adic
	module of sign \(-1\). By Lemma~\ref{lem:otherprimes}(b), \(M\) has a basis in
	which \(H_0=\langle1,u\rangle\) with \(u\in\Z_p^{\times}\); as \(V_p\) is
	not isotropic, \(-u\) is not a square, and then
	\(M=\{x\in V_p:H_0(x,x)\in\Z_p\}\) by the same lemma. The right-hand side
	does not depend on \(L\); applied to \(L=L_{0,p}\) this gives
	\(M=L_{0,p}\), so \(L=\pi^{-k}L_{0,p}\). If \(\mu(g)\in\Z_p^{\times}\),
	then \(H_0(gx,gx)=\mu(g)H_0(x,x)\) shows that \(g\) preserves
	\(\{x:H_0(x,x)\in\Z_p\}=L_{0,p}\). So \(U_p=\mu^{-1}(\Z_p^{\times})
	=\nu^{-1}(\K_p^{1}\times\Z_p^{\times})\), and
	\(\nu(U_p)=\K_p^{1}\times\Z_p^{\times}\) by Lemma~\ref{lem:nu}(a).
\end{proof}

The quaternion algebra \(\Bq\) of \S\ref{ss:quat} is split at \(2\), because
\(V_2\) has a hyperbolic basis, and at every \(\ell\nmid2p\); it is a division
algebra at \(p\) by Lemma~\ref{lem:quat}(c), because
\(\{x\in V_p:H_0(x,x)\in\Z_p\}=L_{0,p}\) is a lattice (Lemma~\ref{lem:away}(b)). So \(\Bq\) is ramified exactly at \(p\) and \(\infty\).

\subsection{The local graph at \texorpdfstring{$2$}{2}}\label{sec:local}

For a prime \(q\ne p\) let \(\Gamma_q\) be the graph with vertex set \(W_q\) in
which \(L\) and \(L'\) are adjacent if \(L\subset L'\subset q^{-1}L\) and
\(k(L')=k(L)+1\), or the same with \(L\) and \(L'\) exchanged, and put
\(\mathcal N(L)=\{L'\in W_q:L\subset L'\subset q^{-1}L,\ k(L')=k(L)+1\}\). The
group \(\GU(\Q_q)\) acts on \(\Gamma_q\) by automorphisms, because
\(k(gL)=k(L)-v_q(\mu(g))\), and \(\mathcal N(gL)=g\mathcal N(L)\). For \(L\in W_q\)
let \(C_q(L)\) be the component of \(L\) in \(\Gamma_q\), and
\[
\mathcal H_q(L)=\{g\in\GU(\Q_q):gL\in C_q(L)\}.
\]
If \(gL\in C_q(L)\), then \(gC_q(L)\) is a component that meets \(C_q(L)\), so
\(gC_q(L)=C_q(L)\); hence \(\mathcal H_q(L)\) is the stabiliser of \(C_q(L)\). It
is a subgroup, it contains the stabiliser of \(L\), and it contains every
\(g\in\GU(\Q_q)\) for which there is \(M\in C_q(L)\) with \(gM\in C_q(L)\).

Let \(L_0=L_{0,2}=R_2e\oplus R_2f\) with \(H_0(e,e)=H_0(f,f)=0\),
\(H_0(e,f)=1\). Thus, for \(x=x_1e+x_2f\), \(y=y_1e+y_2f\),
\[
H_0(x,y)=x_1\bar y_2+x_2\bar y_1,\qquad E_0(x,y)=c_\pi\bigl(H_0(x,y)\bigr),
\]
where \(c_\pi(a+b\pi)=b\) for \(a,b\in\Q_2\). Put \(\Gamma=\Gamma_2\),
\(C=C_2(L_0)\) and \(\mathcal H=\mathcal H_2(L_0)\).

For a \(\Z_2\)-lattice \(\mathfrak a\subset\K_2\) let
\(\mathfrak a^{\sharp}=\{z\in\K_2:c_\pi(z\mathfrak a)\subset\Z_2\}\). Then
\((\lambda\mathfrak a)^{\sharp}=\lambda^{-1}\mathfrak a^{\sharp}\) for
\(\lambda\in\K_2^{\times}\), and
\begin{equation}\label{eq:sharp}
	R_2^{\sharp}=R_2,\qquad O_2^{\sharp}=2O_2\ \text{ if }O_2\ne R_2 .
\end{equation}
Indeed \(z=a+b\pi\) satisfies \(c_\pi(z)=b\) and \(c_\pi(z\pi)=a\); and if
\(O_2\ne R_2\), then \(O_2=\Z_2\oplus\Z_2\xi\) with \(\xi=(1+\pi)/2\), and
\(c_\pi(z\xi)=(a+b)/2\), so \(O_2^{\sharp}=\{a+b\pi:a,b\in\Z_2,\ a\equiv b\bmod2\}
=2O_2\). For \(R_2\)-submodules \(\mathfrak a,\mathfrak b\) of \(\K_2\) that are
lattices and stable under the conjugation,
\begin{equation}\label{eq:dualab}
	(\mathfrak ae\oplus\mathfrak bf)^{\vee}
	=\mathfrak b^{\sharp}e\oplus\mathfrak a^{\sharp}f ,
\end{equation}
because \(E_0(z_1e+z_2f,\,x_1e+x_2f)=c_\pi(z_1\bar x_2+z_2\bar x_1)\).

\begin{lemma}\label{lem:steps}
	\begin{enumerate}[label=\textup{(\roman*)},leftmargin=*]
		\item \(\delta=\diag(\tfrac12,1)\) and
		\(\tau=\tfrac12\diag(\tfrac12,2)\) lie in \(\mathcal H\), and
		\(\nu(\delta)=(1,\tfrac12)\).
		\item \(M_0=O_2e\oplus O_2f\) lies in \(C\); if \(O_2\ne R_2\), then
		\(M_0\in\mathcal N(L_0)\).
		\item If \(t\in O_2\) and \(\Nm(t)\in2\Z_2^{\times}\), then the scalar
		\(t^{-1}\) lies in \(\mathcal H\), and
		\(\nu(t^{-1})=(\bar t/t,\Nm(t)^{-1})\).
	\end{enumerate}
\end{lemma}

\begin{proof}
	(i) Let \(L_1=\frac12R_2e\oplus R_2f\) and
	\(L_2=\frac14R_2e\oplus R_2f\). By \eqref{eq:sharp} and \eqref{eq:dualab},
	\(L_0^{\vee}=L_0\), \(L_1^{\vee}=R_2e\oplus2R_2f=2L_1\) and
	\(L_2^{\vee}=R_2e\oplus4R_2f=4L_2\). As
	\(L_0\subset L_1\subset\frac12L_0\) and
	\(L_1\subset L_2\subset\frac12L_1\), the lattices \(L_0,L_1,L_2\) form a
	path in \(\Gamma\). The maps \(\delta\) and \(\tau\) are similitudes of
	\(H_0\) with multipliers \(\frac12\) and \(\frac14\), \(\delta L_0=L_1\)
	and \(\tau L_0=L_2\). Finally \(\det\delta=\frac12\).

	(ii) If \(O_2=R_2\), then \(M_0=L_0\). Otherwise
	\(L_0\subset M_0\subset\frac12L_0\), because \(O_2\subset\frac12R_2\), and
	\(M_0^{\vee}=2M_0\) by \eqref{eq:sharp} and \eqref{eq:dualab}; so
	\(k(M_0)=1=k(L_0)+1\), \(M_0\in\mathcal N(L_0)\), and \(M_0\) is adjacent to \(L_0\).

	(iii) Let \(M\in W_2\) be stable under \(O_2\). Then
	\(M\subset t^{-1}M\subset\frac12M\), because \(t\in O_2\) and
	\(t^{-1}=\bar t/\Nm(t)\in\frac12O_2\). The scalar \(t^{-1}\) is a
	similitude with multiplier \(\Nm(t)^{-1}\), so
	\(k(t^{-1}M)=k(M)+1\) by \eqref{eq:dual}. Hence \(t^{-1}M\) is adjacent to
	\(M\). For \(M=M_0\in C\) this gives \(t^{-1}M_0\in C\), so
	\(t^{-1}\in\mathcal H\). Its determinant is \(t^{-2}\).
\end{proof}

\begin{lemma}\label{lem:SU}
	\(\mathcal H\) contains
	\(G^{1}(\Q_2)=\{g\in\GU(\Q_2):\mu(g)=1,\ \det g=1\}\).
\end{lemma}

\begin{proof}
	Let \(g\) have the matrix
	\(\bigl(\begin{smallmatrix}\alpha&\beta\\ \gamma&\delta'\end{smallmatrix}\bigr)\)
	in the basis \(e,f\), and let \(J=\bigl(\begin{smallmatrix}0&1\\1&0
	\end{smallmatrix}\bigr)\) be the Gram matrix of \(H_0\). The condition
	\(\mu(g)=1\) reads \(g^{-1}=J\bar g^{\mathsf T}J\), and for \(\det g=1\) we
	have \(g^{-1}=\bigl(\begin{smallmatrix}\delta'&-\beta\\ -\gamma&\alpha
	\end{smallmatrix}\bigr)\). Comparing with
	\(J\bar g^{\mathsf T}J=\bigl(\begin{smallmatrix}\bar\delta'&\bar\beta\\
	\bar\gamma&\bar\alpha\end{smallmatrix}\bigr)\), we see that \(G^{1}(\Q_2)\)
	is the set of the matrices
	\(\bigl(\begin{smallmatrix}a&b\pi\\ c\pi^{-1}&d\end{smallmatrix}\bigr)\)
	with \(a,b,c,d\in\Q_2\) and \(ad-bc=1\); here we use that the elements
	\(z\in\K_2\) with \(\bar z=-z\) are those of \(\Q_2\pi\). This is the
	conjugate of \(\SL_2(\Q_2)\) by \(\diag(\pi,1)\), so it is generated by the
	elements
	\[
	u(z)=\begin{pmatrix}1&z\pi\\0&1\end{pmatrix},\qquad
	u'(z)=\begin{pmatrix}1&0\\ z\pi^{-1}&1\end{pmatrix}\qquad(z\in\Q_2).
	\]
	For \(z\in\Z_2\) these elements preserve \(L_0\), because
	\(\pi^{-1}=-\pi/p\in R_2\); so they lie in \(\mathcal H\). Moreover
	\(\tau u(z)\tau^{-1}=u(z/4)\) and \(\tau^{-1}u'(z)\tau=u'(z/4)\), and
	\(\tau\in\mathcal H\) by Lemma~\ref{lem:steps}(i). Hence \(\mathcal H\)
	contains \(u(z)\) and \(u'(z)\) for all \(z\in\Q_2\).
\end{proof}

\begin{lemma}\label{lem:nuH}
	\(\nu(\mathcal H)=\K_2^{1}\times\Q_2^{\times}\).
\end{lemma}

\begin{proof}
	The stabiliser of \(M_0\) is contained in \(\mathcal H\) by
	Lemma~\ref{lem:steps}(ii). It contains \(\diag(c/\bar y,y)\) for
	\(y\in O_2^{\times}\), \(c\in\Z_2^{\times}\), with \(\nu=(y/\bar y,c)\).
	Together with \(\nu(\delta)=(1,\frac12)\) this shows that
	\(\nu(\mathcal H)\supset\K_2^{1,0}\times\Q_2^{\times}\), where
	\(\K_2^{1,0}=\{y/\bar y:y\in O_2^{\times}\}\). Write \(u\in\K_2^{1}\) as
	\(z/\bar z\) with \(z\in\K_2^{\times}\). If \(2\) is inert in \(\K\), then
	\(z\in2^{\Z}O_2^{\times}\) and \(u\in\K_2^{1,0}\). If \(2\) is ramified
	(\(p\equiv1\bmod4\)), let \(t=\varpi=\pi-1\); then \(\Nm(t)=1+p\in2\Z_2^{\times}\),
	\(t\) is a uniformiser of \(O_2=R_2\) by Lemma~\ref{lem:norms}(b),
	\(z\in t^{\Z}O_2^{\times}\) and \(u\in(t/\bar t)^{\Z}\K_2^{1,0}\). If \(2\) is
	split (\(p\equiv7\bmod8\)), \(O_2=\Z_2\times\Z_2\); let \(t=(2,1)\); then
	\(\Nm(t)=2\), \(z\in t^{\Z}\bar t^{\Z}O_2^{\times}\) and again
	\(u\in(t/\bar t)^{\Z}\K_2^{1,0}\). In the last two cases
	\((\bar t/t,\Nm(t)^{-1})\in\nu(\mathcal H)\) by Lemma~\ref{lem:steps}(iii),
	hence \((\bar t/t,1)\in\nu(\mathcal H)\).
\end{proof}

Hence \(\mathcal H=\GU(\Q_2)\): for \(g\in\GU(\Q_2)\) there is \(h\in\mathcal H\) with
\(\nu(h)=\nu(g)\) (Lemmas~\ref{lem:nu}(a) and~\ref{lem:nuH}), and
\(h^{-1}g\in\ker\nu=G^{1}(\Q_2)\subset\mathcal H\) (Lemma~\ref{lem:SU}). The component
\(C\) is infinite modulo the scalars \(\K_2^{\times}\), in particular modulo \(\Q_2^{\times}\): for \(n\in\Z\) the element
\(\diag(2^{-n},2^{n})\) of \(G^{1}(\Q_2)\subset\mathcal H\) maps \(L_0\) to
\(2^{-n}R_2e\oplus2^{n}R_2f\in C\), and
\(\lambda(2^{-m}R_2e\oplus2^{m}R_2f)=2^{-n}R_2e\oplus2^{n}R_2f\) with
\(\lambda\in\K_2^{\times}\) gives \(\lambda R_2=2^{m-n}R_2=2^{n-m}R_2\), so \(m=n\).

For \(L\in W_2\) the triple \((L,\pi,2^{k(L)}E_0)\) is a polarised \(2\)-adic
module of sign \(-1\); we call its class the \emph{class} of \(L\).

\begin{lemma}\label{lem:orbits2}
	The \(\GU(\Q_2)\)-orbits on \(W_2\) are the sets
	\(W_2^{X}=\{L\in W_2:\ L\text{ has class }X\}\), where \(X\) runs over the
	\(2\)-adic classes that are isotropic at \(2\): \(\cls{OO}\), \(\cls{RO}\),
	\(\cls{RR}_{\mathrm n}\), \(\cls{RR}_{\mathrm a}\) if \(p\equiv7\pmod8\);
	\(\cls{OO}\), \(\cls{RR}_{\mathrm n}\), \(\cls{RR}_{\mathrm a}\) if
	\(p\equiv3\pmod8\); \(\cls N_{-}\), \(\cls N_{\mathrm a}\) if
	\(p\equiv1\pmod4\). For \(\Lambda\in W\) the vertex \(v(\Lambda)\) has the
	class of \(\Lambda_2\).
\end{lemma}

\begin{proof}
	The Hermitian space of \((L,\pi,2^{k(L)}E_0)\) is \((V_2,2^{k(L)}H_0)\), which
	is isotropic; so the class is one of those listed
	(Lemma~\ref{lem:classes}). Each \(W_2^{X}\) is non-empty: lattices of class
	\(X\) in \(W_2\) are given in Lemma~\ref{lem:loc7lattices}(a),(c) if \(p\equiv7\pmod8\), in
	\S\ref{ss:local3} if \(p\equiv3\pmod8\), and in \S\ref{ss:local1} if
	\(p\equiv1\pmod4\). Let \(g\in\GU(\Q_2)\). Then \(g\) is an
	isomorphism from \((L,\pi,2^{k(gL)}\mu(g)E_0)\) to \((gL,\pi,2^{k(gL)}E_0)\),
	and \(2^{k(gL)}\mu(g)=u\,2^{k(L)}\) with \(u\in\Z_2^{\times}\). By
	Lemma~\ref{lem:rescale}, \(gL\) and \(L\) have the same class. Conversely, let
	\(L,L'\in W_2\) have the same class, and let \(g_1\in\GU(\Q_2)\) have
	\(\mu(g_1)=2^{j}\), \(j=k(L)-k(L')\) (Lemma~\ref{lem:nu}(a)). Then
	\(k(g_1L)=k(L')\), and \(g_1\) is an isomorphism
	\((L,\pi,2^{k(L)}E_0)\to(g_1L,\pi,2^{k(L')}E_0)\). An isomorphism
	\((g_1L,\pi,2^{k(L')}E_0)\to(L',\pi,2^{k(L')}E_0)\) extends to a
	\(\K_2\)-linear automorphism \(g_2\) of \(V_2\) preserving \(E_0\), that
	is, to an element of \(\GU(\Q_2)\), and \(L'=g_2g_1L\). The last
	assertion holds because the form of \(v(\Lambda)\) on \(\Lambda_2\) is
	\(c(\Lambda)E_0\in2^{k(\Lambda_2)}\Z_2^{\times}E_0\).
\end{proof}

\subsection{Components and the torus}\label{sec:count}

Let \(\A_f\) be the ring of finite ad\`eles of \(\Q\),
\(\hat\Z=\prod_\ell\Z_\ell\), \(\A_{\K,f}^{\times}\) the group of finite id\`eles of
\(\K\), that is, the restricted product of the \(\K_\ell^{\times}\) with respect to
the \(O_\ell^{\times}\), \(\GU(\A_f)\) the
restricted product of the \(\GU(\Q_\ell)\) with respect to the \(U_\ell\), and
\(\Lambda_0=(L_{0,\ell})_\ell\). The group \(\GU(\A_f)\) acts on \(W\). Let
\(T(\Q_\ell)=\K_\ell^{1}\times\Q_\ell^{\times}\),
\(T(\A_f)=\A^{1}_{\K,f}\times\A_f^{\times}\), where \(\A^{1}_{\K,f}\) is the
restricted product of the \(\K_\ell^{1}\) with respect to the
\(O_\ell^{1}\) (\(\ell\nmid p\)), and \(T(\Q)^{+}=\K^{1}\times\Q_{>0}\). By
Lemmas~\ref{lem:nu} and~\ref{lem:away}, \(\nu\colon\GU(\A_f)\to T(\A_f)\) is
surjective and \(\nu(\GU(\Q))=T(\Q)^{+}\). Its kernel is \(G^{1}(\A_f)\), the
restricted product of the groups \(G^{1}(\Q_\ell)=\ker\nu\). The following
proposition is stated for an arbitrary base point, because it is also used in
Sections~\ref{sec:aniso} and~\ref{sec:odd}; the objects \(\GU(\A_f)\), \(U_\ell\),
\(T\), \(\nu\) are then formed with that base point.

\begin{proposition}\label{prop:cosets}
	Let \((A_0,\theta_0)\in\cA_{-1}\) be any base point, \(\Lambda_*\in W\), and
	\(\mathcal S\) a non-empty finite set of primes different from \(p\). Put
	\(\mathcal H_q=\mathcal H_q(\Lambda_{*,q})\) for \(q\in\mathcal S\), let
	\(U_q^{*}\) be the stabiliser of \(\Lambda_{*,q}\) in \(\GU(\Q_q)\) for
	\(q\notin\mathcal S\), and put
	\(\mathcal U_{\mathcal S}=\prod_{q\in\mathcal S}\mathcal H_q\times\prod_{q\notin\mathcal S}U_q^{*}\subset\GU(\A_f)\).
	Let \(\cG_{\mathcal S}\) be the graph on the vertices of \(\cG_p^{-}\) whose edges
	are those of the graphs \(\cG_{p,q}^{-}\), \(q\in\mathcal S\).
	\begin{enumerate}[label=\textup{(\alph*)},leftmargin=*]
		\item The map \(x\mapsto\) component of \(v(x\Lambda_*)\) in
		\(\cG_{\mathcal S}\) induces a bijection from
		\(\GU(\Q)\backslash\GU(\A_f)/\mathcal U_{\mathcal S}\) onto the set of the
		components of \(\cG_{\mathcal S}\) that contain a vertex \(v(x\Lambda_*)\),
		\(x\in\GU(\A_f)\).
		\item Suppose that \(\nu(\GU(\Q))=T(\Q)^{+}\), that
		\(\nu(\GU(\A_f))=T(\A_f)\), and that for some \(q_0\in\mathcal S\) the algebra
		\(\Bq\) is split at \(q_0\) and \(G^{1}(\Q_{q_0})\subset\mathcal H_{q_0}\).
		Then \(\nu\) induces a bijection
		\[
		\GU(\Q)\backslash\GU(\A_f)/\mathcal U_{\mathcal S}\longrightarrow
		T(\Q)^{+}\backslash T(\A_f)/\nu(\mathcal U_{\mathcal S}).
		\]
	\end{enumerate}
\end{proposition}

\begin{proof}
	As \(\Lambda_{*,q}=L_{0,q}\) for almost all \(q\), \(\mathcal U_{\mathcal S}\) is an
	open subgroup of \(\GU(\A_f)\), and \(x\Lambda_*\in W\) for
	\(x\in\GU(\A_f)\).

	(a) We first show that the map is constant on double cosets. Let
	\(y=\gamma xhk\) with \(\gamma\in\GU(\Q)\),
	\(h\in\prod_{q\in\mathcal S}\mathcal H_q\) and \(k\in\prod_{q\notin\mathcal S}U_q^{*}\).
	Then \(v(y\Lambda_*)=v(xh\Lambda_*)\) by Lemma~\ref{lem:dict}(a). For
	\(q\in\mathcal S\), the lattice \(x_qh_q\Lambda_{*,q}\) lies in
	\(x_qC_q(\Lambda_{*,q})\), the component of \(x_q\Lambda_{*,q}\) in \(\Gamma_q\),
	so there is a path in \(\Gamma_q\) from \(x_q\Lambda_{*,q}\) to
	\(x_qh_q\Lambda_{*,q}\). A step of such a path, applied to the component at \(q\)
	of an element of \(W\) whose other components are kept, gives an edge of
	\(\cG_{p,q}^{-}\), in one direction or the other, between the corresponding
	vertices (Lemma~\ref{lem:dict}(c)). Following these paths for the primes of
	\(\mathcal S\) one after the other gives a path in \(\cG_{\mathcal S}\) from
	\(v(x\Lambda_*)\) to \(v(xh\Lambda_*)\).

	Next we show that paths in \(\cG_{\mathcal S}\) lift to \(W\). Let
	\(\Lambda\in W\) and let
	\(v(\Lambda)=w_0,w_1,\dots,w_n\) be vertices such that \(w_i\) and
	\(w_{i+1}\) are joined by an edge of \(\cG_{\mathcal S}\), in one direction or
	the other. We claim that there are \(\Lambda^{(i)}\in W\) with
	\(\Lambda^{(0)}=\Lambda\), \(v(\Lambda^{(i)})=w_i\), such that
	\(\Lambda^{(i+1)}\) differs from \(\Lambda^{(i)}\) only at one prime
	\(q_i\in\mathcal S\), where \(\Lambda^{(i)}_{q_i}\) and
	\(\Lambda^{(i+1)}_{q_i}\) are adjacent in \(\Gamma_{q_i}\). Suppose
	\(\Lambda^{(i)}\) is constructed, and let the edge have degree \(q\in\mathcal S\).
	If it goes from \(w_{i+1}\) to \(w_i\), then by Lemma~\ref{lem:dict}(c), applied
	with \(w_{i+1}\) as base point, there is also an edge of degree \(q\) from \(w_i\)
	to \(w_{i+1}\); so we may assume that the edge goes from
	\(w_i=v(\Lambda^{(i)})\) to \(w_{i+1}\). By Lemma~\ref{lem:dict}(c) for
	\(\Lambda^{(i)}\), it is the edge attached to a lattice \(\Lambda'_q\) with
	\(\Lambda^{(i)}_q\subset\Lambda'_q\subset q^{-1}\Lambda^{(i)}_q\) and
	\(k(\Lambda'_q)=k(\Lambda^{(i)}_q)+1\), and its end point is \(w_{i+1}=v(\Lambda')\),
	where \(\Lambda'\in W\) and \(\Lambda'_{q'}=\Lambda^{(i)}_{q'}\) for \(q'\ne q\).
	Then \(\Lambda^{(i+1)}=\Lambda'\) has the required properties: \(\Lambda^{(i)}_q\)
	and \(\Lambda'_q\) are adjacent in \(\Gamma_q\) by the definition of \(\Gamma_q\).

	It remains to show that each fibre of the map is a single double coset. Let
	\(x,y\in\GU(\A_f)\), and suppose that \(v(x\Lambda_*)\)
	and \(v(y\Lambda_*)\) are in the same component. By the lifting of paths there
	is \(\Lambda'\in W\) with \(v(\Lambda')=v(y\Lambda_*)\),
	\(\Lambda'_q=x_q\Lambda_{*,q}\) for \(q\notin\mathcal S\) and
	\(\Lambda'_q\in x_qC_q(\Lambda_{*,q})\) for \(q\in\mathcal S\). By
	Lemma~\ref{lem:dict}(a), \(\Lambda'=\gamma^{-1}y\Lambda_*\) with
	\(\gamma\in\GU(\Q)\). Then \(x_q^{-1}\gamma^{-1}y_q\Lambda_{*,q}\in
	C_q(\Lambda_{*,q})\), so \(x_q^{-1}\gamma^{-1}y_q\in\mathcal H_q\), for
	\(q\in\mathcal S\), and \(x_q^{-1}\gamma^{-1}y_q\in U_q^{*}\) for
	\(q\notin\mathcal S\). Hence \(y\in\GU(\Q)\,x\,\mathcal U_{\mathcal S}\).

	(b) The map is defined, because \(T(\A_f)\) is commutative and
	\(\nu(\GU(\Q))\subset T(\Q)^{+}\), and it is surjective because
	\(\nu(\GU(\A_f))=T(\A_f)\). For the injectivity we use strong approximation.
	By \S\ref{ss:quat}, \(G^{1}\) is the group of the elements of reduced norm one
	of the definite quaternion algebra \(\Bq\), which is split at \(q_0\). Hence, by
	the strong approximation theorem \cite[Main Theorem~28.5.3]{Voight}, for every
	open subgroup \(U^{\circ}\) of the restricted product \(G^{1}(\A_f^{(q_0)})\) of
	the \(G^{1}(\Q_q)\), \(q\ne q_0\),
	\begin{equation}\label{eq:SA}
		G^{1}(\A_f)=G^{1}(\Q)\,G^{1}(\Q_{q_0})\,U^{\circ}.
	\end{equation}
	Let \(x,y\in\GU(\A_f)\) have the same image. As \(T(\A_f)\) is commutative and
	\(\nu(\GU(\Q))=T(\Q)^{+}\), there are \(\gamma\in\GU(\Q)\) and
	\(k\in\mathcal U_{\mathcal S}\) with \(\nu(y)=\nu(\gamma xk)\), so
	\(y=\gamma xks\) with \(s\in G^{1}(\A_f)\). Put \(z=xk\) and
	\(s'=zsz^{-1}\in G^{1}(\A_f)\), so that \(y=\gamma s'z\). Let
	\(\mathcal U^{(q_0)}\) be the product of the factors of \(\mathcal U_{\mathcal S}\)
	at the primes \(q\ne q_0\); it is open, as \(\mathcal H_q\) contains the
	stabiliser of \(\Lambda_{*,q}\) in \(\GU(\Q_q)\). Apply \eqref{eq:SA} with
	\(U^{\circ}=z^{(q_0)}\bigl(\mathcal U^{(q_0)}\cap G^{1}(\A_f^{(q_0)})\bigr)(z^{(q_0)})^{-1}\),
	where \(z^{(q_0)}\) is the component of \(z\) away from \(q_0\):
	\(s'=\gamma_1s_{q_0}w\) with \(\gamma_1\in G^{1}(\Q)\),
	\(s_{q_0}\in G^{1}(\Q_{q_0})\), \(w\in U^{\circ}\). Then \(wz=zw'\) with
	\(w'\in\mathcal U^{(q_0)}\), and \(s_{q_0}z_{q_0}=z_{q_0}(z_{q_0}^{-1}s_{q_0}z_{q_0})
	\in z_{q_0}\mathcal H_{q_0}\), because \(G^{1}(\Q_{q_0})\) is normal in
	\(\GU(\Q_{q_0})\) and contained in \(\mathcal H_{q_0}\). Therefore
	\(y=\gamma\gamma_1s_{q_0}zw'\in\GU(\Q)\,z\,\mathcal U_{\mathcal S}
	=\GU(\Q)\,x\,\mathcal U_{\mathcal S}\).
\end{proof}

\begin{lemma}\label{lem:classgroup}
	Let \(\mathcal S'\) be a finite set of odd primes different from \(p\),
	possibly empty, and \(\Omega\) a subgroup of \(\K_2^{1}\). Put
	\(\vartheta(a)=a/\bar a\),
	\(\vartheta_2^{-1}(\Omega)=\{a\in\K_2^{\times}:a/\bar a\in\Omega\}\), which
	contains \(\Q_2^{\times}\), and \(O_p^{1}=\K_p^{1}\). The homomorphism
	\(\vartheta\colon\A_{\K,f}^{\times}\to\A^{1}_{\K,f}\) is surjective, and it
	induces an isomorphism
	\[
	\A_{\K,f}^{\times}\Big/\K^{\times}\,\vartheta_2^{-1}(\Omega)
	\prod_{\ell\in\mathcal S'\cup\{p\}}\K_\ell^{\times}
	\prod_{q\nmid2p,\,q\notin\mathcal S'}O_q^{\times}
	\ \xrightarrow{\ \sim\ }\
	\K^{1}\backslash\A^{1}_{\K,f}\Big/\Omega\prod_{\ell\in\mathcal S'}\K_\ell^{1}
	\prod_{q\ne2,\,q\notin\mathcal S'}O_q^{1}.
	\]
	If \(\Omega=\K_2^{1}\) and \(\mathcal S'=\emptyset\), the left-hand side is
	\(\Cl(\mathcal O_\K)/\langle[\mathfrak q]:\mathfrak q\mid2p\rangle=Y_p\).
\end{lemma}

\begin{proof}
	The homomorphism \(\vartheta\colon\A_{\K,f}^{\times}\to\A^{1}_{\K,f}\) is
	surjective: locally by Hilbert's Theorem~90, and for \(q\nmid2p\) every element
	of \(O_q^{1}\) is \(y/\bar y\) with \(y\in O_q^{\times}\) (Lemma~\ref{lem:away}(a)).
	Its kernel is \(\A_f^{\times}\). We have
	\(\vartheta^{-1}(\K^{1})=\K^{\times}\A_f^{\times}\) by Hilbert's Theorem~90 for
	\(\K/\Q\); \(\vartheta^{-1}(\Omega)=\vartheta_2^{-1}(\Omega)\) at the place \(2\);
	\(\vartheta^{-1}(\K_\ell^{1})=\K_\ell^{\times}\) for \(\ell\in\mathcal S'\cup\{p\}\);
	and \(\vartheta^{-1}(O_q^{1})=\Q_q^{\times}O_q^{\times}\) for the other
	\(q\nmid2p\). So the right-hand side is the quotient of
	\(\A_{\K,f}^{\times}\) by the product of \(\K^{\times}\), \(\vartheta_2^{-1}(\Omega)\),
	the \(\K_\ell^{\times}\), the \(O_q^{\times}\) and \(\A_f^{\times}\), and
	\(\A_f^{\times}\) is contained in the product of the other factors, because
	\(\A_f^{\times}=\Q^{\times}\hat\Z^{\times}\) and
	\(\Z_2^{\times}\subset\vartheta_2^{-1}(\Omega)\). If \(\Omega=\K_2^{1}\) and
	\(\mathcal S'=\emptyset\), then \(\vartheta_2^{-1}(\Omega)=\K_2^{\times}\), and this
	is the quotient of \(\Cl(\mathcal O_\K)=\A_{\K,f}^{\times}/\K^{\times}
	\prod_qO_q^{\times}\) by the classes of the primes above \(2\) and \(p\); the
	prime above \(p\) is \((\sqrt{-p})\), which is principal.
\end{proof}

\begin{lemma}\label{lem:primes2}
	Let \(\mathfrak p_2\) be a prime of \(\mathcal O_\K\) above \(2\). If
	\(p\equiv1\pmod4\), then \(2\mathcal O_\K=\mathfrak p_2^{2}\), and \([\mathfrak p_2]\) has
	order two in \(\Cl(\mathcal O_\K)\). If \(p\equiv7\pmod8\) and \(p>7\), then
	\(\mathfrak p_2\) is not principal.
\end{lemma}

\begin{proof}
	If \(p\equiv1\pmod4\), then \(\mathcal O_\K=\Z[\sqrt{-p}]\) has discriminant \(-4p\), so
	\(2\) is ramified, \(2\mathcal O_\K=\mathfrak p_2^{2}\), and \(\mathfrak p_2\) is not
	principal, because a generator \(a+b\sqrt{-p}\) would have norm \(a^{2}+pb^{2}=2\), which
	has no integral solution. If \(p\equiv7\pmod8\) and \(p>7\), a generator of
	\(\mathfrak p_2\) would be \((x+y\sqrt{-p})/2\) with \(x,y\in\Z\), of norm
	\((x^{2}+py^{2})/4=2\); but \(x^{2}+py^{2}=8\) has no solution with \(y\ne0\), as \(p>8\),
	and none with \(y=0\).
\end{proof}

\begin{lemma}\label{lem:hypvertices}
	The vertices \(v(x\Lambda_0)\), \(x\in\GU(\A_f)\), are exactly the vertices of
	\(\cG_p^{-}\) that are hyperbolic at~\(2\).
\end{lemma}

\begin{proof}
	For \(x\in\GU(\A_f)\) the
	\(2\)-adic module of \(v(x\Lambda_0)\) is \((x_2L_0,\pi,cE_0)\) with
	\(c\in\mu(x_2)^{-1}\Z_2^{\times}\); it is isomorphic to \((L_0,\pi,wE_0)\) for
	some \(w\in\Z_2^{\times}\) through \(x_2\), and to \((L_0,\pi,E_0)\) through
	\(x_2\diag(w^{-1},1)\). So \(v(x\Lambda_0)\) is hyperbolic at \(2\).
	Conversely let \((A,\theta)\) be hyperbolic at \(2\). By
	Lemma~\ref{lem:X0} it is \(v(\Lambda)\) for some \(\Lambda\in W\). For
	\(\ell\ne2\), \(\Lambda_\ell=x_\ell L_{0,\ell}\) with
	\(x_\ell\in\GU(\Q_\ell)\) by Lemma~\ref{lem:away}, and \(x_\ell\in U_\ell\)
	for almost all \(\ell\). The module \((\Lambda_2,\pi,c(\Lambda)E_0)\) is
	isomorphic to \((L_0,\pi,E_0)\), as both have hyperbolic \(R_2\)-bases
	(Lemma~\ref{lem:herm}), and an isomorphism
	\(L_0\to\Lambda_2\) extends to an element \(x_2\in\GU(\Q_2)\). So
	\(\Lambda=x\Lambda_0\).
\end{proof}

\begin{proof}[Proof of the count in Theorem~\textup{\ref{thm:main1}(b)}]
	The vertices isotropic at \(2\) form a
	union of components (Lemma~\ref{lem:X0}), and each of them is joined to a
	vertex hyperbolic at \(2\) (Lemma~\ref{lem:hyppath}(d)). So, by
	Lemma~\ref{lem:hypvertices} and
	Proposition~\ref{prop:cosets}(a) with \(\mathcal S=\{2\}\) and
	\(\Lambda_*=\Lambda_0\), for which \(\mathcal U_{\mathcal S}=\mathcal HU^{(2)}\)
	with \(U^{(2)}=\prod_{\ell\ne2}U_\ell\), the set \(\mathcal C_{\mathrm{iso}}\) of the
	components formed by the vertices isotropic at \(2\) is in bijection with
	\(\GU(\Q)\backslash\GU(\A_f)/\mathcal HU^{(2)}\). Proposition~\ref{prop:cosets}(b)
	applies with \(q_0=2\): the hypotheses on \(\nu\) were checked before it, \(\Bq\)
	is split at \(2\) (\S\ref{sec:away}), and \(G^{1}(\Q_2)\subset\mathcal H\)
	(Lemma~\ref{lem:SU}). By Lemmas~\ref{lem:nuH}
	and~\ref{lem:away}, \(\nu(\mathcal HU^{(2)})\) is the product of
	\(\K_2^{1}\times\Q_2^{\times}\) and of the groups
	\(O_\ell^{1}\times\Z_\ell^{\times}\), \(\ell\ne2\) (with \(O_p^{1}=\K_p^{1}\)).
	All these groups are products, so the target of Proposition~\ref{prop:cosets}(b)
	is the product of
	\(\K^{1}\backslash\A^{1}_{\K,f}/\K_2^{1}\prod_{\ell\ne2}O_\ell^{1}\) and of
	\(\Q_{>0}\backslash\A_f^{\times}/\Q_2^{\times}\prod_{\ell\ne2}\Z_\ell^{\times}\),
	and the second set has one element. By Lemma~\ref{lem:classgroup} with
	\(\Omega=\K_2^{1}\) and \(\mathcal S'=\emptyset\),
	\(\#\mathcal C_{\mathrm{iso}}=\#Y_p\). If
	\(p\equiv3\pmod8\), the prime above \(2\) is \((2)\), and
	\(\#\Cl(\mathcal O_\K)=h(-p)\). If \(p\equiv7\pmod8\), the two primes above
	\(2\) have inverse classes. If \(p\equiv1\pmod4\), then
	\(\#\Cl(\mathcal O_\K)=h(-4p)\), and the class of the prime above \(2\) has order two
	(Lemma~\ref{lem:primes2}).
\end{proof}

\subsection{The action of the Picard group}\label{ss:picard}

Let \(R=\Z[\sqrt{-p}]\), \(\hat R^{\times}=\prod_\ell R_\ell^{\times}\) and
\(\Pic=\A_{\K,f}^{\times}/\K^{\times}\hat R^{\times}\). An invertible fractional
ideal \(\mathfrak a\) of \(R\) is determined by its completions
\(\mathfrak a\otimes\Z_\ell=a_\ell R_\ell\), which are principal because \(R_\ell\)
is semilocal, and every family \((a_\ell R_\ell)_\ell\) with \(a_\ell\in
R_\ell^{\times}\) for almost all \(\ell\) arises in this way; this identifies
\(\Pic\) with the Picard group of \(R\).

\begin{lemma}\label{lem:picker}
	\begin{enumerate}[label=\textup{(\alph*)},leftmargin=*]
		\item If \(p\equiv7\pmod8\) or \(p\equiv1\pmod4\), then
		\(R_2^{\times}=O_2^{\times}\) and \(\Pic=\Cl(\mathcal O_\K)\). If
		\(p\equiv3\pmod8\), the map \(\Pic\to\Cl(\mathcal O_\K)\) is surjective
		with kernel \(O_2^{\times}/R_2^{\times}\), cyclic of order three.
		\item The element \(\pi=\sqrt{-p}\) lies in \(R_\ell^{\times}\) for every
		\(\ell\ne p\), and the id\`ele equal to \(\sqrt{-p}\) at \(p\) and to \(1\)
		elsewhere has trivial class in \(\Pic\).
	\end{enumerate}
\end{lemma}

\begin{proof}
	(a) For \(\ell\) odd, \(R_\ell=O_\ell\). If \(p\equiv1\pmod4\), \(R_2=O_2\).
	If \(p\equiv7\pmod8\), \(\K_2=\Q_2\times\Q_2\) and \(\pi=(s,-s)\) with
	\(s\in\Z_2^{\times}\), so \(R_2=\{(x,y)\in\Z_2^{2}:x\equiv y\bmod2\}\), which
	contains \(O_2^{\times}=\Z_2^{\times}\times\Z_2^{\times}\). In these cases
	\(\hat R^{\times}=\prod_\ell O_\ell^{\times}\). If \(p\equiv3\pmod8\), the
	kernel of \(\Pic\to\Cl(\mathcal O_\K)\) is
	\(\prod_\ell O_\ell^{\times}/\hat R^{\times}\mathcal O_\K^{\times}
	=O_2^{\times}/R_2^{\times}\{\pm1\}=O_2^{\times}/R_2^{\times}\), as
	\(\mathcal O_\K^{\times}=\{\pm1\}\) for \(p>3\); and
	\(O_2^{\times}/R_2^{\times}\cong\F_4^{\times}/\F_2^{\times}\) because
	\(R_2=\Z_2+2O_2\) and \(O_2/2O_2\cong\F_4\).

	(b) \(\Nm(\pi)=p\) is prime to \(\ell\ne p\), so \(\pi\in O_\ell^{\times}\);
	for \(\ell=2\), \(R_2\) is local with residue field \(\F_2\) and its units are
	the \(a+b\pi\) with \(a+b\) odd by Lemma~\ref{lem:norms}, so
	\(\pi\in R_2^{\times}\). Hence the id\`ele equal to \(\sqrt{-p}\) at \(p\) and
	to \(1\) elsewhere is the principal id\`ele \(\sqrt{-p}\) times an element
	of \(\hat R^{\times}\).
\end{proof}

\begin{proposition}\label{prop:picaction}
	Let \((A_0,\theta_0)\in\cA_{-1}\) be any base point. An id\`ele
	\(a\in\A_{\K,f}^{\times}\) acts on \(W\) by \(a\Lambda=(a_\ell\Lambda_\ell)_\ell\),
	and \(v(\Lambda)\mapsto v(a\Lambda)\) is a well-defined action on the set
	\(X_0\) of Lemma~\textup{\ref{lem:X0}}, which does not depend on the base point
	and factors through \(\Pic\). For every prime \(\ell\ne p\) and all
	\(u,w\in X_0\) it preserves the number of edges of \(\cG_{p,\ell}^{-}\) from
	\(u\) to \(w\). It
	preserves the \(2\)-adic class of a vertex and the group
	\(\Aut_{\Fp}(A,\theta)\) up to isomorphism, and it maps products of two elliptic
	curves with the product polarisation to such products. Applied with a base
	point isotropic at \(2\) and, if there are vertices anisotropic at \(2\), with
	one of them \textup{(}there are such vertices if and only if
	\(p\not\equiv7\pmod8\), by Lemmas~\textup{\ref{lem:classes}}
	and~\textup{\ref{lem:anisoexists})},
	it gives an action of \(\Pic\) on the set of all vertices by automorphisms of
	every graph \(\cG_{p,\ell}^{-}\).
\end{proposition}

\begin{proof}
	The scalar \(a_\ell\) lies in \(\GU(\Q_\ell)\) with \(\mu(a_\ell)=\Nm(a_\ell)\);
	so \(a\Lambda\) is in \(W\) for \(\Lambda\in W\). This action commutes with that
	of \(\GU(\Q)\), whose elements are \(\K\)-linear, and so it induces an action
	on \(X_0=\GU(\Q)\backslash W\) (Lemma~\ref{lem:dict}(a),(b)). It does not depend
	on the base point: let \((A_0',\theta_0')\in X_0\) be a second base point, with
	vertex map \(v'\), and let \(W'\), \(c'\), \(\varphi'\) be the objects of
	\S\ref{ss:lattices} for it. By Lemma~\ref{lem:dict}(b),
	\((A_0',\theta_0')=v(M)\) for some \(M\in W\), so there is an \(\Fp\)-quasi-isogeny
	\(\psi\colon A_0\to A_0'\) with \(\psi^{*}\theta_0'=c\,\theta_0\),
	\(c\in\Q_{>0}\) (the inverse of \(\varphi_M\) followed by an isomorphism
	\(v(M)\to(A_0',\theta_0')\); then \(c=c(M)\)). Hence
	\(E_{\theta_0'}(\psi x,\psi y)=cE_0(x,y)\), so \(\psi\) maps \(W\) onto \(W'\),
	with \(c'(\psi\Lambda)=c(\Lambda)/c\), and \(v'(\psi\Lambda)=v(\Lambda)\) for
	\(\Lambda\in W\), as one may take \(\varphi'_{\psi\Lambda}=\psi\varphi_\Lambda\);
	that is, \(\psi\) intertwines \(v\) and \(v'\). Moreover \(\psi\) commutes with \(\pi\), hence is \(\K_\ell\)-linear on
	the \(V_\ell\) and commutes with the scalars \(a_\ell\), so
	\(v'(a\,\psi\Lambda)=v'(\psi(a\Lambda))=v(a\Lambda)\). The elements of \(\K^{\times}\) act trivially by
	Lemma~\ref{lem:dict}(a), and those of \(\hat R^{\times}\) because they preserve
	every lattice. As \(k(a_\ell L)=k(L)-v_\ell(\Nm a_\ell)\) for \(L\in W_\ell\), the
	map \(L'\mapsto a_\ell L'\) is a bijection from the lattices \(\Lambda'_\ell\) of
	Lemma~\ref{lem:dict}(c) for \(\Lambda\) onto those for \(a\Lambda\), and the end
	point \(v(\Lambda')\) of the edge attached to \(\Lambda'_\ell\) is mapped to
	\(v(a\Lambda')\), the end point of the edge attached to \(a_\ell\Lambda'_\ell\); so
	the number of edges from \(u\) to \(w\) is preserved for all \(u,w\in X_0\). By
	Lemma~\ref{lem:dict}(a) the automorphism group of \(v(\Lambda)\) is
	\(\{\gamma\in\GU(\Q):\gamma\Lambda=\Lambda\}\), and this is also the stabiliser
	of \(a\Lambda\). The \(2\)-adic module of \(v(a\Lambda)\) is
	\((a_2\Lambda_2,\pi,c(a\Lambda)E_0)\), which is isomorphic through \(a_2\) to
	\((\Lambda_2,\pi,wc(\Lambda)E_0)\) with \(w\in\Z_2^{\times}\). By
	Lemma~\ref{lem:rescale} it has the class of \((\Lambda_2,\pi,c(\Lambda)E_0)\). By
	(T2) the ring \(\End_{\Fp}(A_\Lambda)\) is \(\{b\in B:b\Lambda\subset\Lambda\}\),
	which is also the ring of \(a\Lambda\), and in both cases the Rosati involution
	is \(\dagger\), because the polarisations are rational multiples of
	\(\theta_0\). A vertex is a product of two elliptic curves with the product
	polarisation if and only if its endomorphism ring contains an idempotent
	\(e\ne0,1\) with \(e^{\dagger}=e\): such an \(e\) decomposes the surface as
	\(eA\times(1-e)A\), and \(e^{\dagger}=e\) means that the two factors are
	orthogonal for the polarisation. So products are mapped to products. The last
	assertion follows, because by Lemma~\ref{lem:X0} the set of all vertices is the
	union of the sets \(X_0\) for these base points, and the edges do not join
	them.
\end{proof}

\begin{proof}[Proof of the rest of Theorem~\textup{\ref{thm:main1}(b)}]
	Proposition~\ref{prop:picaction}, with \((A_0,\theta_0)\) hyperbolic at \(2\),
	for which \(X_0\) is the set of the vertices isotropic at \(2\)
	(Lemma~\ref{lem:X0}), gives the action and its properties. Let
	\(\Phi\colon\mathcal C_{\mathrm{iso}}\to Y_p\) be the bijection of the proof of the
	count: \(\Phi\) maps the component of \(v(x\Lambda_0)\) to the class
	\(y\in Y_p\) with \(\vartheta(y)\equiv\det x/\mu(x)\) in
	\(\K^{1}\backslash\A^{1}_{\K,f}/\K_2^{1}\prod_{\ell\ne2}O_\ell^{1}\)
	(Lemma~\ref{lem:classgroup}). For \(a\in\A_{\K,f}^{\times}\) the component of
	\(v(ax\Lambda_0)\) corresponds to \(\nu(a)\nu(x)\), and
	\(\nu(a)=(a^{2}/\Nm(a),\Nm(a))=(\vartheta(a),\Nm(a))\). So
	\(\Phi(a\Sigma)=[a]\Phi(\Sigma)\) for every \(\Sigma\in\mathcal C_{\mathrm{iso}}\),
	where \([a]\) is the image of \(a\) in \(Y_p\). As
	\(\A_{\K,f}^{\times}\to Y_p\) is surjective, the action of \(\Pic\) on
	\(\mathcal C_{\mathrm{iso}}\) factors through \(Y_p\), and \(Y_p\) acts simply
	transitively. An automorphism of the graph that maps one component to another
	restricts to an isomorphism between them, which respects the \(2\)-adic classes
	and the orders of the automorphism groups; and the mass of a component is the
	sum of the inverses of the orders of the automorphism groups of its vertices.
\end{proof}

On products of elliptic curves the action is explicit. For a supersingular
elliptic curve \(E/\Fp\) and an integral invertible ideal \(\mathfrak a\) of \(R\)
prime to \(2p\) put \(\mathfrak a*E=E/E[\mathfrak a]\), where
\(E[\mathfrak a]=\bigcap_{\alpha\in\mathfrak a}\ker\alpha\); these ideals represent
all classes of \(\Pic\).

\begin{proposition}\label{prop:products}
	Let \(P=E_1\times E_2\) be a product of supersingular elliptic curves over
	\(\Fp\), with the product polarisation \(\theta_P\), that is isotropic at \(2\).
	Let \(\mathfrak a\) be an integral invertible ideal of \(R\) prime to \(2p\), and
	\(a\in\A_{\K,f}^{\times}\) with \(a_\ell R_\ell=\mathfrak a\otimes\Z_\ell\) for all
	\(\ell\). Then \(a^{-1}P=(\mathfrak a*E_1)\times(\mathfrak a*E_2)\) for the action
	of Theorem~\textup{\ref{thm:main1}(b)}; that is, the id\`ele of \(\mathfrak a\)
	acts on products as the ideal \(\mathfrak a^{-1}\). In particular
	\((\mathfrak a*E_1)\times(\mathfrak a*E_2)\) is again isotropic at \(2\).
\end{proposition}

\begin{proof}
	Let \(E\) be one of the \(E_i\), \(\varphi_{\mathfrak a}\colon E\to\mathfrak a*E\) the
	quotient map, \(\psi=\varphi_{\mathfrak a}^{-1}\) and \(a_\ell\) a generator of
	\(\mathfrak a\otimes\Z_\ell\). As \(\mathfrak a\) is prime to \(p\), so is
	\(\Nm(\mathfrak a)\), and \(\Nm(\mathfrak a)\in\mathfrak a\bar{\mathfrak a}\subset\mathfrak a\)
	because \(\mathfrak a\bar{\mathfrak a}=\Nm(\mathfrak a)R\) for an invertible ideal;
	hence \(E[\mathfrak a]\subset E[\Nm(\mathfrak a)]\) is \'etale, and
	\(\varphi_{\mathfrak a}\) is separable. For
	\(\ell\ne p\), \(\psi(T_\ell(\mathfrak a*E))=\{x\in V_\ell E:\mathfrak ax\subset
	T_\ell E\}=a_\ell^{-1}T_\ell E\), and so
	\(\deg\varphi_{\mathfrak a}=\#E[\mathfrak a](\bar\F_p)
	=\prod_{\ell\ne p}[a_\ell^{-1}T_\ell E:T_\ell E]=\Nm(\mathfrak a)\), which is prime
	to \(p\). So \(\varphi_{\mathfrak a}\) induces an
	isomorphism of the Dieudonn\'e modules \(T_pE\to T_p(\mathfrak a*E)\), and
	\(\psi(T_p(\mathfrak a*E))=T_pE=a_p^{-1}T_pE\), as \(a_p\in R_p^{\times}\). For the
	principal polarisations \(\lambda\),
	\(\varphi_{\mathfrak a}^{*}\lambda_{\mathfrak a*E}=\Nm(\mathfrak a)\lambda_E\), hence
	\(\psi^{*}\lambda_E=\Nm(\mathfrak a)^{-1}\lambda_{\mathfrak a*E}\). Let
	\(P'=(\mathfrak a*E_1)\times(\mathfrak a*E_2)\), with the product polarisation
	\(\theta_{P'}\). Then \(\psi_1\times\psi_2\) maps \(T_\ell P'\) onto
	\(a_\ell^{-1}T_\ell P\) for all \(\ell\) and pulls \(\theta_P\) back to
	\(\Nm(\mathfrak a)^{-1}\theta_{P'}\). By Lemma~\ref{lem:X0},
	\(P=v(\Lambda)\) for some \(\Lambda\in W\), and by (T1), (T2) and
	Lemma~\ref{lem:dict}(a) there is an \(\Fp\)-quasi-isogeny \(\varphi\colon P\to A_0\)
	with \(\varphi(T_\ell P)=\Lambda_\ell\) for all \(\ell\) and
	\(\varphi^{*}\theta_0=c(\Lambda)^{-1}\theta_P\). Let \(\Lambda'=a^{-1}\Lambda\) and
	\(\tilde\varphi=\varphi(\psi_1\times\psi_2)\); then
	\(\tilde\varphi(T_\ell P')=\Lambda'_\ell\) for all
	\(\ell\) and \(\tilde\varphi^{*}\theta_0=c(\Lambda)^{-1}\Nm(\mathfrak a)^{-1}\theta_{P'}\). As in
	the proof of Lemma~\ref{lem:dict}(b), \(f=\varphi_{\Lambda'}^{-1}\tilde\varphi\colon P'\to
	A_{\Lambda'}\) maps \(T_\ell P'\) onto \(T_\ell A_{\Lambda'}\) for all \(\ell\), so it
	is an \(\Fp\)-isomorphism by (T1) and (T2); and
	\(k(a_\ell^{-1}\Lambda_\ell)=k(\Lambda_\ell)+v_\ell(\Nm a_\ell)\) by \eqref{eq:dual},
	so \(c(\Lambda')=\Nm(\mathfrak a)c(\Lambda)\) and \(f\) pulls
	\(c(\Lambda')\varphi_{\Lambda'}^{*}\theta_0\) back to
	\(c(\Lambda')\tilde\varphi^{*}\theta_0=\theta_{P'}\). Hence
	\((P',\theta_{P'})\cong v(a^{-1}\Lambda)=a^{-1}P\). The last
	assertion holds because the action preserves the set of the vertices isotropic
	at~\(2\).
\end{proof}

\section{The vertices anisotropic at \texorpdfstring{$2$}{2}}\label{sec:aniso}

In this section \(\eps=-1\) and \(p\not\equiv7\pmod8\); together with \(p\ge7\)
this means that \(p\ge11\) and that \(p\equiv3\pmod8\) or \(p\equiv1\pmod4\). We
prove Theorem~\ref{thm:main1}(c), the compact case: the quaternion algebra of the
base point is ramified at \(2\) (Lemma~\ref{lem:anisoalg}(a)), so \(G^{1}(\Q_2)\) is
compact and strong approximation with respect to \(\{2\}\) is not available. As in
Section~\ref{sec:iso}, the stabiliser of the
component of the base lattice in the local graph at \(2\) is the whole group
\(\GU(\Q_2)\); here the local graph is even connected, and finite modulo scalars
(Lemma~\ref{lem:anisolocal}). In place of strong approximation we use type sets
of Eichler orders (\S\ref{ss:aniso-fibres}).

\subsection{A base point anisotropic at \texorpdfstring{$2$}{2}}\label{ss:typeB}

Let \(X_{\mathrm{an}}\) be the class \(\cls{RO}\) if
\(p\equiv3\pmod8\) and \(\cls N_{+}\) if \(p\equiv1\pmod4\).

\begin{lemma}\label{lem:anisoexists}
	\begin{enumerate}[label=\textup{(\alph*)},leftmargin=*]
		\item Let \(p\equiv3\pmod8\). There are supersingular elliptic curves
		\(E_{\mathrm f}\) and \(E_{\mathrm s}\) over \(\Fp\) with
		\(\End_{\Fp}(E_{\mathrm f})=\Z[\sqrt{-p}]\) and
		\(\End_{\Fp}(E_{\mathrm s})=\mathcal O_\K\). For
		\(A_1=E_{\mathrm f}\times E_{\mathrm s}\) with the product polarisation
		\(\theta_1\), the module \(T_2A_1\) has a basis \(e_1,e_2\) with
		\(T_2A_1=R_2e_1\oplus O_2e_2\) in which \(H=\langle1,2\rangle\).
		\item Let \(p\equiv1\pmod4\). There is a supersingular elliptic curve \(E\)
		over \(\Fp\), and for \(A_1=E\times E\) with the product polarisation
		\(\theta_1\), the module \(T_2A_1\) has an \(R_2\)-basis \(e_1,e_2\) in which
		\(H=\langle1,1\rangle\).
	\end{enumerate}
	In both cases \((A_1,\theta_1)\in\cA_{-1}\), its class is \(X_{\mathrm{an}}\), and
	it is anisotropic at~\(2\).
\end{lemma}

\begin{proof}
	By Lemma~\ref{lem:ssec}(a) the supersingular elliptic curves over \(\Fp\) exist and
	form one isogeny class; for each of them \(\pi_E^{2}=-p\) and
	\(\End^{0}_{\Fp}(E)=\K\), and the rings \(\End_{\Fp}(E)\) are exactly the orders of
	\(\K\) that contain \(\pi_E=\sqrt{-p}\) and have conductor prime to \(p\). If
	\(p\equiv3\pmod8\), these are \(\Z[\sqrt{-p}]\), of conductor \(2\), and
	\(\mathcal O_\K\); this gives \(E_{\mathrm f}\) and \(E_{\mathrm s}\) (\(\mathrm f\) and
	\(\mathrm s\) for floor and surface, in the terminology of \cite{DelfsGalbraith}; by
	\cite[Theorem~2.7(2)(b)]{DelfsGalbraith} there are \(3h(-p)\), resp.\ \(h(-p)\), of them
	up to \(\Fp\)-isomorphism). If \(p\equiv1\pmod4\), any of these curves can be taken as
	\(E\). By Lemma~\ref{lem:ssec}(c), \((A_1,\theta_1)\in\cA_{-1}\).

	Write \(A_1=E_1\times E_2\). Then \(T_2A_1=T_2E_1\oplus T_2E_2\), orthogonally for
	\(E_{\theta_1}\) (Lemma~\ref{lem:weilres}(b), with \(f\) the identity), hence for \(H\),
	and each \(T_2E_i\) is \(R_2y_i\) with \(H(y_i,y_i)\in\Z_2^{\times}\) or \(O_2y_i\) with
	\(H(y_i,y_i)\in2\Z_2^{\times}\) (Proposition~\ref{prop:tw-prodwr}(a)). As
	\(T_2E_i\otimes\Q\) is free of rank one over
	\(\K_2\), the \(\Z_2\)-linear endomorphisms of \(T_2E_i\) that commute with \(\pi\) are
	the multiplications by the \(z\in\K_2\) with \(zT_2E_i\subset T_2E_i\); so, by Tate's
	theorem \cite[Main Theorem]{Tate66}, in the form stated in
	\cite[\S1.1, Theorem (Tate)]{Waterhouse69},
	\(\End_{\Fp}(E_i)\otimes\Z_2=\{z\in\K_2:zT_2E_i\subset T_2E_i\}\).

	(a) The module \(T_2E_{\mathrm s}\) is stable under \(\mathcal O_\K\otimes\Z_2=O_2\), and
	\(T_2E_{\mathrm f}\) is not, as \(\Z[\sqrt{-p}]\otimes\Z_2=R_2\) does not contain
	\(\xi=(1+\pi)/2\). So the class of \((A_1,\theta_1)\) is \(\cls{RO}\) by
	Proposition~\ref{prop:tw-prodwr}(a), and \((A_1,\theta_1)\) is anisotropic at \(2\) by
	Lemma~\ref{lem:classes}.

	(b) Here \(T_2E=R_2y\) with \(\rho=H(y,y)\in\Z_2^{\times}\), as \(p\equiv1\pmod4\), so in
	the \(R_2\)-basis \((y,0),(0,y)\) of
	\(T_2A_1\) the Gram matrix of \(H\) is \(\langle\rho,\rho\rangle\), of determinant
	\(\rho^{2}\). By Lemma~\ref{lem:norms}(b), an element of \(\K_2^{\times}\) whose norm is a
	unit is a unit, and \(\Nm(R_2^{\times})=1+4\Z_2\); so \(-\rho^{2}\equiv-1\pmod8\) is not a
	norm from \(\K_2\), and \((A_1,\theta_1)\) is anisotropic at \(2\) (\S\ref{sec:space}). By
	Lemma~\ref{lem:classes} its class is \(\cls N_{+}\).

	In both cases the class is \(X_{\mathrm{an}}\). By Proposition~\ref{prop:tw-class}(b)
	there is an isomorphism from the module of the class \(X_{\mathrm{an}}\) in
	Table~\ref{tab:classes} onto \(T_2(A_1,\theta_1)\); it carries the Hermitian form of the
	table to \(H\) (Lemma~\ref{lem:herm}), so the images of the basis vectors \(e_1,e_2\) of
	the table have the stated properties.
\end{proof}

We fix an object \((A_1,\theta_1)\in\cA_{-1}\) as in Lemma~\ref{lem:anisoexists}, of
class \(X_{\mathrm{an}}\), and form the objects of Section~\ref{sec:lattices} and of the
beginning of Section~\ref{sec:iso} with \((A_1,\theta_1)\) in place of
\((A_0,\theta_0)\); we denote them with a prime: \(\GU'\), \(V'_q\), \(W'_q\),
\(W'\), \(v'\), \(U'_q=\operatorname{Stab}(T_qA_1)\), \(\Bq'\), and
\(\nu\colon\GU'\to T\). By Lemma~\ref{lem:anisoexists}, \(V'_2\) is not isotropic, so
\(V'_p\) is isotropic by Lemma~\ref{lem:reciprocity}. Let \(e_1,e_2\) be the basis of
\(T_2A_1\) of Lemma~\ref{lem:anisoexists}.

\begin{lemma}\label{lem:typeB}
	\begin{enumerate}[label=\textup{(\roman*)},leftmargin=*]
		\item The image of \(v'\) is the set of the vertices anisotropic at~\(2\), and
		all of them have class \(X_{\mathrm{an}}\).
		\item For every prime \(q\), \(\nu\colon\GU'(\Q_q)\to T(\Q_q)\) is
		surjective, and \(\nu(\GU'(\Q))=T(\Q)^{+}\).
		\item For \(q\nmid2p\), \(\GU'(\Q_q)\) is transitive on \(W'_q\), and
		\(\nu(U'_q)=O_q^{1}\times\Z_q^{\times}\).
		\item \(T_pA_1\) has a hyperbolic \(R_p\)-basis; \(\GU'(\Q_p)\) is
		transitive on \(W'_p\), and \(\nu(U'_p)=\K_p^{1}\times\Z_p^{\times}\).
		\item \(\GU'(\Q_2)\) is transitive on \(W'_2\), and
		\(\nu(U'_2)=\K_2^{1}\times\Z_2^{\times}\).
	\end{enumerate}
\end{lemma}

\begin{proof}
	(i) By Lemma~\ref{lem:X0}, which holds for every base point, the image of
	\(v'\) is the set of the vertices anisotropic at \(2\), and they
	have class \(X_{\mathrm{an}}\) by Lemma~\ref{lem:classes}.

	(ii) For \(q\nmid2p\), the proof of Lemma~\ref{lem:nu}(a) uses only a
	hyperbolic basis of \(V'_q\), which exists by Lemma~\ref{lem:otherprimes}(a); for
	\(q=p\) such a basis exists by the first assertion of (iv), whose proof
	does not use (ii). Let \(q=2\). For \(b\in\K_2^{1}\), the map
	\(\diag(1,b)\) in the basis \(e_1,e_2\) is an isometry with determinant \(b\),
	so \(\nu(\diag(1,b))=(b,1)\); and a scalar \(\alpha\in\K_2^{\times}\) has
	multiplier \(\Nm(\alpha)\). It suffices to show that \(\mu(\GU'(\Q_2))=\Q_2^{\times}\).
	If \(X_{\mathrm{an}}=\cls{RO}\), the \(\K_2\)-linear map \(g\) with \(ge_1=e_2\),
	\(ge_2=2e_1\) satisfies \(H(ge_1,ge_1)=2=2H(e_1,e_1)\),
	\(H(ge_2,ge_2)=4=2H(e_2,e_2)\) and \(H(ge_1,ge_2)=0\), so \(\mu(g)=2\); as
	\(\K_2\) is unramified, \(\Nm(\K_2^{\times})\) is the set of the elements of even
	valuation, and \(\mu(\GU'(\Q_2))=\Q_2^{\times}\). Let \(X_{\mathrm{an}}=\cls N_{+}\),
	and let \(\varpi=\pi-1\), a uniformiser of \(O_2=R_2\) with
	\(\Nm(\varpi)=1+p\in2\Z_2^{\times}\) by Lemma~\ref{lem:norms}(b). As
	\(-(2+p)\in1+4\Z_2=\Nm(R_2^{\times})\) by Lemma~\ref{lem:norms}(b), there is
	\(a\in R_2^{\times}\) with \(\Nm(a)=-(2+p)\). Let \(g_{-}\) be the
	\(\K_2\)-linear map with
	\[
	g_{-}e_1=ae_1+\varpi e_2,\qquad g_{-}e_2=-\bar\varpi e_1+\bar ae_2 .
	\]
	Then \(H(g_{-}e_1,g_{-}e_1)=H(g_{-}e_2,g_{-}e_2)=\Nm(a)+\Nm(\varpi)=-1\) and
	\(H(g_{-}e_1,g_{-}e_2)=-a\varpi+\varpi a=0\), so \(\mu(g_{-})=-1\); and
	\(\det g_{-}=\Nm(a)+\Nm(\varpi)=-1\), so \(g_{-}\in\GL_2(R_2)\) preserves
	\(T_2A_1\), and \(\nu(g_{-})=(1,-1)\). Hence \(\mu(\GU'(\Q_2))\) contains
	\(-1\), \(\Nm(\varpi)=1+p\) and \(\Nm(R_2^{\times})=1+4\Z_2\), which generate
	\(\Q_2^{\times}\). Finally, the proof of Lemma~\ref{lem:nu}(b) uses only the
	positive definite Hermitian form \(s_0\) of Section~\ref{sec:lattices}, which
	exists for every base point by Lemma~\ref{lem:genus}(b).

	(iii) This is the proof of Lemma~\ref{lem:away}(a), which uses only
	Lemma~\ref{lem:otherprimes}(a) and (ii).

	(iv) By Lemma~\ref{lem:otherprimes}(b), \(T_pA_1\) has an \(R_p\)-basis in which
	\(H=\langle1,u\rangle\) with \(u\in\Z_p^{\times}\). As \(V'_p\) is isotropic,
	\(-u=\Nm(x)\) for some \(x\in\K_p^{\times}\) (\S\ref{sec:space}). Since
	\(\K_p/\Q_p\) is ramified with uniformiser \(\pi\) and \(\Nm(\pi)=p\), we have
	\(v_p(\Nm x)=v_\pi(x)\), so \(x\in O_p^{\times}\); and
	\(\Nm(a+b\pi)=a^{2}+pb^{2}\equiv a^{2}\pmod p\), so the norms of the units of
	\(O_p=R_p\) are squares, by Hensel's lemma. Hence \(-u\) is a square, and
	\(T_pA_1\) has a hyperbolic basis \(f_1,f_2\) by Lemma~\ref{lem:otherprimes}(b). Let
	\(L\in W'_p\) and choose \(g\in\GU'(\Q_p)\) with \(\mu(g)=p^{k(L)}\) (by (ii)).
	Then \(k(gL)=0\), so \((gL,\pi,E_0)\) is a polarised \(p\)-adic module with
	Hermitian space \((V'_p,H_0)\); by Lemma~\ref{lem:otherprimes}(b) it is isomorphic to
	\((T_pA_1,\pi,E_0)\), and an isomorphism extends to an element \(g'\) of
	\(\GU'(\Q_p)\) with \(\mu(g')=1\) and \(g'gL=T_pA_1\). If \(gL=L\), then
	\(\mu(g)\in\Z_p^{\times}\) by \eqref{eq:dual}, so
	\(\nu(U'_p)\subset\K_p^{1}\times\Z_p^{\times}\). Conversely, in the basis
	\(f_1,f_2\), the elements \(\diag(c/\bar y,y)\) with \(y\in O_p^{\times}\),
	\(c\in\Z_p^{\times}\) preserve \(T_pA_1\) and have \(\nu=(y/\bar y,c)\), and the
	exchange of \(f_1\) and \(f_2\) preserves \(T_pA_1\) and has \(\nu=(-1,1)\). By
	Hilbert's Theorem~90 every element of \(\K_p^{1}\) is \(a/\bar a\) with
	\(a=\pi^{j}y\), \(y\in O_p^{\times}\), and \(a/\bar a=(-1)^{j}y/\bar y\) because
	\(\bar\pi=-\pi\). So \(\nu(U'_p)=\K_p^{1}\times\Z_p^{\times}\).

	(v) Let \(L\in W'_2\) and choose \(g\in\GU'(\Q_2)\) with \(\mu(g)=2^{k(L)}\). Then
	\((gL,\pi,E_0)\) is a polarised \(2\)-adic module whose Hermitian space
	\((V'_2,H_0)\) is not isotropic, so its class is \(X_{\mathrm{an}}\)
	(Lemma~\ref{lem:classes}), and by Proposition~\ref{prop:tw-class}(b) it is
	isomorphic to \((T_2A_1,\pi,E_0)\); we conclude as in (iv). The inclusion
	\(\nu(U'_2)\subset\K_2^{1}\times\Z_2^{\times}\) is proved as in (iv). Conversely,
	as \(\K_2\) is a field, every element of \(\K_2^{1}\) is a unit, so
	\(\K_2^{1}=O_2^{1}\). For \(b\in O_2^{1}\), \(\diag(1,b)\) is an isometry that
	preserves \(T_2A_1\) (in both cases \(be_2\) lies in \(O_2e_2\), resp.\
	\(R_2e_2=O_2e_2\)), with \(\nu=(b,1)\). For \(r\in R_2^{\times}\), \(\diag(r,\bar r)\)
	preserves \(T_2A_1\) and multiplies \(H\) by \(\Nm(r)\), with
	\(\det=\Nm(r)\), so \(\nu=(1,\Nm r)\). If \(X_{\mathrm{an}}=\cls{RO}\), then
	\(\Nm(R_2^{\times})=\Z_2^{\times}\) by Lemma~\ref{lem:norms}(a). If
	\(X_{\mathrm{an}}=\cls N_{+}\), then \(\Nm(R_2^{\times})=1+4\Z_2\), and \(g_{-}\in U'_2\)
	has \(\nu(g_{-})=(1,-1)\) by the proof of (ii). In both cases
	\(\nu(U'_2)=\K_2^{1}\times\Z_2^{\times}\).
\end{proof}

\emph{Notation.} In the rest of this section, and in Section~\ref{sec:odd} when
the base point is \((A_1,\theta_1)\), we drop the primes: \(B=\End^{0}_{\Fp}(A_1)\),
\(\GU\), \(\mu\), \(\nu\), \(V_q\), \(E_0=E_{\theta_1}\), \(H_0\), \(W_q\), \(W\), \(k(L)\),
\(c(\Lambda)\), \(v\), \(U_q=\operatorname{Stab}_{\GU(\Q_q)}(T_qA_1)\),
\(U^{(2)}=\prod_{q\ne2}U_q\), \(L_X=T_2A_1\) and \(\Lambda_X=(T_qA_1)_q\). We keep
the prime in \(\Bq'=\{b\in B:b^{\dagger}=\bar b\}\), the quaternion algebra of
\S\ref{ss:quat} for this base point, to distinguish it from the algebra \(\Bq\) of
a base point hyperbolic at \(2\), which is ramified at \(p\). By
Lemma~\ref{lem:typeB}(ii),(iii), \(\nu(\GU(\Q))=T(\Q)^{+}\) and
\(\nu\colon\GU(\A_f)\to T(\A_f)\) is surjective. Let \(V_{\mathrm{an}}\) be the set
of the vertices of \(\cG_p^{-}\) that are anisotropic at~\(2\), and
\(\mathcal C_{\mathrm{an}}\) the set of the components of \(\cG_p^{-}\) contained in
\(V_{\mathrm{an}}\). By Lemmas~\ref{lem:typeB}(i) and~\ref{lem:X0}, \(V_{\mathrm{an}}\)
is the image of \(v\), and it is a non-empty union of components.

\begin{figure}[!t]
	\centering
	\begin{tikzpicture}[x=1cm,y=1cm,
		vr/.style={cl-RO,minimum size=9mm},
		ml/.style={font=\small,inner sep=1pt},
		lp/.style={looseness=8,min distance=8.5mm}]
		\useasboundingbox (-0.02,-1.72) rectangle (15.12,4.17);
		\draw[anbox] (0,-1.7) rectangle (15.1,4.15);
		\node[boxlabel] at (7.55,3.98) {anisotropic at \(2\): \(120\) vertices of class \(\cls{RO}\),
			\(\#Y_{131}\,T(2,131)=5\cdot5=25\) components};
		\node[vr] (k1v1) at (0.89,2.45) {2};
		\node[vr] (k1v2) at (1.89,2.45) {2};
		\node[vr] (k1v3) at (2.89,2.45) {2};
		\node[vr] (k1v4) at (0.89,0.2) {2};
		\node[vr] (k1v5) at (1.89,0.2) {2};
		\node[vr] (k1v6) at (2.89,0.2) {2};
		\draw[ed] (k1v1) -- (k1v4);
		\draw[ed] (k1v1) -- (k1v5);
		\draw[ed] (k1v1) -- (k1v6);
		\draw[ed] (k1v2) -- (k1v4);
		\draw[ed] (k1v2) -- (k1v5);
		\draw[ed] (k1v2) -- (k1v6);
		\draw[ed] (k1v3) -- (k1v4);
		\draw[ed] (k1v3) -- (k1v5);
		\draw[ed] (k1v3) -- (k1v6);
		\node[ml] at (1.89,-1.2) {\(\times5\), mass \(3\)};
		\node[vr] (k2v1) at (4.96,0.35) {2};
		\node[vr] (k2v2) at (6.36,0.35) {2};
		\node[vr] (k2v3) at (5.66,1.85) {2};
		\draw[ed] (k2v1) -- (k2v2);
		\draw[ed] (k2v2) -- (k2v3);
		\draw[ed] (k2v3) -- (k2v1);
		\draw[ed] (k2v1) to[out=250,in=200,lp] (k2v1);
		\draw[ed] (k2v2) to[out=-20,in=-70,lp] (k2v2);
		\draw[ed] (k2v3) to[out=115,in=65,lp] (k2v3);
		\node[ml] at (5.66,-1.2) {\(\times5\), mass \(3/2\)};
		\node[vr] (k3v1) at (8.44,2.45) {4};
		\node[vr] (k3v2) at (9.44,2.45) {4};
		\node[vr] (k3v3) at (10.44,2.45) {4};
		\node[vr] (k3v4) at (8.44,0.2) {4};
		\node[vr] (k3v5) at (9.44,0.2) {4};
		\node[vr] (k3v6) at (10.44,0.2) {4};
		\draw[ed] (k3v1) -- (k3v4);
		\draw[ed] (k3v1) -- (k3v5);
		\draw[ed] (k3v1) -- (k3v6);
		\draw[ed] (k3v2) -- (k3v4);
		\draw[ed] (k3v2) -- (k3v5);
		\draw[ed] (k3v2) -- (k3v6);
		\draw[ed] (k3v3) -- (k3v4);
		\draw[ed] (k3v3) -- (k3v5);
		\draw[ed] (k3v3) -- (k3v6);
		\node[ml] at (9.44,-1.2) {\(\times10\), mass \(3/2\)};
		\node[vr] (k4v1) at (12.51,0.35) {4};
		\node[vr] (k4v2) at (13.91,0.35) {4};
		\node[vr] (k4v3) at (13.21,1.85) {4};
		\draw[ed] (k4v1) -- (k4v2);
		\draw[ed] (k4v2) -- (k4v3);
		\draw[ed] (k4v3) -- (k4v1);
		\draw[ed] (k4v1) to[out=250,in=200,lp] (k4v1);
		\draw[ed] (k4v2) to[out=-20,in=-70,lp] (k4v2);
		\draw[ed] (k4v3) to[out=115,in=65,lp] (k4v3);
		\node[ml] at (13.21,-1.2) {\(\times5\), mass \(3/4\)};
		\draw[anline,line width=0.5pt,dash pattern=on 1pt off 1.5pt] (3.775,-1.45) -- (3.775,3.4);
		\draw[anline,line width=0.5pt,dash pattern=on 1pt off 1.5pt] (7.55,-1.45) -- (7.55,3.4);
		\draw[anline,line width=0.5pt,dash pattern=on 1pt off 1.5pt] (11.325,-1.45) -- (11.325,3.4);
	\end{tikzpicture}
	\caption{The components of \(\cG_{131}^{-}\) anisotropic at \(2\), computed in the
		lattice model of Section~\ref{sec:comp} (Table~\ref{tab:checks}): \(120\) vertices,
		all of class \(\cls{RO}\) (diamonds), and
		\(\#Y_{131}\,T(2,131)=5\cdot5=25\) components (Theorem~\ref{thm:main1}(c) and
		Proposition~\ref{prop:pizer}). Up to isomorphisms that respect
		\(\#\Aut_{\F_{131}}(A,\theta)\) (inside the vertices) there are four kinds of
		components; one of each kind is drawn, with the number of components of that kind
		and its mass. Each line stands for one edge in each direction and each loop for one
		edge, so every vertex has three outgoing edges. The components are of the
		forms~(ii) (six vertices) and~(i) (three vertices) of
		Proposition~\ref{prop:shapes}, with \(n(w)=1\) for every vertex \(w\). The masses
		add up to \(165/4=\Mass(\cls{RO})\), as in Corollary~\ref{cor:anisomass}.}\label{fig:p131}
\end{figure}

\subsection{The count and the shapes}\label{ss:aniso-statements}

A quaternion algebra over \(\Q\) is determined up to isomorphism by its set of
ramified places \cite[Main Theorem~14.6.1]{Voight}, and \(\Bq'\) is the one ramified
exactly at \(2\) and \(\infty\) (Lemma~\ref{lem:anisoalg}(a)). An \emph{Eichler
order} is an intersection of two maximal orders \cite[Definition~23.4.1]{Voight}.
The Eichler orders of \(\Bq'\) of reduced discriminant \(2p\), that is, of
\emph{level}~\(p\), form one genus \cite[23.4.19]{Voight}. The type set
\(\operatorname{Typ}\mathcal O\) of an order \(\mathcal O\) is the set of the
isomorphism classes of the orders in its genus \cite[Definition~17.4.8]{Voight},
and \(\operatorname{Cls}\mathcal O\) denotes its right class set. We put
\[
T(2,p)=\#\operatorname{Typ}\mathcal O\qquad\text{for an Eichler order }\mathcal O
\text{ of level }p\text{ in }\Bq' .
\]
This is the number of isomorphism classes of Eichler orders of level \(p\) in the
quaternion algebra over \(\Q\) ramified exactly at \(2\) and \(\infty\), the
\emph{type number}; it does not depend on the choice of this algebra, because an
isomorphism of quaternion algebras maps Eichler orders of level \(p\) to Eichler
orders of level \(p\).

\begin{proposition}\label{prop:aniso}
	Let \(\mathcal E\) be an Eichler order of level \(p\) in \(\Bq'\). There is a
	bijection
	\[
	(\Phi,\kappa)\colon\mathcal C_{\mathrm{an}}\longrightarrow
	Y_p\times\operatorname{Typ}\mathcal E .
	\]
	In particular
	\[
	\#\mathcal C_{\mathrm{an}}=\#Y_p\cdot T(2,p)=
	\begin{cases}
		h(-p)\,T(2,p)&\text{if }p\equiv3\pmod8,\\
		\tfrac12\,h(-4p)\,T(2,p)&\text{if }p\equiv1\pmod4.
	\end{cases}
	\]
\end{proposition}

The bijection is constructed in \S\ref{ss:aniso-fibres}, where
\(\mathcal E\) is the order of Lemma~\ref{lem:anisoglobal}; see
\eqref{eq:anisoPsi}. It is compatible with the action of \(\Pic\)
(Remark~\ref{rem:anisopic}).

\begin{proposition}\label{prop:pizer}
	Let \(p\not\equiv7\pmod8\), as throughout this section, and put
	\[
	h_{2,p}=\frac{p+1}{12}+\frac14\Bigl(1+\leg{-4}{p}\Bigr)
	+\frac23\Bigl(1+\leg{-3}{p}\Bigr),\qquad
	t_2=\frac12\Bigl(\Bigl(1+\leg{-4}{p}\Bigr)+\Bigl(1+\leg{-8}{p}\Bigr)\Bigr),
	\]
	\[
	t_p=\begin{cases}h(-p)&\text{if }p\equiv3\pmod8,\\
		\tfrac12\,h(-4p)&\text{if }p\equiv1\pmod4,\end{cases}\qquad
	t_{2p}=\tfrac12\,h(-8p).
	\]
	Let \(\mathcal O\) be an Eichler order of level \(p\) in \(\Bq'\). Then
	\(\#\operatorname{Cls}\mathcal O=h_{2,p}\) and
	\[
	T(2,p)=\tfrac14\bigl(h_{2,p}+t_2+t_p+t_{2p}\bigr).
	\]
\end{proposition}

This is a special case of results of Pizer \cite[Theorems~16 and~26]{Pizer76}
(\S\ref{ss:aniso-pizer}). Only this evaluation of \(T(2,p)\) uses Pizer's formula,
in the corrected form explained there; the count
\(\#\mathcal C_{\mathrm{an}}=\#Y_p\,T(2,p)\) of Proposition~\ref{prop:aniso} does not.
For example \(T(2,p)=1,2,2,2,2\) for
\(p=11,13,17,19,29\), and \(T(2,131)=5\), with \(h_{2,131}=11\), \(t_2=1\),
\(t_p=h(-131)=5\) and \(t_{2p}=h(-1048)/2=3\). For \(p=131\) the
\(\#Y_{131}\,T(2,131)=25\) components anisotropic at \(2\), computed in the lattice
model of Section~\ref{sec:comp}, are shown in Figure~\ref{fig:p131}.

\begin{proposition}\label{prop:shapes}
	Let \(\Sigma\in\mathcal C_{\mathrm{an}}\). There are integers \(n(w)\in\{1,2,3\}\),
	\(w\) a vertex of \(\Sigma\), such that one of the following holds.
	\begin{enumerate}[label=\textup{(\roman*)},leftmargin=*]
		\item \(\Sigma\) has at most three vertices, \(\sum_wn(w)=3\), and for any two
		vertices \(u,w\) of \(\Sigma\), equal or not, the number of edges from \(u\) to
		\(w\) is \(n(w)\). Thus \(\Sigma\) is a complete graph with at least one loop at
		every vertex.
		\item The vertex set of \(\Sigma\) is the disjoint union of two non-empty sets
		\(V_0\), \(V_1\) with at most three elements each, and
		\(\sum_{w\in V_i}n(w)=3\) for \(i=0,1\); no edge joins two vertices of the
		same set, and for \(u\in V_i\) and \(w\in V_{1-i}\) the number of edges from
		\(u\) to \(w\) is \(n(w)\). Thus \(\Sigma\) is a complete bipartite graph.
	\end{enumerate}
	In particular \(\Sigma\) has at most six vertices.
\end{proposition}

Proposition~\ref{prop:shapes} is proved in \S\ref{ss:aniso-mass}.

\subsection{The local graph at \texorpdfstring{$2$}{2} for an anisotropic base point}\label{ss:aniso-local}

Let \(\Gamma=\Gamma_2\) and \(\mathcal N(L)\) be as in \S\ref{sec:local}, for the
base point \((A_1,\theta_1)\). For \(k\in\Z\) put
\[
W_2(k)=\{L\in W_2:k(L)=k\},\qquad P_k=\{x\in V_2:\ 2^{k}H_0(x,x)\in\Z_2\}.
\]
Recall that \(H_0(x,x)=E_0(\pi x,x)=-E_0(x,\pi x)\), and that
\(\mathfrak a^{\sharp}\) is defined in \S\ref{sec:local}. If \(H_0\) has the
Gram matrix \(\langle u_1,u_2\rangle\), \(u_i\in\Q_2^{\times}\), in the basis
\(e_1,e_2\), then, for \(\Z_2\)-lattices \(\mathfrak a,\mathfrak b\subset\K_2\) stable
under the conjugation,
\begin{equation}\label{eq:anisodual}
	(\mathfrak ae_1\oplus\mathfrak be_2)^{\vee}
	=u_1^{-1}\mathfrak a^{\sharp}e_1\oplus u_2^{-1}\mathfrak b^{\sharp}e_2 ,
\end{equation}
because \(E_0(z_1e_1+z_2e_2,y_1e_1+y_2e_2)=c_\pi(u_1z_1\bar y_1)+c_\pi(u_2z_2\bar y_2)\)
by Lemma~\ref{lem:herm}.

\begin{lemma}\label{lem:anisolocal}
	\begin{enumerate}[label=\textup{(\alph*)},leftmargin=*]
		\item \(P_0\) is a lattice, \(P_0^{\vee}\subset L_X\subset P_0\),
		\([P_0:P_0^{\vee}]=4\), and \(2P_0+(\pi-1)P_0\subset P_0^{\vee}\).
		\item \(W_2(0)\) consists of the three lattices \(L\) with
		\(P_0^{\vee}\subset L\subset P_0\) and \([L:P_0^{\vee}]=2\).
		\item \(\#W_2(k)=3\) for every \(k\in\Z\), and
		\(\mathcal N(L)=W_2(k(L)+1)\) for every \(L\in W_2\).
		\item The graph \(\Gamma\) is connected. In particular \(\GU(\Q_2)\) is the
		stabiliser of the component of \(L_X\) in \(\Gamma\).
	\end{enumerate}
\end{lemma}

\begin{proof}
	(a) \emph{Case \(p\equiv3\pmod8\).} Here \(T_2A_1=R_2e_1\oplus O_2e_2\) and
	\(H_0=\langle1,2\rangle\) (Lemma~\ref{lem:anisoexists}), \(\K_2\) is unramified over
	\(\Q_2\), and \(v_2(\Nm z)=2v_2(z)\) is even. For \(x=z_1e_1+z_2e_2\) the terms of
	\(H_0(x,x)=\Nm z_1+2\Nm z_2\) have valuations of different parities, so
	\[
	v_2\bigl(H_0(x,x)\bigr)=\min\bigl(2v_2(z_1),\,1+2v_2(z_2)\bigr),
	\]
	and \(H_0(x,x)\in\Z_2\) if and only if \(z_1,z_2\in O_2\). So
	\(P_0=O_2e_1\oplus O_2e_2\). By \eqref{eq:anisodual}
	and \eqref{eq:sharp}, \(P_0^{\vee}=2O_2e_1\oplus O_2e_2\). As
	\(2O_2\subset R_2=\Z_2+2O_2\subset O_2\), we get \(P_0^{\vee}\subset L_X\subset
	P_0\), and \(P_0/P_0^{\vee}\cong O_2/2O_2=\F_4\) has four elements. Clearly
	\(2P_0\subset P_0^{\vee}\), and \(\pi-1=2(\xi-1)\in2O_2\) with \(\xi=(1+\pi)/2\),
	so \((\pi-1)P_0\subset2P_0\).

	\emph{Case \(p\equiv1\pmod4\).} Here \(T_2A_1=R_2e_1\oplus R_2e_2\),
	\(H_0=\langle1,1\rangle\), \(R_2=O_2\) is a discrete valuation ring with
	uniformiser \(\varpi=\pi-1\), \(\Nm(\varpi)=1+p\in2\Z_2^{\times}\),
	\(\Nm(O_2^{\times})=1+4\Z_2\) by Lemma~\ref{lem:norms}(b), and
	\(v_2(\Nm z)=v_\varpi(z)\); also \(\bar\varpi=-(\pi+1)\) is a uniformiser, and
	\(\varpi^{2}=2u_0\) with \(u_0=\frac{1-p}2-\pi\in O_2^{\times}\)
	(\(\Nm(u_0)=(\frac{1-p}2)^{2}+p\) is odd). Let
	\(x=z_1e_1+z_2e_2\). If \(v_\varpi(z_1)=v_\varpi(z_2)=j\), write
	\(z_i=\varpi^{j}w_i\) with \(w_i\in O_2^{\times}\); then
	\(\Nm z_1+\Nm z_2=(1+p)^{j}(\Nm w_1+\Nm w_2)\) with
	\(\Nm w_1+\Nm w_2\in2+4\Z_2\), of valuation \(j+1\). If
	\(v_\varpi(z_1)\ne v_\varpi(z_2)\), the valuation of \(H_0(x,x)\) is the minimum.
	Hence \(H_0(x,x)\in\Z_2\) if and only if \(z_1,z_2\in O_2\) or
	\(v_\varpi(z_1)=v_\varpi(z_2)=-1\). We claim that
	\[
	P_0=O_2e_1\oplus O_2e_2+O_2\varpi^{-1}(e_1+e_2).
	\]
	An element \((a+t\varpi^{-1})e_1+(b+t\varpi^{-1})e_2\) of the right-hand side, with
	\(a,b,t\in O_2\), has integral coordinates if \(t\in\varpi O_2\), and coordinates of
	valuation \(-1\) if \(t\in O_2^{\times}\); so it lies in \(P_0\). Conversely, if
	\(z_i=\varpi^{-1}w_i\) with \(w_i\in O_2^{\times}\), then \(w_2-w_1\in\varpi O_2\)
	because the residue field is \(\F_2\), and
	\(x=w_1\varpi^{-1}(e_1+e_2)+(w_2-w_1)\varpi^{-1}e_2\). So \(P_0\) is an
	\(O_2\)-lattice containing \(L_X=O_2e_1\oplus O_2e_2\). As \(L_X\subset P_0\), we have
	\(P_0^{\vee}\subset L_X^{\vee}=L_X\). For \(x=z_1e_1+z_2e_2\in L_X\) and \(t\in O_2\),
	\(E_0(x,t\varpi^{-1}(e_1+e_2))=c_\pi\bigl((z_1+z_2)\bar t\bar\varpi^{-1}\bigr)\); by
	\eqref{eq:sharp}, \(R_2^{\sharp}=R_2\), so \(x\in P_0^{\vee}\) if and only if
	\((z_1+z_2)\bar\varpi^{-1}\in O_2\), that is, \(z_1\equiv z_2\pmod\varpi\). Thus
	\(P_0^{\vee}=\{z_1e_1+z_2e_2:z_i\in O_2,\ z_1\equiv z_2\bmod\varpi\}\) has index
	\(2\) in \(L_X\), and \([P_0:P_0^{\vee}]=4\). Finally \(2L_X\subset\varpi
	L_X\subset P_0^{\vee}\), \(2\varpi^{-1}(e_1+e_2)=u_0^{-1}\varpi(e_1+e_2)\in
	P_0^{\vee}\), and \((\pi-1)P_0=\varpi P_0=\varpi O_2e_1\oplus\varpi O_2e_2
	+O_2(e_1+e_2)\subset P_0^{\vee}\).

	(b) Let \(L\in W_2(0)\). For \(x\in L\) we have \(\pi x\in L\) and \(L^{\vee}=L\),
	so \(H_0(x,x)=-E_0(x,\pi x)\in\Z_2\); hence \(L\subset P_0\), and
	\(P_0^{\vee}\subset L^{\vee}=L\). For \(x,y\in P_0\) put
	\(\mathsf b(\bar x,\bar y)=2E_0(x,y)\bmod2\in\F_2\), where \(\bar x\) is the image
	of \(x\) in \(P_0/P_0^{\vee}\). This is well defined, as
	\(E_0(P_0,P_0)\subset\frac12\Z_2\) by \(2P_0\subset P_0^{\vee}\) and
	\(E_0(P_0,P_0^{\vee})\subset\Z_2\); it is alternating; and it is non-degenerate,
	because \(\mathsf b(\bar x,\cdot)=0\) means \(E_0(x,P_0)\subset\Z_2\), that is,
	\(x\in P_0^{\vee}\). By (a), \(P_0/P_0^{\vee}\) is an \(\F_2\)-plane. For
	\(P_0^{\vee}\subset L\subset P_0\) we have \(P_0^{\vee}\subset L^{\vee}\subset P_0\)
	and \(L^{\vee}/P_0^{\vee}=(L/P_0^{\vee})^{\perp}\), so \(L^{\vee}=L\) if and only
	if \(L/P_0^{\vee}\) is a line. Every such \(L\) is \(\pi\)-stable, since \(\pi\) acts
	as the identity on \(P_0/P_0^{\vee}\) by (a). Hence \(W_2(0)\) consists of the
	preimages of the three lines of \(P_0/P_0^{\vee}\).

	(c) By Lemma~\ref{lem:typeB}(ii) there is \(g\in\GU(\Q_2)\) with
	\(\mu(g)=\frac12\). By \eqref{eq:dual}, \(L\mapsto gL\) is a bijection from
	\(W_2(k)\) onto \(W_2(k+1)\), so \(\#W_2(k)=3\) by (b). As
	\(H_0(gx,gx)=\frac12H_0(x,x)\), we have \(gP_j=P_{j+1}\) for all \(j\), and
	\((gN)^{\vee}=2gN^{\vee}\) for every lattice \(N\) by \eqref{eq:dual}.

	Let \(L\in W_2(k)\). Then \(2^{k}E_0\) is integral on \(L\), so
	\(2^{k}H_0(x,x)=-2^{k}E_0(x,\pi x)\in\Z_2\) for \(x\in L\); hence \(L\subset P_k\),
	and \(L=2^{-k}L^{\vee}\supset2^{-k}P_k^{\vee}\). We show that, for every \(k\),
	\[
	\text{(i) }P_k\subset2^{-k-1}P_{k+1}^{\vee},\qquad
	\text{(ii) }P_{k+1}\subset2^{-k-1}P_k^{\vee}.
	\]
	Let \(k=0\). If \(p\equiv3\pmod8\), then \(2H_0(x,x)=2\Nm z_1+4\Nm z_2\) has terms of
	valuations of different parities, so \(P_1=O_2e_1\oplus\frac12O_2e_2=\frac12P_0^{\vee}\)
	and, by \eqref{eq:anisodual}, \(P_1^{\vee}=2O_2e_1\oplus2O_2e_2=2P_0\); so (i) and
	(ii) hold with equality. If \(p\equiv1\pmod4\), then
	\(H_0(\varpi^{-1}y,\varpi^{-1}y)=(1+p)^{-1}H_0(y,y)\) and \(2/(1+p)\in\Z_2^{\times}\)
	give \(P_1=\varpi^{-1}P_0\), and \eqref{eq:dual} for the scalar \(\varpi^{-1}\), of
	multiplier \((1+p)^{-1}\), gives \(P_1^{\vee}=(1+p)\varpi^{-1}P_0^{\vee}
	=\bar\varpi P_0^{\vee}=\varpi P_0^{\vee}\); here \(P_0^{\vee}\) is an
	\(O_2\)-module because \(P_0\) is and \(E_0(\pi x,y)=-E_0(x,\pi y)\). As
	\(\frac12=u_0\varpi^{-2}\), we get \(\frac12P_1^{\vee}=\varpi^{-1}P_0^{\vee}\) and
	\(\frac12P_0^{\vee}=\varpi^{-2}P_0^{\vee}\), and both (i) and (ii) are equivalent to
	\(\varpi P_0\subset P_0^{\vee}\), which is (a). For general \(k\), apply \(g^{k}\):
	\(g^{k}P_j=P_{j+k}\) and \(g^{k}N^{\vee}=2^{-k}(g^{k}N)^{\vee}\), so
	\(g^{k}(\frac12P_1^{\vee})=2^{-k-1}P_{k+1}^{\vee}\) and
	\(g^{k}(\frac12P_0^{\vee})=2^{-k-1}P_k^{\vee}\).

	Now let \(L\in W_2(k)\) and \(L'\in W_2(k+1)\). Then
	\[
	L\subset P_k\subset2^{-k-1}P_{k+1}^{\vee}\subset L',\qquad
	L'\subset P_{k+1}\subset2^{-k-1}P_k^{\vee}\subset\tfrac12L .
	\]
	So \(L'\in\mathcal N(L)\). Conversely \(\mathcal N(L)\subset W_2(k+1)\) by
	definition.

	(d) By (c), two lattices of \(W_2\) are adjacent in \(\Gamma\) if and only if their
	levels \(k\) differ by \(1\). Let \(L\in W_2(k)\) and \(L''\in W_2(k')\) with
	\(k\le k'\). If \(k<k'\), choose \(L_j\in W_2(j)\) for \(k<j<k'\); then
	\(L,L_{k+1},\dots,L_{k'-1},L''\) is a path. If \(k=k'\), then \(L,L_1,L''\) with
	\(L_1\in W_2(k+1)\) is a path. So \(\Gamma\) is connected, and every element of
	\(\GU(\Q_2)\) maps the component of \(L_X\), which is \(W_2\), onto itself.
\end{proof}

By Lemma~\ref{lem:anisolocal}(c), modulo \(\Q_2^{\times}\), whose element \(2^{j}\) maps \(W_2(k)\) onto \(W_2(k-2j)\), the graph \(\Gamma\) is the complete bipartite graph \(K_{3,3}\) on
\(W_2(0)\sqcup W_2(1)\). Modulo the larger group \(\K_2^{\times}\) the quotient can be
smaller: if \(p\equiv1\pmod4\), the scalar \(\varpi\), of multiplier
\(1+p\in2\Z_2^{\times}\), maps \(W_2(k)\) onto \(W_2(k-1)\) by \eqref{eq:dual}.

\subsection{Components as double cosets}\label{ss:aniso-cosets}

Put \(\mathcal U=\GU(\Q_2)\,U^{(2)}\subset\GU(\A_f)\), the group of the elements
whose components at the primes \(q\ne2\) lie in \(U_q\).

\begin{proposition}\label{prop:anisocosets}
	\begin{enumerate}[label=\textup{(\alph*)},leftmargin=*]
		\item \(W=\GU(\A_f)\Lambda_X\), so the vertices \(v(x\Lambda_X)\), \(x\in\GU(\A_f)\),
		are the vertices of \(\cG_p^{-}\) that are anisotropic at \(2\).
		\item The map \(x\mapsto\) component of \(v(x\Lambda_X)\) induces a bijection
		\[
		\GU(\Q)\backslash\GU(\A_f)/\mathcal U\longrightarrow\mathcal C_{\mathrm{an}} .
		\]
	\end{enumerate}
\end{proposition}

\begin{proof}
	(a) By Lemma~\ref{lem:typeB}(iii)--(v), every \(\Lambda\in W\) satisfies
	\(\Lambda_q=x_qT_qA_1\) with \(x_q\in\GU(\Q_q)\), and one can take \(x_q=1\) when
	\(\Lambda_q=T_qA_1\), which holds for almost all \(q\); so
	\(W=\GU(\A_f)\Lambda_X\), and the vertices \(v(x\Lambda_X)\),
	\(x\in\GU(\A_f)\), are all the vertices of \(V_{\mathrm{an}}\).

	(b) By Lemma~\ref{lem:anisolocal}(d), \(\mathcal H_2(L_X)=\GU(\Q_2)\). So, by (a), the
	assertion is Proposition~\ref{prop:cosets}(a) with \(\mathcal S=\{2\}\) and
	\(\Lambda_*=\Lambda_X\), for which \(\mathcal U_{\mathcal S}=\mathcal U\).
\end{proof}

\subsection{The quaternion algebra \texorpdfstring{$\Bq'$}{B'} and its orders}\label{ss:aniso-orders}

For a prime \(q\ne2\) let
\[
\mathcal E_q=\{b\in\Bq'_q:\ bT_qA_1\subset T_qA_1\}.
\]
At \(2\) we do not use the stabiliser of \(T_2A_1\), but the maximal order: by
Lemma~\ref{lem:anisoalg}(a), \(D=\Bq'_2\) is a division algebra, and we let
\(\mathcal E_2=O_D\) be its maximal order.

\begin{lemma}\label{lem:anisoalg}
	\begin{enumerate}[label=\textup{(\alph*)},leftmargin=*]
		\item \(\Bq'\) is ramified exactly at \(2\) and \(\infty\). The algebra
		\(D=\Bq'_2\) has a unique maximal order \(O_D=\{x\in D:\nrd x\in\Z_2\}\);
		\(O_D^{\times}=\{x\in D:\nrd x\in\Z_2^{\times}\}\); there is \(\Pi\in O_D\) with
		\(v_2(\nrd\Pi)=1\), and \(D^{\times}=\Pi^{\Z}O_D^{\times}\); and
		\(N_{D^{\times}}(O_D)=D^{\times}\).
		\item Lemma~\textup{\ref{lem:isog}} holds with \(\Bq'\) in place of \(\Bq\): for
		\(F=\Q\) or \(F=\Q_q\), the map
		\(m\colon(\K\otimes F)^{\times}\times\Bq'(F)^{\times}\to\GU(F)\),
		\(m(a,b)=ab\), is a surjective homomorphism with kernel
		\(\{(\lambda,\lambda^{-1}):\lambda\in F^{\times}\}\), and \(\mu(m(a,b))=\Nm(a)\nrd(b)\).
		\item Let \(q\nmid2p\). Then \(\mathcal E_q\cong M_2(\Z_q)\),
		\(m_q^{-1}(U_q)=\ker(m_q)\,(O_q^{\times}\times\mathcal E_q^{\times})\), and the
		normaliser of \(\mathcal E_q\) in \(\Bq'^{\times}_q\) is
		\(\Q_q^{\times}\mathcal E_q^{\times}\).
	\end{enumerate}
\end{lemma}

\begin{proof}
	(a) \(\Bq'\) is definite by Lemma~\ref{lem:quat}(a), so it is ramified at \(\infty\).
	It is split at every \(q\nmid2p\) (\S\ref{ss:quat}). By
	Lemma~\ref{lem:typeB}(iv), \(T_pA_1\) has a hyperbolic basis, so \(\Bq'_p\) is a
	matrix algebra by Lemma~\ref{lem:quat}(b). By Lemma~\ref{lem:anisolocal}(a),
	the set \(P_0=\{x\in V_2:H_0(x,x)\in\Z_2\}\) is a lattice, so \(D\) is a division algebra
	by Lemma~\ref{lem:quat}(c). The description of \(O_D\) and \(O_D^{\times}\) is
	\cite[Proposition~13.3.4, (13.3.1) and (13.3.8)]{Voight}, and \(\Pi\) exists by
	\cite[Theorem~13.3.11(b)]{Voight}. If \(x\in D^{\times}\) has
	\(v_2(\nrd x)=n\), then \(\Pi^{-n}x\in O_D^{\times}\). A conjugate of \(O_D\) is a
	maximal order, hence equal to \(O_D\).

	(b) Lemma~\ref{lem:isog} was proved for every base point.

	(c) By Lemma~\ref{lem:otherprimes}(a), \(T_qA_1\) has a hyperbolic \(O_q\)-basis
	\(f_1,f_2\). By Lemma~\ref{lem:quat}(b), \(\Bq'_q=\End_{\Q_q}(V_0)\) with
	\(V_0=\Q_qf_1+\Q_q\pi f_2\), extended \(\K_q\)-linearly. As \(\pi\in O_q^{\times}\), \(T_qA_1=O_q\otimes\Lambda'\)
	with \(\Lambda'=\Z_qf_1+\Z_q\pi f_2\), and \(T_qA_1\cap V_0=\Lambda'\) because
	\(O_q\) has a \(\Z_q\)-basis containing \(1\); so
	\(\mathcal E_q=\End_{\Z_q}(\Lambda')\cong M_2(\Z_q)\). Clearly
	\(m(O_q^{\times}\times\mathcal E_q^{\times})\subset U_q\). Conversely, for
	\(g\in U_q\) we have \(\nu(g)\in O_q^{1}\times\Z_q^{\times}\) (Lemma~\ref{lem:typeB}(iii)),
	and \(\det(g)/\mu(g)=y/\bar y\) with \(y\in O_q^{\times}\) (Lemma~\ref{lem:away}(a));
	with this \(y\) the proof of Lemma~\ref{lem:isog} gives
	\(g=m(y,b)\), and \(bT_qA_1=y^{-1}gT_qA_1=T_qA_1\). So
	\(U_q=m(O_q^{\times}\times\mathcal E_q^{\times})\), whence the second assertion.
	Let \(e_{ij}\in\mathcal E_q\) be the matrix units in the basis \((f_1,\pi f_2)\).
	An \(\mathcal E_q\)-stable lattice of \(V_0\) is stable under \(e_{11}\) and
	\(e_{22}\), so it is \(q^{r}\Z_qf_1\oplus q^{s}\Z_q\pi f_2\), and stability under
	\(e_{12}\) and \(e_{21}\) gives \(r=s\). An element \(g\) of the normaliser
	maps \(\mathcal E_q\)-stable lattices to \(\mathcal E_q\)-stable lattices, so
	\(g\Lambda'=q^{r}\Lambda'\) for some \(r\), and \(q^{-r}g\in\mathcal E_q^{\times}\).
	The converse inclusion is clear.
\end{proof}

At \(p\) let \(f_1,f_2\) be a hyperbolic \(R_p\)-basis of \(T_pA_1\)
(Lemma~\ref{lem:typeB}(iv)); recall that \(R_p=O_p=\Z_p[\pi]\), with \(\pi\) a
uniformiser of the ramified extension \(\K_p\), \(\pi^{2}=-p\). Let
\(V_0=\Q_pf_1+\Q_p\pi f_2\). By Lemma~\ref{lem:quat}(b), \(\Bq'_p=\End_{\Q_p}(V_0)\),
acting \(\K_p\)-linearly on \(V_p=V_0\otimes\K_p\). We identify \(\Bq'_p\) with
\(M_2(\Q_p)\) through the basis \((f_1,\pi f_2)\): the matrix
\(\bigl(\begin{smallmatrix}\alpha&\beta\\ \gamma&\delta\end{smallmatrix}\bigr)\) is the
map \(b\) with \(bf_1=\alpha f_1+\gamma\pi f_2\) and \(b(\pi f_2)=\beta f_1+\delta\pi f_2\).
Put
\[
\eta_p=\begin{pmatrix}0&-p\\1&0\end{pmatrix}.
\]

\begin{lemma}\label{lem:anisop}
	\begin{enumerate}[label=\textup{(\alph*)},leftmargin=*]
		\item \(\mathcal E_p=\bigl\{\bigl(\begin{smallmatrix}\alpha&\beta\\ \gamma&\delta
		\end{smallmatrix}\bigr)\in M_2(\Z_p):\beta\in p\Z_p\bigr\}\). It is conjugate to
		the standard Eichler order of level \(p\); in particular it is an Eichler order
		of level \(p\).
		\item \(\eta_p^{2}=-p\), \(\eta_p\) normalises \(\mathcal E_p\), and the
		normaliser of \(\mathcal E_p\) in \(\Bq'^{\times}_p\) is
		\(\Q_p^{\times}\mathcal E_p^{\times}\sqcup\Q_p^{\times}\mathcal E_p^{\times}\eta_p\).
		\item The element \(s=m(\pi^{-1},\eta_p)\) is the \(\K_p\)-linear map that
		exchanges \(f_1\) and \(f_2\); it lies in \(U_p\).
		\item \(m_p^{-1}(U_p)=\ker(m_p)(O_p^{\times}\times\mathcal E_p^{\times})\sqcup
		\ker(m_p)(O_p^{\times}\times\mathcal E_p^{\times})(\pi^{-1},\eta_p)\); the
		first part consists of the \((a,b)\) with \(v_\pi(a)\) even, the second of those
		with \(v_\pi(a)\) odd.
	\end{enumerate}
\end{lemma}

\begin{proof}
	(a) Let \(b\) have the matrix
	\(\bigl(\begin{smallmatrix}\alpha&\beta\\ \gamma&\delta\end{smallmatrix}\bigr)\).
	By \(\K_p\)-linearity, \(\pi^{2}=-p\) and \(\pi^{-1}=-\pi/p\),
	\[
	b(\pi f_1)=\alpha\pi f_1-p\gamma f_2,\qquad
	bf_2=b(\pi^{-1}\cdot\pi f_2)=-\tfrac{\beta}{p}\pi f_1+\delta f_2 .
	\]
	As \(T_pA_1\) is the \(\Z_p\)-span of \(f_1\), \(\pi f_1\), \(f_2\), \(\pi f_2\), we
	have \(bT_pA_1\subset T_pA_1\) if and only if the six coefficients \(\alpha\),
	\(\gamma\), \(p\gamma\), \(\beta/p\), \(\delta\), \(\beta\) lie in \(\Z_p\), that is,
	\(\alpha,\gamma,\delta\in\Z_p\) and \(\beta\in p\Z_p\). Conjugation by
	\(\bigl(\begin{smallmatrix}0&1\\1&0\end{smallmatrix}\bigr)\) maps
	\(\bigl(\begin{smallmatrix}\alpha&\beta\\ \gamma&\delta\end{smallmatrix}\bigr)\) to
	\(\bigl(\begin{smallmatrix}\delta&\gamma\\ \beta&\alpha\end{smallmatrix}\bigr)\),
	so \(\mathcal E_p\) is conjugate to the standard Eichler order
	\(\bigl(\begin{smallmatrix}\Z_p&\Z_p\\ p\Z_p&\Z_p\end{smallmatrix}\bigr)\) of level
	\(p\) \cite[Definition~23.4.11 and Proposition~23.4.3]{Voight}.

	(b) Clearly \(\eta_p^{2}=-p\), so \(\eta_p^{-1}=-\eta_p/p\), and
	\[
	\eta_p\begin{pmatrix}\alpha&\beta\\ \gamma&\delta\end{pmatrix}\eta_p^{-1}
	=\begin{pmatrix}\delta&-p\gamma\\ -\beta/p&\alpha\end{pmatrix},
	\]
	which lies in \(\mathcal E_p\) if the left-hand matrix does. As conjugation by
	\(\eta_p^{-1}\) equals conjugation by \(\eta_p\), \(\eta_p\) normalises
	\(\mathcal E_p\). By (a) and \cite[Proposition~23.4.14]{Voight}, the normaliser
	contains \(\Q_p^{\times}\mathcal E_p^{\times}\) with index \(2\). The determinant of
	an element of \(\Q_p^{\times}\mathcal E_p^{\times}\) has even valuation, and
	\(\det\eta_p=p\); so \(\eta_p\) represents the non-trivial coset.

	(c) We have \(\eta_pf_1=\pi f_2\), and \(\eta_pf_2=\pi f_1\) by the formula for
	\(bf_2\) in (a). So \(sf_1=\pi^{-1}\eta_pf_1=f_2\) and \(sf_2=f_1\). As
	\(H_0(f_1,f_1)=H_0(f_2,f_2)=0\) and \(H_0(f_1,f_2)=H_0(f_2,f_1)=1\), \(s\) is an
	isometry; it permutes an \(R_p\)-basis of \(T_pA_1\), so \(s\in U_p\).

	(d) The right-hand side is contained in \(m_p^{-1}(U_p)\): \(\ker m_p\) maps to
	\(1\); for \(u\in O_p^{\times}=R_p^{\times}\) and \(o\in\mathcal E_p^{\times}\), the map
	\(uo\) preserves the \(R_p\)-module \(T_pA_1\); and \(m(\pi^{-1},\eta_p)=s\in U_p\) by
	(c). Conversely let \(m(a,b)\in U_p\), and write \(a=\pi^{j}u\) with
	\(u\in O_p^{\times}\) (\(\K_p^{\times}=\pi^{\Z}O_p^{\times}\)). If \(j=2i\), then
	\(\pi^{2i}=(-p)^{i}\in\Q_p^{\times}\), and
	\((a,b)=((-p)^{i},(-p)^{-i})\,(u,(-p)^{i}b)\); the element \((-p)^{i}b\) of
	\(\Bq'_p\) equals \(u^{-1}m(a,b)\), which maps \(T_pA_1\) onto itself, so it lies in
	\(\mathcal E_p^{\times}\). If \(j\) is odd, then
	\((a,b)(\pi^{-1},\eta_p)^{-1}=(a\pi,b\eta_p^{-1})\) has image \(m(a,b)s^{-1}\in U_p\)
	and first coordinate of even valuation, so it lies in the first part. The two parts
	are disjoint, because the first coordinates of the elements of the first part are
	\(\lambda u\) with \(\lambda\in\Q_p^{\times}\), \(u\in O_p^{\times}\), and \(v_\pi(\lambda)=2v_p(\lambda)\).
\end{proof}

\begin{lemma}\label{lem:anisoglobal}
	There is an Eichler order \(\mathcal E\) of level \(p\) in \(\Bq'\) with
	\(\mathcal E\otimes\Z_q=\mathcal E_q\) for every prime \(q\).
\end{lemma}

\begin{proof}
	Every element of \(B=\End^{0}_{\Fp}(A_1)\) has a non-zero integral multiple in
	\(\End_{\Fp}(A_1)\). So there is a \(\Q\)-basis of \(\Bq'\) contained in
	\(\End_{\Fp}(A_1)\); let \(J\) be its \(\Z\)-span. By \textup{(T2)}, which holds for
	every base point, applied with
	\(\Lambda=\Lambda'=\Lambda_X\), every element of \(\End_{\Fp}(A_1)\) maps
	\(T_qA_1\) into itself for every \(q\); so \(J\otimes\Z_q\subset\mathcal E_q\) for
	\(q\ne2\). Let \(d_J\Z\) be the discriminant of \(J\); then \(d_J\ne0\), because the reduced
	trace form is non-degenerate on \(\Bq'\). For \(q\nmid2pd_J\), \(J\otimes\Z_q\) is
	contained in \(\mathcal E_q\cong M_2(\Z_q)\), and both have discriminant \(\Z_q\)
	\cite[Example~15.2.11]{Voight}, so \(J\otimes\Z_q=\mathcal E_q\)
	\cite[Lemma~15.2.15]{Voight}. By \cite[Theorem~9.4.9 and Lemma~9.5.3]{Voight} there is a
	\(\Z\)-lattice \(\mathcal E\subset\Bq'\) with \(\mathcal E\otimes\Z_q=\mathcal E_q\)
	for every \(q\), namely \(\mathcal E=\bigcap_q(\Bq'\cap\mathcal E_q)\); it is a ring
	containing \(1\), so it is an order. Being an Eichler order is a local property
	\cite[23.4.2]{Voight}: \(\mathcal E_q\) is a maximal order for \(q\ne p\)
	(Lemma~\ref{lem:anisoalg}(a),(c)) and an Eichler order of level \(p\) for \(q=p\)
	(Lemma~\ref{lem:anisop}(a)). So \(\mathcal E\) is an Eichler order of reduced
	discriminant \(2p\), that is, of level \(p\) \cite[23.4.19]{Voight}.
\end{proof}

From now on \(\mathcal E\) is the order of Lemma~\ref{lem:anisoglobal}. Let
\(\hat\Bq'^{\times}\) be the restricted product of the groups \(\Bq'^{\times}_q\) with
respect to the \(\mathcal E_q^{\times}\), and
\(\hat{\mathcal E}=\prod_q\mathcal E_q\); by Lemma~\ref{lem:anisoglobal} these are the
groups \((\Bq'\otimes\A_f)^{\times}\) and \(\mathcal E\otimes\hat\Z\). Let \(\hat\Pi\)
and \(\hat\eta_p\) be the elements of \(\hat\Bq'^{\times}\) with component \(\Pi\),
resp.\ \(\eta_p\), at \(2\), resp.\ at \(p\), and \(1\) elsewhere. We embed
\(\Q^{\times}\) and \(\A_f^{\times}\) diagonally; they are central. Let
\(N(\hat{\mathcal E})\) be the normaliser of \(\hat{\mathcal E}\) in
\(\hat\Bq'^{\times}\).

\begin{lemma}\label{lem:anisoW}
	\begin{enumerate}[label=\textup{(\alph*)},leftmargin=*]
		\item \(N(\hat{\mathcal E})=\{n\in\hat\Bq'^{\times}:\ n_q\mathcal E_qn_q^{-1}
		=\mathcal E_q\text{ for all }q\}=\Q^{\times}\hat{\mathcal E}^{\times}
		\langle\hat\Pi,\hat\eta_p\rangle\).
		\item Let \(\mathcal W=N(\hat{\mathcal E})/\Q^{\times}\hat{\mathcal E}^{\times}\). Right
		multiplication induces an action of \(\mathcal W\) on
		\(\operatorname{Cls}\mathcal E=\Bq'^{\times}\backslash\hat\Bq'^{\times}/
		\hat{\mathcal E}^{\times}\), and the map \(y\mapsto\mathcal E_y=\Bq'\cap
		y\hat{\mathcal E}y^{-1}\) induces a bijection
		\begin{equation}\label{eq:anisotyp}
			\operatorname{Cls}\mathcal E/\mathcal W=\Bq'^{\times}\backslash\hat\Bq'^{\times}
			/N(\hat{\mathcal E})\longrightarrow\operatorname{Typ}\mathcal E .
		\end{equation}
	\end{enumerate}
\end{lemma}

\begin{proof}
	(a) The first equality holds because \(\hat{\mathcal E}\) is the product of the
	\(\mathcal E_q\). The local normalisers are \(D^{\times}=\Pi^{\Z}O_D^{\times}\) at
	\(2\) (Lemma~\ref{lem:anisoalg}(a)), \(\Q_p^{\times}\mathcal E_p^{\times}\langle
	\eta_p\rangle\) at \(p\) (Lemma~\ref{lem:anisop}(b)) and
	\(\Q_q^{\times}\mathcal E_q^{\times}\) for \(q\nmid2p\)
	(Lemma~\ref{lem:anisoalg}(c)). So the right-hand side is contained in
	\(N(\hat{\mathcal E})\). Conversely let \(n\in N(\hat{\mathcal E})\). Write
	\(n_2=\Pi^{j}u_2\), \(n_p=\lambda_pu_p\eta_p^{i}\) and \(n_q=\lambda_qu_q\) for
	\(q\nmid2p\), with \(u_q\in\mathcal E_q^{\times}\), \(\lambda_q\in\Q_q^{\times}\) and
	\(i\in\{0,1\}\), taking \(\lambda_q=1\) whenever \(n_q\in\mathcal E_q^{\times}\),
	which holds for almost all \(q\). With \(\lambda_2=1\), the family \(\lambda=(\lambda_q)\) lies in
	\(\A_f^{\times}=\Q^{\times}\hat\Z^{\times}\), say \(\lambda=rz\). At \(2\),
	\(rz_2=\lambda_2=1\), so \(r^{-1}=z_2\in\Z_2^{\times}\subset O_D^{\times}\) and
	\(r^{-1}n_2=z_2\Pi^{j}u_2\). As \(\Pi\) normalises
	\(O_D\) and \(\hat\Z^{\times}\subset\hat{\mathcal E}^{\times}\), we get
	\(n\in r\hat{\mathcal E}^{\times}\hat\Pi^{j}\hat\eta_p^{i}\).

	(b) As \(N(\hat{\mathcal E})\) normalises \(\hat{\mathcal E}^{\times}\), the map
	\([y]\mapsto[yn]\) is well defined on \(\operatorname{Cls}\mathcal E\), and
	\(\Q^{\times}\hat{\mathcal E}^{\times}\) acts trivially, \(\Q^{\times}\) being central
	and contained in \(\Bq'^{\times}\). So the double cosets of \(N(\hat{\mathcal E})\)
	are the \(\mathcal W\)-orbits. By Lemma~\ref{lem:anisoglobal},
	\(\hat{\mathcal E}=\mathcal E\otimes\hat\Z\), and \eqref{eq:anisotyp} is the
	bijection \cite[(27.6.24)]{Voight} of \cite[27.6.23]{Voight}.
\end{proof}

By \cite[Lemma~27.6.8]{Voight}, \(\operatorname{Cls}\mathcal E\) is the right class set
of \(\mathcal E\), the class of \(y\) corresponding to the ideal
\(\Bq'\cap y\hat{\mathcal E}\), whose left order is \(\mathcal E_y\).

For \(a\in\A_{\K,f}^{\times}\) and \(b\in\hat\Bq'^{\times}\) put \(m(a,b)=(a_qb_q)_q\).

\begin{lemma}\label{lem:anisom}
	The map \(m\colon\A_{\K,f}^{\times}\times\hat\Bq'^{\times}\to\GU(\A_f)\) is a
	surjective homomorphism with kernel \(\{(\lambda,\lambda^{-1}):\lambda\in\A_f^{\times}\}\), which is
	central, and \(m(\K^{\times}\times\Bq'^{\times})=\GU(\Q)\).
\end{lemma}

\begin{proof}
	By Lemma~\ref{lem:anisoalg}(c), \(m(O_q^{\times}\times\mathcal E_q^{\times})=U_q\) for
	\(q\nmid2p\), so \(m\) maps the restricted product into \(\GU(\A_f)\). Let
	\(g\in\GU(\A_f)\). By Lemma~\ref{lem:anisoalg}(b) each \(g_q\) is \(m(a_q,b_q)\),
	and for the almost all \(q\nmid2p\) with \(g_q\in U_q\) we may take
	\((a_q,b_q)\in O_q^{\times}\times\mathcal E_q^{\times}\) by
	Lemma~\ref{lem:anisoalg}(c); then \(((a_q),(b_q))\) lies in the restricted product.
	An element of the kernel is \((\lambda,\lambda^{-1})\) with \(\lambda_q\in\Q_q^{\times}\), and
	\(\lambda_q\in O_q^{\times}\cap\Q_q^{\times}=\Z_q^{\times}\) for almost all \(q\); so
	\(\lambda\in\A_f^{\times}\). The last assertion is Lemma~\ref{lem:anisoalg}(b) for
	\(F=\Q\).
\end{proof}

\subsection{The fibres}\label{ss:aniso-fibres}

Let \(\mathcal M=m^{-1}(\mathcal U)\). By Lemma~\ref{lem:anisom},
\(\mathcal M\) is the set of the \((a,b)\in\A_{\K,f}^{\times}\times\hat\Bq'^{\times}\)
with \((a_q,b_q)\in\mathcal M_q\) for all \(q\), where
\(\mathcal M_2=\K_2^{\times}\times D^{\times}\), \(\mathcal M_q=m_q^{-1}(U_q)\) for
\(q\ne2\), and the \(\mathcal M_q\) are given by Lemma~\ref{lem:anisoalg}(c) for
\(q\nmid2p\) and by Lemma~\ref{lem:anisop}(d) for \(q=p\). Note that
\(\ker m\subset\mathcal M\), and that the second coordinates of the elements of
\(\mathcal M_q\) lie in the normaliser of \(\mathcal E_q\) for every \(q\): they lie in
\(D^{\times}\) for \(q=2\), in \(\Q_p^{\times}\mathcal E_p^{\times}\langle\eta_p\rangle\) for
\(q=p\), and in \(\Q_q^{\times}\mathcal E_q^{\times}\) for \(q\nmid2p\)
(Lemmas~\ref{lem:anisoalg}(a),(c) and~\ref{lem:anisop}(b),(d)). Hence, by
Lemma~\ref{lem:anisoW}(a),
\begin{equation}\label{eq:anisopr2}
	\{b:(a,b)\in\mathcal M\text{ for some }a\}\subset N(\hat{\mathcal E}).
\end{equation}
Put
\[
\mathcal X=(\K^{\times}\times\Bq'^{\times})\backslash
(\A_{\K,f}^{\times}\times\hat\Bq'^{\times})/\mathcal M .
\]

\emph{Step 1.} We show that \(m\) induces a bijection
\(\mathcal X\to\GU(\Q)\backslash\GU(\A_f)/\mathcal U\). It is surjective because
\(m\) is (Lemma~\ref{lem:anisom}). If \(m(x)=m(\gamma)m(y)h\) with
\(\gamma\in\K^{\times}\times\Bq'^{\times}\) and \(h\in\mathcal U\), choose
\(\zeta\in\mathcal M\) with \(m(\zeta)=h\); then \(x=\gamma y\zeta\zeta_0\) with
\(\zeta_0\in\ker m\subset\mathcal M\), so \(x\in(\K^{\times}\times\Bq'^{\times})y\mathcal M\).

\emph{Step 2: the first coordinate.} Let \(\mathrm{pr}_1(\mathcal M)\) be the set of
the first coordinates of the elements of \(\mathcal M\). It is the set of the
\(a\in\A_{\K,f}^{\times}\) with \(a_q\in\mathrm{pr}_1(\mathcal M_q)\) for all \(q\):
given such an \(a\), choose \(b_q\) with \((a_q,b_q)\in\mathcal M_q\), and \(b_q=1\)
whenever \(q\nmid2p\) and \(a_q\in O_q^{\times}\), which is possible as
\(O_q^{\times}\times1\subset\mathcal M_q\); then \(b=(b_q)\in\hat\Bq'^{\times}\) and
\((a,b)\in\mathcal M\). We have \(\mathrm{pr}_1(\mathcal M_2)=\K_2^{\times}\),
\(\mathrm{pr}_1(\mathcal M_p)=\Q_p^{\times}O_p^{\times}\cup\Q_p^{\times}O_p^{\times}\pi^{-1}
=\K_p^{\times}\), and \(\mathrm{pr}_1(\mathcal M_q)=\Q_q^{\times}O_q^{\times}\) for
\(q\nmid2p\). As \(\A_f^{\times}=\Q^{\times}\hat\Z^{\times}\), it follows, as in the
proof of Lemma~\ref{lem:classgroup}, that
\[
\K^{\times}\backslash\A_{\K,f}^{\times}/\mathrm{pr}_1(\mathcal M)
=\A_{\K,f}^{\times}\Big/\K^{\times}\K_2^{\times}\K_p^{\times}\prod_{q\nmid2p}O_q^{\times}
=\Cl(\mathcal O_\K)/\langle[\mathfrak q]:\mathfrak q\mid2p\rangle=Y_p ,
\]
since the prime above \(p\) is \((\sqrt{-p})\).

\emph{Step 3.} We show that \(\K^{\times}\cap\mathrm{pr}_1(\mathcal M)=\Q^{\times}\sqcup
\Q^{\times}\sqrt{-p}\). The right-hand side is contained in the left-hand side, since
\(\Q^{\times}\subset\Q_q^{\times}O_q^{\times}\) and \(\sqrt{-p}\in O_q^{\times}\) for
\(q\nmid2p\). Conversely let \(\rho\in\K^{\times}\cap\mathrm{pr}_1(\mathcal M)\). For
\(q\nmid2p\), \(\rho\in\Q_q^{\times}O_q^{\times}\), so \(\rho\mathcal O_\K\) is the
product of an ideal generated by a rational number and of powers of the primes above
\(2\) and \(p\). If \(p\equiv3\pmod8\), the prime above \(2\) is \((2)\), and the prime
above \(p\) is \((\sqrt{-p})\); so \(\rho\mathcal O_\K=r(\sqrt{-p})^{f}\mathcal O_\K\) with
\(r\in\Q^{\times}\) and \(f\in\Z\). If \(p\equiv1\pmod4\), then
\(2\mathcal O_\K=\mathfrak p_2^{2}\) with \(\mathfrak p_2\) not principal
(Lemma~\ref{lem:primes2}); an odd power of \(\mathfrak p_2\)
in \(\rho\mathcal O_\K\) would make \(\mathfrak p_2\) principal, so again
\(\rho\mathcal O_\K=r(\sqrt{-p})^{f}\mathcal O_\K\). As \(\mathcal O_\K^{\times}=\{\pm1\}\)
for \(p>3\), \(\rho\in\Q^{\times}(\sqrt{-p})^{\Z}=\Q^{\times}\sqcup\Q^{\times}\sqrt{-p}\),
because \((\sqrt{-p})^{2}=-p\).

\emph{Step 4: two groups.} Put
\[
\mathcal M^{1}=\{\beta:(1,\beta)\in\mathcal M\},\qquad
\mathcal M'=\{\beta:(\rho,\beta)\in\mathcal M\text{ for some }\rho\in\K^{\times}\};
\]
both are subgroups of \(\hat\Bq'^{\times}\). We claim that
\[
\mathcal M^{1}=D^{\times}\times\prod_{q\ne2}\mathcal E_q^{\times},\qquad
\{\beta:(\sqrt{-p},\beta)\in\mathcal M\}=\mathcal M^{1}\hat\eta_p^{-1},\qquad
\mathcal M'=\Q^{\times}\mathcal M^{1}\langle\hat\eta_p\rangle .
\]
For \(q\nmid2p\), \((1,\beta_q)=(\lambda u,\lambda^{-1}o)\) with \(\lambda\in\Q_q^{\times}\),
\(u\in O_q^{\times}\), \(o\in\mathcal E_q^{\times}\) forces
\(\lambda=u^{-1}\in\Z_q^{\times}\), so \(\beta_q\in\mathcal E_q^{\times}\); and as
\(\sqrt{-p}\in O_q^{\times}\), \((\sqrt{-p},\beta_q)\in\mathcal M_q\) if and only if
\((1,\beta_q)\in\mathcal M_q\). At \(p\), \((1,\beta_p)\) lies in the first part of
Lemma~\ref{lem:anisop}(d), so by the same argument \((1,\beta_p)\in\mathcal M_p\) if and
only if \(\beta_p\in\mathcal E_p^{\times}\); and \(\sqrt{-p}\) has component \(\pi\)
at \(p\), and \((\pi,\beta_p)\in\mathcal M_p\) if and only if
\((\pi,\beta_p)(\pi^{-1},\eta_p)=(1,\beta_p\eta_p)\in\mathcal M_p\), that is,
\(\beta_p\in\mathcal E_p^{\times}\eta_p^{-1}\). At \(2\) there is no condition. This
proves the first two assertions. By Step~3, an element \(\rho\in\K^{\times}\) with
\((\rho,\beta)\in\mathcal M\) is \(r\) or \(r\sqrt{-p}\) with \(r\in\Q^{\times}\); as
\((r^{-1},r)\in\ker m\subset\mathcal M\), this gives
\(\mathcal M'=\Q^{\times}(\mathcal M^{1}\cup\mathcal M^{1}\hat\eta_p^{-1})\). Finally
\(\hat\eta_p\) normalises \(\mathcal M^{1}\) by Lemma~\ref{lem:anisop}(b), and
\(\hat\eta_p^{2}\in\Q^{\times}\mathcal M^{1}\), because \(\eta_p^{2}=-p\) and so
\(\hat\eta_p^{2}\) is \(-p\) times the element of \(\hat{\mathcal E}^{\times}\subset\mathcal M^{1}\)
with components \(1\) at \(p\) and \((-p)^{-1}\in\Z_q^{\times}\) at \(q\ne p\); so
\(\Q^{\times}(\mathcal M^{1}\cup\mathcal M^{1}\hat\eta_p^{-1})
=\Q^{\times}\mathcal M^{1}\langle\hat\eta_p\rangle\).

\emph{Step 5.} We show that \(\mathcal M'=N(\hat{\mathcal E})\). By
Lemma~\ref{lem:anisoalg}(a),
\(\mathcal M^{1}=\hat{\mathcal E}^{\times}\langle\hat\Pi\rangle\). So Step~4 and
Lemma~\ref{lem:anisoW}(a) give
\(\mathcal M'=\Q^{\times}\hat{\mathcal E}^{\times}\langle\hat\Pi,\hat\eta_p\rangle
=N(\hat{\mathcal E})\).

\emph{Step 6: the bijection.} The map
\begin{equation}\label{eq:anisoPsi}
	\Psi\colon\mathcal X\longrightarrow Y_p\times\Bq'^{\times}\backslash
	\hat\Bq'^{\times}/N(\hat{\mathcal E}),\qquad
	[(a,b)]\longmapsto\bigl([a],[b]\bigr),
\end{equation}
is well defined: if \((a',b')=(\sigma,\gamma)(a,b)(\rho,\beta)\) with
\((\sigma,\gamma)\in\K^{\times}\times\Bq'^{\times}\) and \((\rho,\beta)\in\mathcal M\),
then \([a']=[a]\) by Step~2, and \([b']=[b]\) by \eqref{eq:anisopr2}. It is
surjective, as every pair is the image of some \((a,b)\). It is injective: let
\([a']=[a]\) and \([b']=[b]\). Then \(a'=\sigma a\rho\) with \(\sigma\in\K^{\times}\)
and \((\rho,\beta_0)\in\mathcal M\) for some \(\beta_0\), and
\((\sigma,1)^{-1}(a',b')(\rho,\beta_0)^{-1}=(a,b'\beta_0^{-1})\), where
\([b'\beta_0^{-1}]=[b]\) by \eqref{eq:anisopr2}. So we may assume \(a'=a\). Then
\(b'=\gamma bn\) with \(\gamma\in\Bq'^{\times}\) and \(n\in N(\hat{\mathcal E})\), and by
Step~5 there is \(\rho'\in\K^{\times}\) with \((\rho',n)\in\mathcal M\). Hence
\((a,b')=(\rho'^{-1},\gamma)(a,b)(\rho',n)\), and \([(a,b')]=[(a,b)]\).

\begin{proof}[Proof of Proposition~\textup{\ref{prop:aniso}}]
	Let \((\Phi,\kappa)\) be the composite of the bijections of
	Proposition~\ref{prop:anisocosets}(b) (inverted), of Step~1 (inverted), of \(\Psi\),
	and of \eqref{eq:anisotyp} on the second factor. Explicitly, if \(\Sigma\) is the
	component of \(v(m(a,y)\Lambda_X)\), then \(\Phi(\Sigma)\) is the class of \(a\) in
	\(Y_p\), and \(\kappa(\Sigma)\) is the isomorphism class of
	\(\mathcal E_y=\Bq'\cap y\hat{\mathcal E}y^{-1}\), that is, the
	\(\mathcal W\)-orbit of \([y]\in\operatorname{Cls}\mathcal E\). Hence
	\(\#\mathcal C_{\mathrm{an}}=\#Y_p\cdot\#\operatorname{Typ}\mathcal E\), and
	\(\#\operatorname{Typ}\mathcal E=T(2,p)\) by definition, as \(\mathcal E\) is an
	Eichler order of level \(p\) (Lemma~\ref{lem:anisoglobal}). The values of
	\(\#Y_p\) are given in Theorem~\ref{thm:main1}(b). For another Eichler order
	\(\mathcal E'\) of level \(p\) in \(\Bq'\), \(\operatorname{Typ}\mathcal E'=
	\operatorname{Typ}\mathcal E\), since the two orders have the same genus
	\cite[23.4.19]{Voight}.
\end{proof}

\begin{remark}\label{rem:anisopic}
	\(\Pic\) acts on \(V_{\mathrm{an}}\) by automorphisms of \(\cG_p^{-}\) that preserve
	the orders of the automorphism groups (Proposition~\ref{prop:picaction}). If \(\Sigma\)
	is the component of \(v(m(a',y)\Lambda_X)\), then \(a\Sigma\) is that of
	\(v(am(a',y)\Lambda_X)=v(m(aa',y)\Lambda_X)\); so \(\Phi(a\Sigma)=[a]\Phi(\Sigma)\) and
	\(\kappa(a\Sigma)=\kappa(\Sigma)\), where \([a]\) is the image of \(a\) in \(Y_p\). As
	\(\A_{\K,f}^{\times}\to Y_p\) is surjective, any two components \(\Sigma,\Sigma'\) with
	\(\kappa(\Sigma)=\kappa(\Sigma')\) are isomorphic, by an isomorphism that preserves the
	orders of the automorphism groups.
\end{remark}

\subsection{Shapes and masses}\label{ss:aniso-mass}

Let \(\Sigma\in\mathcal C_{\mathrm{an}}\). By Proposition~\ref{prop:anisocosets}(b), \(\Sigma\) is the
component of \(v(x\Lambda_X)\) for some \(x\in\GU(\A_f)\). Put
\[
\Delta_x=x^{-1}\GU(\Q)x\cap\mathcal U,\qquad
\Delta_x^{0}=\{g\in\Delta_x:\mu(g)=1\},
\]
where \(\mu(g)\) is the common value \(\mu(g_q)=\mu(xgx^{-1})\in\Q_{>0}\). The group
\(\Delta_x\) acts on \(W_2\) through the components at \(2\), and an element \(g\)
maps \(W_2(k)\) onto \(W_2(k-v_2(\mu(g)))\) by \eqref{eq:dual}.

\emph{Step S1: vertices, automorphisms and edges.} By
Proposition~\ref{prop:anisocosets}(b), the vertices of \(\Sigma\) are the \(v(xh\Lambda_X)\),
\(h\in\mathcal U\). The stabiliser of \(\Lambda_X\) in \(\GU(\A_f)\) is
\(\prod_qU_q\subset\mathcal U\), so by Lemma~\ref{lem:dict}(a),
\(v(xh\Lambda_X)=v(xh'\Lambda_X)\) if and only if \(x^{-1}\gamma x\in
h'(\prod_qU_q)h^{-1}\) for some \(\gamma\in\GU(\Q)\); such an element lies in
\(\Delta_x\). As \(\GU(\Q_2)\) is transitive on \(W_2\) with stabiliser \(U_2\)
(Lemma~\ref{lem:typeB}(v)), the map \(v(xh\Lambda_X)\mapsto\Delta_x\,h_2L_X\) is a
bijection from the vertex set of \(\Sigma\) onto \(\Delta_x\backslash W_2\). By
Lemma~\ref{lem:dict}(a), \(\Aut_{\Fp}(v(xh\Lambda_X))\) is isomorphic to
\(\{\gamma\in\GU(\Q):\gamma xh\Lambda_X=xh\Lambda_X\}\), and \(\gamma\mapsto x^{-1}\gamma x\)
maps it onto the stabiliser of \(h_2L_X\) in \(\Delta_x\), because the components of
the elements of \(\mathcal U\) at \(q\ne2\) fix \(T_qA_1\). Finally, by
Lemma~\ref{lem:dict}(c), the edges that start at \(v(xh\Lambda_X)\) correspond to the
lattices \(x_2L'\in\mathcal N(x_2h_2L_X)=x_2\mathcal N(h_2L_X)\), and the end point of
the edge attached to \(x_2L'\) is \(v(xh'\Lambda_X)\) with \(h'_2L_X=L'\) and
\(h'_q=h_q\) for \(q\ne2\). So the number of edges from \(v(xh\Lambda_X)\) to the
vertex corresponding to \(\Delta_xM\) is the number of the \(L'\in\mathcal N(h_2L_X)\)
with \(L'\in\Delta_xM\). By Lemma~\ref{lem:anisolocal}(c),
\(\mathcal N(L)=W_2(k(L)+1)\).

\emph{Step S2: the grading by \(\mu\).} For \(g\in\Delta_x\) and \(q\ne2\),
\(g_q\in U_q\), so \(\mu(g)\in\Z_q^{\times}\) by \eqref{eq:dual}; hence
\(\mu(\Delta_x)\subset\Q_{>0}\cap\prod_{q\ne2}\Z_q^{\times}=2^{\Z}\). The scalar \(2\)
lies in \(\GU(\Q)\), is central, and lies in \(U_q\) for \(q\ne2\); so
\(2\in\Delta_x\), with \(\mu(2)=4\). Hence \(\mu(\Delta_x)=2^{r\Z}\) with
\(r\in\{1,2\}\).

\emph{Step S3: orbits.} As \(g\in\Delta_x\) maps \(W_2(k)\) onto
\(W_2(k-v_2(\mu(g)))\), every \(\Delta_x\)-orbit on \(W_2\) meets
\(Z_r=\bigsqcup_{0\le k<r}W_2(k)\); two elements of \(Z_r\) in the same orbit are
related by an element with \(\lvert v_2(\mu)\rvert<r\), that is, by an element of
\(\Delta_x^{0}\); and the stabiliser in \(\Delta_x\) of a lattice is contained in
\(\Delta_x^{0}\). Hence \(\Delta_x\backslash W_2=\Delta_x^{0}\backslash Z_r\).

\begin{proof}[Proof of Proposition~\textup{\ref{prop:shapes}}]
	By Steps~S1 and~S3 the vertices of \(\Sigma\) correspond to the
	\(\Delta_x^{0}\)-orbits on \(Z_r\), which has \(3r\le6\) elements
	(Lemma~\ref{lem:anisolocal}(c)). For a vertex \(w\) corresponding to the orbit
	\(\Delta_x^{0}M\), \(M\in Z_r\), put \(n(w)=\#\Delta_x^{0}M\). It lies in
	\(\{1,2,3\}\), as \(\Delta_x^{0}M\subset W_2(k(M))\). If a vertex \(u\) corresponds
	to \(\Delta_x^{0}L\) with \(L\in Z_r\), we choose the representative \(h\) of
	Step~S1 with \(h_2L_X=L\in Z_r\): take \(h_2\in\GU(\Q_2)\) with \(h_2L_X=L\)
	(Lemma~\ref{lem:typeB}(v)) and \(h_q=1\) for \(q\ne2\); then \(h\in\mathcal U\),
	and \(u=v(xh\Lambda_X)\), because both vertices correspond to \(\Delta_xL\) under
	the bijection of Step~S1. With this choice, Step~S1 counts the edges from \(u\)
	to the vertex of \(\Delta_xM\) as the number of the \(L'\in\mathcal N(L)\) with
	\(L'\in\Delta_xM\).

	Let \(r=1\), and choose \(g\in\Delta_x\) with \(\mu(g)=2\). The vertices of \(\Sigma\)
	correspond to the \(\Delta_x^{0}\)-orbits on \(W_2(0)\), so there are at most three,
	and \(\sum_wn(w)=\#W_2(0)=3\).
	Let \(u\) and \(w\) correspond to \(\Delta_x^{0}L\) and \(\Delta_x^{0}M\) with
	\(L,M\in W_2(0)\). The elements of \(\Delta_x\) that map \(M\) into
	\(W_2(1)=\mathcal N(L)\) are those with \(\mu=1/2\), that is, the elements of
	\(g^{-1}\Delta_x^{0}\). By Step~S1 the number of edges from \(u\) to \(w\) is
	\(\#(g^{-1}\Delta_x^{0}M)=n(w)\). This is case (i).

	Let \(r=2\). Every \(\Delta_x\)-orbit on \(W_2\) meets exactly one of \(W_2(0)\),
	\(W_2(1)\), since \(v_2(\mu)\) is even on \(\Delta_x\). Let \(V_i\) be the set of the
	vertices whose orbits meet \(W_2(i)\); it is not empty, has at most three
	elements, and \(\sum_{w\in V_i}n(w)=\#W_2(i)=3\). Each edge changes the level by
	\(1\), and the parity of the level is \(\Delta_x\)-invariant, so no edge joins two
	vertices of the same \(V_i\). Let \(u\in V_0\) and \(w\in V_1\) correspond to
	\(\Delta_x^{0}L\) and \(\Delta_x^{0}M\), \(L\in W_2(0)\), \(M\in W_2(1)\); the elements
	of \(\Delta_x\) mapping \(M\) into \(W_2(1)\) have \(\mu=1\), so there are
	\(\#\Delta_x^{0}M=n(w)\) edges from \(u\) to \(w\). Let \(u\in V_1\) and \(w\in V_0\)
	correspond to \(\Delta_x^{0}L\) and \(\Delta_x^{0}M\), \(L\in W_2(1)\), \(M\in W_2(0)\);
	the elements of \(\Delta_x\) mapping \(M\) into \(W_2(2)\) are those with
	\(\mu=1/4\), that is, the elements of \(\frac12\Delta_x^{0}\), so there are
	\(n(w)\) edges from \(u\) to \(w\). This is case (ii).
\end{proof}

We now compute the mass of a component in terms of the order attached to it by
Proposition~\ref{prop:aniso}. For \(y\in\hat\Bq'^{\times}\) recall that
\(\mathcal E_y=\Bq'\cap y\hat{\mathcal E}y^{-1}\), and let
\[
N(\mathcal E_y)=\{\gamma\in\Bq'^{\times}:\ \gamma\mathcal E_y\gamma^{-1}=\mathcal E_y\}
\]
be its normaliser in \(\Bq'^{\times}\). For \(\gamma\in\Bq'^{\times}\) and
\(u\in\hat{\mathcal E}^{\times}\) we have \(\mathcal E_{\gamma yu}=\gamma\mathcal
E_y\gamma^{-1}\), so the order of \(\mathcal E_y^{\times}\) depends only on the class
\([y]\in\operatorname{Cls}\mathcal E\). Let \(\mathcal W_{[y]}\) be the stabiliser of
\([y]\) in the group \(\mathcal W\) of Lemma~\ref{lem:anisoW}(b).

\begin{lemma}\label{lem:anisomass}
	Let \(\Sigma\in\mathcal C_{\mathrm{an}}\), and let
	\((a,y)\in\A_{\K,f}^{\times}\times\hat\Bq'^{\times}\) be such that \(\Sigma\) is the
	component of \(v(m(a,y)\Lambda_X)\) \textup{(}Proposition~\ref{prop:anisocosets}(b) and
	Lemma~\ref{lem:anisom}\textup{)}. Then \(N(\mathcal E_y)/\Q^{\times}\) is finite, and:
	\begin{enumerate}[label=\textup{(\alph*)},leftmargin=*]
		\item \(\Mass(\Sigma)=3/\#\bigl(N(\mathcal E_y)/\Q^{\times}\bigr)\);
		\item \(\#\bigl(N(\mathcal E_y)/\Q^{\times}\bigr)=\#\bigl(\mathcal E_y^{\times}/\{\pm1\}\bigr)
		\cdot\#\mathcal W_{[y]}\), and \(\#\mathcal W=4\);
		\item \(\displaystyle\Mass(\Sigma)=\frac34\sum_{[y']\in[y]\mathcal W}
		\frac1{\#\bigl(\mathcal E_{y'}^{\times}/\{\pm1\}\bigr)}\).
	\end{enumerate}
\end{lemma}

\begin{proof}
	Put \(x=m(a,y)\), so that \(\Sigma\) is the component of \(v(x\Lambda_X)\), and let
	\(\Delta_x\) be as in Steps~S1 and~S2.

	(i) We first describe \(\Delta_x\). Let
	\[
	G_y=\{(\rho,\gamma)\in\K^{\times}\times\Bq'^{\times}:\ (\rho,y^{-1}\gamma y)\in\mathcal M\},
	\]
	a subgroup of \(\K^{\times}\times\Bq'^{\times}\), as \(\mathcal M=m^{-1}(\mathcal U)\) is a
	group. For \((\rho,\gamma)\in\K^{\times}\times\Bq'^{\times}\) we have
	\(x^{-1}m(\rho,\gamma)x=m(a^{-1}\rho a,y^{-1}\gamma y)=m(\rho,y^{-1}\gamma y)\), because \(m\)
	is a homomorphism and \(\A_{\K,f}^{\times}\) is commutative (Lemma~\ref{lem:anisom}); so
	\(m(\rho,\gamma)\in x\mathcal Ux^{-1}\) if and only if \((\rho,\gamma)\in G_y\). By
	Lemma~\ref{lem:anisom}, \(m(\K^{\times}\times\Bq'^{\times})=\GU(\Q)\), and by
	Lemma~\ref{lem:anisoalg}(b) with \(F=\Q\) the kernel of \(m\) on
	\(\K^{\times}\times\Bq'^{\times}\) is
	\(Z_{\Q}=\{(\lambda,\lambda^{-1}):\lambda\in\Q^{\times}\}\), which is contained in \(G_y\)
	because \(\lambda^{-1}\) is central and \(\ker m\subset\mathcal M\). Hence
	\[
	\chi\colon G_y\longrightarrow\Delta_x,\qquad \chi(\rho,\gamma)=x^{-1}m(\rho,\gamma)x,
	\]
	is a surjective homomorphism with kernel \(Z_{\Q}\).

	(ii) Next we show that \(N(\mathcal E_y)=\Bq'^{\times}\cap yN(\hat{\mathcal E})y^{-1}\).
	The family \((y_q\mathcal E_qy_q^{-1})_q\) agrees with \((\mathcal E_q)_q\) for almost all
	\(q\), as \(y_q\in\mathcal E_q^{\times}\) for almost all \(q\); so, as in the proof of
	Lemma~\ref{lem:anisoglobal}, \cite[Theorem~9.4.9 and Lemma~9.5.3]{Voight} give
	\(\mathcal E_y\otimes\Z_q=y_q\mathcal E_qy_q^{-1}\) for every \(q\). Let
	\(\gamma\in\Bq'^{\times}\). If \(\gamma\) normalises \(\mathcal E_y\), it normalises
	every \(y_q\mathcal E_qy_q^{-1}\), so \(y^{-1}\gamma y\in N(\hat{\mathcal E})\) by
	Lemma~\ref{lem:anisoW}(a). Conversely, if \(y^{-1}\gamma y\in N(\hat{\mathcal E})\),
	then \(\gamma\mathcal E_y\gamma^{-1}=\Bq'\cap\gamma y\hat{\mathcal E}y^{-1}\gamma^{-1}
	=\Bq'\cap y\hat{\mathcal E}y^{-1}=\mathcal E_y\).

	(iii) We now determine the second coordinates of the elements of \(G_y\), and the
	elements of \(G_y\) whose second coordinate is rational. Let
	\(\mathrm{pr}_2(\rho,\gamma)=\gamma\) on \(G_y\). By the definition of \(\mathcal M'\) and
	Step~5 of \S\ref{ss:aniso-fibres}, \(\gamma\in\mathrm{pr}_2(G_y)\) if and only if
	\(y^{-1}\gamma y\in\mathcal M'=N(\hat{\mathcal E})\); so \(\mathrm{pr}_2(G_y)=N(\mathcal E_y)\)
	by (ii). Let \((\rho,\lambda)\in G_y\) with \(\lambda\in\Q^{\times}\). Then
	\((\rho\lambda,1)=(\rho,\lambda)(\lambda,\lambda^{-1})\) lies in \(G_y\), that is, in
	\(\mathcal M\), so \(\rho\lambda\in\K^{\times}\cap\mathrm{pr}_1(\mathcal M)
	=\Q^{\times}\sqcup\Q^{\times}\sqrt{-p}\) by Step~3 of \S\ref{ss:aniso-fibres}. The
	elements of \(\mathcal E_q\) have reduced norm in \(\Z_q\) for every \(q\) (by the
	definition of \(O_D\) for \(q=2\), as \(\mathcal E_q\cong M_2(\Z_q)\) for \(q\nmid2p\) by
	Lemma~\ref{lem:anisoalg}(c), and as \(\mathcal E_p\subset M_2(\Z_p)\) by
	Lemma~\ref{lem:anisop}(a)), so \(\nrd(\mathcal E_q^{\times})\subset\Z_q^{\times}\).
	Suppose that \(\rho\lambda=r\sqrt{-p}\) with \(r\in\Q^{\times}\). Then
	\((\sqrt{-p},r)=(\rho\lambda,1)(r^{-1},r)\in\mathcal M\), since
	\((r^{-1},r)\in\ker m\subset\mathcal M\); so \(r\in\mathcal M^{1}\hat\eta_p^{-1}\) by
	Step~4 of \S\ref{ss:aniso-fibres}, and the component \(r\eta_p\) of \(r\hat\eta_p\) at
	\(p\) lies in \(\mathcal E_p^{\times}\). This is impossible, as
	\(\nrd(r\eta_p)=\det(r\eta_p)=r^{2}p\) has odd valuation. Hence
	\(\rho\lambda=r\in\Q^{\times}\), and \((1,r)=(r,1)(r^{-1},r)\in\mathcal M\), that is,
	\(r\in\mathcal M^{1}=D^{\times}\times\prod_{q\ne2}\mathcal E_q^{\times}\) (Step~4). Then
	\(r^{2}=\nrd(r)\in\Z_q^{\times}\) for every \(q\ne2\), so \(r=\pm2^{k}\) with
	\(k\in\Z\). Conversely \((\pm2^{k},1)\in G_y\), because \(m(\pm2^{k},1)\) is the scalar
	\(\pm2^{k}\), which lies in \(U_q\) for \(q\ne2\). Therefore
	\[
	\{(\rho,\gamma)\in G_y:\ \gamma\in\Q^{\times}\}=Z_{\Q}\cdot\{(\pm2^{k},1):k\in\Z\}.
	\]

	(iv) Let \({\pm2^{\Z}}=\{\pm2^{k}:k\in\Z\}\), a group of central elements of \(\GU(\Q)\)
	contained in \(U_q\) for \(q\ne2\); so \({\pm2^{\Z}}\subset\Delta_x\), and
	\(\chi(\pm2^{k},1)=\pm2^{k}\). By (iii), the homomorphism
	\(G_y\to N(\mathcal E_y)/\Q^{\times}\), \((\rho,\gamma)\mapsto\gamma\Q^{\times}\), is
	surjective, and its kernel \(Z_{\Q}\cdot\{(\pm2^{k},1)\}\) contains
	\(\ker\chi=Z_{\Q}\). By (i) it induces a surjective homomorphism
	\(\Delta_x\to N(\mathcal E_y)/\Q^{\times}\) with kernel \(\chi(\{(\pm2^{k},1)\})={\pm2^{\Z}}\), so
	\[
	\Delta_x/{\pm2^{\Z}}\cong N(\mathcal E_y)/\Q^{\times}.
	\]

	(v) We prove (a). By Step~S1, the vertices of \(\Sigma\) correspond to the
	\(\Delta_x\)-orbits on \(W_2\), and the automorphism group of the vertex that
	corresponds to the orbit of \(L\in W_2\) is isomorphic to the stabiliser
	\(\Delta_{x,L}\) of \(L\) in \(\Delta_x\), which is finite
	\cite[Chapter~I, Proposition~14.4(a)]{MilneAV}. The element \(-1\) of \({\pm2^{\Z}}\) acts
	trivially on \(W_2\), and \(2\) maps \(W_2(k)\) onto \(W_2(k-2)\) by \eqref{eq:dual};
	so the set \(W_2/2^{\Z}\) of the orbits of \(2^{\Z}\) on \(W_2\) has six elements,
	represented by the lattices of \(W_2(0)\sqcup W_2(1)\)
	(Lemma~\ref{lem:anisolocal}(c)), and \(\Delta_x/{\pm2^{\Z}}\) acts on it. As \(2\in\Delta_x\), two
	lattices of \(W_2\) lie in the same \(\Delta_x\)-orbit if and only if their images in
	\(W_2/2^{\Z}\) lie in the same \((\Delta_x/{\pm2^{\Z}})\)-orbit. For \(L\in W_2\) with image
	\([L]\), an element \(g\in\Delta_x\) maps \([L]\) to itself if and only if
	\(gL=2^{j}L\) for some \(j\in\Z\), that is, \(2^{-j}g\in\Delta_{x,L}\); and
	\(\Delta_{x,L}\cap{\pm2^{\Z}}=\{\pm1\}\), as \(2^{j}\) maps \(W_2(k)\) onto \(W_2(k-2j)\). So the
	stabiliser of \([L]\) in \(\Delta_x/{\pm2^{\Z}}\) is the image of \(\Delta_{x,L}\), of order
	\(\#\Delta_{x,L}/2\). Hence \(\Delta_x/{\pm2^{\Z}}\), which acts on a finite set with finite
	stabilisers, is finite, and, with \(\omega\) running over the \((\Delta_x/{\pm2^{\Z}})\)-orbits on
	\(W_2/2^{\Z}\) and \([L_\omega]\in\omega\),
	\[
	\Mass(\Sigma)=\sum_\omega\frac1{\#\Delta_{x,L_\omega}}
	=\sum_\omega\frac{\#\omega}{2\,\#(\Delta_x/{\pm2^{\Z}})}=\frac{6}{2\,\#(\Delta_x/{\pm2^{\Z}})}
	=\frac3{\#(\Delta_x/{\pm2^{\Z}})} .
	\]
	By (iv), \(N(\mathcal E_y)/\Q^{\times}\) is finite, of the same order as
	\(\Delta_x/{\pm2^{\Z}}\); this proves (a).

	(vi) We prove (b). By (ii), \(\tau(\gamma)=\) the class of \(y^{-1}\gamma y\) defines a
	homomorphism \(\tau\colon N(\mathcal E_y)\to\mathcal W\). If \(y^{-1}\gamma y=ru\) with
	\(r\in\Q^{\times}\) and \(u\in\hat{\mathcal E}^{\times}\), then
	\(r^{-1}\gamma=yuy^{-1}\) is an element of \(\Bq'^{\times}\) which, as well as its
	inverse, lies in \(y\hat{\mathcal E}y^{-1}\), so \(r^{-1}\gamma\in\mathcal E_y^{\times}\);
	conversely \(y^{-1}\mathcal E_y^{\times}y\subset\hat{\mathcal E}^{\times}\). Hence
	\(\ker\tau=\Q^{\times}\mathcal E_y^{\times}\). The image of \(\tau\) is
	\(\mathcal W_{[y]}\): if \(n\in N(\hat{\mathcal E})\) and \([yn]=[y]\), then
	\(yn=\gamma yu\) with \(\gamma\in\Bq'^{\times}\) and \(u\in\hat{\mathcal E}^{\times}\), so
	\(y^{-1}\gamma y=nu^{-1}\in N(\hat{\mathcal E})\), \(\gamma\in N(\mathcal E_y)\) by (ii),
	and \(\tau(\gamma)\) is the class of \(n\); conversely, if \(\gamma\in N(\mathcal E_y)\)
	and \(\tau(\gamma)\) is the class of \(n\in N(\hat{\mathcal E})\), then
	\(y^{-1}\gamma y=nru\) with \(r\in\Q^{\times}\) and \(u\in\hat{\mathcal E}^{\times}\), as
	\(\Q^{\times}\hat{\mathcal E}^{\times}\) is normal in \(N(\hat{\mathcal E})\); so
	\(yn=(r^{-1}\gamma)yu^{-1}\) and \([yn]=[y]\). Moreover
	\(\Q^{\times}\cap\mathcal E_y^{\times}=\{\pm1\}\): a rational number \(r\) in the order
	\(\mathcal E_y\) is integral over \(\Z\), because \(\Z[r]\subset\mathcal E_y\) is a
	finitely generated \(\Z\)-module, so \(r\in\Z\), and \(r^{-1}\in\Z\) if \(r\) is a unit.
	Hence \(\#(N(\mathcal E_y)/\Q^{\times})=\#(\Q^{\times}\mathcal E_y^{\times}/\Q^{\times})\cdot
	\#\mathcal W_{[y]}=\#(\mathcal E_y^{\times}/\{\pm1\})\cdot\#\mathcal W_{[y]}\).

	By Lemma~\ref{lem:anisoW}(a), \(\mathcal W\) is generated by the classes of
	\(\hat\Pi\) and \(\hat\eta_p\), which commute, as their non-trivial components are at
	different places. Their squares lie in \(\Q^{\times}\hat{\mathcal E}^{\times}\): as
	\(v_2(\nrd\Pi^{2})=2\), \(\frac12\Pi^{2}\in O_D^{\times}\) (Lemma~\ref{lem:anisoalg}(a)),
	so \(\hat\Pi^{2}\) is \(2\) times the element of \(\hat{\mathcal E}^{\times}\) with
	components \(\frac12\Pi^{2}\) at \(2\) and \(\frac12\in\Z_q^{\times}\) at \(q\ne2\); and
	\(\hat\eta_p^{2}\in\Q^{\times}\hat{\mathcal E}^{\times}\) by Step~4 of
	\S\ref{ss:aniso-fibres}. So \(\#\mathcal W\le4\). Since
	\(\nrd(\mathcal E_q^{\times})\subset\Z_q^{\times}\) for every \(q\) (proof of (iii)), the
	reduced norm of every element of \(\Q^{\times}\hat{\mathcal E}^{\times}\) has even
	valuation at every prime, whereas \(\nrd(\hat\Pi^{i}\hat\eta_p^{j})\) has valuation \(i\)
	at \(2\) and \(j\) at \(p\). So the classes of \(1\), \(\hat\Pi\), \(\hat\eta_p\),
	\(\hat\Pi\hat\eta_p\) are distinct, and \(\#\mathcal W=4\).

	(vii) We prove (c). For \(n\in N(\hat{\mathcal E})\),
	\(\mathcal E_{yn}=\Bq'\cap yn\hat{\mathcal E}n^{-1}y^{-1}=\mathcal E_y\). So all the
	terms of the sum in (c) are equal to \(1/\#(\mathcal E_y^{\times}/\{\pm1\})\), and the
	orbit \([y]\mathcal W\) has \(4/\#\mathcal W_{[y]}\) elements by (b). The sum is
	therefore \(4/\#(N(\mathcal E_y)/\Q^{\times})\) by (b), and (c) follows from (a).
\end{proof}

\begin{corollary}\label{cor:anisomass}
	For every \(c\in Y_p\), the components \(\Sigma\in\mathcal C_{\mathrm{an}}\) with
	\(\Phi(\Sigma)=c\) have total mass \((p+1)/16\). Hence the set of the vertices of
	\(\cG_p^{-}\) anisotropic at \(2\) has mass \(\#Y_p\,(p+1)/16\), that is,
	\(\Mass(\cls{RO})=(p+1)h(-p)/16\) if \(p\equiv3\pmod8\) and
	\(\Mass(\cls N_{+})=(p+1)h(-4p)/32\) if \(p\equiv1\pmod4\).
\end{corollary}

\begin{proof}
	Choose \(a\in\A_{\K,f}^{\times}\) whose image in \(Y_p\) is \(c\). By the description of
	\((\Phi,\kappa)\) in the proof of Proposition~\ref{prop:aniso}, for every
	\(y\in\hat\Bq'^{\times}\) the component of \(v(m(a,y)\Lambda_X)\) has \(\Phi=c\) and
	\(\kappa=\) the \(\mathcal W\)-orbit of \([y]\) (Lemma~\ref{lem:anisoW}(b)). As
	\((\Phi,\kappa)\) and \eqref{eq:anisotyp} are bijective, the components with
	\(\Phi(\Sigma)=c\) are obtained in this way, each from exactly one \(\mathcal W\)-orbit
	in \(\operatorname{Cls}\mathcal E\). By Lemma~\ref{lem:anisomass}(c), the sum of their
	masses is
	\[
	\frac34\sum_{[y]\in\operatorname{Cls}\mathcal E}\frac1{\#\bigl(\mathcal E_y^{\times}/\{\pm1\}\bigr)} .
	\]
	By \cite[Lemma~27.6.8]{Voight}, \([y]\) is the class of the right ideal
	\(J=\Bq'\cap y\hat{\mathcal E}\), whose left order is \(\mathcal E_y\); so the sum is the
	mass \(\sum_{[J]\in\operatorname{Cls}\mathcal E}1/w_J\), where \(w_J\) is the order of the
	unit group of the left order of \(J\) modulo \(\{\pm1\}\), of the Eichler mass formula
	\cite[Theorem~25.3.18]{Voight} (the case \(F=\Q\) of \cite[Theorem~26.1.12]{Voight}).
	As \(\mathcal E\) is an Eichler order of level \(p\) in a definite quaternion algebra of
	discriminant \(2\) (Lemmas~\ref{lem:anisoalg}(a) and~\ref{lem:anisoglobal}), that formula
	gives \(\varphi(2)\psi(p)/12=(p+1)/12\), and the total mass is
	\(\frac34\cdot\frac{p+1}{12}=\frac{p+1}{16}\). The second assertion follows by summing
	over \(c\in Y_p\): the vertices anisotropic at \(2\) are the disjoint union of the
	components in \(\mathcal C_{\mathrm{an}}\), and they are the vertices of class
	\(X_{\mathrm{an}}\) (Lemmas~\ref{lem:classes} and~\ref{lem:typeB}(i)); \(\#Y_p\) is given
	in Theorem~\ref{thm:main1}(b).
\end{proof}

\begin{remark}[A computation for \(p=13\)]\label{rem:p13}
	The graph \(\cG_{13}^{-}\), computed in the lattice model of
	Section~\ref{sec:comp}, has three components, with \(4\), \(3\) and \(1\) vertices,
	and the vertices of class \(\cls N_{+}\) are those of the components with \(3\)
	and \(1\) vertices (Table~\ref{tab:checks}; the same graph is drawn in
	\cite[Fig.~4]{WYXTW}). So, by this computation, the two components of
	Theorem~\ref{thm:main1}(c) for \(p=13\) have three vertices and one vertex, of
	masses \(3/8\) and \(1/2\). The proof of Theorem~\ref{thm:main1}(c) does not use
	this computation.
\end{remark}

\begin{proof}[Proof of Theorem~\textup{\ref{thm:main1}(c)}]
	The first sentence is Lemma~\ref{lem:classes}. By Lemma~\ref{lem:typeB}(i) and
	Proposition~\ref{prop:aniso}, the vertices anisotropic at \(2\) form
	\(\#Y_p\cdot T(2,p)\) components, and Proposition~\ref{prop:shapes} gives their
	shapes.

	Now let \(p=13\). Then \(\#Y_{13}=h(-52)/2=1\) and \(T(2,13)=2\)
	(Proposition~\ref{prop:pizer}; the type number is also computed directly in
	Section~\ref{sec:comp}), so the vertices isotropic at \(2\), of classes
	\(\cls N_{\mathrm a}\) and \(\cls N_{-}\), form one component, and the vertices
	anisotropic at \(2\), of class \(\cls N_{+}\), form two, \(\Sigma_1\) and
	\(\Sigma_2\). By Corollary~\ref{cor:anisomass},
	\(\Mass(\Sigma_1)+\Mass(\Sigma_2)=14/16=7/8\). An isomorphism \(\Sigma_1\to\Sigma_2\)
	that preserves the orders of the automorphism groups would give
	\(\Mass(\Sigma_1)=\Mass(\Sigma_2)=7/16\). But \(\Mass(\Sigma_1)=3/n\) with a positive
	integer \(n\) by Lemma~\ref{lem:anisomass}(a), and \(3/n=7/16\) would mean \(7n=48\),
	which is impossible. So \(\Sigma_1\) and \(\Sigma_2\) have different masses, and there
	is no such isomorphism.
\end{proof}

\subsection{The type number}\label{ss:aniso-pizer}

\begin{proof}[Proof of Proposition~\textup{\ref{prop:pizer}}]
	By Lemma~\ref{lem:anisoalg}(a), \(\Bq'\) is a definite quaternion algebra over
	\(\Q\) of discriminant \(2\), and \(\mathcal O\) has reduced discriminant
	\(N=2p\). By the Eichler class number formula
	\cite[Theorem~30.1.5]{Voight},
	\(\#\operatorname{Cls}\mathcal O=\varphi(2)\psi(p)/12+\epsilon_2/4+\epsilon_3/3\) with
	\(\varphi(2)=1\), \(\psi(p)=p+1\), and, as \(4\nmid2p\) and \(9\nmid2p\),
	\(\epsilon_2=\bigl(1-\leg{-4}{2}\bigr)\bigl(1+\leg{-4}{p}\bigr)=1+\leg{-4}{p}\) and
	\(\epsilon_3=\bigl(1-\leg{-3}{2}\bigr)\bigl(1+\leg{-3}{p}\bigr)=2\bigl(1+\leg{-3}{p}\bigr)\),
	since the Kronecker symbols are \(\leg{-4}{2}=0\) and \(\leg{-3}{2}=-1\). This is
	\(h_{2,p}\); it is also the case \(q=2\), \(m=p\) of \cite[Theorem~16]{Pizer76}.

	The type number is given by \cite[Theorem~26]{Pizer76} for the orders of level
	\(m\) in the sense of \cite[Definition~1]{Pizer76} (type number \(T_{qm}\)) in the
	definite quaternion algebra over \(\Q\) ramified at the primes dividing \(q\),
	\(m\) being prime to \(q\); these are the Eichler orders of level \(m\) (cf.\
	\cite[Remark~30.9.12]{Voight}). In display (3) of that theorem the sum
	is printed over the \(s\ge4\) with \(s\parallel m\); it must run over the
	\(s\ge4\) with \(s\parallel qm\), as in \cite[Lemma~29]{Pizer76} and in the proof,
	\cite[p.~86]{Pizer76}; read literally, the printed formula would give
	\(T(2,11)=3/4\). Here \(s\parallel n\) means \(s\mid n\) and
	\(\gcd(s,n/s)=1\). We take \(q=2\) and \(m=p\), so that the number \(e\) of primes
	dividing \(qm\) is \(2\). Pizer's formula then reads
	\[
	T(2,p)=2^{-e}h_{2,p}+t_2^{\mathrm P}+t_3^{\mathrm P}+t_p^{\mathrm P}+t_{2p}^{\mathrm P},
	\]
	where \(t_3^{\mathrm P}=0\) because \(3\nmid2p\), and the sum over \(s\) consists of
	\(s=p\) and \(s=2p\), the divisors \(s\ge4\) of \(2p\) with \(s\parallel2p\). Put
	\(\delta(s,r)=2^{-e}\prod_{\ell\mid q}\bigl(1-\leg{-s}{\ell}\bigr)
	\prod_{\ell\mid m,\,\ell\nmid r}\bigl(1+\leg{-s}{\ell}\bigr)\), and let
	\(h_{\mathrm P}(-s)\) be Pizer's class number of the order \(\Z+\Z\sqrt{-s}\), of
	discriminant \(-4s\). The terms are as follows.
	\begin{itemize}[leftmargin=*]
		\item \(t_2^{\mathrm P}=\frac12\delta(8,1)+\frac12\delta(4,1)\), with
		\(\delta(8,1)=\frac14\bigl(1+\leg{-8}{p}\bigr)\) and
		\(\delta(4,1)=\frac14\bigl(1+\leg{-4}{p}\bigr)\), since
		\(\leg{-8}{2}=\leg{-4}{2}=0\); so \(t_2^{\mathrm P}=t_2/4\).
		\item If \(p\equiv1\pmod4\): \(t_p^{\mathrm P}=\frac12\delta(4p,p)\,h_{\mathrm P}(-p)\)
		with \(\delta(4p,p)=\frac14\) and \(h_{\mathrm P}(-p)=h(-4p)\); so
		\(t_p^{\mathrm P}=h(-4p)/8=t_p/4\).
		\item If \(p\equiv3\pmod8\): \(t_p^{\mathrm P}=\frac12\delta(p,p)\,h_{\mathrm P}(-p)
		\big/\bigl(2-\leg{-p}{2}\bigr)\) with \(\leg{-p}{2}=-1\),
		\(\delta(p,p)=\frac12\), and \(h_{\mathrm P}(-p)=3h(-p)\)
		\cite[Lemma~44]{Pizer76}, which is the order of \(\Pic(\Z[\sqrt{-p}])\)
		(Lemma~\ref{lem:picker}(a)); so \(t_p^{\mathrm P}=h(-p)/4=t_p/4\).
		\item \(t_{2p}^{\mathrm P}=\frac12\delta(8p,2p)\,h_{\mathrm P}(-2p)\) with
		\(\delta(8p,2p)=\frac14\) and \(h_{\mathrm P}(-2p)=h(-8p)\); so
		\(t_{2p}^{\mathrm P}=h(-8p)/8=t_{2p}/4\).
	\end{itemize}
	Adding up gives \(T(2,p)=\frac14(h_{2,p}+t_2+t_p+t_{2p})\).
\end{proof}

\section{The case \texorpdfstring{$\pi^{2}=p$}{pi\textasciicircum 2 = p}}\label{sec:plus}

For \(\pi^{2}=p\) every vertex is in the non-compact case: the quaternion algebra
\(B\) below, over \(\Q(\sqrt p)\), is split at the places above \(2\), so the
norm-one group is not compact at \(2\) and strong approximation with respect to
\(\{2\}\) applies.

Let \(\eps=+1\), \(\K_{+}=\Q(\sqrt p)\), and fix \((A_0,\theta_0)\in\cA_{+1}\) of
class \(\cls R^{+}\); it exists, because the Weil restrictions of
supersingular elliptic curves \(E/\F_{p^{2}}\) with \(\pi_E=p\) are objects of \(\cA_{+1}\)
of this class (Lemma~\ref{lem:ssec}(c) and Proposition~\ref{prop:tw-prodwr}(b)), and such
curves and their Weil restrictions exist (Lemmas~\ref{lem:ssec}(b) and~\ref{lem:weilres}(a)).
Let \(B=\End^{0}_{\Fp}(A_0)\). It is a quaternion algebra over
\(\K_{+}=\Q(\pi)\), ramified exactly at the two real places, and the Rosati
involution is its canonical involution \cite[(1.7) and \S3.1.2]{XueYu2020}. So
\(g^{\dagger}g\) is the reduced norm \(\nrd(g)\), and we put
\[
\GU=\{g\in B^{\times}:\nrd(g)\in\Q^{\times}\},\qquad
\mu=\nrd,\qquad G^{1}=\ker\mu .
\]
With \(V_\ell=T_\ell A_0\otimes\Q\), free of rank two over
\(\K_{+,\ell}=\K_{+}\otimes\Q_\ell\), Tate's theorem gives
\(B\otimes\Q_\ell=\End_{\K_{+,\ell}}(V_\ell)\), the reduced norm is the determinant
over \(\K_{+,\ell}\), and
\(\GU(\Q_\ell)=\{g\in\GL_{\K_{+,\ell}}(V_\ell):\det g\in\Q_\ell^{\times}\}\),
\(E_0(gx,gy)=\det(g)E_0(x,y)\); indeed \(E_0=\Tr\circ\Psi\) with a
\(\K_{+,\ell}\)-bilinear alternating form \(\Psi\) by Lemma~\ref{lem:sympl}, and
\(\Psi(gx,gy)=\det(g)\Psi(x,y)\). In particular a \(\K_{+,\ell}\)-linear automorphism
\(g\) of \(V_\ell\) with \(E_0(gx,gy)=cE_0(x,y)\) for some \(c\in\Q_\ell^{\times}\)
lies in \(\GU(\Q_\ell)\), with \(\mu(g)=c\): then
\(\Tr\bigl((\det g-c)\Psi(x,y)\bigr)=0\) for all \(x,y\), and \(\Psi\) takes all
values in \(\K_{+,\ell}\) while the trace form of \(\K_{+,\ell}\) is non-degenerate, so
\(\det g=c\). Lattices, duals, \(W_\ell\), \(W\),
\(c(\Lambda)\), \(v(\Lambda)\) are defined as in Section~\ref{sec:lattices},
\eqref{eq:dual} holds, and so do \textup{(T1)}--\textup{(T3)} and
Lemma~\ref{lem:dict}, with the same proofs; \(\mu(g)>0\) for
\(g\in\GU(\Q)\), because a reduced norm is totally positive. By
\cite[Lemma~3.1.3]{XueYu2020}, for every \((A,\theta)\in\cA_{+1}\) there is a
quasi-isogeny \(\varphi\colon A\to A_0\) with \(\varphi^{*}\theta_0=\theta\);
so \(v\) is surjective onto the set of all vertices of \(\cG_p^{+}\).

\begin{lemma}\label{lem:plusaway}
	\begin{enumerate}[label=\textup{(\alph*)},leftmargin=*]
		\item For \(\ell\ne2\), \(\GU(\Q_\ell)\) is transitive on \(W_\ell\), and the
		stabiliser \(U_\ell\) of \(L_{0,\ell}=T_\ell A_0\) satisfies
		\(\mu(U_\ell)\supset\Z_\ell^{\times}\).
		\item Two lattices \(L,L'\in W_2\) lie in the same \(\GU(\Q_2)\)-orbit if and only if
		\(d(L)=d(L')\), that is, if and only if the modules \((L,\pi,2^{k(L)}E_0)\) and
		\((L',\pi,2^{k(L')}E_0)\) have the same class.
	\end{enumerate}
\end{lemma}

\begin{proof}
	(a) By Lemma~\ref{lem:otherprimes} any two polarised \(\ell\)-adic modules of sign
	\(+1\) are isomorphic and they are free over \(O_\ell\). Let \(L\in W_\ell\)
	and \(k=k(L)\). In a \(\K_{+,\ell}\)-basis of \(V_\ell\) the element
	\(g=\diag(\ell^{k},1)\) has \(\mu(g)=\ell^{k}\), so \(k(gL)=0\) and
	\(gL\) is a polarised \(\ell\)-adic module; an isomorphism from it to
	\(L_{0,\ell}\) is an element of \(\GU(\Q_\ell)\). In an \(O_\ell\)-basis of
	\(L_{0,\ell}\), \(\diag(c,1)\) with \(c\in\Z_\ell^{\times}\) preserves
	\(L_{0,\ell}\) and has \(\mu=c\).

	(b) By Proposition~\ref{prop:tw-class}(b) and Lemma~\ref{lem:tw-cells}(b), the class
	of the module \((L,\pi,2^{k(L)}E_0)\) is determined by \(d(L)\). An element of
	\(\GU(\Q_2)\) commutes with \(\pi\), so \(d(gL)=d(L)\). Conversely let \(d(L)=d(L')\). In a
	\(\K_{+,2}\)-basis of \(V_2\) the element \(g_1=\diag(2^{j},1)\), \(j=k(L)-k(L')\), has
	\(\mu(g_1)=2^{j}\), so \(k(g_1L)=k(L')\), and \(d(g_1L)=d(L')\). So
	\((g_1L,\pi,2^{k(L')}E_0)\) and \((L',\pi,2^{k(L')}E_0)\) have the same class, that is,
	they are isomorphic, and an
	isomorphism between them extends to a \(\K_{+,2}\)-linear automorphism \(g_2\) of \(V_2\)
	that preserves \(E_0\), which lies in \(\GU(\Q_2)\) by the beginning of this section;
	then \(L'=g_2g_1L\).
\end{proof}

By Proposition~\ref{prop:tw-class}(b), Table~\ref{tab:classes} and
Lemma~\ref{lem:sympl}, \(L_0=T_2A_0\) has an \(R_2\)-basis
\(e_1,e_2\) in which
\(E_0(x,y)=\Tr\bigl((x_1y_2-x_2y_1)/2\pi\bigr)\), and \(R_2\) is its own dual
for the form \((z,z')\mapsto\Tr(zz'/2\pi)\). Hence, for lattices
\(\mathfrak a,\mathfrak b\subset \K_{+,2}\) that are \(R_2\)-modules,
\begin{equation}\label{eq:dualplus}
	(\mathfrak ae_1\oplus\mathfrak be_2)^{\vee}
	=\mathfrak b^{\star}e_1\oplus\mathfrak a^{\star}e_2,\qquad
	R_2^{\star}=R_2,\quad(\lambda\mathfrak a)^{\star}=\lambda^{-1}
	\mathfrak a^{\star},
\end{equation}
where \(\mathfrak a^{\star}=\{z:\Tr(z\mathfrak a/2\pi)\subset\Z_2\}\) is the analogue,
for \(\K_{+,2}\) and the trace form \(\Tr(zz'/2\pi)\), of the dual
\(\mathfrak a^{\sharp}\) of \S\ref{sec:local}. Let
\(\Gamma=\Gamma_2\), \(C=C_2(L_0)\) and \(\mathcal H=\mathcal H_2(L_0)\) be defined as
in \S\ref{sec:local}.

\begin{lemma}\label{lem:pluslocal}
	\(\mathcal H\) contains \(G^{1}(\Q_2)=\SL_{\K_{+,2}}(V_2)\), and
	\(\mu(\mathcal H)=\Q_2^{\times}\).
\end{lemma}

\begin{proof}
	By \eqref{eq:dualplus}, \(L_1=\frac12R_2e_1\oplus R_2e_2\) and
	\(L_2=\frac14R_2e_1\oplus R_2e_2\) satisfy \(L_1^{\vee}=2L_1\),
	\(L_2^{\vee}=4L_2\), and \(L_0\subset L_1\subset\frac12L_0\),
	\(L_1\subset L_2\subset\frac12L_1\). So \(\delta=\diag(\frac12,1)\) and
	\(\tau=\frac12\diag(\frac12,2)\), which have determinants \(\frac12\) and
	\(\frac14\) and map \(L_0\) to \(L_1\) and \(L_2\), lie in \(\mathcal H\).
	The elements \(\diag(c,1)\), \(c\in\Z_2^{\times}\), preserve \(L_0\). This
	gives \(\mu(\mathcal H)=\Q_2^{\times}\). The algebra \(\K_{+,2}\) is a field or a
	product of two fields, so \(\SL_2(\K_{+,2})\) is generated by the matrices
	\(u(s)=\bigl(\begin{smallmatrix}1&s\\0&1\end{smallmatrix}\bigr)\) and
	\(u'(s)=\bigl(\begin{smallmatrix}1&0\\ s&1\end{smallmatrix}\bigr)\),
	\(s\in \K_{+,2}\). For \(s\in R_2\) they preserve \(L_0\), and
	\(\tau u(s)\tau^{-1}=u(s/4)\), \(\tau^{-1}u'(s)\tau=u'(s/4)\). As
	\(\K_{+,2}=\bigcup_n4^{-n}R_2\), all \(u(s)\) and \(u'(s)\) lie in
	\(\mathcal H\).
\end{proof}

For \(\gamma\in\K_{+,2}^{\times}\) and a lattice \(\mathfrak a\subset\K_{+,2}\) that is
an \(R_2\)-module put
\(\mathfrak a^{[\gamma]}=\{z\in\K_{+,2}:\Tr(\gamma z\mathfrak a)\subset\Z_2\}\); thus
\(\mathfrak a^{\star}=\mathfrak a^{[1/2\pi]}\) in \eqref{eq:dualplus}, and
\(\mathfrak a^{[\gamma]}=\gamma^{-1}\mathfrak a^{[1]}\). If \(f_1,f_2\) is a
\(\K_{+,2}\)-basis of \(V_2\) and \(E'(x,y)=\Tr\bigl(\gamma(x_1y_2-x_2y_1)\bigr)\) for
\(x=x_1f_1+x_2f_2\), \(y=y_1f_1+y_2f_2\), then the dual of
\(\mathfrak af_1\oplus\mathfrak bf_2\) for \(E'\) is
\(\mathfrak b^{[\gamma]}f_1\oplus\mathfrak a^{[\gamma]}f_2\): taking \(y\) with
\(y_1=0\), resp.\ \(y_2=0\), one sees that
\(E'(x,\mathfrak af_1\oplus\mathfrak bf_2)\subset\Z_2\) if and only if
\(x_1\in\mathfrak b^{[\gamma]}\) and \(x_2\in\mathfrak a^{[\gamma]}\).

\begin{lemma}\label{lem:plusedges}
	Let \(p\equiv1\pmod4\). Every vertex of \(\cG_p^{+}\) of class \(\cls R^{+}\) has an
	edge to a vertex of class \(\cls O^{+}\), and every vertex of class \(\cls O^{+}\) has
	an edge to a vertex of class \(\cls R^{+}\).
\end{lemma}

\begin{proof}
	As \(p\equiv1\pmod4\), \(O_2=\Z_2+\Z_2\xi\) with \(\xi=(1+\pi)/2\),
	\(\xi^{2}=\xi+(p-1)/4\), and \(R_2=\Z_2+2O_2\), so
	\(R_2\subset O_2\subset\frac12R_2\); and \(\pi\in R_2^{\times}\), since \(\Nm(\pi)=-p\)
	is a unit. In the basis \(1,\pi\) of \(R_2\) the trace form has the Gram matrix
	\(\diag(2,2p)\), so \(R_2^{[1]}=\frac12R_2\); in the basis \(1,\xi\) of \(O_2\) it has the
	Gram matrix \(\bigl(\begin{smallmatrix}2&1\\1&(p+1)/2\end{smallmatrix}\bigr)\), of
	determinant \(p\), so \(O_2^{[1]}=O_2\). Hence, as
	\((\lambda\mathfrak a)^{[1]}=\lambda^{-1}\mathfrak a^{[1]}\) for
	\(\lambda\in\K_{+,2}^{\times}\),
	\begin{gather*}
		R_2^{[1/2\pi]}=2\pi R_2^{[1]}=R_2,\qquad O_2^{[1/2\pi]}=2\pi O_2=2O_2,\\
		O_2^{[1/\pi]}=\pi O_2=O_2,\qquad
		\bigl(\tfrac12R_2\bigr)^{[1/\pi]}=2\pi R_2^{[1]}=R_2 .
	\end{gather*}
	Every vertex is \(v(\Lambda)\) with \(\Lambda\in W\), and its \(2\)-adic module is
	\((\Lambda_2,\pi,cE_0)\) with \(c=c(\Lambda)\), so that \(v_2(c)=k(\Lambda_2)\). For a
	lattice \(N\subset V_2\) the dual of \(N\) for \(cE_0\) is \(c^{-1}N^{\vee}\); so if \(N\)
	is \(\pi\)-stable and its dual for \(cE_0\) is \(2^{j}N\), then \(N\in W_2\) and
	\(k(N)=k(\Lambda_2)+j\).

	Let \(v(\Lambda)\) have class \(\cls R^{+}\). By Table~\ref{tab:classes}, \(\Lambda_2\)
	has an \(R_2\)-basis \(f_1,f_2\) in which
	\(cE_0(x,y)=\Tr\bigl((x_1y_2-x_2y_1)/2\pi\bigr)\). Put \(M=O_2f_1\oplus O_2f_2\). Then
	\(\Lambda_2\subset M\subset\frac12\Lambda_2\), \(M\) is \(\pi\)-stable, and the dual of
	\(M\) for \(cE_0\) is \(O_2^{[1/2\pi]}f_1\oplus O_2^{[1/2\pi]}f_2=2M\); so
	\(k(M)=k(\Lambda_2)+1\) and \(M\in\mathcal N(\Lambda_2)\). By Lemma~\ref{lem:dict}(c),
	which holds here, there is an edge from \(v(\Lambda)\) to \(v(\Lambda')\), where
	\(\Lambda'_2=M\), \(\Lambda'_q=\Lambda_q\) for \(q\ne2\) and \(c(\Lambda')=2c\). The
	\(2\)-adic module of \(v(\Lambda')\) is \((M,\pi,2cE_0)\), and in the \(O_2\)-basis
	\(f_1,f_2\) of \(M\), \(2cE_0(x,y)=\Tr\bigl((x_1y_2-x_2y_1)/\pi\bigr)\); by
	Table~\ref{tab:classes} its class is \(\cls O^{+}\).

	Let \(v(\Lambda)\) have class \(\cls O^{+}\). By Table~\ref{tab:classes}, \(\Lambda_2\)
	has an \(O_2\)-basis \(f_1,f_2\) in which
	\(cE_0(x,y)=\Tr\bigl((x_1y_2-x_2y_1)/\pi\bigr)\). Put
	\(M=\frac12R_2f_1\oplus\frac12R_2f_2\). Then
	\(\Lambda_2\subset M\subset\frac12\Lambda_2\), \(M\) is \(\pi\)-stable, and the dual of
	\(M\) for \(cE_0\) is
	\((\frac12R_2)^{[1/\pi]}f_1\oplus(\frac12R_2)^{[1/\pi]}f_2=R_2f_1\oplus R_2f_2=2M\); so
	\(M\in\mathcal N(\Lambda_2)\), and there is an edge from \(v(\Lambda)\) to
	\(v(\Lambda')\) with \(\Lambda'_2=M\) and \(c(\Lambda')=2c\). In the \(R_2\)-basis
	\(\frac12f_1,\frac12f_2\) of \(M\),
	\(2cE_0(x,y)=\frac12\Tr\bigl((x_1y_2-x_2y_1)/\pi\bigr)
	=\Tr\bigl((x_1y_2-x_2y_1)/2\pi\bigr)\), where now \(x_i,y_i\) are the coordinates in this
	basis; so \(v(\Lambda')\) has class \(\cls R^{+}\).
\end{proof}

\begin{proof}[Proof of Theorem~\textup{\ref{thm:main1}(a)}]
	The proof of Proposition~\ref{prop:cosets}(a) uses only
	Lemma~\ref{lem:dict}(a),(c); so it applies here, with \(\mathcal S=\{2\}\) and
	\(\Lambda_*=\Lambda_0=(L_{0,\ell})_\ell\), and the components of \(\cG_p^{+}\) that
	contain a vertex \(v(x\Lambda_0)\), \(x\in\GU(\A_f)\), are in bijection with
	\(\GU(\Q)\backslash\GU(\A_f)/\mathcal HU^{(2)}\), \(U^{(2)}=\prod_{\ell\ne2}U_\ell\).
	These are the components that contain a vertex of class \(\cls R^{+}\): the
	\(2\)-adic module of \(v(x\Lambda_0)\) is isomorphic through \(x_2\) to
	\((L_0,\pi,wE_0)\) with \(w\in\Z_2^{\times}\), of class \(\cls R^{+}\)
	(Lemma~\ref{lem:rescale}); conversely, if \(v(\Lambda)\) has class \(\cls R^{+}\),
	then \(\Lambda_\ell=x_\ell L_{0,\ell}\) for \(\ell\ne2\) with \(x_\ell=1\) for almost
	all \(\ell\) (Lemma~\ref{lem:plusaway}(a)), and the module
	\((\Lambda_2,\pi,c(\Lambda)E_0)\), of class \(\cls R^{+}\), is isomorphic to
	\((L_0,\pi,E_0)\) by Proposition~\ref{prop:tw-class}(b); an isomorphism
	\(L_0\to\Lambda_2\) extends to a \(\K_{+,2}\)-linear automorphism \(x_2\) of \(V_2\)
	with \(E_0(x_2x,x_2y)=c(\Lambda)^{-1}E_0(x,y)\), which lies in \(\GU(\Q_2)\) by the
	remark above; so \(\Lambda=x\Lambda_0\). The group \(G^{1}\) is the group of the elements of
	reduced norm one of \(B\), and \(B\) splits at the places of \(\K_{+}\) above
	\(2\), where \(G^{1}(\Q_2)=\SL_2(\K_{+,2})\) is not compact. By strong approximation
	\cite[Main Theorem~28.5.3]{Voight}, applied with the set of places formed by
	the two real places of \(\K_{+}\) and the places above \(2\), at which \(B\) is
	split, \eqref{eq:SA} holds with \(q_0=2\), and the
	argument of Proposition~\ref{prop:cosets}(b), with \(\mu\) in place of \(\nu\),
	\(\Q_{>0}\backslash\A_f^{\times}\) in place of \(T(\Q)^{+}\backslash T(\A_f)\), and
	Lemma~\ref{lem:pluslocal} in place of the inclusion \(G^{1}(\Q_{q_0})\subset
	\mathcal H_{q_0}\), shows that \(\mu\) induces an injection of this double coset
	space into
	\[
	\mu(\GU(\Q))\backslash\A_f^{\times}\Big/\mu(\mathcal H)\prod_{\ell\ne2}\mu(U_\ell).
	\]
	Every positive rational number is the reduced norm of an element of
	\(B^{\times}\) \cite[Main Theorem~14.7.4]{Voight}, so
	\(\mu(\GU(\Q))=\Q_{>0}\). By Lemmas~\ref{lem:plusaway}(a)
	and~\ref{lem:pluslocal} the subgroup by which we divide contains
	\[
	\Q_{>0}\,\Q_2^{\times}\prod_{\ell\ne2}\Z_\ell^{\times}=\A_f^{\times}.
	\]
	Hence exactly one component contains a vertex of class \(\cls R^{+}\). If
	\(p\equiv3\pmod4\), every vertex is of class \(\cls R^{+}\). If
	\(p\equiv1\pmod4\), the other vertices are of class \(\cls O^{+}\)
	(Proposition~\ref{prop:tw-class}(b)), and each of them has a neighbour of class
	\(\cls R^{+}\) by Lemma~\ref{lem:plusedges}.
\end{proof}

\section{Isogenies of odd degree}\label{sec:odd}

In this section we prove Theorem~\ref{thm:main2} and Corollary~\ref{cor:wrjac}. At
an odd prime \(\ell\ne p\) every vertex is in the non-compact case: the quaternion
algebra of every base point is split at \(\ell\) (\S\ref{ss:quat} and
Section~\ref{sec:plus}), and strong
approximation with respect to \(\{\ell\}\) applies, also to the vertices
anisotropic at \(2\).
Throughout, \(\ell\) is an odd prime with \(\ell\ne p\). Then
\(\ell\nmid2p\), so \(\ell\) is unramified in \(\K\) and in
\(\K_{+}=\Q(\sqrt p)\), and \(R_\ell=O_\ell\) for both signs, because the
discriminant \(4\eps p\) of \(T^{2}-\eps p\) is a unit at \(\ell\).

\emph{Base points.} Let \(\eps=-1\). For a class \(X\) isotropic at \(2\), the base
point \((A_0,\theta_0)\) is hyperbolic at \(2\), as in Section~\ref{sec:iso},
\(L_X\in W_2\) is the lattice of class \(X\) fixed in Appendix~\ref{app:local},
\(U_X=\operatorname{Stab}_{\GU(\Q_2)}(L_X)\) and
\(\Lambda_X=(L_X,(L_{0,q})_{q\ne2})\in W\). For \(X=X_{\mathrm{an}}\) (\(p\not\equiv7\pmod8\)),
the base point is \((A_1,\theta_1)\) of \S\ref{ss:typeB}, with the notation
introduced there: \(L_X=T_2A_1\), \(U_X=U_2\) and \(\Lambda_X=(T_qA_1)_q\). In both
cases \(\nu(U_X)=\Omega_X\times\Z_2^{\times}\) with
\(\Omega_X\subset\K_2^{1}\) given as follows (Lemmas~\ref{lem:nuUX}
and~\ref{lem:typeB}(v)), where \(O_2^{1}=\K_2^{1}\cap O_2^{\times}\),
\(\Omega_R=\{\alpha/\bar\alpha:\alpha\in R_2^{\times}\}\) and
\(\Omega_N=\{\alpha/\bar\alpha:\alpha\in O_2^{\times}\}\): \(\Omega_X=O_2^{1}\) for all \(X\)
if \(p\equiv7\pmod8\); \(\Omega_X=\K_2^{1}\) for \(X=\cls{OO},\cls{RO}\) and
\(\Omega_X=\Omega_R\) for \(X=\cls{RR}_{\mathrm n},\cls{RR}_{\mathrm a}\) if
\(p\equiv3\pmod8\); \(\Omega_X=\Omega_N\) for \(X=\cls N_{\mathrm a}\) and
\(\Omega_X=\K_2^{1}\) for \(X=\cls N_{-},\cls N_{+}\) if \(p\equiv1\pmod4\).
For \(\eps=+1\) the base point is that of Section~\ref{sec:plus}, of class
\(\cls R^{+}\).

\emph{References to earlier proofs.} Several proofs below are proofs of
Sections~\ref{sec:lattices} to~\ref{sec:plus} with \(\ell\) in place of \(2\) and
with further stated substitutions. In such a reference, a variable prime that is
denoted by \(\ell\) in the earlier proof is denoted by \(q\); where it runs over the
primes different from \(2\), \(q\) runs over the primes different from \(\ell\).

\emph{Ideal classes.} Let \(\mathfrak l\) be a prime of \(\mathcal O_\K\) above
\(\ell\). We also write \([\mathfrak l]\) for the class in \(\Pic\) of an id\`ele
whose component at \(\mathfrak l\) is a uniformiser and whose other components are
\(1\); it maps to \([\mathfrak l]\) in \(\Cl(\mathcal O_\K)\). The subgroup
\(\langle[\mathfrak l]\rangle\) does not depend on the choice of \(\mathfrak l\):
in \(\Cl(\mathcal O_\K)\), \([\bar{\mathfrak l}]=[\mathfrak l]^{-1}\), and in \(\Pic\),
\([\mathfrak l][\bar{\mathfrak l}]\) is the class of the id\`ele equal to \(\ell\) at
\(\ell\) and to \(1\) elsewhere, which is the principal id\`ele \(\ell\) times an
element of \(\prod_{q\ne\ell}\Z_q^{\times}\subset\hat R^{\times}\). It is trivial if
\(\ell\) is inert in \(\K\), that is, if \(\leg{-p}{\ell}=-1\).

\subsection{Edges and local counts}\label{ss:odd-edges}

\begin{lemma}\label{lem:oddclass}
	The two end points of an edge of \(\cG_{p,\ell}^{\eps}\) have the same
	\(2\)-adic class.
\end{lemma}

\begin{proof}
	Let there be an edge from \(v\) to \(w\). Write \(v=v(\Lambda)\) with
	\(\Lambda\in W\) (for \(\eps=-1\) take \(v\) as base point; for \(\eps=+1\) see
	Section~\ref{sec:plus}), and \(w=v(\Lambda')\) as in
	Lemma~\ref{lem:dict}(c). The \(2\)-adic classes of \(v\) and \(w\) are
	those of \((\Lambda_2,\pi,c(\Lambda)E_0)\) and
	\((\Lambda_2,\pi,\ell c(\Lambda)E_0)\), modules with the same lattice and the
	same \(\pi\), whose forms differ by the factor \(\ell\in\Z_2^{\times}\); by
	Lemma~\ref{lem:rescale} they have the same class.
\end{proof}

\begin{proposition}\label{prop:oddlocal}
	Let \((L,\pi,E)\) be a polarised \(\ell\)-adic module of sign \(\eps\)
	as in Definition~\ref{def:ladic}. The number
	\(c_\ell\) of the \(\pi\)-stable \(\F_\ell\)-planes in \(L/\ell L\) that are
	Lagrangian for the reduction of \(E\) modulo \(\ell\) is
	\(\ell+3\) if \(\eps=-1\) and \(\leg{-p}{\ell}=1\); \(\ell+1\) if \(\eps=-1\) and
	\(\leg{-p}{\ell}=-1\); \((\ell+1)^{2}\) if \(\eps=+1\) and \(\leg{p}{\ell}=1\); and
	\(\ell^{2}+1\) if \(\eps=+1\) and \(\leg{p}{\ell}=-1\).
\end{proposition}

\begin{proof}
	Let \(\bar L=L/\ell L\), a four-dimensional \(\F_\ell\)-space, and let
	\(\bar e\) be the reduction of \(E\); it is a non-degenerate alternating
	form with \(\bar e(\pi x,y)=\eps\,\bar e(x,\pi y)\), and the characteristic
	polynomial of \(\pi\) on \(\bar L\) is \((T^{2}-\eps p)^{2}\)
	by Definition~\ref{def:ladic}.

	\emph{\(\eps=-1\), \(\leg{-p}{\ell}=1\).} Let \(s\in\F_\ell^{\times}\) with
	\(s^{2}=-p\). As \(\ell\) is odd, \(s\ne-s\), so the minimal polynomial of
	\(\pi\), which divides \((T-s)(T+s)\), is separable, and
	\(\bar L=V_{+}\oplus V_{-}\) with \(V_{\pm}=\ker(\pi\mp s)\), each of
	dimension two by the characteristic polynomial. For \(x,y\in V_{+}\),
	\(s\bar e(x,y)=\bar e(\pi x,y)=-\bar e(x,\pi y)=-s\bar e(x,y)\), so
	\(\bar e=0\) on \(V_{+}\), and likewise on \(V_{-}\); as \(\bar e\) is
	non-degenerate, it pairs \(V_{+}\) and \(V_{-}\) perfectly. A \(\pi\)-stable
	plane \(P\) is \((P\cap V_{+})\oplus(P\cap V_{-})\). The Lagrangian ones are
	\(V_{+}\), \(V_{-}\), and the planes \(\langle a\rangle\oplus\langle b\rangle\)
	with \(a\in V_{+}\), \(b\in V_{-}\) and \(\bar e(a,b)=0\); for each of the
	\(\ell+1\) lines \(\langle a\rangle\subset V_{+}\) there is exactly one such
	\(\langle b\rangle\), the line \(V_{-}\cap a^{\perp}\). So \(c_\ell=\ell+3\).

	\emph{\(\eps=-1\), \(\leg{-p}{\ell}=-1\).} Here \(\F_\ell[\pi]\cong\F_{\ell^{2}}\),
	and \(\bar L\) is a two-dimensional \(\F_{\ell^{2}}\)-space, whose
	\(\pi\)-stable \(\F_\ell\)-planes are its \(\ell^{2}+1\) lines over
	\(\F_{\ell^{2}}\). For \(\alpha=a+b\pi\), \(\beta=c+d\pi\) with
	\(a,b,c,d\in\F_\ell\), and \(x\in\bar L\),
	\(\bar e(\alpha x,\beta x)=(ad-bc)\,\bar e(x,\pi x)\), because
	\(\bar e(x,x)=\bar e(\pi x,\pi x)=0\) and \(\bar e(\pi x,x)=-\bar e(x,\pi x)\). So
	the line \(\F_{\ell^{2}}x\) is Lagrangian if and only if
	\(\bar e(x,\pi x)=0\). By Lemma~\ref{lem:herm},
	\(E(x,\pi x)=-H(x,x)\), where \(H\) is the Hermitian form of \(L\), which is
	\(O_\ell\)-valued and unimodular on \(L\); as \(L\) is free over \(O_\ell\)
	by Lemma~\ref{lem:otherprimes}(a), it has an \(O_\ell\)-basis \(e_1,e_2\) in which
	\(H=\langle1,1\rangle\) by the same lemma.
	Hence, for \(x=x_1e_1+x_2e_2\) with \(x_i\in\F_{\ell^{2}}\),
	\(\bar e(x,\pi x)=-(\Nm(x_1)+\Nm(x_2))\), with the norm \(\Nm\) of
	\(\F_{\ell^{2}}/\F_\ell\). The line spanned by \(e_1\) is not Lagrangian, and
	the other lines are spanned by the vectors \(x_1e_1+e_2\); such a line is
	Lagrangian if and only if \(\Nm(x_1)=-1\). As the norm
	\(\F_{\ell^{2}}^{\times}\to\F_\ell^{\times}\) is surjective with kernel of order
	\(\ell+1\), we get \(c_\ell=\ell+1\).

	\emph{\(\eps=+1\), \(\leg p\ell=1\).} Let \(s\in\F_\ell^{\times}\) with
	\(s^{2}=p\); as before \(\bar L=V_{+}\oplus V_{-}\), \(V_{\pm}=\ker(\pi\mp s)\),
	both of dimension two. For \(x\in V_{+}\), \(y\in V_{-}\),
	\(s\bar e(x,y)=\bar e(\pi x,y)=\bar e(x,\pi y)=-s\bar e(x,y)\), so
	\(V_{+}\perp V_{-}\) and \(\bar e\) is non-degenerate on each of them. Hence
	\(V_{+}\) and \(V_{-}\) are not isotropic, while every plane
	\(\langle a\rangle\oplus\langle b\rangle\) with \(a\in V_{+}\), \(b\in V_{-}\) is.
	So \(c_\ell=(\ell+1)^{2}\).

	\emph{\(\eps=+1\), \(\leg p\ell=-1\).} The \(\pi\)-stable planes are the
	\(\ell^{2}+1\) lines over \(\F_\ell[\pi]\cong\F_{\ell^{2}}\). Here
	\(\bar e(x,\pi x)=\bar e(\pi x,x)=-\bar e(x,\pi x)\), so \(\bar e(x,\pi x)=0\),
	and, as in the second case, every line is Lagrangian:
	\(c_\ell=\ell^{2}+1\).
\end{proof}

\subsection{The local graph at \texorpdfstring{$\ell$}{l}}\label{ss:odd-local}

Let \(\eps=-1\) and let \((A_0,\theta_0)\in\cA_{-1}\) be any base point. Put
\(L_*=T_\ell A_0\subset V_\ell\); by Lemma~\ref{lem:otherprimes}(a) it has an
\(O_\ell\)-basis \(f_1,f_2\) that is hyperbolic for \(H_0\). Let
\(\Gamma_\ell\) be the graph of \S\ref{sec:local}, \(C_\ell=C_\ell(L_*)\) and
\(\mathcal H_\ell=\mathcal H_\ell(L_*)\); it contains \(U_\ell=\operatorname{Stab}(L_*)\).
Let \(G^{1}(\Q_\ell)=\ker\nu\).

\begin{lemma}\label{lem:oddlocalgraph}
	\(\mathcal H_\ell\) contains \(G^{1}(\Q_\ell)\), and
	\(\nu(\mathcal H_\ell)=T(\Q_\ell)\).
\end{lemma}

\begin{proof}
	The proofs of Lemmas~\ref{lem:steps}(i),(iii), \ref{lem:SU} and~\ref{lem:nuH}
	apply with \(\ell\), \(\ell^{-1}\), \(\ell^{-2}\), \(\ell^{2}\), \(O_\ell\), \(f_1,f_2\),
	\(L_*\), \(\Gamma_\ell\), \(C_\ell\), \(\mathcal H_\ell\), \(U_\ell\), \(O_\ell^{1}\) in place
	of \(2\), \(\frac12\), \(\frac14\), \(4\), \(R_2\) and \(O_2\), \(e,f\), \(L_0\) and \(M_0\),
	\(\Gamma\), \(C\), \(\mathcal H\), the stabiliser of \(M_0\), \(\K_2^{1,0}\); so
	\(\delta=\diag(\ell^{-1},1)\), \(\tau=\ell^{-1}\diag(\ell^{-1},\ell)\), and \(t=(\ell,1)\) in the
	split case. In particular, in the basis \(f_1,f_2\), \(G^{1}(\Q_\ell)\) is generated by
	\(u(z)=\bigl(\begin{smallmatrix}1&z\pi\\0&1\end{smallmatrix}\bigr)\) and
	\(u'(z)=\bigl(\begin{smallmatrix}1&0\\ z\pi^{-1}&1\end{smallmatrix}\bigr)\),
	\(z\in\Q_\ell\), which preserve \(L_*\) for \(z\in\Z_\ell\), and
	\(\tau u(z)\tau^{-1}=u(z/\ell^{2})\), \(\tau^{-1}u'(z)\tau=u'(z/\ell^{2})\).
	They use the following facts, which hold at \(\ell\). With
	\(c_\pi(a+b\pi)=b\) for \(a,b\in\Q_\ell\) we have \(E_0=c_\pi\circ H_0\)
	by Lemma~\ref{lem:herm}, and \(O_\ell^{\sharp}=\{z\in\K_\ell:c_\pi(zO_\ell)\subset
	\Z_\ell\}=O_\ell\), because \(c_\pi(z)=b\), \(c_\pi(z\pi)=a\) and
	\(O_\ell=\Z_\ell+\Z_\ell\pi\); so \eqref{eq:dualab} holds in the basis \(f_1,f_2\)
	for \(\mathfrak a,\mathfrak b\in\{\ell^{n}O_\ell:n\in\Z\}\). The elements
	\(z\in\K_\ell\) with \(\bar z=-z\) are those of \(\Q_\ell\pi\), also when
	\(\K_\ell=\Q_\ell\times\Q_\ell\), where \(\pi=(s,-s)\) with \(s\ne0\) and the
	conjugation exchanges the factors; and \(\pi^{-1}=-\pi/p\in O_\ell\). Every
	lattice in \(W_\ell\) is an \(O_\ell\)-module, as \(R_\ell=O_\ell\), so \(L_*\) can
	play the role of \(M_0\) (Lemma~\ref{lem:steps}(ii) is not needed), and
	\(t^{-1}=\bar t/\ell\in\ell^{-1}O_\ell\). Every element of \(O_\ell^{1}\) is
	\(y/\bar y\) with \(y\in O_\ell^{\times}\) (Lemma~\ref{lem:away}(a)).
	Finally, \(\ell\) is unramified in \(\K\): if \(\ell\) is inert, then
	\(\K_\ell^{1}=O_\ell^{1}\), and if \(\ell\) splits, then \(O_\ell=\Z_\ell\times\Z_\ell\),
	\(\Nm(t)=\ell\), and \(\K_\ell^{1}\) is generated by \(\bar t/t\) and \(O_\ell^{1}\).
\end{proof}

\subsection{From the torus to class groups}\label{ss:odd-classgroup}

\begin{lemma}\label{lem:oddclassgroup}
	\begin{enumerate}[label=\textup{(\alph*)},leftmargin=*]
		\item We have \(\vartheta_2^{-1}(\K_2^{1})=\K_2^{\times}\),
		\(\vartheta_2^{-1}(\Omega_N)=\Q_2^{\times}O_2^{\times}\) and
		\(\vartheta_2^{-1}(\Omega_R)=\Q_2^{\times}R_2^{\times}\); if \(p\equiv7\pmod8\),
		then \(\vartheta_2^{-1}(O_2^{1})=\Q_2^{\times}O_2^{\times}\).
		\item Let \(\mathcal S'\) be a non-empty finite set of odd primes different
		from \(p\), \(G_{\mathcal S'}\subset\Pic\) the subgroup generated by the classes
		of the primes of \(\mathcal O_\K\) above the elements of \(\mathcal S'\), and
		\(\bar G_{\mathcal S'}\) its image in \(\Cl(\mathcal O_\K)\). The group on the left
		of Lemma~\textup{\ref{lem:classgroup}} is
		\(\Cl(\mathcal O_\K)/\langle[\mathfrak q]:\mathfrak q\mid2\rangle\bar G_{\mathcal S'}\)
		if \(\Omega=\K_2^{1}\); it is \(\Cl(\mathcal O_\K)/\bar G_{\mathcal S'}\) if
		\(\Omega=O_2^{1}\) and \(p\equiv7\pmod8\), and if \(\Omega=\Omega_N\) and
		\(p\equiv1\pmod4\); and it is \(\Pic/G_{\mathcal S'}\) if \(\Omega=\Omega_R\) and
		\(p\equiv3\pmod8\).
	\end{enumerate}
\end{lemma}

\begin{proof}
	(a) The first assertion is clear. If \(p\equiv7\pmod8\), then
	\(\K_2=\Q_2\times\Q_2\), and \(a=(x,y)\) has \(a/\bar a=(x/y,y/x)\), which lies in
	\(O_2^{1}\) if and only if \(v_2(x)=v_2(y)\), that is, if and only if
	\(a\in\Q_2^{\times}O_2^{\times}\). If \(\Omega=\{\alpha/\bar\alpha:\alpha\in A\}\) for a
	subgroup \(A\) of \(\K_2^{\times}\), then \(a/\bar a=\alpha/\bar\alpha\) if and only
	if \(a/\alpha\) is fixed by the conjugation, that is, \(a\in\Q_2^{\times}\alpha\); so
	\(\vartheta_2^{-1}(\Omega)=\Q_2^{\times}A\). Apply this to \(A=O_2^{\times}\) and
	\(A=R_2^{\times}\).

	(b) If \(\vartheta_2^{-1}(\Omega)\supset O_2^{\times}\), the group is the quotient of
	\(\Cl(\mathcal O_\K)=\A_{\K,f}^{\times}/\K^{\times}\prod_qO_q^{\times}\) by the images
	of the \(\K_\ell^{\times}\), \(\ell\in\mathcal S'\), of \(\K_p^{\times}\) and of
	\(\vartheta_2^{-1}(\Omega)\): the classes of the primes above the elements of
	\(\mathcal S'\), which generate \(\bar G_{\mathcal S'}\); the class of the prime
	\((\sqrt{-p})\) above \(p\), which is trivial; and the classes of the primes above
	\(2\) if \(\vartheta_2^{-1}(\Omega)=\K_2^{\times}\), resp.\ the class of \((2)\), which is
	trivial, if \(\vartheta_2^{-1}(\Omega)=\Q_2^{\times}O_2^{\times}\). If \(p\equiv3\pmod8\)
	and \(\vartheta_2^{-1}(\Omega)=\Q_2^{\times}R_2^{\times}\), the group is the quotient of
	\(\Pic=\A_{\K,f}^{\times}/\K^{\times}\prod_qR_q^{\times}\) (recall \(R_q=O_q\) for odd
	\(q\)) by the images of \(\Q_2^{\times}\), \(\K_p^{\times}\) and the \(\K_\ell^{\times}\),
	\(\ell\in\mathcal S'\). The image of \(\Q_2^{\times}\) is trivial, because the id\`ele
	equal to \(2\) at \(2\) and to \(1\) elsewhere is the principal id\`ele \(2\) times
	an element of \(\prod_{q\ne2}\Z_q^{\times}\); that of
	\(\K_p^{\times}=\pi^{\Z}O_p^{\times}\) is trivial by Lemma~\ref{lem:picker}(b); and
	that of \(\K_\ell^{\times}\), which is generated by the uniformisers at the primes
	above \(\ell\) and by \(O_\ell^{\times}=R_\ell^{\times}\), is generated by the classes of
	the primes above \(\ell\).
\end{proof}

\subsection{Proof of Theorem~\texorpdfstring{\ref{thm:main2}}{2}}\label{ss:odd-proofs}

\begin{proof}[Proof of Theorem~\textup{\ref{thm:main2}(a)}]
	The first assertion is Lemma~\ref{lem:oddclass}. For the opposite edge, apply
	Lemma~\ref{lem:dict}(c), for \(\eps=-1\) with the starting point of the edge as
	base point, for \(\eps=+1\) with the base point of Section~\ref{sec:plus}, of
	which every vertex is a \(v(\Lambda)\). By Lemma~\ref{lem:dict}(c) and its proof,
	the edges that start at a vertex \((A,\theta)\) correspond to the
	\(\pi_A\)-stable subgroups of order \(\ell^{2}\) of \(A[\ell]\cong T_\ell A/\ell T_\ell A\)
	that are isotropic for the reduction of \(E_\theta\), that is, to the planes of
	Proposition~\ref{prop:oddlocal} for the polarised \(\ell\)-adic module
	\(T_\ell(A,\theta)\), see Lemma~\ref{lem:Aeps}(a); this gives the number of edges.
\end{proof}

\begin{proof}[Proof of Theorem~\textup{\ref{thm:main2}(b)}]
	We begin by showing that the vertices of class \(X\) are the
	\(v(x\Lambda_X)\), \(x\in\GU(\A_f)\). If \(X=X_{\mathrm{an}}\), the vertices of
	class \(X\) are those anisotropic at \(2\) (Lemma~\ref{lem:classes}), and this is
	Proposition~\ref{prop:anisocosets}(a). Let \(X\) be isotropic at \(2\). A vertex of
	class \(X\) is isotropic at \(2\) (Lemma~\ref{lem:classes}), so it is
	\(v(\Lambda)\) with \(\Lambda\in W\) (Lemma~\ref{lem:X0}); for \(q\ne2\),
	\(\Lambda_q=x_qL_{0,q}\) with \(x_q\in\GU(\Q_q)\), and \(x_q=1\) when
	\(\Lambda_q=L_{0,q}\) (Lemma~\ref{lem:away}); and \(\Lambda_2\) has class \(X\), so
	\(\Lambda_2=x_2L_X\) with \(x_2\in\GU(\Q_2)\) (Lemma~\ref{lem:orbits2}). So
	\(\Lambda=x\Lambda_X\). Conversely \(v(x\Lambda_X)\) has class \(X\) by
	Lemma~\ref{lem:orbits2}.

	Next we determine the components that contain a vertex of class \(X\). By
	Lemma~\ref{lem:oddclass}, they consist of vertices of class \(X\). By the first
	part of the proof and Proposition~\ref{prop:cosets}(a) with \(\mathcal S=\{\ell\}\) and
	\(\Lambda_*=\Lambda_X\), they are in bijection with
	\(\GU(\Q)\backslash\GU(\A_f)/\mathcal U_{\{\ell\}}\), where
	\(\mathcal U_{\{\ell\}}=\mathcal H_\ell\times U_X\times\prod_{q\ne2,\ell}U_q\) and
	\(\mathcal H_\ell\) is the group of \S\ref{ss:odd-local} for the base point used.
	Proposition~\ref{prop:cosets}(b) applies with \(q_0=\ell\): \(\nu(\GU(\Q))=T(\Q)^{+}\)
	and \(\nu(\GU(\A_f))=T(\A_f)\) (\S\ref{sec:count} and \S\ref{ss:typeB}),
	\(\Bq\), resp.\ \(\Bq'\), is split at \(\ell\) (\S\ref{ss:quat}), and
	\(G^{1}(\Q_\ell)\subset\mathcal H_\ell\) (Lemma~\ref{lem:oddlocalgraph}). All the groups
	involved are products of a subgroup of \(\K_\bullet^{1}\) and a subgroup of
	\(\Q_\bullet^{\times}\): \(T(\Q)^{+}=\K^{1}\times\Q_{>0}\);
	\(\nu(U_X)=\Omega_X\times\Z_2^{\times}\); \(\nu(\mathcal H_\ell)=T(\Q_\ell)\)
	(Lemma~\ref{lem:oddlocalgraph}); \(\nu(U_q)=O_q^{1}\times\Z_q^{\times}\) for
	\(q\nmid2p\ell\) and \(\nu(U_p)=\K_p^{1}\times\Z_p^{\times}\) (Lemmas~\ref{lem:away}
	and~\ref{lem:typeB}(iii),(iv)). So the target of Proposition~\ref{prop:cosets}(b)
	is the product of
	\[
	\K^{1}\backslash\A^{1}_{\K,f}\Big/\Omega_X\,\K_\ell^{1}\prod_{q\ne2,\ell}O_q^{1}
	\qquad\text{and}\qquad
	\Q_{>0}\backslash\A_f^{\times}\Big/\Z_2^{\times}\Q_\ell^{\times}
	\prod_{q\ne2,\ell}\Z_q^{\times},
	\]
	and the second set has one element, because
	\(\A_f^{\times}=\Q_{>0}\hat\Z^{\times}\). By Lemma~\ref{lem:classgroup} with
	\(\mathcal S'=\{\ell\}\) and Lemma~\ref{lem:oddclassgroup}, and as
	\(G_{\{\ell\}}=\langle[\mathfrak l]\rangle\), the first set is
	\(\Cl(\mathcal O_\K)/\langle[\mathfrak l]\rangle\) if \(\Omega_X=O_2^{1}\)
	(\(p\equiv7\pmod8\)) or \(\Omega_X=\Omega_N\); it is
	\(\Cl(\mathcal O_\K)/\langle[\mathfrak q]:\mathfrak q\mid2\ell\rangle=
	\Cl(\mathcal O_\K)/\langle[\mathfrak l]\rangle\) if \(p\equiv3\pmod8\) and
	\(\Omega_X=\K_2^{1}\), as the prime above \(2\) is \((2)\); it is
	\(\Pic/\langle[\mathfrak l]\rangle\) if \(\Omega_X=\Omega_R\); and it is
	\(\Cl(\mathcal O_\K)/\langle[\mathfrak p_2],[\mathfrak l]\rangle\) if
	\(p\equiv1\pmod4\) and \(\Omega_X=\K_2^{1}\). In each case this is
	\(G_X/\langle[\mathfrak l]\rangle\).

	It remains to prove the assertions on the action of \(\Pic\). By
	Proposition~\ref{prop:picaction}, \(\Pic\) acts on the
	vertices by automorphisms of \(\cG_{p,\ell}^{-}\) that preserve the \(2\)-adic
	classes and the automorphism groups. For \(a\in\A_{\K,f}^{\times}\), the component
	of \(v(ax\Lambda_X)\) corresponds to \(\nu(a)\nu(x)\), with
	\(\nu(a)=(\vartheta(a),\Nm(a))\); as \(\vartheta\colon\A_{\K,f}^{\times}\to\A^{1}_{\K,f}\)
	is surjective (Lemma~\ref{lem:classgroup}) and the second set above has
	one element, the action is transitive on the components of class \(X\). An
	automorphism of the graph that maps one component onto another is an
	isomorphism between them which preserves the orders of the automorphism groups
	of the vertices, hence the masses.
\end{proof}

\begin{proof}[Proof of Theorem~\textup{\ref{thm:main2}(c)}]
	\emph{Vertices isotropic at~\(2\).} Use the base point hyperbolic at \(2\) and
	Proposition~\ref{prop:cosets} with \(\mathcal S=\{2,\ell\}\) and
	\(\Lambda_*=\Lambda_0\), so that
	\(\mathcal U_{\mathcal S}=\mathcal H\times\mathcal H_\ell\times\prod_{q\ne2,\ell}U_q\).
	The vertices \(v(x\Lambda_0)\) are the vertices hyperbolic at \(2\)
	(Lemma~\ref{lem:hypvertices}), the vertices isotropic at \(2\)
	form a union of components of \(\cG_p^{-}\cup\cG_{p,\ell}^{-}\)
	(Lemma~\ref{lem:X0}), and each of them is joined to a vertex hyperbolic at \(2\)
	by \((2,2)\)-edges (Lemma~\ref{lem:hyppath}(d)). So these components are in
	bijection with \(\GU(\Q)\backslash\GU(\A_f)/\mathcal U_{\mathcal S}\).
	Proposition~\ref{prop:cosets}(b) applies with \(q_0=\ell\) (\S\ref{sec:count},
	\S\ref{ss:quat} and Lemma~\ref{lem:oddlocalgraph}), and
	\(\nu(\mathcal U_{\mathcal S})\) is the product of \(\K_2^{1}\times\Q_2^{\times}\)
	(Lemma~\ref{lem:nuH}), \(T(\Q_\ell)\) and the \(\nu(U_q)\). As in the proof of (b),
	the target is
	\(\K^{1}\backslash\A^{1}_{\K,f}/\K_2^{1}\K_\ell^{1}\prod_{q\ne2,\ell}O_q^{1}\), that
	is, \(\Cl(\mathcal O_\K)/\langle[\mathfrak q]:\mathfrak q\mid2\ell\rangle\) by
	Lemmas~\ref{lem:classgroup} and~\ref{lem:oddclassgroup}(b) with
	\(\Omega=\K_2^{1}\).

	\emph{Vertices anisotropic at~\(2\).} Let \(p\not\equiv7\pmod8\), and use the base
	point \((A_1,\theta_1)\) and Proposition~\ref{prop:cosets} with
	\(\mathcal S=\{2,\ell\}\) and \(\Lambda_*=\Lambda_{X_{\mathrm{an}}}\). By
	Lemma~\ref{lem:anisolocal}(d), \(\mathcal H_2(T_2A_1)=\GU(\Q_2)\). The vertices
	\(v(x\Lambda_{X_{\mathrm{an}}})\) are all the vertices anisotropic at \(2\)
	(Proposition~\ref{prop:anisocosets}(a)), and they form a union of components of \(\cG_p^{-}\cup\cG_{p,\ell}^{-}\) (Lemma~\ref{lem:X0}).
	Proposition~\ref{prop:cosets}(b) applies with \(q_0=\ell\)
	(Lemma~\ref{lem:typeB}(ii),(iii), \S\ref{ss:quat} and
	Lemma~\ref{lem:oddlocalgraph}), and
	\(\nu(\mathcal U_{\mathcal S})\) is the product of \(T(\Q_2)\)
	(Lemma~\ref{lem:typeB}(ii)), \(T(\Q_\ell)\) and the \(\nu(U_q)\). As in the proof
	of (b), the target is the set
	\[
	\K^{1}\backslash\A^{1}_{\K,f}/\K_2^{1}\K_\ell^{1}\prod_{q\ne2,\ell}O_q^{1},
	\]
	which
	is also the set obtained in the proof of (b) for \(X=X_{\mathrm{an}}\), since
	\(\Omega_{X_{\mathrm{an}}}=\K_2^{1}\); it has
	\(\#\Cl(\mathcal O_\K)/\langle[\mathfrak q]:\mathfrak q\mid2\ell\rangle\) elements.
	So the vertices anisotropic at \(2\) form as many components of
	\(\cG_p^{-}\cup\cG_{p,\ell}^{-}\) as of \(\cG_{p,\ell}^{-}\). Every component of the
	union is a union of components of \(\cG_{p,\ell}^{-}\); hence the two sets of
	components coincide.
\end{proof}

\begin{proof}[Proof of Theorem~\textup{\ref{thm:main2}(d)}]
	We use the base point of class \(\cls R^{+}\) and the notation of
	Section~\ref{sec:plus}: \(\mu=\nrd\), \(G^{1}=\ker\mu\), and
	\(U_q=\operatorname{Stab}(L_{0,q})\). By Lemma~\ref{lem:oddclass} the vertices of
	a \(2\)-adic class form a union of components. Let \(X\) be \(\cls R^{+}\) or, if
	\(p\equiv1\pmod4\), \(\cls O^{+}\). The class \(X\) is not empty: the Weil
	restrictions, which exist (Section~\ref{sec:plus}), have class \(\cls R^{+}\) by
	Proposition~\ref{prop:tw-prodwr}(b), and if
	\(p\equiv1\pmod4\), every vertex of class \(\cls R^{+}\) has a
	\((2,2)\)-neighbour of class \(\cls O^{+}\) by Lemma~\ref{lem:plusedges}.

	We first describe the vertices of class \(X\) by lattices at \(2\). Fix a
	lattice \(L_X\in W_2\) such that the module
	\((L_X,\pi,2^{k(L_X)}E_0)\) has class \(X\), let \(U_X\) be its stabiliser in
	\(\GU(\Q_2)\), and put \(\Lambda_X=(L_X,(L_{0,q})_{q\ne2})\). The class of a
	vertex \(v(\Lambda)\) is that of \((\Lambda_2,\pi,c(\Lambda)E_0)\), and
	\(c(\Lambda)\in2^{k(\Lambda_2)}\Z_2^{\times}\); so, by Lemmas~\ref{lem:rescale}
	and~\ref{lem:plusaway}(b), \(v(\Lambda)\) has class \(X\) if and only if
	\(\Lambda_2\in\GU(\Q_2)L_X\). By
	Section~\ref{sec:plus} every vertex is \(v(\Lambda)\) with \(\Lambda\in W\), and by
	Lemma~\ref{lem:plusaway}(a), \(\Lambda_q=x_qL_{0,q}\) for \(q\ne2\), with \(x_q=1\) for
	almost all \(q\). So the vertices of class \(X\) are the \(v(x\Lambda_X)\),
	\(x\in\GU(\A_f)\).

	Next, the multipliers of the stabilisers contain the local units. By
	Lemma~\ref{lem:sympl}, \(L_X\) has
	a basis over \(R_2\) or \(O_2\) in which \(\Psi=\gamma\det\) for some
	\(\gamma\in \K_{+,2}^{\times}\); in this basis
	\(\diag(c,1)\) with \(c\in\Z_2^{\times}\) preserves \(L_X\) and has \(\mu=c\). So
	\(\mu(U_X)\supset\Z_2^{\times}\); and \(\mu(U_q)\supset\Z_q^{\times}\) for \(q\ne2\)
	by Lemma~\ref{lem:plusaway}(a).

	We now turn to the local graph at \(\ell\). By Lemmas~\ref{lem:otherprimes}(a)
	and~\ref{lem:sympl},
	\(L_{0,\ell}\) has an \(O_\ell\)-basis \(e_1,e_2\) in which \(\Psi=\det\), because
	\(O_\ell^{\vee}=(2\pi)^{-1}O_\ell=O_\ell\), as \(2\pi\in O_\ell^{\times}\). So
	\(E_0(x,y)=\Tr(x_1y_2-x_2y_1)\), and \eqref{eq:dualplus} holds at \(\ell\) for
	\(O_\ell\)-lattices \(\mathfrak a,\mathfrak b\subset \K_{+,\ell}\), with
	\(\mathfrak a^{\star}=\{z\in \K_{+,\ell}:\Tr(z\mathfrak a)\subset\Z_\ell\}\) and
	\(O_\ell^{\star}=O_\ell\) in place of \(R_2^{\star}=R_2\). Let
	\(\mathcal H_\ell=\mathcal H_\ell(L_{0,\ell})\) (\S\ref{sec:local}). The proof of
	Lemma~\ref{lem:pluslocal}, with \(\ell\), \(\ell^{-1}\), \(\ell^{-2}\), \(\ell^{2}\),
	\(O_\ell\), \(L_{0,\ell}\), \(\K_{+,\ell}=\K_{+}\otimes\Q_\ell\) in place of \(2\), \(\frac12\),
	\(\frac14\), \(4\), \(R_2\), \(L_0\), \(\K_{+,2}\) (so that \(\delta=\diag(\ell^{-1},1)\) and
	\(\tau=\ell^{-1}\diag(\ell^{-1},\ell)\)), shows that \(G^{1}(\Q_\ell)=\SL_2(\K_{+,\ell})\) is contained
	in \(\mathcal H_\ell\) and that \(\mu(\mathcal H_\ell)=\Q_\ell^{\times}\): in the basis
	\(e_1,e_2\), \(\SL_2(\K_{+,\ell})\) is generated by
	\(u(s)=\bigl(\begin{smallmatrix}1&s\\0&1\end{smallmatrix}\bigr)\) and
	\(u'(s)=\bigl(\begin{smallmatrix}1&0\\ s&1\end{smallmatrix}\bigr)\),
	\(s\in\K_{+,\ell}\), which preserve \(L_{0,\ell}\) for \(s\in O_\ell\), and
	\(\tau u(s)\tau^{-1}=u(s/\ell^{2})\), \(\tau^{-1}u'(s)\tau=u'(s/\ell^{2})\).

	Finally we count the components of class \(X\).
	Proposition~\ref{prop:cosets}(a), whose proof applies for
	\(\eps=+1\) (proof of Theorem~\ref{thm:main1}(a)), with \(\mathcal S=\{\ell\}\) and
	\(\Lambda_*=\Lambda_X\), and the argument of Proposition~\ref{prop:cosets}(b), with
	\(\mu\) in place of \(\nu\) and \(\Q_{>0}\backslash\A_f^{\times}\) in place of
	\(T(\Q)^{+}\backslash T(\A_f)\), show that the components of class \(X\) are in
	bijection with \(\GU(\Q)\backslash\GU(\A_f)/\mathcal H_\ell U_X\prod_{q\ne2,\ell}U_q\),
	and that \(\mu\) induces an injection of this set into
	\[
	\Q_{>0}\backslash\A_f^{\times}\Big/\mu(U_X)\,\Q_\ell^{\times}\prod_{q\ne2,\ell}
	\mu(U_q).
	\]
	As in the proof of Theorem~\ref{thm:main1}(a), the injectivity uses
	\(\mu(\GU(\Q))=\Q_{>0}\) \cite[Main Theorem~14.7.4]{Voight}, the inclusion of the
	normal subgroup \(G^{1}(\Q_\ell)\) in \(\mathcal H_\ell\), and strong approximation
	\cite[Main Theorem~28.5.3]{Voight} for the group of the elements of reduced
	norm one of \(B\), now with the set of places formed by the two real places of
	\(\K_{+}\) and the places above \(\ell\), at which \(B\) is split because it is
	ramified only at the real places. By what we have shown, the subgroup by which
	we divide contains \(\Q_{>0}\hat\Z^{\times}=\A_f^{\times}\), so the set has one
	element, and the vertices of class \(X\) form one component.
\end{proof}

\begin{proof}[Proof of Theorem~\textup{\ref{thm:main2}(e)}]
	Replace \(\{\ell\}\) by \(S\) in the proof of (b), and \(\{2,\ell\}\) by
	\(\{2\}\cup S\) in the proof of (c). Lemma~\ref{lem:oddlocalgraph} holds for each
	\(\ell\in S\); Proposition~\ref{prop:cosets} applies with \(q_0\) any element of
	\(S\), which exists because \(S\) is not empty; and Lemma~\ref{lem:classgroup}
	and Lemma~\ref{lem:oddclassgroup}(b) apply with \(\mathcal S'=S\). With these
	changes the proofs of (b) and (c) apply.
\end{proof}

\subsection{Consequences}\label{ss:odd-cor}

\begin{corollary}\label{cor:connect}
	Let \(S\) be a non-empty finite set of odd primes different from \(p\)
	such that the classes of the primes of \(\mathcal O_\K\) above the elements
	of \(S\) generate \(Y_p=\Cl(\mathcal O_\K)/\langle[\mathfrak q]:\mathfrak q\mid2\rangle\).
	\begin{enumerate}[label=\textup{(\arabic*)},leftmargin=*]
		\item The vertices isotropic at~\(2\) are connected in
		\(\cG_p^{-}\cup\bigcup_{\ell\in S}\cG_{p,\ell}^{-}\).
		\item The vertices anisotropic at~\(2\) are connected already in
		\(\bigcup_{\ell\in S}\cG_{p,\ell}^{-}\).
		\item The graph \(\cG_p^{-}\cup\bigcup_{\ell\in S}\cG_{p,\ell}^{-}\) is
		connected if \(p\equiv7\pmod8\), and has exactly two components, the
		set of the vertices isotropic at~\(2\) and that of the vertices anisotropic
		at~\(2\), otherwise.
	\end{enumerate}
	Such a set \(S\) exists: one can take the odd primes \(\ell\) that split in
	\(\K\) and satisfy \(\ell\le\sqrt{\lvert d_\K\rvert/3}\), where \(d_\K\) is
	the discriminant of \(\K\), together with one further odd prime
	\(\ell\ne p\) if there is no such prime. Moreover, for a \(2\)-adic class
	\(X\) and a non-empty finite set \(S\) of odd primes different from \(p\),
	the graphs \(\cG_{p,\ell}^{-}\), \(\ell\in S\), connect all vertices of
	class \(X\) if and only if the images in \(G_X\) of the classes of the
	primes above the elements of \(S\) generate \(G_X\).
\end{corollary}

\begin{proof}
	By Theorem~\ref{thm:main2}(c),(e), the graph
	\(\cG_p^{-}\cup\bigcup_{\ell\in S}\cG_{p,\ell}^{-}\) has
	\(\#\Cl(\mathcal O_\K)/\langle[\mathfrak q]:\mathfrak q\mid2,\text{ or }
	\mathfrak q\mid\ell\text{ with }\ell\in S\rangle\) components on the vertices
	isotropic at~\(2\), and as many on the vertices anisotropic at~\(2\), where they
	are the components of \(\bigcup_{\ell\in S}\cG_{p,\ell}^{-}\). By the hypothesis on
	\(S\) this number is \(1\), which proves (1) and (2). If \(p\equiv7\pmod8\) there
	are no vertices anisotropic at~\(2\) (Lemma~\ref{lem:classes}). Otherwise both sets
	of vertices are not empty (the Weil restrictions are isotropic at~\(2\), and the
	class \(X_{\mathrm{an}}\) is not empty, \S\ref{ss:typeB}), and no edge joins them
	(Lemma~\ref{lem:X0}). This proves (3).

	We now prove that a set \(S\) as stated exists. For this we show that every
	ideal class of \(\mathcal O_\K\) contains an integral ideal of norm at most
	\(\sqrt{\lvert d_\K\rvert/3}\). Let \(\mathfrak b\) be an integral ideal in
	the inverse class, and embed \(\K\) in \(\mathbb C\); then \(\mathfrak b\) is a
	lattice in \(\mathbb C\) of covolume \(\Nm(\mathfrak b)\sqrt{\lvert d_\K\rvert}/2\).
	Let \(\alpha\in\mathfrak b\smallsetminus\{0\}\) have minimal absolute value. Then
	\(\alpha\) is not of the form \(n\beta\) with \(\beta\in\mathfrak b\) and \(n\ge2\), so
	\(\mathfrak b=\Z\alpha+\Z\beta\) for some \(\beta\), and replacing \(\beta\) by
	\(\beta-k\alpha\), \(k\in\Z\), we may assume
	\(\lvert\operatorname{Re}(\beta/\alpha)\rvert\le1/2\). As
	\(\lvert\beta\rvert\ge\lvert\alpha\rvert\), we get
	\(\lvert\operatorname{Im}(\beta/\alpha)\rvert\ge\sqrt3/2\), and the covolume of
	\(\mathfrak b\) is \(\lvert\operatorname{Im}(\bar\alpha\beta)\rvert=
	\lvert\alpha\rvert^{2}\lvert\operatorname{Im}(\beta/\alpha)\rvert\ge
	(\sqrt3/2)\lvert\alpha\rvert^{2}\). Hence
	\(\Nm(\alpha)=\lvert\alpha\rvert^{2}\le\Nm(\mathfrak b)\sqrt{\lvert d_\K\rvert/3}\),
	and \(\mathfrak a=\alpha\mathfrak b^{-1}\) is an integral ideal in the given class
	with \(\Nm(\mathfrak a)=\Nm(\alpha)/\Nm(\mathfrak b)\le\sqrt{\lvert d_\K\rvert/3}\).
	The prime factors of \(\mathfrak a\) have norm at most
	\(\sqrt{\lvert d_\K\rvert/3}\). A prime of \(\mathcal O_\K\) above an inert prime
	\(q\) is \((q)\), the prime above \(p\) is \((\sqrt{-p})\), and the primes above
	\(2\) are divided out. So the classes of the primes above the odd primes
	\(\ell\le\sqrt{\lvert d_\K\rvert/3}\) that split in \(\K\) generate
	\(Y_p\), and \(S\) can be chosen as stated.

	Finally, the last assertion follows from Theorem~\ref{thm:main2}(b),(e): the
	vertices of class \(X\) form one component of \(\bigcup_{\ell\in S}\cG_{p,\ell}^{-}\) if and only if
	\(G_X\) is generated by the images of the classes of the primes above the
	elements of \(S\).
\end{proof}

The condition \(S\ne\emptyset\) cannot be omitted: for \(p=13\) the group
\(Y_{13}=\Cl(\mathcal O_\K)/\langle[\mathfrak p_2]\rangle\) is trivial, but
\(\cG_{13}^{-}\) has \(\#Y_{13}\bigl(1+T(2,13)\bigr)=3\) components
(Theorem~\ref{thm:main1}(b),(c); see also Remark~\ref{rem:p13}).
Corollary~\ref{cor:connect} answers question~(2) of \cite[Section~7]{III}, whether
the \(\Fp\)-rational \((\ell,\ell)\)-isogenies for odd \(\ell\) connect the
components of \(\cG_p^{-}\): they do, with the restriction of (3).

\begin{corollary}\label{cor:weilres}
	Let \(\ell\) be an odd prime inert in \(\K\). The Weil restrictions of the supersingular
	elliptic curves \(E/\F_{p^{2}}\) with \(\pi_E=-p\), with their principal
	polarisations, form exactly one component of \(\cG_{p,\ell}^{-}\). Every
	other component of class \(\cls{RR}_{\mathrm a}\) if \(p\equiv3\pmod4\),
	resp.\ \(\cls N_{\mathrm a}\) if \(p\equiv1\pmod4\), is the image of this
	component under an element of \(\Pic\).
\end{corollary}

\begin{proof}
	Let \(X\) be \(\cls{RR}_{\mathrm a}\) if \(p\equiv3\pmod4\) and
	\(\cls N_{\mathrm a}\) if \(p\equiv1\pmod4\). The Weil restrictions in \(\cA_{-1}\)
	are those of the supersingular elliptic curves \(E/\F_{p^{2}}\) with
	\(\pi_E=-p\) (Lemma~\ref{lem:Aeps}(b)); such curves and their Weil restrictions exist
	(Lemmas~\ref{lem:ssec}(b) and~\ref{lem:weilres}(a)), and the Weil restrictions have class
	\(X\) by Proposition~\ref{prop:tw-prodwr}(b). With \(\sigma\) as in \S\ref{ss:conv},
	\(\pi_A\) acts on \(A(\bar\F_p)\) as \(\sigma\) for \((A,\theta)\in\cA_{-1}\). By
	Lemma~\ref{lem:weilres}(e),(d), a Weil restriction \((A,\theta)\) is over
	\(\bar\F_p\) a product \(E_1\times E_2\) of two elliptic curves with the product
	polarisation, and \(\pi_A(x,z)=(\varphi'z,\varphi x)\) for \(x\in E_1\),
	\(z\in E_2\), where \(\varphi\colon E_1\to E_2\) and \(\varphi'\colon E_2\to E_1\)
	are isogenies of degree \(p\) with
	\(\varphi'\varphi=\pi_{E_1}=\pi_A^{2}|_{E_1}=-p\); we call \(E_1\) a \emph{factor}
	of \((A,\theta)\). The curve \(E_1\) is supersingular by Lemma~\ref{lem:ssec}(b).

	We first show that the neighbours of a Weil restriction in
	\(\cG_{p,\ell}^{-}\) are Weil restrictions. Let \((A,\theta)\) be a Weil
	restriction, with the notation above. By Lemma~\ref{lem:weilres}(b),
	\(T_\ell A=T_\ell E_1\oplus T_\ell E_2\), the two summands are orthogonal for
	\(E_\theta\), and \(E_\theta\) restricts to \(E_{\lambda_{E_i}}\) on \(T_\ell E_i\); reducing
	modulo \(\ell\) as in Lemma~\ref{lem:Aeps}(c), we see that \(E_1[\ell]\) and \(E_2[\ell]\)
	are orthogonal for the Weil pairing of \(\theta\), which restricts to the Weil pairings
	of \(E_1\) and \(E_2\). For each of the
	\(\ell+1\) subgroups \(D\subset E_1[\ell]\) of
	order \(\ell\) put \(\mathcal K_D=D\times\varphi(D)\subset A[\ell]\). It has order
	\(\ell^{2}\), because \(\varphi\) is injective on \(E_1[\ell]\); it is stable under
	\(\pi_A\), because
	\(\pi_A(\mathcal K_D)=\varphi'\varphi(D)\times\varphi(D)=(-p)D\times\varphi(D)=
	\mathcal K_D\); and it is isotropic, because the Weil pairings of \(E_1\) and \(E_2\)
	are trivial on the cyclic groups \(D\) and \(\varphi(D)\). These \(\ell+1\)
	subgroups are distinct, and as \(\ell\) is inert, Theorem~\ref{thm:main2}(a)
	shows that they are the kernels of all the edges that start at
	\((A,\theta)\). Over \(\bar\F_p\),
	\(A/\mathcal K_D=(E_1/D)\times(E_2/\varphi(D))\), and the product polarisation of
	this surface pulls back to \(\ell\theta\), because an isogeny \(f\) of degree
	\(\ell\) between elliptic curves satisfies \(f^{\vee}\lambda'f=\ell\lambda\) for
	their principal polarisations \(\lambda,\lambda'\); by the uniqueness in
	Lemma~\ref{lem:dict}, \(\theta_{\mathcal K_D}\) is this product
	polarisation. The quotient map \(q\colon A\to A/\mathcal K_D\) is defined over
	\(\Fp\), so \(\pi_{A/\mathcal K_D}\,q=q\,\pi_A\), and \(\pi_{A/\mathcal K_D}\) maps
	the factor \(q(E_1)\cong E_1/D\) of this product onto
	\(q(\varphi(E_1))=q(E_2)\), the other factor, which meets \(q(E_1)\) only
	in \(0\). By Lemma~\ref{lem:weilres}(b),(d),
	\((A/\mathcal K_D,\theta_{\mathcal K_D})\) is therefore a Weil restriction, and
	\(q(E_1)\cong E_1/D\) is a factor of it. As every edge has an opposite edge
	(Theorem~\ref{thm:main2}(a)), the Weil restrictions form a union of components
	of \(\cG_{p,\ell}^{-}\).

	Next, a Weil restriction is determined up to isomorphism by a factor. Let
	\((A,\theta)\) and \((A'',\theta'')\) be Weil restrictions with factors
	\(E_1\) and \(E_1''\), with the notation above and \(\varphi'',\varphi'''\) in place of
	\(\varphi,\varphi'\) for \((A'',\theta'')\), and let \(\psi\colon E_1\to E_1''\)
	be an isomorphism over \(\bar\F_p\). We identify \(E_1\) and \(E_2\) with the
	subvarieties \(E_1\times\{0\}\) and \(\{0\}\times E_2\) of \(A_{\bar\F_p}\), and
	similarly for \(A''\). By Lemma~\ref{lem:weilres}(d), \(E_2=E_1^{\sigma}\) and
	\(E_2''=E_1''^{\sigma}\), so the conjugate \(\psi^{\sigma}\) of \(\psi\) (\S\ref{ss:conv})
	is an isomorphism \(E_2\to E_2''\) with \(\psi^{\sigma}(\sigma x)=\sigma(\psi(x))\) for
	\(x\in E_1(\bar\F_p)\). As \(\pi_A\) and \(\pi_{A''}\) act as \(\sigma\), this gives
	\(\psi^{\sigma}(\varphi x)=\varphi''(\psi(x))\), and hence
	\(\psi(\varphi'(\varphi x))=-p\,\psi(x)=\varphi'''\varphi''(\psi(x))
	=\varphi'''(\psi^{\sigma}(\varphi x))\). As \(\varphi\) is surjective,
	\(\psi^{\sigma}\varphi=\varphi''\psi\) and \(\psi\varphi'=\varphi'''\psi^{\sigma}\).
	So the isomorphism \(\tilde\psi=\psi\times\psi^{\sigma}\colon E_1\times E_2\to
	E_1''\times E_2''\) satisfies \(\tilde\psi\pi_A=\pi_{A''}\tilde\psi\); that is, it commutes
	with the action of \(\sigma\) on the \(\bar\F_p\)-points, and it is therefore
	defined over \(\Fp\) (\S\ref{ss:conv}). An isomorphism \(f\) of elliptic curves satisfies
	\(f^{\vee}\lambda'f=\lambda\) for their principal polarisations
	\(\lambda,\lambda'\); so \(\tilde\psi^{\vee}\theta''\tilde\psi=\theta\), as one checks over
	\(\bar\F_p\), and \((A,\theta)\cong(A'',\theta'')\).

	It remains to show that any two Weil restrictions are joined by a path in
	\(\cG_{p,\ell}^{-}\). Let \((A,\theta)\) and \((A'',\theta'')\) be Weil
	restrictions, with factors \(E_1\) and \(E_1''\). As
	these curves are supersingular and \(\ell\ne p\), there is an isogeny
	\(E_1\to E_1''\) whose degree is a power of \(\ell\)
	\cite[Theorem~42(b)]{JordanZaytman}. We show by induction on \(m\ge0\): a Weil
	restriction with a factor \(F\) for which there is an isogeny
	\(g\colon F\to E_1''\) of degree \(\ell^{m}\) is joined to \((A'',\theta'')\) by a
	path in \(\cG_{p,\ell}^{-}\). If \(m=0\), then \(g\) is an isomorphism, and the
	Weil restriction is \((A'',\theta'')\) by the previous paragraph. Let
	\(m\ge1\). As \(\ell\ne p\), \(g\) is separable and \(\ker g\) is a group of order \(\ell^{m}\);
	let \(D\subset\ker g\) be a subgroup of order \(\ell\), so that \(D\subset F[\ell]\).
	Then \(g=h\circ q_D\), where \(q_D\colon F\to F/D\) is the quotient map and
	\(h\colon F/D\to E_1''\) is an isogeny of degree \(\ell^{m-1}\)
	\cite[Chapter~I, Remark~8.12]{MilneAV}. As shown above, the subgroup
	\(\mathcal K_D\) gives an edge from our Weil restriction to a Weil restriction
	with a factor \(F'\cong F/D\); through this isomorphism \(h\) gives an isogeny
	\(F'\to E_1''\) of degree \(\ell^{m-1}\), and by the induction hypothesis the
	latter Weil restriction is joined to \((A'',\theta'')\). Taking \(F=E_1\), we see
	that \((A,\theta)\) is joined to \((A'',\theta'')\).

	Hence the Weil restrictions form a non-empty union of components of
	\(\cG_{p,\ell}^{-}\), and any two of them are joined by a path; so they form
	exactly one component, of class \(X\). The last assertion follows from the
	transitivity in Theorem~\ref{thm:main2}(b).
\end{proof}

\begin{proof}[Proof of Corollary~\textup{\ref{cor:wrjac}}]
	Let \(X\) be \(\cls{RR}_{\mathrm a}\) if \(p\equiv3\pmod4\) and
	\(\cls N_{\mathrm a}\) if \(p\equiv1\pmod4\). There is an odd prime
	\(\ell\ne p\) that is inert in \(\K\): otherwise the quadratic character
	\(\leg{-p}{\cdot}\), a non-trivial character of \((\Z/4p\Z)^{\times}\), would take
	the value \(1\) at every odd prime \(\ell\ne p\), hence at every integer prime to
	\(4p\). Fix such an \(\ell\).

	By Theorem~\ref{thm:main2}(b) and Lemma~\ref{lem:picker}(a), \(G_X=\Pic\): if
	\(p\equiv3\pmod8\) by definition, and if \(p\equiv7\pmod8\) or
	\(p\equiv1\pmod4\) because \(G_X=\Cl(\mathcal O_\K)=\Pic\). As \(\ell\) is inert,
	\(\langle[\mathfrak l]\rangle=1\), so the components of \(\cG_{p,\ell}^{-}\) of
	class \(X\) are \(\#\Pic\) in number. The action of Theorem~\ref{thm:main2}(b)
	and that of Theorem~\ref{thm:main1}(b) are both the action of
	Proposition~\ref{prop:picaction}, and \(\Pic\) acts transitively on the
	\(\#\Pic\) components of class \(X\); a finite group acting transitively on a set
	with as many elements as the group acts simply transitively. Hence \(\Pic\) acts
	simply transitively on the components of class \(X\).

	By Corollary~\ref{cor:weilres} the Weil restrictions form
	one component \(\Sigma\) of \(\cG_{p,\ell}^{-}\), of class \(X\). For
	\(\mathfrak c\ne1\) the component \(\mathfrak c\Sigma\) is different from
	\(\Sigma\), so \(\mathfrak c(A,\theta)\) is a vertex of class
	\(X\) that is not a Weil restriction. It is not a product of two elliptic
	curves over \(\Fp\) with the product polarisation either, because these
	products have the classes \(\cls{OO}\), \(\cls{RO}\), \(\cls{RR}_{\mathrm n}\),
	\(\cls N_{+}\), \(\cls N_{-}\) by Proposition~\ref{prop:tw-prodwr}(a). Hence it is the
	Jacobian of a curve of genus two by Lemma~\ref{lem:Aeps}(b).

	Finally, the hypothesis \(p\ge11\) gives \(\Pic\ne1\). If \(p\equiv3\pmod8\), then
	\(\#\Pic=3h(-p)\ge3\) (Lemma~\ref{lem:picker}(a)). If \(p\equiv1\pmod4\), the class
	\([\mathfrak p_2]\) has order two (Lemma~\ref{lem:primes2}). If \(p\equiv7\pmod8\) and
	\(p>7\), a prime \(\mathfrak p_2\) above \(2\) is not principal
	(Lemma~\ref{lem:primes2}), so \(\Pic=\Cl(\mathcal O_\K)\ne1\). For \(p=7\) the group \(\Pic\)
	is trivial and the statement is empty.
\end{proof}

\section{Numerical checks}\label{sec:comp}

Table~\ref{tab:checks} lists the computations with which the statements were
compared; the methods are described in the README of the supplementary package,
available on request with the scripts and their logs. \emph{Curve graphs} are
graphs \(\cG_p^{\pm}\) computed from curves, with explicit isogenies, as in
\cite[Section~6]{III}; for \(p\le199\) they are the graphs of \cite{III}. In the
\emph{lattice model} a vertex of \(\cG_p^{-}\) is a triple \((\Z^{4},P,G)\), where
\(P^{2}=-p\) and \(G\) is the Gram matrix of a perfect alternating form \(E\) with
\(E(Px,y)=-E(x,Py)\) and \(P^{\mathsf T}G\) symmetric positive definite, and the
\(\ell\)-neighbours are computed as in Lemma~\ref{lem:dict}(c); in the \emph{ideal
model}, for \(\pi^{2}=p\), the vertices are right ideals of the order
\(\End(\mathrm{Res}_{\F_{p^2}/\Fp}E)\), \(\pi_E=p\) (Section~\ref{sec:plus}). The mass
formulas of \cite[Theorem~A.4]{III} are used to certify that the computed vertex
sets are complete (for the classes anisotropic at \(2\) these masses are those of
Corollary~\ref{cor:anisomass}). For an odd prime \(\ell\) inert in \(\K\) and
\(X=\cls{RR}_{\mathrm a}\), resp.\ \(\cls N_{\mathrm a}\), the \(\#G_X\) components of
\(\cG_{p,\ell}^{-}\) of class \(X\) have the same mass (Theorem~\ref{thm:main2}(b)); by
\cite[Theorem~A.4]{III} and Lemma~\ref{lem:picker}(a) it is
\(\Mass(X)/\#G_X=(p-1)/48\), the total mass of the Weil restrictions
\cite[Lemma~A.7(c)]{III}, in agreement with Corollary~\ref{cor:weilres}. In the last
line of the table the curves \(\mathfrak a*E\) are computed by isogenies of odd prime
degree between supersingular elliptic curves over \(\Fp\); these data contain the
components of the curve graphs but not the lattices, so they test that the moves of that line
permute the components isotropic at \(2\), not that these moves are the action of
Theorem~\ref{thm:main1}(b).

\begin{table}[p]
	\centering
	\footnotesize
	\caption{Numerical checks; \(p\le199\) means the \(43\) primes \(7\le p\le199\).}\label{tab:checks}
	\begin{tabular}{@{}>{\raggedright\arraybackslash}p{0.47\textwidth}>{\raggedright\arraybackslash}p{0.23\textwidth}>{\raggedright\arraybackslash}p{0.22\textwidth}@{}}
		\toprule
		Claim & Primes & Method\\
		\midrule
		Theorem~\ref{thm:main1}(a) and the count in (b) & \(p\le199\) & graphs of \cite[Section~6]{III}\\
		\addlinespace[2pt]
		\(\cG_{431}^{-}\): \(4368\) vertices, three components of \(1456\), with equal numbers of vertices of each class; \(\cG_{431}^{+}\): \(167\) vertices, connected & \(431\) (\(h(-431)=21\), \(\ord[\mathfrak p_2]=7\)) & curve graphs\\
		\addlinespace[2pt]
		The \((2,2)\)-graph of the lattice model is \(\cG_p^{-}\) & \(p\le199\), \(431\) & lattice model vs.\ curve graphs\\
		\addlinespace[2pt]
		Theorem~\ref{thm:main2}(a)--(c), \(\ell=3,5\): \(88\) cases \((p,\ell)\); \(312\) cases \((p,\ell,X)\), in \(176\) of which the orders of \(\Cl(\mathcal O_\K)/\langle[\mathfrak l]\rangle\), \(\Pic/\langle[\mathfrak l]\rangle\), \(\Cl(\mathcal O_\K)/\langle[\mathfrak q]:\mathfrak q\mid2\ell\rangle\) are not all equal; (c) in \(88\) and \(62\) cases & \(p\le199\), \(431\) & lattice model\\
		\addlinespace[2pt]
		Theorem~\ref{thm:main2}, \(\ell=7\): \(21\) components on each class; the union with \(\cG_{431}^{-}\) has \(3\) & \(431\) & lattice model\\
		\addlinespace[2pt]
		Orders of the groups of Theorem~\ref{thm:main2}(b),(c), \(\ell\le13\) & \(7\le p\le3000\) & class groups\\
		\addlinespace[2pt]
		Proposition~\ref{prop:oddlocal}, both signs: all planes for \(\ell\le7\) (\(58\) cases); random modules for \(\ell\le13\) (\(294\) and \(424\) cases) & various & planes in \(\F_\ell^{4}\)\\
		\addlinespace[2pt]
		Theorem~\ref{thm:main2}(a),(d), \(\ell\in\{3,5,7,11\}\) (\(174\) cases); the \((2,2)\)-graph of the ideal model is \(\cG_p^{+}\) & \(p\le199\), \(431\) & ideal model vs.\ curve graphs\\
		\addlinespace[2pt]
		Indices \(3\), \(2\) of Lemma~\ref{lem:nuUX}; \(g_{-}\) of Lemma~\ref{lem:typeB}; \cite[Lemma~A.24]{III} with the \(\Omega_X\) gives the masses of \cite[Theorem~A.4]{III} & \(p<200\), \(p<200\) and \(p<2000\), respectively & modulo \(2^{8}\), modulo \(2^{40}\) and exact, respectively\\
		\addlinespace[2pt]
		Corollary~\ref{cor:weilres}: for inert \(\ell\), components of class \(\cls{RR}_{\mathrm a}\), resp.\ \(\cls N_{\mathrm a}\), of mass \((p-1)/48\) \cite[Lemma~A.7(c)]{III}, with as many vertices as Weil restrictions (\(44\) cases) & \(p\le199\) & lattice model\\
		\addlinespace[2pt]
		\(\cG_{13}^{-}\) has components with \(4\), \(3\), \(1\) vertices; class \(\cls N_{+}\) on the last two (Remark~\ref{rem:p13}) & \(13\) & curve graph; lattice model\\
		\addlinespace[2pt]
		Theorem~\ref{thm:main1}(c): \(\#Y_p\,T(2,p)\) components, \(T(2,p)\) as in Proposition~\ref{prop:pizer}; the shapes of Proposition~\ref{prop:shapes} for all \(90437\) components & all \(222\) primes \(11\le p<2000\), \(p\not\equiv7\bmod8\), and \(16\) such primes in \((2000,3000)\) & lattice model\\
		\addlinespace[2pt]
		\(120\) vertices of class \(\cls{RO}\), \(25\) components, of masses \(3\), \(3/2\), \(3/4\) & \(131\) & lattice model\\
		\addlinespace[2pt]
		Type numbers of Proposition~\ref{prop:pizer} & the same \(222\) primes & Eichler orders (for \(p<1000\)); Hurwitz order; ternary forms\\
		\addlinespace[2pt]
		Lemma~\ref{lem:anisolocal} & \(28\) primes & lattices from \(2L_X\) to \(\frac12L_X\)\\
		\addlinespace[2pt]
		Appendix~\ref{app:local}: the \(35\) planes of \(\frac12L_A/L_A\) for the eight \(L_A\) (\(p\equiv7\bmod8\)); all planes for \S\S\ref{ss:local3}--\ref{ss:local1} & \S\ref{ss:local7}: independent of \(p\); \S\S\ref{ss:local3}--\ref{ss:local1}: \(11,19,43,211\) and \(13,17,29,37,229,233\) & enumeration of planes\\
		\addlinespace[2pt]
		Lemmas~\ref{lem:hyppath}(a)--(c) and~\ref{lem:plusedges} & \(p\le113\); also \(113<p\le163\) with \(p\equiv3\bmod8\) & enumeration of planes\\
		\addlinespace[2pt]
		The numbers \(c(X\to Y)\) of \S\ref{sec:space} & \(p\le43\) and \(p=59\) & enumeration of planes\\
		\addlinespace[2pt]
		Lemma~\ref{lem:anisoexists}: \(3h(-p)\) curves \(E_{\mathrm f}\) and \(h(-p)\) curves \(E_{\mathrm s}\); \(T_2A_1\) anisotropic at \(2\) & \(p\equiv3\bmod8\), \(p\le131\); \(p\equiv1\bmod4\), \(p\le53\) & supersingular curves\\
		\addlinespace[2pt]
		Proposition~\ref{prop:products}: the moves \(E_1\times E_2\mapsto(\mathfrak a*E_1)\times(\mathfrak a*E_2)\) permute the components isotropic at \(2\) & \(p\le199\), \(431\) & curve graphs; isogenies of elliptic curves\\
		\bottomrule
	\end{tabular}
\end{table}

\clearpage

\appendix
\section{Lattices at \texorpdfstring{$2$}{2}, class by class}\label{app:local}

In this appendix \(\eps=-1\) and \((A_0,\theta_0)\) is hyperbolic at \(2\), with the
notation of Sections~\ref{sec:lattices} and~\ref{sec:iso}. For each class \(X\) of
Lemma~\ref{lem:orbits2} we fix a lattice \(L_X\in W_2\) of class \(X\), and we
determine its stabiliser \(U_X\) in \(\GU(\Q_2)\), except for \(X=\cls N_{-}\), where we
only find the elements of \(U_X\) needed for \(\nu(U_X)\) (Lemma~\ref{lem:stab1}), and
we determine the group \(\nu(U_X)\), which is used in Section~\ref{sec:odd}. In
\S\ref{ss:hyppath} we join every lattice of \(W_2\) to a lattice of the class hyperbolic
at \(2\) by a path of at most two edges, which is used in Sections~\ref{sec:iso}
and~\ref{sec:odd}. We use the map \(m\) of Lemma~\ref{lem:isog}. The
algebra \(\Bq\) is split at \(2\); we fix an isomorphism \(\Bq_2\cong M_2(\Q_2)\) (it
is specified in \S\S\ref{ss:local7}--\ref{ss:local1}), so that
\(\Bq_2^{\times}=\GL_2(\Q_2)\), and we put \(K_0=\GL_2(\Z_2)\) and
\(I_0=\{k\in K_0:k_{21}\in2\Z_2\}\).

\subsection{The case \texorpdfstring{$p\equiv7\pmod8$}{p = 7 mod 8}}\label{ss:local7}

Let \(p\equiv7\pmod8\) and let \(s\in\Z_2\) with \(s^{2}=-p\). The
characteristic polynomial of \(\pi\) on \(T_2A_0\) is
\((T^{2}+p)^{2}=(T-s)^{2}(T+s)^{2}\), so \(V_2=V'\oplus V''\) with
\(V'=\ker(\pi-s)\), \(V''=\ker(\pi+s)\), both of dimension two. For
\(x,y\in V'\), \(sE_0(x,y)=E_0(\pi x,y)=-E_0(x,\pi y)=-sE_0(x,y)\), so \(V'\) and
likewise \(V''\) are isotropic, and \(E_0\) pairs them perfectly. We choose a
basis of \(V'\) and the dual basis of \(V''\) and write
\(x=(x',x'')\in\Q_2^{2}\times\Q_2^{2}\) (columns), so that
\[
E_0(x,y)=x'^{\mathsf T}y''-x''^{\mathsf T}y'.
\]
\(\K_2=\Q_2\times\Q_2\) acts by \((z_1,z_2)(x',x'')=(z_1x',z_2x'')\), and
\(\pi=(s,-s)\). As \(R_2=\Z_2+\Z_2\chi_0\) with
\(\chi_0=(2,0)=1+\pi/s\), a \(\Z_2\)-lattice is \(\pi\)-stable if and only
if it is stable under \(\chi_0\colon(x',x'')\mapsto(2x',0)\). Let
\(\mathrm{pr}'(x',x'')=x'\).

\begin{lemma}\label{lem:loc7coord}
	\begin{enumerate}[label=\textup{(\alph*)},leftmargin=*]
		\item \(\GU(\Q_2)\) is the group of the pairs \((g,\mu)\in\GL_2(\Q_2)\times
		\Q_2^{\times}\), acting by \((x',x'')\mapsto(gx',\mu g^{-\mathsf T}x'')\), with
		multiplier \(\mu\).
		\item \(\Bq_2=\{(b',\bar b'^{\mathsf T})\}\), and \(b\mapsto b'\) is an
		isomorphism \(\Bq_2\to M_2(\Q_2)\) with \(\nrd(b)=\det b'\); we use it to
		identify \(\Bq_2^{\times}\) with \(\GL_2(\Q_2)\).
		\item \(m((a_1,a_2),b)=(a_1b',\,a_1a_2\det b')\).
	\end{enumerate}
\end{lemma}

\begin{proof}
	(a) \(\K_2\)-linear maps preserve \(V'\) and \(V''\), and
	\(E_0(g'x',g''y'')=\mu\,x'^{\mathsf T}y''\) for all \(x',y''\) if and only if
	\(g'^{\mathsf T}g''=\mu\). (b) The adjoint of \(b=(b',b'')\) for \(E_0\) is
	\((b''^{\mathsf T},b'^{\mathsf T})\), the adjugate over \(\K_2\) is
	\((\bar b',\bar b'')\), and \(b^{\dagger}=\bar b\) means \(b''=\bar b'^{\mathsf T}\);
	the map is multiplicative because \(\overline{b_1'b_2'}=\bar b_2'\bar b_1'\), and
	\(\nrd(b)=\det_{\K_2}(b)=(\det b',\det b'')=\det b'\). (c) For invertible \(b\),
	\(\bar b'^{\mathsf T}=\det(b')\,b'^{-\mathsf T}\), so \(b=(b',\det b')\) in the
	coordinates of (a); multiply by the scalar \((a_1,a_2)\).
\end{proof}

For \(A\in M_2(\Z_2)\) put
\(L_A=\{(x',\tfrac12Ax'+y):x',y\in\Z_2^{2}\}\); it depends only on \(A\bmod2\).
Let \(\mathrm{Sym}\) be the set of the eight symmetric matrices in
\(M_2(\F_2)\), and \(w=\bigl(\begin{smallmatrix}0&1\\1&0\end{smallmatrix}\bigr)\),
\(A_2=\bigl(\begin{smallmatrix}0&1\\1&1\end{smallmatrix}\bigr)\),
\(n_1=\bigl(\begin{smallmatrix}1&1\\0&1\end{smallmatrix}\bigr)\). For
\(A=\bigl(\begin{smallmatrix}a&b\\b&d\end{smallmatrix}\bigr)\in\mathrm{Sym}\) let
\(\lambda_A(x)=x^{\mathsf T}Ax=ax_1+dx_2\), a linear form on \(\F_2^{2}\).

\begin{lemma}\label{lem:loc7lattices}
	\begin{enumerate}[label=\textup{(\alph*)},leftmargin=*]
		\item \(L_A^{\vee}=L_{A^{\mathsf T}}\). The \(L_A\), \(A\in\mathrm{Sym}\), are
		eight distinct lattices; they are exactly the \(L\in W_2\) with \(k(L)=0\)
		and \(\mathrm{pr}'(L)=\Z_2^{2}\).
		\item For \(h\in\GL_2(\Z_2)\) and \(\mu\in\Z_2^{\times}\),
		\((h,\mu)L_A=L_{h^{-\mathsf T}Ah^{-1}}\); and \((c,c^{2})L=cL\) for
		\(c\in\Q_2^{\times}\).
		\item The class of \(L_A\) is \(\cls{OO}\) if \(A=0\), \(\cls{RO}\) if
		\(A\) has rank one, \(\cls{RR}_{\mathrm n}\) if \(A\) is invertible and
		\(\lambda_A\ne0\), and \(\cls{RR}_{\mathrm a}\) if \(A=w\).
		\item \(\operatorname{Stab}(L_A)=\Gamma_A\times\Z_2^{\times}\) with
		\(\Gamma_A=\{h\in K_0:h^{\mathsf T}Ah\equiv A\bmod2\}\); and
		\(\Gamma_0=\Gamma_w=K_0\), \(\Gamma_{\diag(0,1)}=\Gamma_{A_2}=I_0\).
	\end{enumerate}
	We take \(L_{\cls{OO}}=L_A\) with \(A=0\), \(L_{\cls{RO}}=L_{\diag(0,1)}\),
	\(L_{\cls{RR}_{\mathrm n}}=L_{A_2}\), \(L_{\cls{RR}_{\mathrm a}}=L_w\).
\end{lemma}

\begin{proof}
	(a) \(y\in L_A^{\vee}\) if and only if
	\(y'^{\mathsf T}(\tfrac12Ax'+z)-y''^{\mathsf T}x'\in\Z_2\) for all \(x',z\), that
	is, \(y'\in\Z_2^{2}\) and \(y''\in\tfrac12A^{\mathsf T}y'+\Z_2^{2}\). Also
	\(\chi_0(x',\tfrac12Ax'+z)=(2x',0)=(2x',\tfrac12A(2x')-Ax')\in L_A\). So for
	symmetric \(A\), \(L_A\in W_2\) with \(k(L_A)=0\); and \(\tfrac12Ax'\bmod\Z_2^{2}\)
	is read off from \(L_A\), so the eight lattices are distinct. Conversely, if
	\(k(L)=0\) and \(\mathrm{pr}'(L)=\Z_2^{2}\), then
	\(L\cap V''=L^{\vee}\cap V''=\mathrm{pr}'(L)^{*}=\Z_2^{2}\), so
	\(L=\{(x',\phi(x')+z)\}\) with \(\phi\colon\Z_2^{2}\to V''/\Z_2^{2}\) linear;
	\((2x',0)\in L\) gives \(2\phi=0\), so \(\phi(x')=\tfrac12Ax'\), and
	\(L^{\vee}=L\) forces \(A\equiv A^{\mathsf T}\).
	(b) \((h,\mu)L_A=\{(hx',\mu h^{-\mathsf T}(\tfrac12Ax'+z))\}
	=\{(u,\tfrac12\mu h^{-\mathsf T}Ah^{-1}u+z')\}\), and \(\mu\equiv1\bmod2\). The
	second assertion follows from Lemma~\ref{lem:loc7coord}(c) with \(b=1\),
	\(a_1=a_2=c\).
	(c) As \(s\) is odd, \(\pi-1=-(s+1)+s\chi_0\equiv\chi_0\) modulo
	\(2\End(L)\). Now \(\chi_0(x',\tfrac12Ax'+z)=(2x',0)\) lies in \(2L_A\)
	if and only if \(Ax'\equiv0\bmod 2\); so
	\(d(L_A)=\dim\ker(\pi-1\mid L_A/2L_A)=4-\operatorname{rank}A\). For
	\(x=(x',\tfrac12Ax'+z)\in L_A\),
	\(E_0(x,\pi x)=-2s\,x'^{\mathsf T}(\tfrac12Ax'+z)\equiv\lambda_A(x'\bmod2)\pmod2\),
	so \(L_A\) is alternating if and only if \(\lambda_A=0\). The cells are
	therefore \(1^{6}\), \(1^{4}2\), \(1^{2}2^{2}\), \(2^{3}\), and the cell determines
	the class by Proposition~\ref{prop:tw-class}(b).
	(d) If \((g,\mu)L_A=L_A\), comparing \(\mathrm{pr}'\) and \(k\) gives
	\(g\in K_0\), \(\mu\in\Z_2^{\times}\); then use (b). Moreover
	\(h^{\mathsf T}wh=\det(h)w\); \(h^{\mathsf T}\diag(0,1)h=(h_{21},h_{22})^{\mathsf T}
	(h_{21},h_{22})\equiv\diag(0,1)\) if and only if \(h_{21}\) is even; for \(A_2\),
	\(\lambda_{h^{\mathsf T}A_2h}(x)=\lambda_{A_2}(hx)\) and \(\lambda_{A_2}(x)=x_2\)
	force the second row of \(h\) to be \((0,1)\bmod2\), and
	\(n_1^{\mathsf T}A_2n_1\equiv A_2\).
\end{proof}

\subsection{The lattices at \texorpdfstring{$2$}{2} when \texorpdfstring{$\K_2$}{K\_2} is a field}\label{ss:localfield}

Let \(p\not\equiv7\pmod8\), so that \(\K_2\) is a field, unramified over \(\Q_2\) if
\(p\equiv3\pmod8\) and ramified if \(p\equiv1\pmod4\). Let \(e,f\) be a hyperbolic
\(R_2\)-basis of \(L_{0,2}\), and put \(b_1=e\), \(b_2=\pi f\),
\(V_0=\Q_2b_1+\Q_2b_2\), \(N_0=\Z_2b_1+\Z_2b_2\). By
Lemma~\ref{lem:quat}(b), \(\Bq_2=\End_{\Q_2}(V_0)\), acting
\(\K_2\)-linearly on \(V_2=\K_2\otimes V_0\); we identify \(\Bq_2^{\times}\) with
\(\GL_2(\Q_2)\) through the basis \((b_1,b_2)\), and write
\(v=v_1b_1+v_2b_2\) with \(v_i\in\K_2\). As \(\pi\in R_2^{\times}\)
(Lemma~\ref{lem:picker}(b)), \(L_{0,2}=R_2b_1+R_2b_2=R_2N_0\). For a
\(\Z_2\)-lattice \(\Lambda\subset V_0\) and an \(R_2\)-submodule
\(\mathfrak a\subset\K_2\) which is a lattice, let \(\mathfrak a\Lambda\) be the
\(\Z_2\)-span of the \(\alpha\lambda\) (\(\alpha\in\mathfrak a\), \(\lambda\in\Lambda\)), let
\(\det\Lambda\in\Q_2^{\times}/\Z_2^{\times}\) be the determinant of a basis of
\(\Lambda\), and \(\mathfrak a^{*}=\{z\in\K_2:\Tr(z\bar{\mathfrak a})\subset2\Z_2\}\); if
\(\mathfrak a\) is stable under the conjugation, then \(\mathfrak a^{*}=\mathfrak a^{\sharp}\)
(\S\ref{sec:local}), because \(c_\pi(z)=-\Tr(\pi z)/2p\) and \(\pi\in R_2^{\times}\). We identify
\(N_0/2N_0\) with \(\F_2^{2}\) through the images of \(b_1,b_2\), and write
\(e_1,e_2\) for the standard basis of \(\F_2^{2}\) and \(\langle v\rangle\) for the
line spanned by \(v\).

\begin{lemma}\label{lem:forms}
	\begin{enumerate}[label=\textup{(\alph*)},leftmargin=*]
		\item \(H_0(v,w)=-\pi(v_1\bar w_2-v_2\bar w_1)\) and
		\(E_0(v,w)=-\frac12\Tr(v_1\bar w_2-v_2\bar w_1)\); for \(g\in\GL_2(\Q_2)\) and
		\(\alpha\in\K_2^{\times}\), \(\mu(m(\alpha,g))=\Nm(\alpha)\det g\).
		\item \((\mathfrak a\Lambda)^{\vee}=(\det\Lambda)^{-1}\mathfrak a^{*}\Lambda\);
		\(R_2^{*}=R_2\); if \(p\equiv3\pmod8\), \(O_2^{*}=2O_2\). Hence
		\(k(R_2\Lambda)=-v(\det\Lambda)\), \(k(O_2\Lambda)=1-v(\det\Lambda)\) if
		\(p\equiv3\pmod8\), and \(k(m(\alpha,g)L)=k(L)-v(\Nm\alpha)-v(\det g)\).
		\item If \(L\) is free over \(R_2\) with a basis of Gram matrix \(\Xi\) for
		\(H_0\), and \(c\,\Xi\in\GL_2(R_2)\) for some \(c\in\Q_2^{\times}\), then
		\(L^{\vee}=cL\), that is, \(k(L)=v(c)\).
		\item If \(L\subset L'\) are in \(W_2\) and \(k(L)=k(L')\), then \(L=L'\).
	\end{enumerate}
\end{lemma}

\begin{proof}
	(a) \(H_0(b_1,b_2)=\bar\pi H_0(e,f)=-\pi\), \(H_0(b_2,b_1)=\pi\),
	\(H_0(b_i,b_i)=0\); expand sesquilinearly. \(E_0\) is the coefficient of
	\(\pi\) in \(H_0\), and the coefficient of \(\pi\) in \(-\pi z\),
	\(z=z_0+z_1\pi\), is \(-z_0=-\frac12\Tr z\). For rational \(g\),
	\(v_1\bar w_2-v_2\bar w_1\) is the determinant of the coordinate columns of
	\(v\) and \(\bar w\), which \(g\) multiplies by \(\det g\).
	(b) For \(w=\alpha\lambda\), \(v_1\bar w_2-v_2\bar w_1=\bar\alpha\det(v,\lambda)\). If
	\((\lambda_1,\lambda_2)\) is a basis of \(\Lambda\) and \(v=x_1\lambda_1+x_2\lambda_2\),
	then \(\det(v,\lambda_1)=-x_2d\), \(\det(v,\lambda_2)=x_1d\), \(d=\det\Lambda\); so
	\(v\in(\mathfrak a\Lambda)^{\vee}\) if and only if \(x_1d,x_2d\in\mathfrak a^{*}\).
	For \(z=z_0+z_1\pi\), \(\Tr z=2z_0\) and \(\Tr(z\pi)=-2pz_1\), so \(R_2^{*}=R_2\).
	If \(p\equiv3\pmod8\), write \(z=y_0+y_1\xi\) with \(\xi=(1+\pi)/2\),
	\(\xi^{2}=\xi-c_0\), \(c_0=(1+p)/4\) odd; \(\Tr z=2y_0+y_1\) and
	\(\Tr(z\xi)=y_0+y_1(1-2c_0)\) are both even if and only if \(y_0,y_1\) are even.
	The formula for \(k(m(\alpha,g)L)\) is \eqref{eq:dual}.
	(c) \(L^{\vee}=L^{\#}=\{x:H_0(x,L)\subset R_2\}\) (by Lemma~\ref{lem:herm}, for the \(\pi\)-stable lattice \(L\)), and \(\sum y_ix_i\in L^{\#}\) if and only if
	\((y_1,y_2)\,\Xi\in R_2^{2}\), that is, \((y_i)\in R_2^{2}\Xi^{-1}=cR_2^{2}\).
	(d) \(L\subset L'\) gives \(2^{k}L'=L'^{\vee}\subset L^{\vee}=2^{k}L\).
\end{proof}

\subsection{The case \texorpdfstring{$p\equiv3\pmod8$}{p = 3 mod 8}}\label{ss:local3}

Here \(O_2=\Z_2+\Z_2\xi\), \(\xi=(1+\pi)/2\), \(\xi^{2}=\xi-c_0\) with
\(c_0=(1+p)/4\) odd, \(O_2/2O_2=\F_4\) with \(\omega=\xi\bmod2\),
\(\omega^{2}=\omega+1\), \(R_2=\Z_2+2O_2\), \(\pi=2\xi-1\),
\(\K_2^{\times}=2^{\Z}O_2^{\times}\), and \(O_2^{\times}/R_2^{\times}\) is cyclic of
order three, generated by \(\xi\). Every lattice \(L\in W_2\) satisfies
\(2O_2L\subset L\subset O_2L\). As \(O_2\Lambda=\Lambda\oplus\xi\Lambda\), we have
\(O_2\Lambda\cap V_0=\Lambda\). Put
\[
M_0=O_2N_0,\qquad L_0=R_2N_0=L_{0,2},\qquad
L_n=R_2b_1+R_2g_2,\quad g_2=\xi b_1+b_2 .
\]
(This \(M_0\) is the lattice \(O_2e\oplus O_2f\) of Lemma~\ref{lem:steps}(ii), as
\(\pi\in O_2^{\times}\).) By Lemma~\ref{lem:forms}, \(k(M_0)=1\), \(k(L_0)=0\), and
\(k(L_n)=0\): the Gram
matrix of \(H_0\) in the basis \((b_1,g_2)\) is
\(\bigl(\begin{smallmatrix}0&-\pi\\ \pi&p\end{smallmatrix}\bigr)\)
(\(H_0(g_2,g_2)=-\pi(\xi-\bar\xi)=-\pi^{2}=p\)), of determinant \(-p\). The
lattice \(M_0\) is an \(O_2\)-module, so \(d(M_0)=4\) and its class is \(\cls{OO}\); \(L_0\) is
free over \(R_2\) and alternating (\(H_0(x,x)=2p\,c_\pi(x_1\bar x_2)\in2\Z_2\)),
so its class is \(\cls{RR}_{\mathrm a}\); \(L_n\) is free over \(R_2\) and not
alternating (\(H_0(g_2,g_2)=p\) is odd), so its class is
\(\cls{RR}_{\mathrm n}\) (Lemma~\ref{lem:tw-cells}(c),(d) and
Proposition~\ref{prop:tw-class}(b)). We take
\(L_{\cls{OO}}=M_0\), \(L_{\cls{RR}_{\mathrm a}}=L_0\),
\(L_{\cls{RR}_{\mathrm n}}=L_n\).

Let \(\bar M=M_0/2M_0=\F_4^{2}\) (coordinates with respect to \(b_1,b_2\)), with
the non-degenerate alternating \(\F_2\)-form
\(\mathsf b(x,y)=2E_0(x,y)\bmod2=\Tr_{\F_4/\F_2}(x_1\bar y_2+x_2\bar y_1)\). As
\(R_2\) acts on \(\bar M\) through \(\F_2\), every \(\F_2\)-subspace is
\(R_2\)-stable. Put
\(P_n=L_n/2M_0=\operatorname{span}_{\F_2}\bigl((1,0),(\omega,1)\bigr)\).

\begin{lemma}\label{lem:stab3}
	We have \(m^{-1}(U_{\cls{OO}})=\ker(m)(O_2^{\times}\times K_0)\) and
	\[
	m^{-1}(U_{\cls{RR}_{\mathrm a}})=\ker(m)(R_2^{\times}\times K_0),\qquad
	m^{-1}(U_{\cls{RR}_{\mathrm n}})=\ker(m)(R_2^{\times}\times I_0).
	\]
\end{lemma}

\begin{proof}
	Write \(\alpha=2^{j}u\), \(u\in O_2^{\times}\). Then
	\(m(\alpha,g)M_0=O_2(2^{j}gN_0)\), which is \(M_0\) if and only if
	\(2^{j}g\in K_0\); so \((\alpha,g)=(2^{j},2^{-j})(u,2^{j}g)\) with
	\(u\in O_2^{\times}\), \(2^{j}g\in K_0\). If \(m(\alpha,g)\) fixes \(L_0\) or
	\(L_n\), it fixes their \(O_2\)-hull \(M_0\), so \(k=2^{j}g\in K_0\) and
	\(ukL=L\). For \(L_0\): \(ub_1\in L_0\) forces \(u\in R_2^{\times}\), and
	\(R_2^{\times}\times K_0\) fixes \(L_0\). For \(L_n\): \(ukL_n=L_n\) means
	\(\bar u\bar kP_n=P_n\) in \(\bar M\), with \(\bar k\in\GL_2(\F_2)\) acting
	\(\F_4\)-linearly and \(\bar u\in\F_4^{\times}\). The planes \(P_n\),
	\(\omega P_n\), \(\omega^{2}P_n\) are distinct, with non-zero vectors
	\(\{(1,0),(\omega,1),(\omega^{2},1)\}\), \(\{(\omega,0),(\omega^{2},\omega),(1,\omega)\}\),
	\(\{(\omega^{2},0),(1,\omega^{2}),(\omega,\omega^{2})\}\). The matrix \(n_1\) fixes
	\(P_n\), and \(\bigl(\begin{smallmatrix}1&0\\1&1\end{smallmatrix}\bigr)P_n\ni(1,1)\)
	is none of the three. As \(\GL_2(\F_2)\) commutes with \(\F_4^{\times}\), the
	stabiliser of the set \(\{P_n,\omega P_n,\omega^{2}P_n\}\) is a subgroup
	containing \(\{1,n_1\}\) and different from \(\GL_2(\F_2)\), so it is
	\(\{1,n_1\}\). Hence \(k\in I_0\), then \(\bar kP_n=P_n\), so \(\bar uP_n=P_n\),
	\(\bar u\in\F_2^{\times}\) and \(u\in R_2^{\times}\). Conversely, for \(k\in I_0\)
	and \(r\in R_2^{\times}\), \(kL_n\supset2M_0\) and \(kL_n/2M_0=\bar kP_n=P_n\), so
	\(rkL_n=L_n\).
\end{proof}

\subsection{The case \texorpdfstring{$p\equiv1\pmod4$}{p = 1 mod 4}}\label{ss:local1}

Here \(O_2=R_2\) is a discrete valuation ring with uniformiser \(\varpi=\pi-1\),
\(\Nm(\varpi)=1+p\in2\Z_2^{\times}\) by Lemma~\ref{lem:norms}(b);
\(\varpi^{2}=2u_0\) with \(u_0=\frac{1-p}2-\pi\), a unit
(\(\Nm(u_0)=(\frac{1-p}2)^{2}+p\) is odd); \(\pi\equiv1\bmod\varpi\);
\(\K_2^{\times}=\varpi^{\Z}O_2^{\times}\). Put
\[
L_0=O_2N_0=L_{0,2},\qquad L_-=L_0+O_2h,\quad h=\tfrac12(b_1+\varpi b_2),
\qquad\eta=\begin{pmatrix}0&1\\2&0\end{pmatrix}.
\]
Then \(L_-=O_2h+O_2b_2\), and the Gram matrix of \(2H_0\) in the basis
\((h,b_2)\) is \(\bigl(\begin{smallmatrix}-p&-\pi\\ \pi&0\end{smallmatrix}\bigr)\)
(\(H_0(h,h)=-\frac\pi4(\bar\varpi-\varpi)=-\frac p2\), \(H_0(h,b_2)=-\frac\pi2\)),
of determinant \(-p\); so \(k(L_0)=0\) and \(k(L_-)=1\) (Lemma~\ref{lem:forms}). The
lattice \(L_0\) is free over \(R_2\) and alternating, so its class is \(\cls N_{\mathrm a}\)
(Lemma~\ref{lem:tw-cells}(c) and Proposition~\ref{prop:tw-class}(b)). The module
\((L_-,\pi,2E_0)\) has Hermitian form \(2H_0\) with \(2H_0(h,h)=-p\) odd, so it
is not alternating, and its Hermitian space is isotropic; so its class is
\(\cls N_{-}\) by Proposition~\ref{prop:tw-class}(b). We take
\(L_{\cls N_{\mathrm a}}=L_0\) and \(L_{\cls N_{-}}=L_-\). For
\(\bar v\in\mathbf P^{1}(\F_2)\) and \(v,v'\in N_0\) with \(v\bmod2\) spanning
\(\bar v\) and \(v'\bmod2\notin\bar v\) put
\(L_-(\bar v)=L_0+O_2\frac12(v+\varpi v')\). It depends only on \(\bar v\): replacing
\(v'\) by \(v'+v+2y\) or \(v'+2y\) changes \(v+\varpi v'\) by an element of
\(\varpi v+2L_0\), and \(v+\varpi v'+\varpi v=(1+\varpi)(v+\varpi v')-\varpi^{2}v'\)
with \(1+\varpi=\pi\) a unit and \(\varpi^{2}v'\in2L_0\). Also
\(L_-(\langle e_1\rangle)=L_-\).

\begin{lemma}\label{lem:Lminus}
	For \(k\in K_0\), \(kL_-=L_-(\bar k\langle e_1\rangle)\); in particular
	\(kL_-=L_-\) for \(k\in I_0\). Moreover \(\eta L_-=\varpi L_-\).
\end{lemma}

\begin{proof}
	\(kL_-=kL_0+O_2\frac12(kb_1+\varpi kb_2)=L_0+O_2\frac12(kb_1+\varpi kb_2)\),
	\(kb_1\bmod2\) spans \(\bar k\langle e_1\rangle\) and \(kb_2\bmod2\) is not on it.
	Next \(\eta L_-=O_2(b_2+\frac12\varpi b_1)+O_2b_1\) and
	\(\varpi L_-=O_2\varpi h+O_2\varpi b_2\), with
	\(\varpi h=u_0(b_2+\frac12\varpi b_1)+(1-u_0)\frac12\varpi b_1\), where
	\((1-u_0)\varpi/2\) is a unit (\(\Nm(1-u_0)=(\frac{1+p}2)^{2}+p\equiv2\bmod4\)),
	and \(\varpi b_2=\varpi(b_2+\frac12\varpi b_1)-u_0b_1\). So
	\(\varpi L_-\subset\eta L_-\); both lie in \(W_2\) with \(k=0\), so they are equal
	(Lemma~\ref{lem:forms}(d)).
\end{proof}

\begin{lemma}\label{lem:stab1}
	\(m^{-1}(U_{\cls N_{\mathrm a}})=\ker(m)(O_2^{\times}\times K_0)\), and
	\(m^{-1}(U_{\cls N_{-}})\) contains \(O_2^{\times}\times I_0\) and
	\((\varpi^{-1},\eta)\).
\end{lemma}

\begin{proof}
	Write \(\alpha=\varpi^{j}u\). If \(j=2i\), then \(\varpi^{2i}=2^{i}u_0^{i}\) and
	\(m(\alpha,g)L_0=O_2(2^{i}gN_0)\), which is \(L_0\) if and only if
	\(2^{i}g\in K_0\), since \(O_2\Lambda\cap V_0=\Lambda\). If \(j\) is odd,
	\(m(\alpha,g)L_0=\varpi O_2\Lambda'\) with \(\Lambda'=2^{(j-1)/2}gN_0\), and this is
	never of the form \(O_2\Lambda''\): \(\varpi(x+\pi y)=(-x-py)+\pi(x-y)\) shows
	\(\varpi O_2\Lambda'\cap V_0=2\Lambda'\) (as \(\frac{1+p}2\) is odd), so
	\(\Lambda''=2\Lambda'\), but \(\varpi O_2\Lambda'\ne2O_2\Lambda'\) (indices \(4\) and \(16\)
	in \(O_2\Lambda'\)). The lattice \(L_-\) is an \(O_2\)-module, and by
	Lemma~\ref{lem:Lminus}, \(m(1,I_0)\) and \(m(\varpi^{-1},\eta)\) fix it.
\end{proof}

\subsection{Paths to the hyperbolic class}\label{ss:hyppath}

Let \(L_{\mathrm h}\) be the lattice \(L_X\) fixed above for \(X=\cls{RR}_{\mathrm a}\) if
\(p\equiv3\pmod4\), and for \(X=\cls N_{\mathrm a}\) if \(p\equiv1\pmod4\); thus
\(L_{\mathrm h}=L_w\) if \(p\equiv7\pmod8\), and \(L_{\mathrm h}=L_{0,2}=T_2A_0\) otherwise.
The graph \(\Gamma=\Gamma_2\) and the sets \(\mathcal N(L)\) are those of
\S\ref{sec:local}.

\begin{lemma}\label{lem:hyppath}
	\begin{enumerate}[label=\textup{(\alph*)},leftmargin=*]
		\item Let \(p\equiv7\pmod8\), and let \(L_\star\) be the set of the \((x',x'')\) with
		\(x'\in\Z_2^{2}\) and \(x''\in\frac12\Z_2^{2}\). Then \(L_\star\in W_2\),
		\(k(L_\star)=1\), and \(L_\star\in\mathcal N(L_A)\) for every \(A\in\mathrm{Sym}\).
		Moreover \(L_w\) has an \(R_2\)-basis \(f_1,f_2\) that is hyperbolic for \(H_0\).
		\item Let \(p\equiv3\pmod8\). Then \(M_0\in\mathcal N(L_0)\) and
		\(M_0\in\mathcal N(L_n)\).
		\item Let \(p\equiv1\pmod4\). Then \(L_-\in\mathcal N(L_0)\).
		\item Every \(L\in W_2\) is joined in \(\Gamma\) to a lattice \(gL_{\mathrm h}\),
		\(g\in\GU(\Q_2)\), by a path of at most two edges. Every vertex of \(\cG_p^{-}\) that
		is isotropic at~\(2\) is joined to a vertex hyperbolic at~\(2\) by a path of at most
		two edges of \(\cG_p^{-}\).
	\end{enumerate}
\end{lemma}

\begin{proof}
	(a) The set \(L_\star\) is a \(\Z_2\)-lattice, and it is \(\pi\)-stable because
	\(\chi_0(x',x'')=(2x',0)\in L_\star\) for \((x',x'')\in L_\star\). A vector
	\(y=(y',y'')\) lies in \(L_\star^{\vee}\) if and only if
	\(E_0(y,x)=y'^{\mathsf T}x''-y''^{\mathsf T}x'\in\Z_2\) for all \((x',x'')\in L_\star\);
	taking \(x'=0\), resp.\ \(x''=0\), we see that this holds if and only if
	\(y'\in2\Z_2^{2}\) and \(y''\in\Z_2^{2}\). So \(L_\star^{\vee}=2L_\star\), that is,
	\(L_\star\in W_2\) and \(k(L_\star)=1\). Let \(A\in\mathrm{Sym}\). Every element
	\((x',\frac12Ax'+z)\) of \(L_A\) lies in \(L_\star\). Conversely, for
	\((x',x'')\in L_\star\),
	\[
	2(x',x'')=\bigl(2x',\tfrac12A(2x')+(2x''-Ax')\bigr)\in L_A,
	\]
	because \(2x''-Ax'\in\Z_2^{2}\); so \(L_A\subset L_\star\subset\frac12L_A\). As
	\(k(L_A)=0\) (Lemma~\ref{lem:loc7lattices}(a)), \(L_\star\in\mathcal N(L_A)\).

	Let \(e_1,e_2\) be the standard basis of \(\Q_2^{2}\). As \(\pi\) acts by
	\((x',x'')\mapsto(sx',-sx'')\), we have
	\(E_0(\pi x,y)=s(x'^{\mathsf T}y''+x''^{\mathsf T}y')\), and as \(\pi=(s,-s)\) in
	\(\K_2=\Q_2\times\Q_2\), in which \(\Q_2\) is embedded diagonally, the form
	\(H_0(x,y)=E_0(\pi x,y)+\pi E_0(x,y)\) is
	\[
	H_0(x,y)=\bigl(2s\,x'^{\mathsf T}y'',\ 2s\,x''^{\mathsf T}y'\bigr).
	\]
	Put \(f_1=(e_1,\frac12e_2)\) and \(f_2'=(e_2,\frac12e_1)\). Then
	\(H_0(f_1,f_1)=H_0(f_2',f_2')=0\) and \(H_0(f_1,f_2')=(s,s)=s\). As \(s\) is odd,
	\(f_2=s^{-1}f_2'\) satisfies \(H_0(f_1,f_2)=s^{-1}s=1\) and \(H_0(f_2,f_2)=0\). The
	vectors \(f_1\) and \(f_2'\) lie in \(L_w\), and \(L_w\) is \(R_2\)-stable, so
	\(R_2f_1+R_2f_2=R_2f_1+R_2f_2'\subset L_w\). Conversely, as
	\(R_2=\Z_2+\Z_2\chi_0\), the module \(R_2f_1+R_2f_2'\) contains
	\(2f_1-\chi_0f_1=(0,e_2)\), \(2f_2'-\chi_0f_2'=(0,e_1)\) and
	\(x_1f_1+x_2f_2'=(x',\frac12wx')\) for \(x'=x_1e_1+x_2e_2\), \(x_i\in\Z_2\); so it is
	\(L_w\). The map \(R_2^{2}\to L_w\), \((r_1,r_2)\mapsto r_1f_1+r_2f_2\), is therefore a
	surjection between free \(\Z_2\)-modules of rank four, hence bijective, and
	\(f_1,f_2\) is an \(R_2\)-basis of \(L_w\).

	(b) The first assertion is Lemma~\ref{lem:steps}(ii), as
	\(M_0=O_2e\oplus O_2f\) (\S\ref{ss:local3}) and \(O_2\ne R_2\). As \(b_2=g_2-\xi b_1\), we have
	\(O_2L_n=O_2b_1+O_2b_2=M_0\); so \(L_n\subset M_0\), and
	\(2M_0=2O_2L_n\subset R_2L_n=L_n\) because \(2O_2\subset R_2=\Z_2+2O_2\). Thus
	\(L_n\subset M_0\subset\frac12L_n\), and \(k(M_0)=1=k(L_n)+1\) (\S\ref{ss:local3}); so
	\(M_0\in\mathcal N(L_n)\).

	(c) By definition \(L_0\subset L_-\), and \(L_-\subset\frac12L_0\) because
	\(h\in\frac12L_0\) and \(\frac12L_0\) is an \(O_2\)-module. The lattice \(L_-\) is an
	\(O_2\)-module, hence \(\pi\)-stable, and \(k(L_-)=1=k(L_0)+1\) (\S\ref{ss:local1}); so
	\(L_-\in\mathcal N(L_0)\).

	(d) Let \(L\in W_2\) and let \(X\) be its class. By Lemma~\ref{lem:orbits2}, \(X\) is
	one of the classes listed there and \(L=gL_X\) with \(g\in\GU(\Q_2)\), where \(L_X\) is
	the lattice of class \(X\) fixed in Lemma~\ref{lem:loc7lattices}, \S\ref{ss:local3} or
	\S\ref{ss:local1}. There is a path of at most two edges from \(L_X\) to
	\(L_{\mathrm h}\) in \(\Gamma\): if \(p\equiv7\pmod8\), then \(L_X=L_A\) for some
	\(A\in\mathrm{Sym}\), and \(L_A,L_\star,L_w\) is a path by (a) (of length \(0\) if
	\(A=w\)); if \(p\equiv3\pmod8\), the paths are \(M_0,L_0\) for \(X=\cls{OO}\) and
	\(L_n,M_0,L_0\) for \(X=\cls{RR}_{\mathrm n}\), by (b); if \(p\equiv1\pmod4\), the path
	is \(L_-,L_0\) for \(X=\cls N_{-}\), by (c); and \(L_X=L_{\mathrm h}\) if \(X\) is
	\(\cls{RR}_{\mathrm a}\) or \(\cls N_{\mathrm a}\). As \(\GU(\Q_2)\) acts on \(\Gamma\) by
	automorphisms (\S\ref{sec:local}), \(g\) maps this path to a path of the same length
	from \(L\) to \(gL_{\mathrm h}\).

	Let \((A,\theta)\) be a vertex isotropic at \(2\). By Lemma~\ref{lem:X0},
	\((A,\theta)=v(\Lambda)\) with \(\Lambda\in W\). Let
	\(\Lambda_2=L^{(0)},L^{(1)},\dots,L^{(n)}=gL_{\mathrm h}\), \(n\le2\), be a path in
	\(\Gamma\) as above, and let \(\Lambda^{(i)}\) be the adelic lattice with
	\(\Lambda^{(i)}_2=L^{(i)}\) and \(\Lambda^{(i)}_q=\Lambda_q\) for \(q\ne2\); it lies in
	\(W\). If \(L^{(i+1)}\in\mathcal N(L^{(i)})\), Lemma~\ref{lem:dict}(c), applied to
	\(\Lambda^{(i)}\), gives an edge of \(\cG_p^{-}\) from \(v(\Lambda^{(i)})\) to
	\(v(\Lambda^{(i+1)})\) and one in the opposite direction; if
	\(L^{(i)}\in\mathcal N(L^{(i+1)})\), the same holds by Lemma~\ref{lem:dict}(c) applied to
	\(\Lambda^{(i+1)}\). So \((A,\theta)\) is joined to \(v(\Lambda^{(n)})\) by a path of
	\(n\le2\) edges. It remains to see that \(v(\Lambda^{(n)})\) is hyperbolic at \(2\). Let
	\(f_1,f_2\) be an \(R_2\)-basis of \(L_{\mathrm h}\) that is hyperbolic for \(H_0\): for
	\(p\equiv7\pmod8\) it exists by (a), and otherwise
	\(L_{\mathrm h}=T_2A_0\) and \(A_0\) is hyperbolic at \(2\). The Weil form of
	\(v(\Lambda^{(n)})\) on \(\Lambda^{(n)}_2=gL_{\mathrm h}\) is \(cE_0\), and so its
	Hermitian form is \(cH_0\), with \(c=c(\Lambda^{(n)})\), whose \(2\)-adic valuation is
	\(k(gL_{\mathrm h})=k(L_{\mathrm h})-v_2(\mu(g))=-v_2(\mu(g))\) by \eqref{eq:dual}. The
	vectors \(gf_1,gf_2\) form an \(R_2\)-basis of \(gL_{\mathrm h}\), because \(g\) is
	\(\K_2\)-linear, and \(cH_0(gf_i,gf_j)=c\mu(g)H_0(f_i,f_j)\) with
	\(\rho=c\mu(g)\in\Z_2^{\times}\). Hence \(\rho^{-1}gf_1,gf_2\) is an \(R_2\)-basis of
	\(gL_{\mathrm h}\) which is hyperbolic for \(cH_0\), and \(v(\Lambda^{(n)})\) is
	hyperbolic at~\(2\).
\end{proof}

\subsection{The groups \texorpdfstring{$\nu(U_X)$}{nu(U\_X)}}\label{ss:odd-stab}

By Lemma~\ref{lem:isog} and Lemma~\ref{lem:quat}(a), for
\(\alpha\in\K_2^{\times}\) and \(b\in\Bq_2^{\times}\) the determinant of
\(m(\alpha,b)=\alpha b\) over \(\K_2\) is \(\alpha^{2}\nrd(b)\) and its multiplier is
\(\Nm(\alpha)\nrd(b)\), so
\begin{equation}\label{eq:numab}
	\nu\bigl(m(\alpha,b)\bigr)=\bigl(\alpha/\bar\alpha,\ \Nm(\alpha)\nrd(b)\bigr),
\end{equation}
and the elements of \(\ker m\) have \(\nu=(1,1)\).

\begin{lemma}\label{lem:nuUX}
	\begin{enumerate}[label=\textup{(\alph*)},leftmargin=*]
		\item If \(p\equiv7\pmod8\), then \(\nu(U_X)=O_2^{1}\times\Z_2^{\times}\) for
		\(X\in\{\cls{OO},\cls{RO},\cls{RR}_{\mathrm n},\cls{RR}_{\mathrm a}\}\); here
		\(O_2^{1}=\{(a,a^{-1}):a\in\Z_2^{\times}\}\) has infinite index in \(\K_2^{1}\).
		\item If \(p\equiv3\pmod8\), then \(\nu(U_{\cls{OO}})=\K_2^{1}\times\Z_2^{\times}\)
		and \(\nu(U_{\cls{RR}_{\mathrm a}})=\nu(U_{\cls{RR}_{\mathrm n}})=\Omega_R\times
		\Z_2^{\times}\), where \(\Omega_R=\{\alpha/\bar\alpha:\alpha\in R_2^{\times}\}\) has
		index \(3\) in \(\K_2^{1}\).
		\item If \(p\equiv1\pmod4\), then \(\nu(U_{\cls N_{\mathrm a}})=\Omega_N\times
		\Z_2^{\times}\), where \(\Omega_N=\{\alpha/\bar\alpha:\alpha\in O_2^{\times}\}\) has
		index \(2\) in \(\K_2^{1}\), and
		\(\nu(U_{\cls N_{-}})=\K_2^{1}\times\Z_2^{\times}\).
	\end{enumerate}
\end{lemma}

\begin{proof}
	Let \(\vartheta(\alpha)=\alpha/\bar\alpha\). As \(\nu\) is a homomorphism,
	\(\nu(U_X)\) is generated by the images of generators of
	\(m^{-1}(U_X)\). For every \(X\), \(\nu(U_X)\subset\K_2^{1}\times\Z_2^{\times}\), as
	\(\mu(g)\in\Z_2^{\times}\) for \(g\) in the stabiliser of a lattice of \(W_2\), by
	\eqref{eq:dual}.

	(a) In the coordinates of Lemma~\ref{lem:loc7coord}, \((g,\mu)\) acts on \(V'\) by
	\(g\) and on \(V''\) by \(\mu g^{-\mathsf T}\), and \(\K_2=\Q_2\times\Q_2\) acts on
	\(V'\) through the first and on \(V''\) through the second factor. So the
	determinant of \((g,\mu)\) over \(\K_2\) is \((\det g,\mu^{2}/\det g)\), and
	\(\nu(g,\mu)=((\det g/\mu,\mu/\det g),\mu)\). By Lemma~\ref{lem:loc7lattices}(d),
	\(U_X=\Gamma_X\times\Z_2^{\times}\) with \(I_0\subset\Gamma_X\subset K_0\), and
	\(I_0\) contains \(\diag(d,1)\) for every \(d\in\Z_2^{\times}\). Hence
	\(\nu(U_X)=\{((d/\mu,\mu/d),\mu):d,\mu\in\Z_2^{\times}\}=O_2^{1}\times\Z_2^{\times}\).
	The quotient \(\K_2^{1}/O_2^{1}\) is isomorphic to \(\Z\) through
	\((a,a^{-1})\mapsto v_2(a)\).

	(b) By Lemma~\ref{lem:stab3}, \(m^{-1}(U_{\cls{OO}})=\ker(m)(O_2^{\times}\times K_0)\),
	\(m^{-1}(U_{\cls{RR}_{\mathrm a}})=\ker(m)(R_2^{\times}\times K_0)\) and
	\(m^{-1}(U_{\cls{RR}_{\mathrm n}})=\ker(m)(R_2^{\times}\times I_0)\). As
	\(\nrd(K_0)=\nrd(I_0)=\Z_2^{\times}\), \eqref{eq:numab} gives
	\(\nu(U_{\cls{OO}})=\vartheta(O_2^{\times})\times\Z_2^{\times}\) and
	\(\nu(U_{\cls{RR}_{\mathrm a}})=\nu(U_{\cls{RR}_{\mathrm n}})=\Omega_R\times\Z_2^{\times}\).
	By Hilbert's Theorem~90 and \(\K_2^{\times}=2^{\Z}O_2^{\times}\), \(\vartheta\) maps
	\(O_2^{\times}\) onto \(\K_2^{1}\), with kernel \(O_2^{\times}\cap\Q_2^{\times}=\Z_2^{\times}\).
	So \(\vartheta(O_2^{\times})=\K_2^{1}\) and
	\([\K_2^{1}:\Omega_R]=[O_2^{\times}:R_2^{\times}\Z_2^{\times}]=[O_2^{\times}:R_2^{\times}]=3\)
	(Lemma~\ref{lem:picker}(a)).

	(c) By Lemma~\ref{lem:stab1},
	\(m^{-1}(U_{\cls N_{\mathrm a}})=\ker(m)(O_2^{\times}\times K_0)\), which gives
	\(\nu(U_{\cls N_{\mathrm a}})=\Omega_N\times\Z_2^{\times}\). Recall
	\(\K_2^{\times}=\varpi^{\Z}O_2^{\times}\), \(\varpi^{2}=2u_0\) with \(u_0\in O_2^{\times}\),
	and \(\Nm(\varpi)=1+p\). If
	\(\vartheta(\varpi)\in \Omega_N\), say \(\varpi/\bar\varpi=u/\bar u\) with
	\(u\in O_2^{\times}\), then \(\varpi\bar u\) is fixed by the conjugation, so it
	lies in \(\Q_2^{\times}\); but its \(\varpi\)-adic valuation is \(1\), while the
	elements of \(\Q_2^{\times}\) have even \(\varpi\)-adic valuation, since \(2\) is
	ramified in \(\K\). So \(\vartheta(\varpi)\notin \Omega_N\). On the other hand
	\(\vartheta(\varpi)^{2}=\vartheta(2u_0)=\vartheta(u_0)\in \Omega_N\), and
	\(\K_2^{1}=\vartheta(\K_2^{\times})\) is generated by \(\Omega_N\) and \(\vartheta(\varpi)\).
	Hence \([\K_2^{1}:\Omega_N]=2\). By Lemma~\ref{lem:stab1}, \(m^{-1}(U_{\cls N_{-}})\)
	contains \(O_2^{\times}\times I_0\) and \((\varpi^{-1},\eta)\), where
	\(\nrd(\eta)=\det\eta=-2\). By \eqref{eq:numab} and \(\nrd(I_0)=\Z_2^{\times}\),
	\(\nu(U_{\cls N_{-}})\) contains \(\Omega_N\times\Z_2^{\times}\) and
	\(\nu(m(\varpi^{-1},\eta))=(\bar\varpi/\varpi,\,-2/(1+p))\) with
	\(-2/(1+p)\in\Z_2^{\times}\). So
	\(\nu(U_{\cls N_{-}})\supset\langle \Omega_N,\bar\varpi/\varpi\rangle\times\Z_2^{\times}
	=\K_2^{1}\times\Z_2^{\times}\), and equality holds.
\end{proof}

\section{Local and global facts}\label{app:facts}

This appendix proves the facts on the objects of \(\cA_\eps\) and on their
\(\ell\)-adic modules that are used in the paper; most of them are standard, and we
include proofs to keep the paper self-contained.

\subsection{Conventions on abelian varieties}\label{ss:conv}

Recall from the Notation in Section~\ref{sec:intro} that
\(R_\ell=\Z_\ell[T]/(T^{2}-\eps p)\), with \(\pi\) the class of \(T\), and that \(O_\ell\)
is the maximal order of \(R_\ell\otimes\Q\). One has
\(R_\ell=O_\ell\) unless \(\ell=2\) and \(\eps p\equiv1\pmod4\): if \(\ell\nmid2p\) the
discriminant \(4\eps p\) of \(T^{2}-\eps p\) is a unit; if \(\ell=p\), \(T^{2}-\eps p\) is an
Eisenstein polynomial; if \(\ell=2\) and \(\eps p\equiv3\pmod4\), so is
\((T+1)^{2}-\eps p=T^{2}+2T+1-\eps p\), as \(1-\eps p\equiv2\pmod4\). If \(\ell=2\) and
\(\eps p\equiv1\pmod4\), then \(\xi=(1+\pi)/2\) satisfies \(\xi^{2}-\xi+(1-\eps p)/4=0\),
whose discriminant \(\eps p\) is a unit, so \(O_2=\Z_2[\xi]\) and
\(R_2=\Z_2+2\Z_2\xi=\Z_2+2O_2\).

Let \(\sigma\) be the automorphism \(c\mapsto c^{p}\) of \(\bar\F_p\). For a
quasi-projective variety \(Y\) over \(\bar\F_p\), \(Y^{\sigma}\) is the variety obtained by
applying \(\sigma\) to the coefficients of its equations, and \(\psi^{\sigma}\) is the
conjugate of a morphism \(\psi\); the map \(y\mapsto\sigma y\), which applies \(\sigma\) to
the coordinates, is a bijection \(Y(\bar\F_p)\to Y^{\sigma}(\bar\F_p)\), and
\(\psi^{\sigma}(\sigma y)=\sigma(\psi(y))\). If \(Y\) comes from a variety over
\(\F_{p^{n}}\), then \(Y^{\sigma^{n}}=Y\), and the Frobenius endomorphism of a variety over
\(\F_{p^{n}}\) acts on its \(\bar\F_p\)-points as \(\sigma^{n}\). Galois descent
\cite[Chapter~III, Proposition~1.13(a)]{MilneAV}, applied to a finite extension of
\(\F_{p^{n}}\) over which the objects involved are defined, gives the following: a
morphism \(X_{\bar\F_p}\to X'_{\bar\F_p}\), for varieties \(X,X'\) over \(\F_{p^{n}}\), is
defined over \(\F_{p^{n}}\) if and only if it commutes with \(\sigma^{n}\) on the
\(\bar\F_p\)-points; a closed subvariety \(Z\) of \(X_{\bar\F_p}\) is defined over
\(\F_{p^{n}}\) if and only if \(\sigma^{n}(Z(\bar\F_p))=Z(\bar\F_p)\); and if \(Y\) is a
variety over \(\F_{p^{2}}\) and \(f\colon Y^{\sigma}\to Y\) is an isomorphism with
\(f\circ f^{\sigma}=\mathrm{id}_Y\), there are a variety \(X\) over \(\Fp\) and an
isomorphism \(X_{\F_{p^{2}}}\to Y\) through which \(\sigma\) acts on \(X(\bar\F_p)\) as
\(y\mapsto f(\sigma y)\), and morphisms compatible with such isomorphisms \(f\) descend
in the same way.

A polarisation of an abelian variety \(A\) is an isogeny \(\lambda\colon A\to A^{\vee}\)
which over \(\bar\F_p\) is of the form \(\lambda_{\mathcal L}\colon a\mapsto
t_a^{*}\mathcal L\otimes\mathcal L^{-1}\) for an ample invertible sheaf \(\mathcal L\),
where \(t_a\) is the translation by \(a\) \cite[Chapter~I, \S11]{MilneAV}; a
\(\Q\)-polarisation is a positive rational multiple of one. For a quasi-isogeny
\(f\colon A\to A'\) and a \(\Q\)-polarisation \(\lambda\) of \(A'\) we put
\(f^{*}\lambda=f^{\vee}\lambda f\). The Rosati involution
\(b\mapsto b^{\dagger}=\lambda^{-1}b^{\vee}\lambda\) of \(\End^{0}(A)\) is \(\Q\)-linear and
anti-multiplicative, satisfies \(E_\lambda(bx,y)=E_\lambda(x,b^{\dagger}y)\) on
\(T_\ell A\otimes\Q\) for \(\ell\ne p\), where \(E_\lambda(x,y)=e_\ell(x,\lambda y)\), and \(\Tr(bb^{\dagger})>0\) for \(b\ne0\)
\cite[Chapter~I, \S14 and Theorem~14.3]{MilneAV}, where \(\Tr\) is the trace on
\(T_\ell A\otimes\Q\) \cite[Chapter~I, Proposition~10.20]{MilneAV}; for a quasi-isogeny
\(\gamma\) of \(A\), \(\gamma^{*}\lambda=\gamma^{\vee}\lambda\gamma=\lambda\gamma^{\dagger}\gamma\),
by the definition of \(\dagger\). For an elliptic curve \(E\),
\(\lambda_E=\lambda_{\mathcal O(0)}\) is its principal polarisation. For a homomorphism
\(g\colon E\to E'\) of elliptic curves put \(\hat g=\lambda_E^{-1}g^{\vee}\lambda_{E'}\), the
dual isogeny of \(g\) (or \(0\)). Then \(\hat gg=\deg g\): as \(g\circ t_a=t_{g(a)}\circ g\),
we have \(g^{\vee}\lambda_{\mathcal M}g=\lambda_{g^{*}\mathcal M}\) for every invertible sheaf
\(\mathcal M\) on \(E'\); the sheaf \(g^{*}\mathcal O(0')\) has degree \(\deg g\); and
\(\lambda_{\mathcal N}=(\deg\mathcal N)\lambda_E\) for every invertible sheaf \(\mathcal N\)
on \(E\), by the theorem of the square \cite[Chapter~I, Theorem~5.5]{MilneAV}, as the
invertible sheaves of degree \(0\) on \(E\) lie in \(\Pic^{0}(E)\)
\cite[Chapter~I, \S8, Definition of \(\Pic^{0}(A)\)]{MilneAV}. A homomorphism
\(g=(g_{ij})\colon E_1\times E_2\to E'_1\times E'_2\), with \(g_{ij}\colon E_j\to E'_i\), has
dual \((g_{ji}^{\vee})\), and \(\lambda_{E_1}\times\lambda_{E_2}\) denotes the product
polarisation.

For an abelian variety \(A\) over \(\Fp\), \(T_\ell A\) is the Tate module if \(\ell\ne p\),
and \(T_pA\) is the covariant Dieudonn\'e module, as in \cite[\S2.6]{XueYu2020} and
\cite[\S5.1]{XueYu2021}; the module of \cite{Waterhouse69} is the contravariant one, its
dual, and the results of \cite{Waterhouse69} that we use at \(p\) transfer to it by
duality \cite[\S1.2]{Waterhouse69}. Over \(\Fp\) the operators \(F\) and \(V\) of
\(T_pA\) are \(\Z_p\)-linear, \(\pi_A\) acts as \(F\) with the normalisation of
\cite[\S2.6]{XueYu2020} (with the opposite normalisation it acts as \(V\)), and the other
operator is \(p\pi_A^{-1}\). If \(\pi_A^{2}=\eps p\), then \(p\pi_A^{-1}=\eps\pi_A\), so the
\(\Z_p\)-lattices in \(T_pA\otimes\Q\) that are stable under \(F\) and \(V\) are exactly the
\(\pi_A\)-stable ones.

\subsection{Polarised \texorpdfstring{$\ell$}{l}-adic modules}\label{ss:ladic}

\begin{definition}[cf.~{\cite[Definition~A.1]{III}}]\label{def:ladic}
	Let \(\ell\) be a prime. A \emph{polarised \(\ell\)-adic module of sign \(\eps\)} is a
	triple \((L,\pi,E)\) consisting of a free \(\Z_\ell\)-module \(L\) of rank four, an
	endomorphism \(\pi\) of \(L\) with \(\pi^{2}=\eps p\) and characteristic polynomial
	\((T^{2}-\eps p)^{2}\), and a perfect alternating form \(E\colon L\times L\to\Z_\ell\) with
	\(E(\pi x,y)=\eps E(x,\pi y)\). An isomorphism of such triples is a \(\Z_\ell\)-linear
	bijection that commutes with \(\pi\) and preserves \(E\). For \(\ell=2\),
	\(d(L)=\dim_{\F_2}\ker(\pi-1\mid L/2L)\); \(L\) is \emph{alternating} if
	\(E(x,\pi x)\in2\Z_2\) for all \(x\in L\); and the \emph{cell} of \(L\) is the pair formed
	by \(d(L)\) and the answer to the question whether \(L\) is alternating.
\end{definition}

Such a module is a module over \(R_\ell\), and \(L\otimes\Q\) is free of rank two over
\(R_\ell\otimes\Q\): this is clear if \(R_\ell\otimes\Q\) is a field, of degree two over
\(\Q_\ell\); otherwise \(R_\ell\otimes\Q=\Q_\ell\times\Q_\ell\), \(\pi\) has the two distinct
eigenvalues \(\pm s\) on \(L\otimes\Q\), with \(s^{2}=\eps p\), and both eigenspaces have
dimension two by the condition on the characteristic polynomial.

\subsection{Weil restrictions}\label{ss:weilres}

\begin{definition}\label{def:weilres}
	Let \(E\) be an elliptic curve over \(\F_{p^{2}}\); then \(E^{\sigma}\) is an elliptic curve
	over \(\F_{p^{2}}\) and \(E^{\sigma\sigma}=E\). A \emph{Weil restriction} of \(E\) is a
	principally polarised abelian surface \((A,\theta)\) over \(\Fp\) together with an
	isomorphism \(\iota\colon E\times E^{\sigma}\to A_{\F_{p^{2}}}\) of abelian surfaces over
	\(\F_{p^{2}}\) such that \(\iota^{*}\theta=\lambda_E\times\lambda_{E^{\sigma}}\) and
	\(\sigma(\iota(x,z))=\iota(\sigma z,\sigma x)\) for \(x\in E(\bar\F_p)\),
	\(z\in E^{\sigma}(\bar\F_p)\).
\end{definition}

Here \(\sigma z\in E^{\sigma\sigma}(\bar\F_p)=E(\bar\F_p)\). By Galois descent, the
restriction of scalars \(\operatorname{Res}_{\F_{p^{2}}/\Fp}E\) is \(A\), and \(\theta\) is
the polarisation of \cite[Theorem~1.3(c)]{HNR} and \cite[Theorem~3.1(3)]{GGR}, which over
\(\F_{p^{2}}\) is the product polarisation.

\begin{lemma}\label{lem:weilres}
	\begin{enumerate}[label=\textup{(\alph*)},leftmargin=*]
		\item Every elliptic curve \(E\) over \(\F_{p^{2}}\) has a Weil restriction.
		\item Let \((A,\theta)\) be a principally polarised abelian surface over \(\Fp\), and
		\(f\colon E_1\times E_2\to A_{\bar\F_p}\) an isomorphism, with elliptic curves
		\(E_1,E_2\) over \(\bar\F_p\), such that \(f^{*}\theta=\lambda_{E_1}\times\lambda_{E_2}\);
		we identify \(E_1\) and \(E_2\) with the subvarieties \(f(E_1\times0)\) and
		\(f(0\times E_2)\) of \(A_{\bar\F_p}\). If \(h\colon E'_1\times E'_2\to A_{\bar\F_p}\) is
		another such isomorphism, then \(\{h(E'_1\times0),h(0\times E'_2)\}=\{E_1,E_2\}\). The
		Frobenius endomorphism \(\pi_A\) maps \(E_i\) onto \(E_i^{\sigma}\), and
		\(\{E_1^{\sigma},E_2^{\sigma}\}=\{E_1,E_2\}\). For \(\ell\ne p\),
		\(T_\ell A=T_\ell E_1\oplus T_\ell E_2\), the two summands are orthogonal for \(E_\theta\),
		and \(E_\theta\) restricts to \(E_{\lambda_{E_i}}\) on \(T_\ell E_i\).
		\item In \textup{(b)}, if \(\pi_A(E_1)=E_1\), then \(E_1\) and \(E_2\) are defined over
		\(\Fp\), and \((A,\theta)\) is the product \(E_1\times E_2\) over \(\Fp\) with the
		product polarisation.
		\item In \textup{(b)}, if \(\pi_A(E_1)=E_2\), then \(E_1\) and \(E_2=E_1^{\sigma}\) are
		defined over \(\F_{p^{2}}\); the restrictions \(\varphi=\pi_A|_{E_1}\colon E_1\to E_2\) and
		\(\varphi'=\pi_A|_{E_2}\colon E_2\to E_1\) are isogenies of degree \(p\);
		\(\pi_A(x+z)=\varphi'z+\varphi x\) for \(x\in E_1\), \(z\in E_2\); and
		\(\varphi'\varphi=\pi_A^{2}|_{E_1}\) is the Frobenius endomorphism \(\pi_{E_1}\) of
		\(E_1\) over \(\F_{p^{2}}\). Finally \((A,\theta)\), with \(f\), is a Weil restriction of
		\(E_1\).
		\item Let \((A,\theta,\iota)\) be a Weil restriction of \(E\). Then \((A,\theta)\)
		and \(f=\iota\) satisfy the hypothesis of \textup{(b)}, with
		\(E_1=\iota(E\times0)\cong E\), and \(\pi_A(E_1)=E_2\); in particular \((A,\theta)\)
		is not isomorphic to a product of two elliptic curves over \(\Fp\) with the product
		polarisation. Moreover \(\pi_A^{2}=\iota(\pi_E\times\pi_{E^{\sigma}})\iota^{-1}\), and
		\(\pi_A^{2}=\eps p\) if and only if \(\pi_E=\eps p\).
	\end{enumerate}
\end{lemma}

\begin{proof}
	(a) Put \(Y=E\times E^{\sigma}\), so that \(Y^{\sigma}=E^{\sigma}\times E\), and let
	\(f\colon Y^{\sigma}\to Y\) be \((z,x)\mapsto(x,z)\). Then \(f^{\sigma}\colon Y\to Y^{\sigma}\)
	is \((x,z)\mapsto(z,x)\) and \(f\circ f^{\sigma}=\mathrm{id}_Y\). Galois descent gives a
	variety \(A\) over \(\Fp\) and an isomorphism \(\iota\colon Y\to A_{\F_{p^{2}}}\) with
	\(\sigma(\iota(x,z))=\iota(f(\sigma x,\sigma z))=\iota(\sigma z,\sigma x)\). The group law
	of \(Y\) and the polarisation \(\lambda_E\times\lambda_{E^{\sigma}}\) are compatible with
	\(f\), so they descend: \(A\) is an abelian surface over \(\Fp\), with a homomorphism
	\(\theta\colon A\to A^{\vee}\) such that \(\iota^{*}\theta=\lambda_E\times
	\lambda_{E^{\sigma}}\), which is a principal polarisation because it is one over
	\(\bar\F_p\).

	(b) Let \(g=h^{-1}f=(g_{ij})\), with \(g_{ij}\colon E_j\to E'_i\). The hypothesis
	\(g^{*}(\lambda_{E'_1}\times\lambda_{E'_2})=\lambda_{E_1}\times\lambda_{E_2}\) reads
	\(\sum_ig_{ij}^{\vee}\lambda_{E'_i}g_{ik}=\delta_{jk}\lambda_{E_j}\), that is,
	\(\sum_i\hat g_{ij}g_{ik}=\delta_{jk}\). For \(j=k\) this gives
	\(\deg g_{1j}+\deg g_{2j}=1\) (\S\ref{ss:conv}), so exactly one \(g_{ij}\) is non-zero,
	and it is an isomorphism; hence \(g\) maps the factor \(E_j\) onto the factor \(E'_i\), and
	\(f(E_j)=h(E'_i)\). As \(g\) is bijective, the two indices \(i\) obtained for \(j=1,2\) are
	different. Since \(A\) is defined over \(\Fp\), \(A_{\bar\F_p}^{\sigma}=A_{\bar\F_p}\) and
	\(\theta^{\sigma}=\theta\), so
	\(f^{\sigma}\colon E_1^{\sigma}\times E_2^{\sigma}\to A_{\bar\F_p}\) is again an isomorphism
	with \((f^{\sigma})^{*}\theta=\lambda_{E_1^{\sigma}}\times\lambda_{E_2^{\sigma}}\), and it maps
	the factor \(E_i^{\sigma}\) onto the conjugate of the subvariety \(E_i\). By what we have
	shown, \(\{E_1^{\sigma},E_2^{\sigma}\}=\{E_1,E_2\}\). As \(\pi_A\) acts on \(A(\bar\F_p)\)
	as \(\sigma\), \(\pi_A(E_i)=E_i^{\sigma}\). For \(\ell\ne p\), \(f\) gives
	\(T_\ell A=T_\ell E_1\oplus T_\ell E_2\), and
	\(E_\theta(f(a),f(a'))=E_{f^{*}\theta}(a,a')\) by
	\cite[Chapter~I, Proposition~13.2(b)]{MilneAV}. Writing
	\(\lambda_{E_1}\times\lambda_{E_2}=\sum_i\mathrm{pr}_i^{\vee}\lambda_{E_i}\mathrm{pr}_i\) with
	the projections \(\mathrm{pr}_i\), \cite[Chapter~I, Proposition~13.2(a)]{MilneAV} gives,
	for \(a\in T_\ell E_j\), \(a'\in T_\ell E_k\),
	\(E_{f^{*}\theta}(a,a')=\sum_ie_\ell(\mathrm{pr}_ia,\lambda_{E_i}\mathrm{pr}_ia')\), which is
	\(E_{\lambda_{E_j}}(a,a')\) if \(j=k\) and \(0\) otherwise.

	(c) Here \(E_1^{\sigma}=E_1\), hence \(E_2^{\sigma}=E_2\) by (b), as \(E_1\ne E_2\). By
	Galois descent \(E_1\) and \(E_2\) are defined over \(\Fp\), and they are elliptic curves
	over \(\Fp\), with origin \(0\in A(\Fp)\). The morphism \(E_1\times E_2\to A\),
	\((x,z)\mapsto x+z\), is defined over \(\Fp\), and over \(\bar\F_p\) it is \(f\); its
	inverse commutes with \(\sigma\), so it is an isomorphism over \(\Fp\), and it pulls
	\(\theta\) back to \(\lambda_{E_1}\times\lambda_{E_2}\), as one checks over \(\bar\F_p\).

	(d) Here \(E_1^{\sigma}=E_2\) and \(E_2^{\sigma}=E_1\) by (b), so \(E_i^{\sigma^{2}}=E_i\),
	and \(E_1\), \(E_2\) are defined over \(\F_{p^{2}}\). As
	\(\pi_A(E_1(\bar\F_p))=\sigma(E_1(\bar\F_p))=E_2(\bar\F_p)\), the restriction \(\varphi\) of
	\(\pi_A\) to \(E_1\) is a homomorphism \(E_1\to E_2\), with finite kernel since \(\pi_A\) is
	an isogeny; so \(\varphi\) is an isogeny, and likewise \(\varphi'\). Through \(f\) we have
	\(\theta=\lambda_{E_1}\times\lambda_{E_2}\) and
	\(\pi_A=\bigl(\begin{smallmatrix}0&\varphi'\\ \varphi&0\end{smallmatrix}\bigr)\), that is,
	\(\pi_A(x+z)=\varphi'z+\varphi x\). The Rosati involution of \(\theta\) maps \(\pi_A\) to
	\(\bigl(\begin{smallmatrix}0&\hat\varphi\\ \hat\varphi'&0\end{smallmatrix}\bigr)\), so
	\(\pi_A^{\dagger}\pi_A=\diag(\hat\varphi\varphi,\hat\varphi'\varphi')
	=\diag(\deg\varphi,\deg\varphi')\). Since \(\pi_A^{\dagger}\pi_A=p\)
	\cite[Chapter~II, Lemma~1.2]{MilneAV}, \(\deg\varphi=\deg\varphi'=p\). Next,
	\(\pi_A^{2}=\diag(\varphi'\varphi,\varphi\varphi')\) acts on \(A(\bar\F_p)\) as
	\(\sigma^{2}\); so \(\varphi'\varphi\) acts on \(E_1(\bar\F_p)\) as \(\sigma^{2}\), as does
	\(\pi_{E_1}\), and two endomorphisms of \(E_1\) that agree on \(E_1(\bar\F_p)\) are equal.
	Finally the morphism \(E_1\times E_1^{\sigma}\to A_{\F_{p^{2}}}\), \((x,z)\mapsto x+z\),
	which over \(\bar\F_p\) is \(f\), is defined over \(\F_{p^{2}}\), and for
	\(x\in E_1(\bar\F_p)\), \(z\in E_2(\bar\F_p)\) we have \(\sigma(x+z)=\sigma z+\sigma x\)
	with \(\sigma z\in E_1(\bar\F_p)\), \(\sigma x\in E_2(\bar\F_p)\); so \((A,\theta)\) is a
	Weil restriction of \(E_1\).

	(e) The first assertion holds by Definition~\ref{def:weilres}. For
	\(x\in E(\bar\F_p)\), \(\pi_A(\iota(x,0))=\sigma(\iota(x,0))=\iota(0,\sigma x)\), so
	\(\pi_A(E_1)=E_2\ne E_1\). If \(u\colon E'_1\times E'_2\to A\) were an isomorphism over
	\(\Fp\) pulling \(\theta\) back to the product polarisation, then
	\(\{u(E'_1),u(E'_2)\}=\{E_1,E_2\}\) by (b), and
	\(\pi_A(u(E'_1))=u(\pi_{E'_1\times E'_2}(E'_1))=u(E'_1)\), which contradicts
	\(\pi_A(E_1)=E_2\) and \(\pi_A(E_2)=E_1\). Finally
	\(\sigma^{2}(\iota(x,z))=\iota(\sigma^{2}x,\sigma^{2}z)\), so
	\(\pi_A^{2}=\iota(\pi_E\times\pi_{E^{\sigma}})\iota^{-1}\), and
	\(\pi_{E^{\sigma}}=(\pi_E)^{\sigma}\). Hence \(\pi_A^{2}=\eps p\) if and only if
	\(\pi_E=\eps p\) and \((\pi_E)^{\sigma}=\eps p\), that is, if and only if \(\pi_E=\eps p\).
\end{proof}

\subsection{Supersingular elliptic curves}\label{ss:ssec}

\begin{lemma}\label{lem:ssec}
	\begin{enumerate}[label=\textup{(\alph*)},leftmargin=*]
		\item Let \(E\) be an elliptic curve over \(\Fp\). Then \(\pi_E^{2}\ne p\), and \(E\) is
		supersingular if and only if \(\pi_E^{2}=-p\). The supersingular elliptic curves over
		\(\Fp\) exist and form one isogeny class; for each of them
		\(\End^{0}_{\Fp}(E)=\Q(\pi_E)\), which we identify with \(\K\) through
		\(\pi_E\mapsto\sqrt{-p}\), and the rings \(\End_{\Fp}(E)\), for \(E\) in this class, are
		exactly the orders of \(\K\) that contain \(\pi_E\) and have conductor prime to \(p\).
		\item For \(\eps\in\{\pm1\}\) there is an elliptic curve \(E\) over \(\F_{p^{2}}\) with
		\(\pi_E=\eps p\), and every such curve is supersingular.
		\item A product of two supersingular elliptic curves over \(\Fp\), with the product
		polarisation, is an object of \(\cA_{-1}\), and a Weil restriction of an elliptic curve
		\(E/\F_{p^{2}}\) with \(\pi_E=\eps p\) is an object of \(\cA_\eps\).
	\end{enumerate}
\end{lemma}

\begin{proof}
	(a) The characteristic polynomial of \(\pi_E\) is \(T^{2}-tT+p\) with \(t\in\Z\), and
	\(\pi_E^{2}-t\pi_E+p=0\) by the Cayley--Hamilton theorem on \(T_\ell E\otimes\Q\)
	\cite[Chapter~2, p.~526, and the proof of Theorem~4.1]{Waterhouse69}. If
	\(\pi_E^{2}=\eps p\), then \(t\pi_E=(\eps+1)p\); for \(\eps=+1\) this forces \(t\ne0\) and
	makes \(\pi_E=2p/t\) a rational number of square \(p\), which is impossible. By
	\cite[Theorem~4.1]{Waterhouse69}, applied over \(\Fp\), the isogeny classes of elliptic
	curves over \(\Fp\) correspond to the traces \(t\), and, as \(p\ne2,3\), the supersingular
	ones are those of case~(5) of that theorem (trace \(0\)). If \(t=0\), then
	\(\pi_E^{2}=-p\); conversely, if \(\pi_E^{2}=-p\), then \(t\pi_E=0\), so \(t=0\). This
	proves the first two assertions and shows that the supersingular curves exist and form one
	isogeny class. For them \(T^{2}+p\) is irreducible, and
	\(\End^{0}_{\Fp}(E)=\Q(\pi_E)\) \cite[Chapter~2, p.~527]{Waterhouse69}. By
	\cite[Theorem~4.2, case~(3)]{Waterhouse69} the rings \(\End_{\Fp}(E)\), for \(E\) in this
	class, are exactly the orders of \(\K\) that contain \(\pi_E\) and have conductor prime to
	\(p\).

	(b) By \cite[Theorem~4.1, case~(2)]{Waterhouse69}, applied over \(\F_{p^{2}}\), there is an
	elliptic curve \(E/\F_{p^{2}}\) whose Frobenius endomorphism has characteristic polynomial
	\((T-\eps p)^{2}\), and then \(\pi_E=\eps p\), because \((\pi_E-\eps p)^{2}=0\) and the
	square of a non-zero endomorphism of an elliptic curve, which is surjective, is not zero.
	If \(\pi_E=\eps p\), the trace \(2\eps p\) of \(\pi_E\) is divisible by \(p\), so \(E\) is
	not in case~(1) of \cite[Theorem~4.1]{Waterhouse69}, and it is supersingular.

	(c) A product \(E_1\times E_2\) of supersingular elliptic curves over \(\Fp\), with the
	product polarisation, is a principally polarised abelian surface over \(\Fp\) with
	Frobenius endomorphism \(\pi_{E_1}\times\pi_{E_2}\), whose square is \(-p\) by (a). A Weil
	restriction of \(E\) is a principally polarised abelian surface over \(\Fp\)
	(Definition~\ref{def:weilres}), and its Frobenius endomorphism has square \(\eps p\) if
	\(\pi_E=\eps p\), by Lemma~\ref{lem:weilres}(e).
\end{proof}

\subsection{The groupoid \texorpdfstring{$\cA_\eps$}{A\_eps}}\label{ss:Aeps}

\begin{lemma}[cf.~{\cite[Lemma~A.7]{III}}]\label{lem:Aeps}
	Let \((A,\theta)\in\cA_\eps\).
	\begin{enumerate}[label=\textup{(\alph*)},leftmargin=*]
		\item The characteristic polynomial of \(\pi_A\) is \((T^{2}-\eps p)^{2}\),
		\(\pi_A^{\dagger}=\eps\pi_A\), \(A\) is superspecial, and for every prime \(\ell\),
		\(T_\ell(A,\theta)=(T_\ell A,\pi_A,E_\theta)\) is a polarised \(\ell\)-adic module of sign
		\(\eps\).
		\item \((A,\theta)\) is exactly one of the following: the Jacobian of a superspecial
		curve \(C/\Fp\) of genus two with Weil polynomial \((T^{2}-\eps p)^{2}\); a product of
		two supersingular elliptic curves over \(\Fp\) with the product polarisation, which
		occurs only for \(\eps=-1\); a Weil restriction of a supersingular elliptic curve
		\(E/\F_{p^{2}}\) with \(\pi_E=\eps p\).
		\item Let \(\ell\ne p\), and identify \(\Z_\ell(1)\) with \(\Z_\ell\) through a generator
		\((\zeta_n)_n\). Reduction modulo \(\ell\) identifies \(T_\ell A/\ell T_\ell A\) with
		\(A[\ell](\bar\F_p)\), on which \(\pi_A\) acts as \(\sigma\), and the Weil pairing
		\(e^{\theta}_{\ell}\) of \(\theta\) on \(A[\ell]\) is
		\((\bar x,\bar y)\mapsto\zeta_1^{E_\theta(x,y)}\). In particular
		\(d(T_2A)=\dim_{\F_2}A[2]^{\pi}\), and \(T_2A\) is alternating if and only if
		\(e^{\theta}_{2}(x,\pi x)=1\) for all \(x\in A[2]\).
	\end{enumerate}
\end{lemma}

\begin{proof}
	(a) The characteristic polynomial \(P_A\in\Z[T]\) of \(\pi_A\) is monic of degree four,
	and it is the characteristic polynomial of \(\pi_A\) on \(T_\ell A\otimes\Q\) for
	\(\ell\ne p\) and on \(T_pA\otimes\Q\) \cite[Chapter~2, p.~526]{Waterhouse69}. As
	\(\pi_A^{2}=\eps p\), every root of \(P_A\) is a root of \(T^{2}-\eps p\), which is
	irreducible over \(\Q\); so every irreducible factor of \(P_A\) over \(\Q\) is
	\(T^{2}-\eps p\), and \(P_A=(T^{2}-\eps p)^{2}\). By
	\cite[Chapter~II, Lemma~1.2]{MilneAV}, \(\pi_A^{\dagger}\pi_A=p\), so
	\(\pi_A^{\dagger}=p\pi_A^{-1}=\eps\pi_A\). On \(T_pA\) the operators \(F\) and
	\(V=pF^{-1}\) are \(\pi_A\) and \(\eps\pi_A\), so \(FT_pA=VT_pA\), that is,
	\(\pi_A^{2}T_pA=pT_pA\); hence \(A\) is superspecial
	\cite[proof of Proposition~5.1, p.~1623]{XYY}, \cite[\S3.2]{XueYu2020}. The module
	\(T_\ell A\) is free of rank four over \(\Z_\ell\) \cite[\S\S1.1--1.2]{Waterhouse69}, and
	\(\pi_A^{2}=\eps p\) on it. For \(\ell\ne p\), \(E_\theta(x,y)=e_\ell(x,\theta y)\) is
	alternating \cite[Chapter~I, Proposition~13.2(d)]{MilneAV} and perfect, since
	\(e_\ell\colon T_\ell A\times T_\ell A^{\vee}\to\Z_\ell(1)\) is perfect and \(\theta\) is an
	isomorphism, and
	\(E_\theta(\pi_Ax,y)=E_\theta(x,\pi_A^{\dagger}y)=\eps E_\theta(x,\pi_Ay)\) by
	\S\ref{ss:conv}. For \(\ell=p\), \(E_\theta\) is a non-degenerate alternating form,
	perfect on \(T_pA\) because \(\theta\) is principal, with
	\(E_\theta(Fx,y)=E_\theta(x,Vy)\) \cite[\S\S2.6--2.7, (2.12)]{XueYu2020} (stated there for
	a simple isogeny class, which plays no role); as
	\(\{F,V\}=\{\pi_A,p\pi_A^{-1}\}=\{\pi_A,\eps\pi_A\}\), this gives
	\(E_\theta(\pi_Ax,y)=\eps E_\theta(x,\pi_Ay)\).

	(b) By \cite[Theorem~1.3]{HNR}, a theorem of Weil stated there for an arbitrary base
	field, applied over \(\bar\F_p\), which has no quadratic extension, \((A,\theta)\) is
	over \(\bar\F_p\) either the Jacobian of a curve of genus two or a product of two
	elliptic curves with the product polarisation, and not both. In the first case, by
	\cite[Theorem~1.3]{HNR} over \(\Fp\), \((A,\theta)\) is the Jacobian of a curve \(C\) of
	genus two over \(\Fp\), a product of two polarised elliptic curves over \(\Fp\), or the
	restriction of scalars of a polarised elliptic curve over \(\F_{p^{2}}\); the last two
	are products of polarised elliptic curves over \(\F_{p^{2}}\) (\S\ref{ss:weilres} and
	\cite[Theorem~3.1(3)]{GGR}), so \((A,\theta)\) is the Jacobian of \(C\). The Weil
	polynomial of \(C\) is \(P_A=(T^{2}-\eps p)^{2}\), and \(C\) is superspecial by (a). In
	the second case, by Lemma~\ref{lem:weilres}(b)--(d), \((A,\theta)\) is a product
	\(E_1\times E_2\) over \(\Fp\) with the product polarisation, or a Weil restriction of an
	elliptic curve \(E_1/\F_{p^{2}}\). If \(A=E_1\times E_2\), then \(\pi_{E_i}^{2}=\eps p\), so
	\(\eps=-1\) and \(E_i\) is supersingular by Lemma~\ref{lem:ssec}(a). In the case of a Weil
	restriction, \(\pi_{E_1}=\pi_A^{2}|_{E_1}=\eps p\) by Lemma~\ref{lem:weilres}(d), and
	\(E_1\) is supersingular by Lemma~\ref{lem:ssec}(b). The three cases are exclusive:
	Jacobians are not products over \(\bar\F_p\), and Weil restrictions are not products over \(\Fp\)
	(Lemma~\ref{lem:weilres}(e)).

	(c) The map \(T_\ell A=\varprojlim A[\ell^{n}](\bar\F_p)\to A[\ell](\bar\F_p)\),
	\((x_n)\mapsto x_1\), is surjective with kernel \(\ell T_\ell A\), and \(\pi_A\) acts on the
	\(\ell\)-power torsion as the arithmetic Frobenius \cite[\S1.1]{Waterhouse69}. By the
	definition of \(e_\ell\) on Tate modules \cite[Chapter~I, \S13]{MilneAV},
	\(e_\ell(x,\theta y)=(e_{\ell^{n}}(x_n,\theta y_n))_n\), whose first component is the Weil
	pairing \(e^{\theta}_{\ell}(x_1,y_1)\); with our identification it is
	\(\zeta_1^{E_\theta(x,y)}\). For \(\ell=2\), \(\zeta_1=-1\), and the last assertions follow.
\end{proof}

\subsection{The Hermitian form}\label{ss:herm}

\begin{lemma}[cf.~{\cite[Lemma~A.10]{III}}]\label{lem:herm}
	Let \(\eps=-1\), \(\ell\) a prime, \((L,\pi,E)\) a polarised \(\ell\)-adic module of
	sign \(-1\), \(V=L\otimes\Q\), and \(\K_\ell=R_\ell\otimes\Q\), with the conjugation
	\(\bar\pi=-\pi\). The form \(H(x,y)=E(\pi x,y)+\pi E(x,y)\) on \(V\) is \(\K_\ell\)-linear
	in \(x\), satisfies \(H(y,x)=\overline{H(x,y)}\) and \(H(x,x)=-E(x,\pi x)\), takes values
	in \(R_\ell\) on \(L\), and \(E\) is the coefficient of \(\pi\) in \(H\). For every
	\(\pi\)-stable \(\Z_\ell\)-lattice \(M\subset V\),
	\(\{x\in V:H(x,M)\subset R_\ell\}=\{x\in V:E(x,M)\subset\Z_\ell\}\); in particular
	\(L=L^{\#}:=\{x\in V:H(x,L)\subset R_\ell\}\). If \((L',\pi,E')\) is a second polarised
	\(\ell\)-adic module of sign \(-1\), with Hermitian form \(H'\), a \(\Z_\ell\)-linear
	bijection \(L\to L'\) is an isomorphism if and only if it is \(R_\ell\)-linear and
	carries \(H\) to \(H'\). If \(L\) is free over \(R_\ell\), with a basis of Gram matrix
	\(\Xi\), then \(\det\Xi\in\Z_\ell^{\times}\).
\end{lemma}

\begin{proof}
	Every element of \(\K_\ell\) is \(a+b\pi\) with unique \(a,b\in\Q_\ell\), and
	\(R_\ell=\Z_\ell+\Z_\ell\pi\). Using \(\pi^{2}=-p\) and \(E(x,\pi y)=-E(\pi x,y)\),
	\[
	\begin{aligned}
	H(\pi x,y)&=-pE(x,y)+\pi E(\pi x,y)=\pi H(x,y),\\
	H(y,x)&=-E(x,\pi y)-\pi E(x,y)=E(\pi x,y)-\pi E(x,y)=\overline{H(x,y)},
	\end{aligned}
	\]
	and \(H(x,x)=E(\pi x,x)=-E(x,\pi x)\). An element \(x\in V\) satisfies
	\(H(x,M)\subset R_\ell\) if and only if \(E(x,y)\) and \(E(\pi x,y)=-E(x,\pi y)\) lie in
	\(\Z_\ell\) for all \(y\in M\), that is, as \(\pi M\subset M\), if and only if
	\(E(x,M)\subset\Z_\ell\); for \(M=L\) this set is \(L\), because \(E\) is perfect. A
	\(\Z_\ell\)-linear bijection \(g\colon L\to L'\) commutes with \(\pi\) if and only if it is
	\(R_\ell\)-linear, and then it carries \(E\) to \(E'\) if and only if it carries \(H\) to
	\(H'\), since \(E\) and \(E'\) are the coefficients of \(\pi\) in \(H\) and \(H'\), and
	\(H'(gx,gy)=E'(g\pi x,gy)+\pi E'(gx,gy)\). If \(e_1,e_2\) is an \(R_\ell\)-basis of \(L\),
	then \(\sum x_ie_i\in L^{\#}\) if and only if \((x_1,x_2)\Xi\in R_\ell^{2}\), so
	\(L^{\#}=L\) means that \(\Xi\in\GL_2(R_\ell)\); and \(\det\Xi\) is fixed by the
	conjugation, as \(\Xi^{\mathsf T}=\bar\Xi\), so
	\(\det\Xi\in R_\ell^{\times}\cap\Q_\ell=\Z_\ell^{\times}\).
\end{proof}

\subsection{Norms at \texorpdfstring{$2$}{2}}\label{ss:norms}

\begin{lemma}[cf.~{\cite[Lemma~A.11]{III}}]\label{lem:norms}
	Let \(\eps=-1\). The ring \(R_2\) is local, \(R_2/2R_2=\F_2[t]/(t^{2})\) with
	\(t=\pi-1\), and its units are the \(a+b\pi\) with \(a+b\) odd.
	\begin{enumerate}[label=\textup{(\alph*)},leftmargin=*]
		\item If \(p\equiv3\pmod4\), then \(\Nm(R_2^{\times})=\Z_2^{\times}\).
		\item If \(p\equiv1\pmod4\), then \(R_2\) is a discrete valuation ring with
		uniformiser \(\varpi=\pi-1\), \(\Nm(\varpi)=1+p\) is twice an odd number,
		\(\Nm(R_2^{\times})=1+4\Z_2\), and an element of \(\K_2^{\times}\) whose norm is a unit
		is a unit.
	\end{enumerate}
\end{lemma}

\begin{proof}
	\(R_2/2R_2=\F_2[T]/(T^{2}+p)=\F_2[T]/((T-1)^{2})\) is local with maximal ideal generated
	by \(t\), and \(R_2\) is finite over \(\Z_2\), so \(R_2\) is local and \(a+b\pi\) is a
	unit if and only if its image \(a+b\) in \(R_2/(2,t)=\F_2\) is non-zero. We have
	\(\Nm(a+b\pi)=a^{2}+pb^{2}\), and \(\Nm(R_2^{\times})\) is a subgroup of \(\Z_2^{\times}\)
	containing \((\Z_2^{\times})^{2}=1+8\Z_2\). (a) The units \(1\), \(1+2\pi\), \(\pi\),
	\(2+\pi\) have norms \(1\), \(1+4p\), \(p\), \(4+p\), which represent the four classes of
	\(\Z_2^{\times}\) modulo \(1+8\Z_2\). (b) The minimal polynomial of \(\varpi\) is
	\((X+1)^{2}+p=X^{2}+2X+(1+p)\), an Eisenstein polynomial as \(1+p\equiv2\pmod4\); so
	\(R_2=\Z_2[\varpi]\) is a discrete valuation ring with uniformiser \(\varpi\),
	\(\Nm(\varpi)=1+p\), and \(v_2(\Nm z)=v_\varpi(z)\) for \(z\in\K_2^{\times}\), which gives
	the last assertion. If \(a+b\) is odd, one of \(a,b\) is even and
	\(a^{2}+pb^{2}\equiv a^{2}+b^{2}\equiv1\pmod4\); and the norms \(1\) and
	\(1+4p\equiv5\pmod8\) occur, so \(\Nm(R_2^{\times})=1+4\Z_2\).
\end{proof}

\subsection{The sign \texorpdfstring{$+1$}{+1}}\label{ss:sympl}

\begin{lemma}[cf.~{\cite[Lemma~A.14]{III}}]\label{lem:sympl}
	Let \(\eps=+1\), \(\ell\) a prime, \((L,\pi,E)\) a polarised \(\ell\)-adic module of sign
	\(+1\), \(V=L\otimes\Q\) and \(\K_{+,\ell}=R_\ell\otimes\Q\). There is a unique
	\(\K_{+,\ell}\)-bilinear alternating form \(\Psi\colon V\times V\to\K_{+,\ell}\) with
	\(E=\Tr\circ\Psi\), where \(\Tr=\Tr_{\K_{+,\ell}/\Q_\ell}\). Let \(\mathfrak o\) be
	\(R_\ell\) or \(O_\ell\), and \(\gamma\) a generator of the dual
	\(\mathfrak o^{\vee}=\{z\in\K_{+,\ell}:\Tr(z\mathfrak o)\subset\Z_\ell\}\). If
	\(L\) is a free \(\mathfrak o\)-module of rank two, it has an \(\mathfrak o\)-basis in which
	\(\Psi=\gamma\det\); so two polarised \(\ell\)-adic modules of sign \(+1\) that are free
	over the same \(\mathfrak o\) are isomorphic. One has \(R_\ell^{\vee}=(2\pi)^{-1}R_\ell\),
	and \(O_2^{\vee}=\pi^{-1}O_2\) if \(p\equiv1\pmod4\).
\end{lemma}

\begin{proof}
	The algebra \(\K_{+,\ell}\) is \'etale over \(\Q_\ell\), so its trace form is
	non-degenerate, and for \(x,y\in V\) there is a unique \(\Psi(x,y)\in\K_{+,\ell}\) with
	\(E(ax,y)=\Tr(a\Psi(x,y))\) for all \(a\in\K_{+,\ell}\). It is \(\K_{+,\ell}\)-linear in
	\(x\) by construction, and in \(y\) because \(E(x,by)=E(bx,y)\) for \(b\in\K_{+,\ell}\),
	as \(E(\pi x,y)=E(x,\pi y)\); and
	\(E(ax,x)=E(x,ax)=-E(ax,x)\) gives \(\Psi(x,x)=0\). Uniqueness follows from the
	non-degeneracy of the trace form. In an \(\mathfrak o\)-basis \(e_1,e_2\) of \(L\),
	\(\Psi=c\det\) with \(c=\Psi(e_1,e_2)\), and \(c\in\K_{+,\ell}^{\times}\) since \(E\) is
	non-degenerate. For \(x\in V\) the set \(\{\det(x,y):y\in L\}\) is the
	\(\mathfrak o\)-module \(x_1\mathfrak o+x_2\mathfrak o\), and for an \(\mathfrak o\)-module
	\(I\subset\K_{+,\ell}\), \(\Tr(cI)\subset\Z_\ell\) if and only if
	\(cI\subset\mathfrak o^{\vee}\).
	Hence the dual of \(L\) for \(E\) is \(c^{-1}\gamma L\), and \(E\) is perfect if and only
	if \(c\in\gamma\mathfrak o^{\times}\); replacing \(e_1\) by \(c^{-1}\gamma e_1\) gives
	\(\Psi=\gamma\det\). Here \(\mathfrak o^{\vee}\) is generated by one element: for
	\(\mathfrak o=R_\ell\) by the computation below, and for \(\mathfrak o=O_\ell\) because
	\(O_\ell\) is a discrete valuation ring or a product of two, so that its fractional
	ideals are principal. The \(\Z_\ell\)-basis \(1,\pi\) of \(R_\ell\) has \(\Tr(1)=2\),
	\(\Tr(\pi)=0\), \(\Tr(\pi^{2})=2p\), so its dual basis is \(1/2\), \(\pi/(2p)=1/(2\pi)\), and
	\(R_\ell^{\vee}=(2\pi)^{-1}R_\ell\). If \(p\equiv1\pmod4\), the trace form on the basis
	\(1,\xi\) of \(O_2=\Z_2[\xi]\) has determinant \(p\), a unit, because
	\(\Tr(\xi)=1\) and \(\Tr(\xi^{2})=(p+1)/2\); so \(O_2^{\vee}=O_2\), and
	\(O_2^{\vee}=\pi^{-1}O_2\) as \(\Nm(\pi)=-p\) is a unit. Two modules free over
	\(\mathfrak o\), with bases in which \(\Psi=\gamma\det\), are isomorphic by the
	\(\mathfrak o\)-linear map matching the bases.
\end{proof}

\subsection{The primes other than \texorpdfstring{$2$}{2}}\label{ss:otherprimes}

\begin{lemma}[cf.~{\cite[Lemmas~A.12 and~A.15]{III}}]\label{lem:otherprimes}
	\begin{enumerate}[label=\textup{(\alph*)},leftmargin=*]
		\item Let \(\ell\nmid2p\). Any two polarised \(\ell\)-adic modules of sign \(\eps\) are
		isomorphic, and they are free of rank two over \(O_\ell\). For \(\eps=-1\) such a module
		has an \(O_\ell\)-basis that is hyperbolic for its Hermitian form, and one in which
		\(H=\langle1,1\rangle\).
		\item Let \(\ell=p\). For \(\eps=+1\) any two polarised \(p\)-adic modules are
		isomorphic, and they are free over \(O_p\). For \(\eps=-1\) a polarised \(p\)-adic
		module \(L\) has an \(R_p\)-basis in which \(H=\langle1,u\rangle\) with
		\(u\in\Z_p^{\times}\); two such modules are isomorphic if and only if the Hermitian
		spaces \(L\otimes\Q\) are isometric; if \(-u\) is a square, \(L\) has a hyperbolic
		basis; if \(-u\) is not a square, then \(L=\{v\in L\otimes\Q:H(v,v)\in\Z_p\}\).
	\end{enumerate}
\end{lemma}

\begin{proof}
	(a) Here \(R_\ell=O_\ell\) is \'etale over \(\Z_\ell\) (\S\ref{ss:conv}): it is
	\(\Z_\ell\times\Z_\ell\), with the conjugation exchanging the factors, or the ring of
	integers of the unramified quadratic extension of \(\Q_\ell\). The module \(L\) is free of
	rank two over \(O_\ell\): in the first case \(L=L_1\times L_2\) with \(\Z_\ell\)-modules
	\(L_i\) of rank two, by the condition on the characteristic polynomial
	(\S\ref{ss:ladic}). For \(\eps=+1\) apply Lemma~\ref{lem:sympl} with
	\(\mathfrak o=O_\ell\). Let \(\eps=-1\). In both cases the trace \(O_\ell\to\Z_\ell\) and
	the norm \(O_\ell^{\times}\to\Z_\ell^{\times}\) are surjective: in the second case the norm
	is surjective on the residue fields, and
	\(\Nm(1+\ell^{k}x)\equiv1+\ell^{k}\Tr(x)\pmod{\ell^{k+1}}\) for \(k\ge1\), so successive
	approximation applies. By Lemma~\ref{lem:herm}, \(H\) is \(O_\ell\)-valued on \(L\) and
	\(L=L^{\#}\); as in its proof, a free \(O_\ell\)-lattice \(N\) satisfies
	\(N=N^{\#}:=\{x:H(x,N)\subset O_\ell\}\) if and only if the Gram matrix of a basis of \(N\)
	is invertible over \(O_\ell\).

	Suppose \(O_\ell=\Z_\ell\times\Z_\ell\). Then the \(L_i\) are isotropic, and
	\(H(x_1,y_2)=(\beta(x_1,y_2),0)\) for \(x_1\in L_1\), \(y_2\in L_2\) with a pairing
	\(\beta\colon L_1\times L_2\to\Z_\ell\), which is perfect because \(L=L^{\#}\). For dual
	bases \(g_1,g_2\) of \(L_1\) and \(g_1^{*},g_2^{*}\) of \(L_2\), the vectors
	\(f_1=g_1+g_2^{*}\), \(f_2=g_2+g_1^{*}\) form a hyperbolic basis.

	Suppose that \(O_\ell\) is the ring of integers of a field; it is local, so some entry
	of the Gram matrix of a basis is a unit, and there are \(x,y\in L\) with \(H(x,y)=1\).
	If \(H(x',x')\in\ell\Z_\ell\) for all \(x'\in L\), then
	\(\Tr H(x',y')=H(x'+y',x'+y')-H(x',x')-H(y',y')\in\ell\Z_\ell\) for all \(x',y'\), which
	is false for \(x'=cx\), \(y'=y\) with \(\Tr c\in\Z_\ell^{\times}\). So there is \(x\) with
	\(H(x,x)\in\Z_\ell^{\times}\); then \(L=O_\ell x\oplus(x^{\perp}\cap L)\), via
	\(y\mapsto y-H(y,x)H(x,x)^{-1}x\), and \(x^{\perp}\cap L\) is free of rank one,
	\(O_\ell y\), with \(H(y,y)\in\Z_\ell^{\times}\), because the Gram determinant
	\(H(x,x)H(y,y)\) is a unit. Multiplying \(x\) and \(y\) by units of suitable norms gives a
	basis \(e_1,e_2\) with \(H=\langle1,1\rangle\). Let \(a\in O_\ell^{\times}\) with
	\(\Nm(a)=-1\). Then \(f_1=e_1+ae_2\) is isotropic, and \(H(f_1,e_1)=1\); with
	\(c\in O_\ell\) such that \(\Tr(c)=-H(e_1,e_1)=-1\), the vector \(f_2=e_1+cf_1\) satisfies
	\(H(f_2,f_2)=1+\Tr(c)=0\) and \(H(f_1,f_2)=1\). The Gram determinant of \(f_1,f_2\) is
	\(-1\), so they span a sublattice \(N\subset L\) with \(N=N^{\#}\), and
	\(L=L^{\#}\subset N^{\#}=N\); so \(f_1,f_2\) is a hyperbolic basis of \(L\).

	In both cases, if \(f_1,f_2\) is a hyperbolic basis and \(\Tr(c)=1\), then \(f_1+cf_2\) and
	\(f_1-\bar cf_2\) are orthogonal, of norms \(1\) and \(-1\), and they form a basis (the
	determinant of the change of basis is \(-1\)); and
	\(\langle1,-1\rangle\cong\langle1,1\rangle\), because \(-1\) is the norm of a unit. Finally,
	the \(O_\ell\)-linear map that matches hyperbolic bases of two such modules carries one
	Hermitian form to the other, so it is an isomorphism by Lemma~\ref{lem:herm}.

	(b) \(R_p=O_p=\Z_p[\pi]\) is a discrete valuation ring with uniformiser \(\pi\) and
	residue field \(\Fp\) (\S\ref{ss:conv}), so \(L\) is free of rank two over it. For
	\(\eps=+1\) apply Lemma~\ref{lem:sympl}. Let \(\eps=-1\). The Gram matrix of a basis is
	invertible, so some \(H(x,y)\) is \(1\); then \(\Tr H(x,y)=2\notin p\Z_p\), and, as in the
	proof of (a), there is \(x\in L\) with \(H(x,x)\in\Z_p^{\times}\), and
	\(H=\langle u_1,u_2\rangle\) in some basis, with \(u_i\in\Z_p^{\times}\). The conic
	\(u_1a^{2}+u_2b^{2}=1\) has a point over \(\Fp\), as the sets \(\{u_1a^{2}\}\) and
	\(\{1-u_2b^{2}\}\) have \((p+1)/2\) elements each, and it lifts to \(\Z_p\) by Hensel's
	lemma; the vector \(ae_1+be_2\) has norm \(1\) and is part of a basis, and splitting it
	off gives \(H=\langle1,u\rangle\). We have \(\Nm(a+b\pi)=a^{2}+pb^{2}\), so the norms of the
	units of \(R_p\) are the squares of \(\Z_p^{\times}\), by Hensel's lemma, and since
	\(v_p(\Nm z)=v_\pi(z)\), a unit that is a norm from \(\K_p^{\times}\) is the norm of a
	unit. Hence the class of \(u\) modulo \((\Z_p^{\times})^{2}\) is the class of the Gram
	determinant modulo \(\Nm(\K_p^{\times})\), an invariant of the Hermitian space; if \(L'\)
	has a basis \(e'_1,e'_2\) with \(H=\langle1,u'\rangle\) and \(u'=uc^{2}\),
	\(c\in\Z_p^{\times}\), the map \(e_1\mapsto e'_1\), \(e_2\mapsto c^{-1}e'_2\) is an isometry,
	hence an isomorphism by Lemma~\ref{lem:herm}. If \(-u=c^{2}\), the basis \(e_1,c^{-1}e_2\)
	has Gram matrix \(\langle1,-1\rangle\), and \(f_1=e_1+c^{-1}e_2\),
	\(f_2=(e_1-c^{-1}e_2)/2\) is a hyperbolic basis. Suppose that \(-u\) is not a square. The
	inclusion \(\subset\) holds as \(H(v,v)=-E(v,\pi v)\). Let \(v\notin L\), let \(k\ge1\) be
	minimal with \(\pi^{k}v\in L\), and write \(\pi^{k}v=a'e_1+b'e_2\); one of \(a',b'\) is a
	unit. With \(a_0,b_0\in\Z_p\) congruent to \(a',b'\) modulo \(\pi\),
	\(\Nm(a')+u\Nm(b')\equiv a_0^{2}+ub_0^{2}\pmod p\), which is a unit because \(-u\) is not a
	square modulo \(p\). So \(H(v,v)=p^{-k}(\Nm(a')+u\Nm(b'))\notin\Z_p\).
\end{proof}

\subsection{The \texorpdfstring{$2$}{2}-adic classes}\label{ss:twoadic}

In this subsection we prove that every polarised \(2\)-adic module is isomorphic to
exactly one module of Table~\ref{tab:classes}, and we determine the classes of the
products and of the Weil restrictions. Let
\((L,\pi,E)\) be a polarised \(2\)-adic module of sign \(\eps\)
(Definition~\ref{def:ladic}), \(V=L\otimes\Q\), \(\bar L=L/2L\), \(t\) the endomorphism
\(\pi-1\) of \(\bar L\), and \(e\) the reduction of \(E\) modulo \(2\), a non-degenerate
alternating form on \(\bar L\). For \(z=a+b\pi\in R_2\otimes\Q\) with \(a,b\in\Q_2\) put
\(c_\pi(z)=b\). We call the cells
\((4,\text{alternating})\), \((3,\text{not alternating})\),
\((2,\text{not alternating})\) and \((2,\text{alternating})\) \(1^{6}\), \(1^{4}2\),
\(1^{2}2^{2}\) and \(2^{3}\). These names come from \cite[Proposition~A.2(b)]{III}: for
the Jacobian of a curve of genus two the cell is the cycle type of the permutation induced
by the Frobenius on the six Weierstrass points; they play no other role here. For
\(\eps=-1\) the Hermitian form of \((L,\pi,E)\) is
\(H(x,y)=E(\pi x,y)+\pi E(x,y)\) (Lemma~\ref{lem:herm}); a basis of a free \(R_2\)- or
\(O_2\)-module carrying a Hermitian form has a Gram matrix, and a change of basis with
matrix \(P\) multiplies its determinant by \(\Nm(\det P)\). We use the following
elementary facts.
\begin{enumerate}[label=\textup{(F\arabic*)},ref=\textup{(F\arabic*)},leftmargin=*]
	\item\label{tw:F1} \(R_2/2R_2=\F_2[T]/(T^{2}-\eps p)=\F_2[t]/(t^{2})\) with
	\(t=\pi-1\), as \(\eps p\) is odd; and \(R_2\cap\Q_2=\Z_2\), hence
	\(R_2^{\times}\cap\Q_2=\Z_2^{\times}\), as \(R_2=\Z_2\oplus\Z_2\pi\). If
	\(x_1,\dots,x_r\) are elements of a finitely generated \(R_2\)-module \(M\) whose images
	generate \(M/2M\) over \(R_2\), then they generate \(M\): for \(M'=\sum R_2x_i\) one has
	\(M=M'+2M\), so \(M=M'\) by Nakayama's lemma over \(\Z_2\).
	\item\label{tw:F2} If \(M\ne0\) is a \(\pi\)-stable \(\Z_2\)-lattice with
	\((\pi-1)M\subset2M\), then \(\eps p\equiv1\pmod4\) and \(M\) is an \(O_2\)-module. Indeed
	\((\pi+1)M\subset(\pi-1)M+2M\subset2M\), so
	\((\eps p-1)M=(\pi-1)(\pi+1)M\subset2(\pi-1)M\subset4M\); and \(\xi=1+(\pi-1)/2\).
	\item\label{tw:F3} If \(\eps p\equiv1\pmod4\), then \(O_2=\Z_2\oplus\Z_2\xi\),
	\(R_2=\Z_2+2O_2\), and \(O_2\) is a discrete valuation ring or \(\Z_2\times\Z_2\); so a
	finitely generated torsion-free \(O_2\)-module \(M\) with \(M\otimes\Q\) free of rank
	\(r\) over \(R_2\otimes\Q\) is free of rank \(r\) (if \(O_2=\Z_2\times\Z_2\), apply this to the two
	idempotent components). Moreover \(O_2\cap\Q_2=\Z_2\), hence
	\(O_2^{\times}\cap\Q_2=\Z_2^{\times}\).
	\item\label{tw:F4} Let \(\eps=-1\). The conjugation of \(\K_2\) fixes exactly \(\Q_2\),
	and \(\Tr(R_2)=2\Z_2\). If \(p\equiv3\pmod4\), then \(\Tr(O_2)=\Z_2\) (as \(\Tr\xi=1\)),
	and every \(O_2\)-submodule \(I\) of \(\K_2\) with \(I\subset R_2\) lies in \(2O_2\): for
	\(z=a+2b\xi\in I\) (\(a,b\in\Z_2\)) also \(\xi z=-b(1+p)/2+(a+2b)\xi\) lies in
	\(R_2=\Z_2+2\Z_2\xi\), because \(\xi^{2}=\xi-(1+p)/4\); so \(a\) is even and \(z\in2O_2\).
\end{enumerate}

\begin{lemma}\label{lem:tw-dict}
	Let \(\eps=-1\), let \(V\) be a free \(\K_2\)-module of rank two with a Hermitian form
	\(H\) \textup(linear in the first variable, \(H(y,x)=\overline{H(x,y)}\)\textup), let
	\(L\subset V\) be a \(\pi\)-stable \(\Z_2\)-lattice with
	\(L=L^{\#}:=\{x\in V:H(x,L)\subset R_2\}\), and put \(E=c_\pi\circ H\). Then
	\((L,\pi,E)\) is a polarised \(2\)-adic module of sign \(-1\), and its Hermitian form is
	\(H\).
\end{lemma}

\begin{proof}
	Write \(H(x,y)=h_0+h_1\pi\) with \(h_0,h_1\in\Q_2\). As \(H(x,x)\) is fixed by the
	conjugation, \(H(x,x)\in\Q_2\) by \ref{tw:F4}, so \(E(x,x)=0\). Since
	\(\pi H(x,y)=-ph_1+h_0\pi\) and \(H(x,\pi y)=\bar\pi H(x,y)=ph_1-h_0\pi\), we get
	\(E(\pi x,y)=h_0=-E(x,\pi y)\) and \(H(x,y)=E(\pi x,y)+\pi E(x,y)\). For \(x\in V\), if
	\(E(x,L)\subset\Z_2\), then \(E(\pi x,y)=-E(x,\pi y)\in\Z_2\) for \(y\in L\), as
	\(\pi L\subset L\), so \(H(x,L)\subset R_2\); the converse is clear. Hence
	\(\{x\in V:E(x,L)\subset\Z_2\}=L^{\#}=L\): \(E\) is \(\Z_2\)-valued and perfect on \(L\).
	Finally \(\pi^{2}=-p\), and \(\pi\) has characteristic polynomial \((T^{2}+p)^{2}\) on
	\(V\cong\K_2^{2}\), because it has characteristic polynomial \(T^{2}+p\) on
	\(\K_2=\Q_2\oplus\Q_2\pi\).
\end{proof}

\begin{lemma}[cf.~{\cite[Lemma~A.8]{III}}]\label{lem:tw-cells}
	Let \((L,\pi,E)\) be a polarised \(2\)-adic module of sign \(\eps\).
	\begin{enumerate}[label=\textup{(\alph*)},leftmargin=*]
		\item \(t^{2}=0\) and \(d(L)=4-\operatorname{rank}t\in\{2,3,4\}\); \(L\) is
		alternating if \(d(L)=4\), and is not alternating if \(d(L)=3\).
		\item If \(\eps=+1\), then \(E(x,\pi x)=0\) for all \(x\in L\); so \(L\) is alternating
		and \(d(L)\in\{2,4\}\).
		\item \(d(L)=2\) if and only if \(L\) is a free \(R_2\)-module \textup(of rank
		two\textup).
		\item \(d(L)=4\) if and only if \((\pi-1)L\subset2L\); then \(\eps p\equiv1\pmod4\) and
		\(L\) is a free \(O_2\)-module of rank two.
	\end{enumerate}
\end{lemma}

\begin{proof}
	(a) On \(\bar L\) we have \(\pi^{2}=\eps p=1\) and \(2=0\), so \(t^{2}=\pi^{2}+1=0\);
	hence \(\operatorname{im}t\subset\ker t\), and \(\operatorname{rank}t\le2\). Let
	\(b(x,y)=e(x,ty)\). Reducing \(E(\pi x,y)=\eps E(x,\pi y)\) modulo \(2\) gives
	\(e(tx,y)=e(x,ty)\), so \(b(y,x)=e(y,tx)=e(tx,y)=b(x,y)\): \(b\) is symmetric, its
	radical is \(\ker t\) because \(e\) is non-degenerate, and
	\(b(x,x)=e(x,\pi x)-e(x,x)=e(x,\pi x)\). So \(L\) is alternating if and only if
	\(b(x,x)=0\) for all \(x\), and then \(b\) induces a non-degenerate alternating form on
	\(\bar L/\ker t\), whose dimension \(4-d(L)\) is therefore even. If \(d(L)=4\), then
	\(t=0\) and \(b=0\). (b) \(E(x,\pi x)=E(\pi x,x)=-E(x,\pi x)\). (c) If
	\(L\cong R_2^{2}\), then \(\bar L\cong(\F_2[t]/(t^{2}))^{2}\) by \ref{tw:F1}, and
	\(\ker t\) has dimension two. Conversely, let \(d(L)=2\). Then
	\(\operatorname{im}t=\ker t\) has dimension two; choose \(x,y\in L\) whose images span a
	complement \(W\) of \(\ker t\). As \(t\) maps \(W\) injectively onto
	\(\operatorname{im}t=\ker t\), the images of \(x,y,tx,ty\) span \(\bar L\), so
	\(L=R_2x+R_2y\) by \ref{tw:F1}, and \(R_2^{2}\to L\), \((a,b)\mapsto ax+by\), is a
	surjection between free \(\Z_2\)-modules of rank four, hence bijective. (d) \(d(L)=4\)
	means \(t=0\). Then \ref{tw:F2} and \ref{tw:F3} apply, since \(L\otimes\Q\) is free of
	rank two over \(R_2\otimes\Q\) (\S\ref{ss:ladic}).
\end{proof}

\begin{lemma}\label{lem:tw-split}
	Let \(\eps=-1\).
	\begin{enumerate}[label=\textup{(\alph*)},leftmargin=*]
		\item Let \((L,\pi,E)\) be a polarised \(2\)-adic module with Hermitian form \(H\),
		\(x\in L\) with \(H(x,x)\in\Z_2^{\times}\), and \(M=\{y\in L:H(y,x)=0\}\). Then
		\(L=R_2x\oplus M\), \(R_2x\cong R_2\), \(M\otimes\Q\) is free of rank one over \(\K_2\),
		and \(M=\{y\in M\otimes\Q:H(y,M)\subset R_2\}\).
		\item Let \(W\) be a free \(\K_2\)-module of rank one with a Hermitian form \(H\), and
		\(M\subset W\) a \(\pi\)-stable \(\Z_2\)-lattice with
		\(M=\{y\in W:H(y,M)\subset R_2\}\); let \(t\) be \(\pi-1\) on \(M/2M\). If \(t\ne0\),
		then \(M=R_2y\) with \(H(y,y)\in\Z_2^{\times}\). If \(t=0\), then \(p\equiv3\pmod4\) and
		\(M=O_2y\) with \(H(y,y)\in2\Z_2^{\times}\).
	\end{enumerate}
\end{lemma}

\begin{proof}
	(a) For \(y\in L\), \(y-H(y,x)H(x,x)^{-1}x\in M\) because \(H(y,x)\in R_2\); so
	\(L=R_2x+M\). If \(a\in\K_2\) and \(ax\in M\otimes\Q\), then \(aH(x,x)=H(ax,x)=0\), so
	\(a=0\). Hence the sum is direct, \(R_2x\cong R_2\), \(L\cap(M\otimes\Q)=M\), and
	\(V=\K_2x\oplus(M\otimes\Q)\) with \(\K_2x\cong\K_2\); as \(V\) is free of rank two,
	\(M\otimes\Q\) is free of rank one (count dimensions, on each idempotent component if
	\(\K_2=\Q_2\times\Q_2\)). If \(y\in M\otimes\Q\) and \(H(y,M)\subset R_2\), then
	\(H(y,L)=H(y,M)\subset R_2\), since \(H(y,x)=0\); so \(y\in L\cap(M\otimes\Q)=M\).
	Conversely \(H(M,M)\subset R_2\).

	(b) \(H\ne0\), since otherwise \(\{y:H(y,M)\subset R_2\}=W\), and the value of \(H\) at
	\((y,y)\) for a \(\K_2\)-basis \(y\) of \(W\) lies in \(\Q_2^{\times}\) by \ref{tw:F4}. The
	\(\F_2\)-space \(M/2M\) has dimension two. If \(t\ne0\), choose \(y\in M\) with
	\(t\bar y\ne0\); then \(\bar y,t\bar y\) are linearly independent, as \(t^{2}=0\), so they
	span \(M/2M\), and \(M=R_2y\) by \ref{tw:F1}; the map \(R_2\to M\), \(a\mapsto ay\), is
	bijective, as both have rank two over \(\Z_2\), and \(y\) is a \(\K_2\)-basis of \(W\).
	With \(c=H(y,y)\in\Q_2^{\times}\) we have \(H(sy,R_2y)=scR_2\) for \(s\in\K_2\), so
	\(M=\{sy:sc\in R_2\}=c^{-1}R_2y\), that is, \(c\in R_2^{\times}\cap\Q_2=\Z_2^{\times}\)
	(\ref{tw:F1}). If \(t=0\), then \(-p\equiv1\pmod4\) and \(M\) is an \(O_2\)-module by
	\ref{tw:F2}, free of rank one by \ref{tw:F3}: \(M=O_2y\). With \(c=H(y,y)\),
	\(H(sy,O_2y)=scO_2\) is an \(O_2\)-module, so it lies in \(R_2\) if and only if
	\(sc\in2O_2\), by \ref{tw:F4}. Hence \(M=2c^{-1}O_2y\), that is,
	\(c\in2(O_2^{\times}\cap\Q_2)=2\Z_2^{\times}\).
\end{proof}

\begin{lemma}\label{lem:tw-hyp}
	Let \(\eps=-1\), and let \(L\) be a free \(R_2\)-module of rank two with a Hermitian
	form \(H\) on \(L\otimes\Q\) such that \(L=L^{\#}\) and \(H(x,x)\in2\Z_2\) for all
	\(x\in L\). Then \(L\) has a hyperbolic basis.
\end{lemma}

\begin{proof}
	Let \(e_1,e_2\) be a basis. Its Gram matrix \(\Xi\) is Hermitian and invertible over
	\(R_2\), because \(L=L^{\#}\); so \(\det\Xi\in R_2^{\times}\cap\Q_2=\Z_2^{\times}\). Write
	\(\Xi=\bigl(\begin{smallmatrix}2\alpha&\beta\\ \bar\beta&2\gamma\end{smallmatrix}\bigr)\)
	with \(\alpha,\gamma\in\Z_2\). Then \(\Nm(\beta)=4\alpha\gamma-\det\Xi\) is a unit, so
	\(\beta\in R_2^{\times}\); replacing \(e_2\) by \(\bar\beta^{-1}e_2\) we may assume
	\(\beta=1\). For \(x=(a+b\pi)e_1+e_2\) with \(a,b\in\Z_2\),
	\[
	H(x,x)=2\alpha\Nm(a+b\pi)+\Tr(a+b\pi)+2\gamma=2g(a),\qquad
	g(X)=\alpha X^{2}+X+\gamma+\alpha pb^{2}.
	\]
	Take \(b=0\) if \(\alpha\) is even, and \(b\in\{0,1\}\) with \(b\equiv\gamma\pmod2\) if
	\(\alpha\) is odd. Then \(g(a)\equiv(\alpha+1)a+\gamma+\alpha b\pmod2\) has a root modulo
	\(2\), and \(g'(a)=2\alpha a+1\) is a unit, so \(g\) has a root \(a\in\Z_2\) by Hensel's
	lemma, and \(H(x,x)=0\). Now \(e_1,x\) is a basis, and
	\(u=H(x,e_1)=2\alpha(a+b\pi)+1\in R_2^{\times}\). Put \(y=\bar u^{-1}e_1\), so that
	\(H(x,y)=1\), choose \(c\in R_2\) with \(\Tr(c)=-H(y,y)\), which is possible because
	\(H(y,y)\in2\Z_2=\Tr(R_2)\), and put \(f=y+cx\). Then \(H(f,f)=H(y,y)+\Tr(c)=0\) and
	\(H(x,f)=1\), and \(x,f\) is a basis, because \(f\equiv\bar u^{-1}e_1\) modulo \(R_2x\).
\end{proof}

\begin{proposition}\label{prop:tw-class}
	Let \((L,\pi,E)\) be a polarised \(2\)-adic module of sign \(\eps\).
	\begin{enumerate}[label=\textup{(\alph*)},leftmargin=*]
		\item The modules of Table~\textup{\ref{tab:classes}} with the given \(\eps\) and
		\(p\bmod4\) are polarised \(2\)-adic modules of sign \(\eps\) \textup(for \(\eps=-1\)
		with \(E=c_\pi\circ H\); for \(\eps=+1\) with
		\(E(x,y)=\Tr\bigl(\gamma(x_1y_2-x_2y_1)\bigr)\), where \(\gamma=\pi^{-1}\) for
		\(\cls O^{+}\) and \(\gamma=(2\pi)^{-1}\) for \(\cls R^{+}\)\textup), with the cells
		listed there. For \(\eps=-1\) the Gram determinants in the bases \(e_1,e_2\) of the
		table are \(4\) for \(\cls{OO}\), \(2\) for \(\cls{RO}\), \(1\) for
		\(\cls{RR}_{\mathrm n}\) and \(\cls N_{+}\), and \(-1\) for \(\cls{RR}_{\mathrm a}\),
		\(\cls N_{-}\) and \(\cls N_{\mathrm a}\).
		\item \((L,\pi,E)\) is isomorphic to exactly one of these modules. Two polarised
		\(2\)-adic modules of sign \(\eps\) with the same cell are isomorphic, except when
		\(\eps=-1\), \(p\equiv1\pmod4\) and the cell is \(1^{2}2^{2}\): then the class is
		\(\cls N_{+}\) if the Hermitian plane \(V\) is anisotropic, and \(\cls N_{-}\) if it is
		isotropic.
		\item Let \(\eps=-1\). Then \(L\) has a hyperbolic \(R_2\)-basis if and only if its
		cell is \(2^{3}\), that is, if and only if its class is \(\cls{RR}_{\mathrm a}\) or
		\(\cls N_{\mathrm a}\).
	\end{enumerate}
\end{proposition}

\begin{proof}
	(a) Let \(\eps=-1\). By Lemma~\ref{lem:tw-dict} we must check \(L=L^{\#}\). For
	\(\langle u_1,u_2\rangle\) on \(\mathfrak a_1e_1\oplus\mathfrak a_2e_2\) with
	\(\mathfrak a_i\in\{R_2,O_2\}\), \(x=x_1e_1+x_2e_2\) lies in \(L^{\#}\) if and only if
	\(u_ix_i\mathfrak a_i\subset R_2\) for \(i=1,2\); for \(u_i=\pm1\) and
	\(\mathfrak a_i=R_2\) this means \(x_i\in R_2\), and for \(u_i=2\) and
	\(\mathfrak a_i=O_2\) it means \(2x_iO_2\subset2O_2\) by \ref{tw:F4}, that is,
	\(x_i\in O_2\). For a hyperbolic basis of \(R_2^{2}\), \(H(x,ae_1)=x_2\bar a\) and
	\(H(x,ae_2)=x_1\bar a\), so again \(L^{\#}=L\). Let \(\eps=+1\) and
	\(\mathfrak o=O_2\) or \(R_2\). By Lemma~\ref{lem:sympl},
	\(\mathfrak o^{\vee}=\gamma\mathfrak o\) for the given \(\gamma\). The form \(E\) is
	alternating, \(E(\pi x,y)=\Tr(\pi\gamma(x_1y_2-x_2y_1))=E(x,\pi y)\), and for
	\(x=x_1e_1+x_2e_2\in V\) we have \(E(x,ae_2)=\Tr(\gamma x_1a)\) and
	\(E(x,ae_1)=-\Tr(\gamma x_2a)\); so \(E(x,L)\subset\Z_2\) if and only if
	\(\gamma x_i\in\mathfrak o^{\vee}\), that is, \(x_i\in\mathfrak o\). Hence \(E\) is perfect
	on \(L\), and the characteristic polynomial of \(\pi\) is \((T^{2}-p)^{2}\), as
	\(V\cong(R_2\otimes\Q)^{2}\). The cells: \(t\) has a kernel of dimension one on \(R_2/2R_2\) and is
	zero on \(O_2/2O_2\), as \(\pi-1=2(\xi-1)\); this gives \(d\). For
	\(\langle u_1,u_2\rangle\), \(H(x,x)=u_1\Nm(x_1)+u_2\Nm(x_2)\), which is odd for \(x=e_1\)
	if \(u_1=1\), and lies in \(2\Z_2\) for \(\langle2,2\rangle\); for a hyperbolic basis over
	\(R_2\), \(H(x,x)=\Tr(x_1\bar x_2)\in2\Z_2\) by \ref{tw:F4}; and \(H(x,x)=-E(x,\pi x)\).
	For \(\eps=+1\) every \(L\) is alternating (Lemma~\ref{lem:tw-cells}(b)). The Gram
	determinants are read off.

	(b) Isomorphic modules have the same cell, and the modules of the table with given
	\(\eps\) and \(p\bmod4\) have pairwise distinct cells, except \(\cls N_{+}\) and
	\(\cls N_{-}\). So it suffices to show: (i) \(L\) is isomorphic to a module of the table
	with the same cell; (ii) \(\cls N_{+}\) and \(\cls N_{-}\) are not isomorphic, the
	Hermitian plane of \(\cls N_{+}\) is anisotropic and that of \(\cls N_{-}\) is isotropic.
	Let \(\eps=-1\), and let \(H\) be the Hermitian form of \(L\), so that \(L=L^{\#}\),
	\(H(L,L)\subset R_2\) and \(H(x,x)=-E(x,\pi x)\in R_2\cap\Q_2=\Z_2\) for \(x\in L\)
	(Lemma~\ref{lem:herm}); \(L\) is alternating if and only if \(H(x,x)\in2\Z_2\) for all
	\(x\in L\). By Lemma~\ref{lem:tw-cells}, \(d(L)\in\{2,3,4\}\), and \(d(L)=4\) only if
	\(p\equiv3\pmod4\); if \(p\equiv1\pmod4\), then \(R_2\) is a discrete valuation ring
	(Lemma~\ref{lem:norms}(b)), so \(L\) is free over \(R_2\) and \(d(L)=2\). Hence the
	following four cases cover all \(L\).

	\emph{Case \(p\equiv3\pmod4\), \(d(L)=4\).} By Lemma~\ref{lem:tw-cells}(d), \(L\) is a
	free \(O_2\)-module. For \(x\in V\), \(H(x,L)\) is an \(O_2\)-module, so
	\(H(x,L)\subset R_2\) if and only if \(H(x,L)\subset2O_2\) (\ref{tw:F4}). Hence \(h=H/2\)
	is an \(O_2\)-valued Hermitian form on \(L\), and \(L=\{x\in V:h(x,L)\subset O_2\}\). Let
	\(f_1,f_2\) be an \(O_2\)-basis of \(L\) and \(\Xi_h\) the Gram matrix of \(h\) in it; as
	\(\sum x_if_i\in L\) if and only if \((x_1,x_2)\Xi_h\in O_2^{2}\), the matrix \(\Xi_h\) is
	invertible and \(O_2^{2}\Xi_h^{-1}=O_2^{2}\), that is, \(\Xi_h\in\GL_2(O_2)\). The vector
	\(x=a_1f_1+a_2f_2\) with \((a_1,a_2)=(1,0)\,\Xi_h^{-1}\) has \(h(x,f_1)=1\); for
	\(x'=\xi f_1\) we get \(h(x,x')=\bar\xi\) and \(\Tr h(x,x')=1\) (\ref{tw:F4}). As
	\(\Tr h(x,x')=h(x+x',x+x')-h(x,x)-h(x',x')\), some \(z\in L\) has
	\(h(z,z)\in O_2\cap\Q_2=\Z_2\) odd. The map \(y\mapsto y-h(y,z)h(z,z)^{-1}z\) projects
	\(L\) onto \(M'=\{y\in L:h(y,z)=0\}\), and the arguments of Lemma~\ref{lem:tw-split}(a),
	with \(O_2\) and \(h\) in place of \(R_2\) and \(H\), show that \(L=O_2z\oplus M'\), that
	\(M'\otimes\Q\) is free of rank one over \(\K_2\), and that
	\(M'=\{y\in M'\otimes\Q:h(y,M')\subset O_2\}\). By \ref{tw:F3}, \(M'=O_2w\); with
	\(c=h(w,w)\), which lies in \(\Q_2\) and is not zero, since otherwise \(h\) would vanish
	on \(M'\otimes\Q\), the last equality reads \(M'=c^{-1}O_2w\), so
	\(c\in O_2^{\times}\cap\Q_2=\Z_2^{\times}\). Since
	\(\Nm(O_2^{\times})\supset\Nm(R_2^{\times})=\Z_2^{\times}\) (Lemma~\ref{lem:norms}(a)),
	after multiplying \(z\) and \(w\) by units we get \(h=\langle1,1\rangle\), that is,
	\(H=\langle2,2\rangle\) on \(O_2e_1\oplus O_2e_2\): the class \(\cls{OO}\).

	\emph{Case \(p\equiv3\pmod4\), \(d(L)=3\).} \(L\) is not alternating
	(Lemma~\ref{lem:tw-cells}(a)); take \(x\in L\) with \(H(x,x)\in\Z_2^{\times}\), and
	\(L=R_2x\oplus M\) as in Lemma~\ref{lem:tw-split}(a). Then
	\(\bar L=R_2x/2R_2x\oplus M/2M\) as \(\F_2[t]\)-modules, and \(\ker t\) has dimension one
	on \(R_2x/2R_2x\cong R_2/2R_2\), so \(t=0\) on \(M/2M\). By
	Lemma~\ref{lem:tw-split}(b), \(M=O_2y\) with \(H(y,y)\in2\Z_2^{\times}\). By
	Lemma~\ref{lem:norms}(a) there are \(a,b\in R_2^{\times}\) with \(\Nm(a)H(x,x)=1\) and
	\(\Nm(b)H(y,y)=2\); in the basis \(ax,by\), \(H=\langle1,2\rangle\) on
	\(R_2e_1\oplus O_2e_2\): the class \(\cls{RO}\).

	\emph{Case \(d(L)=2\), \(L\) not alternating.} \(L\) is free over \(R_2\)
	(Lemma~\ref{lem:tw-cells}(c)). Take \(x\) and \(L=R_2x\oplus M\) as before; now
	\(\ker t\) has dimension one on \(M/2M\), so \(M=R_2y\) with \(H(y,y)\in\Z_2^{\times}\)
	(Lemma~\ref{lem:tw-split}(b)), and \(H=\langle u_1,u_2\rangle\) with
	\(u_i\in\Z_2^{\times}\). If \(p\equiv3\pmod4\), then \(u_i\in\Nm(R_2^{\times})\)
	(Lemma~\ref{lem:norms}(a)), and rescaling gives \(\langle1,1\rangle\): the class
	\(\cls{RR}_{\mathrm n}\). If \(p\equiv1\pmod4\), then
	\(\Z_2^{\times}=\pm(1+4\Z_2)=\pm\Nm(R_2^{\times})\) (Lemma~\ref{lem:norms}(b)), and
	rescaling and permuting gives \(\langle1,1\rangle\), \(\langle1,-1\rangle\) or
	\(\langle-1,-1\rangle\). In \(\langle1,1\rangle\) let \(\varpi=\pi-1\),
	\(v=e_1+\varpi e_2\) and \(w=-\bar\varpi e_1+e_2\). Then
	\(H(v,v)=H(w,w)=1+\Nm(\varpi)=2+p\) and \(H(v,w)=0\), and \(v,w\) is a basis, as the change
	of basis has determinant \(1+\Nm(\varpi)=2+p\in\Z_2^{\times}\); since
	\(-(2+p)\in1+4\Z_2=\Nm(R_2^{\times})\), \(\langle1,1\rangle\cong\langle-1,-1\rangle\). So the
	class is \(\cls N_{+}\) or \(\cls N_{-}\).

	\emph{Case \(d(L)=2\), \(L\) alternating.} \(L\) is free over \(R_2\), and
	Lemma~\ref{lem:tw-hyp} gives a hyperbolic basis: the class \(\cls{RR}_{\mathrm a}\) or
	\(\cls N_{\mathrm a}\).

	Let \(\eps=+1\). By Lemma~\ref{lem:tw-cells}(b), \(L\) is alternating and
	\(d(L)\in\{2,4\}\). If \(d(L)=2\), \(L\) is free over \(R_2\)
	(Lemma~\ref{lem:tw-cells}(c)), and by Lemma~\ref{lem:sympl} it has an \(R_2\)-basis in
	which \(E=\Tr\circ\Psi\) with \(\Psi=(2\pi)^{-1}\det\): the class \(\cls R^{+}\). If
	\(d(L)=4\), then \(p\equiv1\pmod4\) and \(L\) is free over \(O_2\)
	(Lemma~\ref{lem:tw-cells}(d)), and Lemma~\ref{lem:sympl} gives an \(O_2\)-basis with
	\(\Psi=\pi^{-1}\det\): the class \(\cls O^{+}\). This proves (i).

	(ii) An isomorphism maps an \(R_2\)-basis to an \(R_2\)-basis and preserves \(H\)
	(Lemma~\ref{lem:herm}), so the Gram determinant modulo \(\Nm(R_2^{\times})=1+4\Z_2\) is
	an invariant, and it is \(1\) for \(\cls N_{+}\) and \(-1\) for \(\cls N_{-}\). The plane
	of \(\cls N_{-}\) is isotropic, as \(H(e_1+e_2,e_1+e_2)=0\). That of \(\cls N_{+}\) is
	anisotropic: if \(\Nm(z_1)+\Nm(z_2)=0\) with \((z_1,z_2)\ne0\), then \(z_1,z_2\ne0\), as
	\(\K_2\) is a field, and \(z_1/z_2\) has norm \(-1\), so it is a unit with norm
	\(-1\notin1+4\Z_2\), which contradicts Lemma~\ref{lem:norms}(b).

	(c) A hyperbolic \(R_2\)-basis makes \(L\) free over \(R_2\), so \(d(L)=2\), and
	\(H(x,x)=\Tr(x_1\bar x_2)\in2\Z_2\), so \(L\) is alternating; by (b) the class is
	\(\cls{RR}_{\mathrm a}\) or \(\cls N_{\mathrm a}\). Conversely these classes have
	hyperbolic bases by definition.
\end{proof}

\begin{proposition}[cf.~{\cite[Proposition~A.2(b) and Lemma~A.9]{III}}]\label{prop:tw-prodwr}
	\begin{enumerate}[label=\textup{(\alph*)},leftmargin=*]
		\item Let \((A,\theta)\in\cA_{-1}\) be a product \(E_1\times E_2\) of elliptic curves
		over \(\Fp\) with the product polarisation. Then each \(T_2E_i\) is \(R_2y_i\) with
		\(H(y_i,y_i)\in\Z_2^{\times}\), or \(O_2y_i\) with \(H(y_i,y_i)\in2\Z_2^{\times}\), and
		the latter occurs only if \(p\equiv3\pmod4\). The class of \((A,\theta)\) is
		\(\cls{OO}\), \(\cls{RO}\) or \(\cls{RR}_{\mathrm n}\) if \(p\equiv3\pmod4\), according
		as two, one or none of the \(T_2E_i\) are \(O_2\)-modules, and \(\cls N_{+}\) or
		\(\cls N_{-}\) if \(p\equiv1\pmod4\). In particular \((A,\theta)\) is not hyperbolic
		at \(2\).
		\item Let \((A,\theta)\in\cA_\eps\) be a Weil restriction. Then \(T_2A\) is free over
		\(R_2\), and its class is \(\cls{RR}_{\mathrm a}\) if \(\eps=-1\) and
		\(p\equiv3\pmod4\), \(\cls N_{\mathrm a}\) if \(\eps=-1\) and \(p\equiv1\pmod4\), and
		\(\cls R^{+}\) if \(\eps=+1\). In particular, for \(\eps=-1\), \((A,\theta)\) is
		hyperbolic at \(2\).
	\end{enumerate}
	Products of elliptic curves with the product polarisation lie only in \(\cA_{-1}\)
	\textup(Lemma~\textup{\ref{lem:Aeps}(b)}\textup), so the products and the Weil
	restrictions in \(\cA_{-1}\) have different classes.
\end{proposition}

\begin{proof}
	(a) Let \(L=T_2A=M_1\oplus M_2\) with \(M_i=T_2E_i\). The summands are stable under
	\(\pi=\pi_{E_1}\times\pi_{E_2}\) and orthogonal for \(E=E_\theta\), whose restriction to
	\(M_i\) is the perfect Weil form of \(E_i\) (Lemma~\ref{lem:weilres}(b), with \(f\) the
	identity); so they are orthogonal for \(H\), and, as in the proof of
	Lemma~\ref{lem:tw-dict}, \(M_i=\{y\in V_i:H(y,M_i)\subset R_2\}\), where
	\(V_i=M_i\otimes\Q\). The \(\K_2\)-module \(V_i\) has dimension two over \(\Q_2\); it is free
	of rank one. This is clear if \(\K_2\) is a field. If \(\K_2=\Q_2\times\Q_2\), the two
	eigenspaces of \(\pi\) on \(V_i\) are isotropic for \(E\), because
	\(sE(x,y)=E(\pi x,y)=-E(x,\pi y)=-sE(x,y)\) for \(x,y\) in the eigenspace of an eigenvalue
	\(s\ne0\); as \(E\) is non-degenerate on \(V_i\), both have dimension one. So
	Lemma~\ref{lem:tw-split}(b) applies to \(M_i\subset V_i\), which gives the first
	assertion. If \(p\equiv3\pmod4\) and both \(M_i\) are \(O_2\)-modules, then
	\((\pi-1)L\subset2L\), so \(d(L)=4\) and the class is \(\cls{OO}\) by
	Proposition~\ref{prop:tw-class}(b). If \(M_1=R_2y_1\) and \(M_2=O_2y_2\), then \(\ker t\)
	has dimension \(1+2\) on \(\bar L=M_1/2M_1\oplus M_2/2M_2\), so \(d(L)=3\) and the class is
	\(\cls{RO}\). If \(M_i=R_2y_i\) for \(i=1,2\), then \(L\) is free over \(R_2\), so
	\(d(L)=2\), and \(L\) is not alternating because \(H(y_1,y_1)\) is odd; the class is
	\(\cls{RR}_{\mathrm n}\) if \(p\equiv3\pmod4\) and \(\cls N_{\pm}\) if \(p\equiv1\pmod4\).
	None of these classes is \(\cls{RR}_{\mathrm a}\) or \(\cls N_{\mathrm a}\), so
	Proposition~\ref{prop:tw-class}(c) gives the last assertion.

	(b) By Lemma~\ref{lem:weilres}(e),(b),(d), over \(\bar\F_p\) we have \(A=E_1\times E_2\)
	with the product polarisation and \(\pi_A(x,z)=(\varphi'z,\varphi x)\), where
	\(\varphi\colon E_1\to E_2\) is an isogeny of degree \(p\). The Tate module does not
	change under extension of the base field, so \(T_2A=T_2E_1\oplus T_2E_2\), orthogonally
	for \(E=E_\theta\) (Lemma~\ref{lem:weilres}(b)), with \(\pi(x,z)=(\varphi'z,\varphi x)\).
	The map \(\varphi\colon T_2E_1\to T_2E_2\) is bijective, because \(\hat\varphi\varphi\) and
	\(\varphi\hat\varphi\) are multiplication by \(p\in\Z_2^{\times}\). Let \(g_1,g_2\) be a
	\(\Z_2\)-basis of \(T_2E_1\) with \(E(g_1,g_2)=1\), and \(x=(g_1,0)\), \(y=(g_2,0)\). Then
	\(\pi x=(0,\varphi g_1)\) and \(\pi y=(0,\varphi g_2)\), so \(x,\pi x,y,\pi y\) is a
	\(\Z_2\)-basis of \(T_2A\), and \(x,y\) is an \(R_2\)-basis. If \(\eps=+1\), then
	\(d(T_2A)=2\) by Lemma~\ref{lem:tw-cells}(c), and the class is \(\cls R^{+}\) by
	Proposition~\ref{prop:tw-class}(b). Let \(\eps=-1\). By the orthogonality of \(T_2E_1\)
	and \(T_2E_2\), \(H(x,x)=-E(x,\pi x)=0\), \(H(y,y)=0\) and
	\(H(x,y)=E(\pi x,y)+\pi E(x,y)=\pi\). As \(\pi^{-1}=-\pi/p\in R_2\), \(\pi\) is a unit of \(R_2\), and we may put
	\(f=-\pi^{-1}y\); then \(H(x,f)=\overline{(-\pi^{-1})}\,\pi=1\) and \(H(f,f)=0\), so
	\(x,f\) is a hyperbolic \(R_2\)-basis, and the class is \(\cls{RR}_{\mathrm a}\) or
	\(\cls N_{\mathrm a}\) by Proposition~\ref{prop:tw-class}(c).
\end{proof}

\begin{remark}\label{rem:tw-lit}
	For \(\eps=-1\) the relation \(E(\pi x,y)=E(x,\bar\pi y)\) says that \((L,E)\) is a
	self-dual skew-Hermitian \(R_2\)-module of \(\Z_2\)-rank four in the sense of
	\cite[\S1]{Yu2012}, with the same isomorphisms; conversely, for such modules the
	condition on the characteristic polynomial in Definition~\ref{def:ladic} is automatic,
	cf.\ \cite[\S4.1]{Yu2012}. For \(p\equiv3\pmod4\) the number of classes, four, is the case
	\(n=2\) of \cite[Theorems~1.1 and~1.2]{Yu2012}, where it is \(m_0+m_1+m_2=1+1+2\) by
	\cite[(1.1) and Lemma~4.7]{Yu2012}; in the decompositions \(M\cong M_1\oplus L_h^{s}\)
	and \(M\cong M_1\oplus L_0^{s}\) of \cite[Corollaries~4.6 and~5.8]{Yu2012}, \(M_1\) is free
	over \(R_2\) and \(L_h\), \(L_0\) are isomorphic to \(O_2\) as \(R_2\)-modules, as in
	Table~\ref{tab:classes}; and the Gram matrices of the table are those of
	\cite[Definitions~4.5 and~4.7 and Propositions~4.6 and~4.10]{LinXueYu}, where
	Lemma~\ref{lem:tw-hyp} is \cite[Lemma~4.9]{LinXueYu}. For \(p\equiv1\pmod4\), \(R_2\) is
	the ring of integers of a ramified quadratic extension of \(\Q_2\), and the three classes
	are the unimodular planes of Jacobowitz's classification (cf.~\cite{Jacobowitz}), in the
	form of \cite[Propositions~2.12(2) and~2.13(1) and Theorem~2.14]{Yu2012}: such a plane is
	determined by its norm ideal and its determinant modulo \(\Nm(R_2^{\times})\). For
	\(\eps=+1\) the classes \(\cls R^{+}\) and \(\cls O^{+}\) are the self-dual free
	\(R_2\)-lattices and the self-dual \(O_2\)-lattices of
	\cite[Lemmas~8.4 and~8.1]{XueYu2020}, and, if \(p\equiv1\pmod4\), the proof of
	\cite[Proposition~3.2.5]{XueYu2020} shows that no self-dual lattice is isomorphic to
	\(R_2\oplus O_2\) as an \(R_2\)-module.
\end{remark}

\subsection{A Hasse principle}\label{ss:hasse}

\begin{lemma}\label{lem:hasse}
	Let \(s\) and \(s'\) be positive definite Hermitian forms on \(\K^{2}\). If
	\(\det s'/\det s\) is a norm from \(\K_\ell\) for every prime \(\ell\ne p\), then \(s\) and
	\(s'\) are isometric.
\end{lemma}

\begin{proof}
	Let \(d=\det s'/\det s\); it is a positive rational number, as one sees by diagonalising
	\(s\) and \(s'\). For every place \(v\ne p\) of \(\Q\), \(d\) is a norm from
	\(\K\otimes\Q_v\): at the primes by hypothesis, at \(\infty\) because \(d>0\). By the Hasse
	norm theorem in the form that requires local norms at all places but one
	\cite[Theorem~26.8.23]{Voight} (the remaining place is covered by the product formula
	for the Hilbert symbol \cite[Proposition~14.2.1]{Voight}), \(d\in\Nm(\K^{\times})\), so \(-\det s\) and
	\(-\det s'\) have the same class in \(\Q^{\times}/\Nm(\K^{\times})\). The two forms have
	dimension two and the same index \(2\) at the real place, which does not split in \(\K\);
	by Landherr's theorem \cite[Theorem~2.2(i)]{Shimura08} they are isometric.
\end{proof}

\subsection{The endomorphism algebra}\label{ss:genus}

\begin{lemma}[cf.~the proof of {\cite[Lemma~A.17]{III}}]\label{lem:genus}
	Let \((A_0,\theta_0)\in\cA_{-1}\), \(B=\End^{0}_{\Fp}(A_0)\), and \(\dagger\) the Rosati
	involution of \(\theta_0\).
	\begin{enumerate}[label=\textup{(\alph*)},leftmargin=*]
		\item There is an isomorphism \(B\cong M_2(\K)\) under which \(\pi_{A_0}\) corresponds
		to the scalar \(\sqrt{-p}\).
		\item For such an isomorphism there is a positive definite Hermitian form \(s_0\) on
		\(\K^{2}\), unique up to a factor in \(\Q_{>0}\), whose adjoint involution is
		\(\dagger\): writing \(s_0\) also for its Gram matrix, \(s_0(x,y)=y^{*}s_0x\) and
		\(b^{\dagger}=s_0^{-1}b^{*}s_0\), where \(b^{*}=\bar b^{\mathsf T}\).
		\item Let \((A,\theta)\in\cA_{-1}\) and let \(\varphi_1\colon A\to A_0\) be an
		\(\Fp\)-quasi-isogeny. Then \((\varphi_1^{-1})^{*}\theta=\theta_0a\) with \(a\in B\) such
		that \(s_0a\) is a positive definite Hermitian form, and for \(g\in B^{\times}\) the
		quasi-isogeny \(g\varphi_1\) pulls \(\theta_0\) back to \(\theta\) if and only if
		\(g^{\dagger}g=a\).
	\end{enumerate}
\end{lemma}

\begin{proof}
	(a) By Lemma~\ref{lem:ssec}(a) there is a supersingular elliptic curve \(E/\Fp\), and
	\(\pi_E^{2}=-p\) and \(\End^{0}_{\Fp}(E)=\Q(\pi_E)\cong\K\). As \(E\times E\), with the
	product polarisation, is an object of \(\cA_{-1}\) (Lemma~\ref{lem:ssec}(c)), the surfaces
	\(A_0\) and \(E\times E\) have the same characteristic polynomial \((T^{2}+p)^{2}\) of
	Frobenius (Lemma~\ref{lem:Aeps}(a)), so they are \(\Fp\)-isogenous by Tate's theorem
	\cite[Chapter~2, p.~526]{Waterhouse69}. An \(\Fp\)-quasi-isogeny \(u\colon A_0\to E\times E\)
	gives \(B\cong\End^{0}_{\Fp}(E\times E)=M_2(\Q(\pi_E))\) \cite[Chapter~2,
	p.~526]{Waterhouse69}, \(b\mapsto ubu^{-1}\), and it maps \(\pi_{A_0}\) to
	\(\pi_{E\times E}=\pi_E\), because \(u\) commutes with the Frobenius endomorphisms.

	(b) By Lemma~\ref{lem:Aeps}(a), \(\pi_{A_0}^{\dagger}=-\pi_{A_0}\), so \(\dagger\) induces
	the conjugation on the centre \(\K\). Hence \(b\mapsto(b^{\dagger})^{*}\), a composite of
	two anti-automorphisms that both induce the conjugation on \(\K\), is a \(\K\)-algebra
	automorphism of \(M_2(\K)\), and by the Skolem--Noether theorem
	\cite[Corollary~7.7.4]{Voight} there is \(s\in\GL_2(\K)\) with
	\(b^{\dagger}=s^{-1}b^{*}s\) for all \(b\). As \(\dagger\) is an involution,
	\(s^{-1}s^{*}\) is central, \(s^{*}=cs\) with \(c\in\K^{\times}\), and
	\(s=\bar cs^{*}=\bar ccs\), so \(\Nm(c)=1\). By Hilbert's Theorem~90, \(c=y/\bar y\) with
	\(y\in\K^{\times}\), and \(s_0=ys\) satisfies \(s_0^{*}=s_0\) and
	\(b^{\dagger}=s_0^{-1}b^{*}s_0\); this is the identity \(s_0(bx,y)=s_0(x,b^{\dagger}y)\). If
	\(s_1\) is another such form, \(s_1s_0^{-1}\) commutes with \(M_2(\K)\), so \(s_1=zs_0\)
	with \(z\in\K^{\times}\), and \(z=\bar z\) as both forms are Hermitian. In a basis of
	\(\K^{2}\) in which \(s_0=\langle\alpha,\beta\rangle\), with \(\alpha,\beta\in\Q^{\times}\) (a
	change of basis conjugates the isomorphism of (a) and transforms \(s_0\) accordingly),
	the matrix \(b=e_{12}\) satisfies \(b^{\dagger}=(\alpha/\beta)e_{21}\) and
	\(bb^{\dagger}=(\alpha/\beta)e_{11}\). The idempotents \(e_{11}\) and \(e_{22}=1-e_{11}\) are
	conjugate in \(B\), so each has trace \(2\) on the four-dimensional space
	\(T_\ell A_0\otimes\Q\), and \(\Tr(bb^{\dagger})=2\alpha/\beta\). This is positive by
	\S\ref{ss:conv}, so \(s_0\) is definite, and after a change of sign it is positive
	definite, unique up to a factor in \(\Q_{>0}\).

	(c) Let \(\lambda=(\varphi_1^{-1})^{*}\theta\). There is an integer \(m\ge1\) such that
	\(f=m\varphi_1^{-1}\colon A_0\to A\) is an isogeny, and \(\lambda=m^{-2}f^{*}\theta\) is
	a \(\Q\)-polarisation, as \(f^{*}\theta\) is a polarisation. Put
	\(a=\theta_0^{-1}\lambda\in B\). As \(\lambda\) and \(\theta_0\) are symmetric,
	\(a^{\dagger}=\theta_0^{-1}\lambda\theta_0^{-1}\theta_0=a\), so \(h=s_0a\) satisfies
	\(h^{*}=a^{*}s_0=s_0a^{\dagger}=h\): it is a Hermitian form. The Rosati involution of
	\(\lambda\) is \(b\mapsto\lambda^{-1}b^{\vee}\lambda=a^{-1}b^{\dagger}a=h^{-1}b^{*}h\), so the
	argument of (b), with \(h\) in place of \(s_0\), shows that \(h\) is definite. For
	\(t\in\Q_{>0}\), \(\lambda+t\theta_0\) is a \(\Q\)-polarisation, since
	\(\lambda_{\mathcal L}+\lambda_{\mathcal M}=\lambda_{\mathcal L\otimes\mathcal M}\) and
	\(\mathcal L\otimes\mathcal M\) is ample for ample \(\mathcal L,\mathcal M\); its element is
	\(a+t\), so \(h+ts_0\) is definite for every \(t\in\Q_{>0}\). If \(h\) were negative
	definite, then for \(v\in\K^{2}\smallsetminus\{0\}\) and \(t=-h(v,v)/s_0(v,v)\in\Q_{>0}\) we
	would have \((h+ts_0)(v,v)=0\). So \(s_0a=h\) is positive definite. Finally
	\((g\varphi_1)^{*}\theta_0=\varphi_1^{\vee}\theta_0g^{\dagger}g\varphi_1\) by
	\S\ref{ss:conv}, and \(\theta=\varphi_1^{*}\lambda=\varphi_1^{\vee}\theta_0a\varphi_1\); these
	agree if and only if \(g^{\dagger}g=a\).
\end{proof}

\subsection{Adjointness and the quaternion algebra}\label{ss:quatB}

\begin{lemma}[cf.~{\cite[Lemma~A.20(a)--(c)]{III}}]\label{lem:quat}
	Let \((A_0,\theta_0)\in\cA_{-1}\), with \(B\), \(\dagger\) and \(s_0\) as in
	Lemma~\textup{\ref{lem:genus}}, and for a prime \(\ell\) let \(V_\ell=T_\ell A_0\otimes\Q\),
	with the form \(H\) of Lemma~\textup{\ref{lem:herm}}. Then \(B\otimes\Q_\ell\) is the
	algebra of the \(\K_\ell\)-linear endomorphisms of \(V_\ell\), and \(\dagger\) is the adjoint
	involution of \(E_{\theta_0}\) and of \(H\). For \(b\in M_2(\K)\) let
	\(\bar b=\operatorname{tr}(b)-b\) be its adjugate matrix.
	\begin{enumerate}[label=\textup{(\alph*)},leftmargin=*]
		\item \(\Bq=\{b\in M_2(\K):b^{\dagger}=\bar b\}\) is a definite quaternion algebra over
		\(\Q\) with \(\Bq\otimes\K=M_2(\K)\); its reduced norm is the determinant, and the group
		of the \(g\) with \(g^{\dagger}g=1\) and \(\det g=1\) is the group of the elements of
		reduced norm one of \(\Bq\), also after extension of scalars to any field containing
		\(\Q\).
		\item If \(V_\ell\) has a hyperbolic basis \(f_1,f_2\), then \(\Bq\otimes\Q_\ell\) is the
		algebra of the \(\Q_\ell\)-linear endomorphisms of \(V_0=\Q_\ell f_1\oplus\Q_\ell\pi f_2\),
		extended \(\K_\ell\)-linearly to \(V_\ell=V_0\otimes\K_\ell\).
		\item If \(\{v\in V_\ell:H(v,v)\in\Z_\ell\}\) is a lattice, then \(\Bq\otimes\Q_\ell\) is a
		division algebra.
	\end{enumerate}
\end{lemma}

\begin{proof}
	By Tate's theorem \cite[\S\S1.1--1.2]{Waterhouse69}, \(\End_{\Fp}(A_0)\otimes\Z_\ell\) is
	the ring of the \(\Z_\ell\)-linear endomorphisms of \(T_\ell A_0\) that commute with \(\pi\)
	(for \(\ell=p\): with \(F\) and \(V\), that is, with \(\pi\)); this gives the first
	assertion. Write \(E=E_{\theta_0}\). We show that \(E(bx,y)=E(x,b^{\dagger}y)\) for
	\(b\in B\) and \(x,y\in V_\ell\). For \(\ell\ne p\) this holds by \S\ref{ss:conv}. Let
	\(\ell=p\), and first let \(b^{\dagger}=-b\). Choose \(t\in\Q^{\times}\) such that \(1+tb\)
	and \(1-tb\) are invertible in \(B\), which excludes only finitely many \(t\), and put
	\(g=(1-tb)(1+tb)^{-1}\). As \(1+tb\) and \(1-tb\) commute,
	\(g^{\dagger}g=(1-tb)^{-1}(1+tb)(1-tb)(1+tb)^{-1}=1\), that is, \(g^{*}\theta_0=\theta_0\)
	(\S\ref{ss:conv}); so \(g\) is a \(\Q\)-isogeny from \((A_0,\theta_0)\) to itself in the
	sense of \cite[(2.6)]{XueYu2020}, and by \cite[\S2.6]{XueYu2020} (stated there for a
	simple isogeny class, which plays no role) it identifies \(T_pA_0\) with \(gT_pA_0\) in
	\((V_p,E)\): \(E(gx,gy)=E(x,y)\) for \(x,y\in V_p\). For \(x=(1+tb)u\) and \(y=(1+tb)v\)
	this reads \(E((1-tb)u,(1-tb)v)=E((1+tb)u,(1+tb)v)\); expanding both sides gives
	\(2t\bigl(E(bu,v)+E(u,bv)\bigr)=0\), so \(E(bu,v)=-E(u,bv)=E(u,b^{\dagger}v)\). Now let
	\(b^{\dagger}=b\). As \(\pi=\pi_{A_0}\) is central in \(B\) and \(\pi^{\dagger}=-\pi\)
	(Lemma~\ref{lem:Aeps}(a)), \(c=\pi^{-1}b\) satisfies \(c^{\dagger}=-c\), so, by the first
	case and \(E(\pi x,y)=-E(x,\pi y)\) (Lemma~\ref{lem:Aeps}(a)),
	\(E(bu,v)=E(\pi cu,v)=-E(cu,\pi v)=E(u,c\pi v)=E(u,b^{\dagger}v)\). Every \(b\in B\) is the
	sum of \((b+b^{\dagger})/2\) and \((b-b^{\dagger})/2\). As \(b\) commutes with \(\pi\),
	\(H(bx,y)=E(b\pi x,y)+\pi E(bx,y)=H(x,b^{\dagger}y)\), and this extends to
	\(B\otimes\Q_\ell\).

	(a) The maps \(b\mapsto b^{\dagger}\) and \(b\mapsto\bar b\) are anti-automorphisms of the
	ring \(M_2(\K)\); the first induces the conjugation on the scalars \(\K\), the second is
	\(\K\)-linear. For \(b\in M_2(\K)\), the scalar \(\operatorname{tr}(b)^{\dagger}\) is the
	conjugate of \(\operatorname{tr}(b)\), which is
	\(\operatorname{tr}(b^{*})=\operatorname{tr}(s_0^{-1}b^{*}s_0)=\operatorname{tr}(b^{\dagger})\);
	hence \((\bar b)^{\dagger}=\operatorname{tr}(b)^{\dagger}-b^{\dagger}
	=\operatorname{tr}(b^{\dagger})-b^{\dagger}=\overline{b^{\dagger}}\). So
	\(\tau(b)=(\bar b)^{\dagger}\) is a ring automorphism of order two which is semilinear for
	the conjugation, and \(\Bq\) is its fixed ring. By Galois descent for vector spaces
	(every \(b\) is \(b_1+\sqrt{-p}\,b_2\) with \(b_1=(b+\tau b)/2\),
	\(b_2=(b-\tau b)/(2\sqrt{-p})\) in \(\Bq\), and \(b_1+\sqrt{-p}\,b_2=0\) with \(b_i\in\Bq\)
	implies \(b_1-\sqrt{-p}\,b_2=0\)), the multiplication map \(\Bq\otimes_\Q\K\to M_2(\K)\) is
	an isomorphism. So \(\Bq\) is a quaternion algebra over \(\Q\)
	\cite[Corollary~7.1.2]{Voight}. The adjugate preserves \(\Bq\), as
	\(\tau(\bar b)=b^{\dagger}=\bar b\) for \(b\in\Bq\), and it is a standard involution of
	\(\Bq\): \(b+\bar b=\operatorname{tr}(b)\) and \(\bar bb=\det b\) lie in \(\K\cap\Bq=\Q\) (a
	scalar lies in \(\Bq\) if and only if it equals its conjugate). By uniqueness of the
	standard involution \cite[Corollary~3.4.4]{Voight}, the reduced norm of \(\Bq\) is
	\(\bar bb=\det b\). If \(g^{\dagger}g=1\), then \(\det g=1\) if and only if
	\(\bar g=g^{-1}=g^{\dagger}\), that is, \(g\in\Bq\); this holds over every field containing
	\(\Q\). The group of the \(g\in M_2(\K\otimes\mathbb R)\) with \(g^{\dagger}g=1\) is the
	unitary group of the positive definite form \(s_0\), which is compact; so the elements of
	reduced norm one of \(\Bq\otimes\mathbb R\) form a compact group, and
	\(\Bq\otimes\mathbb R\) is not \(M_2(\mathbb R)\): \(\Bq\) is definite.

	(b) For \(v=af_1+c\pi f_2\) and \(w=bf_1+d\pi f_2\) with \(a,b,c,d\in\Q_\ell\) we have
	\(H(v,w)=-\pi(ad-bc)\), that is, \(H=-\pi\det\) on \(V_0\) in the basis \((f_1,\pi f_2)\).
	For a \(\Q_\ell\)-linear endomorphism \(g\) of \(V_0\), \(\det(gv,w)=\det(v,\bar gw)\), so
	\(H(gv,w)=H(v,\bar gw)\) on \(V_0\), and, both sides being sesquilinear, on \(V_\ell\). So
	\(g^{\dagger}=\bar g\), and the algebra of these endomorphisms, of dimension four over
	\(\Q_\ell\), is contained in \(\Bq\otimes\Q_\ell\), which also has dimension four.

	(c) The unitary group of \((V_\ell,H)\) preserves the lattice
	\(P=\{v:H(v,v)\in\Z_\ell\}\), so it is compact, and so is its subgroup of the elements
	of reduced norm one of \(\Bq\otimes\Q_\ell\), by (a). As \(\SL_2(\Q_\ell)\) is not compact,
	\(\Bq\otimes\Q_\ell\) is not \(M_2(\Q_\ell)\), so it is a division algebra
	\cite[Main Theorem~5.4.4]{Voight}.
\end{proof}

\end{document}